\documentclass[11pt, oneside]{article} 

\usepackage{comment}
\usepackage[utf8]{inputenc}
\usepackage[T1]{fontenc}
\usepackage{xcolor} 
\usepackage{color} 

\usepackage{amsmath}
\usepackage{amssymb} 
\usepackage{mathrsfs} 
\usepackage{bm} 
\usepackage{bbm} 

\usepackage{amsthm} 
\theoremstyle{plain}
\newtheorem{theorem}{Theorem}[section] 
\newtheorem{corollary}[theorem]{Corollary} 

\newtheorem{lemma}[theorem]{Lemma}
\newtheorem{proposition}[theorem]{Proposition}
\newtheorem{remark}[theorem]{Remark}

\usepackage{algorithm2e} 
\SetKwInput{KwInputs}{Inputs}
\usepackage[noend]{algpseudocode}
\makeatletter
\def\BState{\State\hskip-\ALG@thistlm}
\makeatother

\usepackage{graphicx} 
\usepackage{subcaption} 

\usepackage{tikz} 
\usetikzlibrary{positioning ,shadows,matrix}

\usepackage[english]{babel} 

\usepackage[round , authoryear]{natbib} 
\usepackage[nottoc]{tocbibind} 

\usepackage{hyperref} 
\hypersetup{
    pdfpagemode={UseOutlines},
    bookmarksopen,
    pdfstartview={FitH},
    colorlinks,
    linkcolor={blue}, 
    citecolor={blue}, 
    urlcolor={blue} 
}

\usepackage[letterpaper,margin=1in]{geometry} 

\usepackage{enumitem} 

\def\iid{\overset{\textnormal{iid}}{\sim}} 
\DeclareMathOperator*{\argmax}{arg\,max} 
\DeclareMathOperator*{\argmin}{arg\,min} 

\makeatletter  
\@ifundefined{@currsizeindex} 
  {\RequirePackage{relsize}\let\dolarger\relsize} 
  {\def\dolarger#1{\larger[#1]}} 
\newcommand*\@@bigtimes[2]{\vphantom{\prod} 
  \vcenter{\hbox{\dolarger{4}$\m@th#1\mkern-2mu\times\mkern-2mu$}}} 
\newcommand*\bigtimes{\mathop{\mathpalette\@@bigtimes\relax}\displaylimits} 
\makeatother

\def\N{\mathbb{N}}\def\R{\mathbb{R}}\def\1{\mathbbm{1}}

\def\Acal{\mathcal{A}}\def\Bcal{\mathcal{B}}\def\Ecal{\mathcal{E}}\def\Fcal{\mathcal{F}}\def\Gcal{\mathcal{G}}\def\Jcal{\mathcal{J}}\def\Lcal{\mathcal{L}}\def\Ncal{\mathcal{N}}\def\Ocal{\mathcal{O}}\def\Xcal{\mathcal{X}}

\title{\bf On adaptive posterior contraction rates in Bayesian nonlinear statistical inverse problems}
\author{Matteo Giordano$^{\dagger}$ and Botond Szab\'o$^*$\\ \\$^{\dagger}$Department of Economics, Social Studies, Applied Mathematics\\ and Statistics (ESOMAS), University of  Turin;\\\\
$^*$Department of Decision Sciences and BIDSA, Bocconi University.} 
\date{} 

\begin{document}

\maketitle

\abstract{
We study nonparametric Bayes procedures for solving nonlinear statistical inverse problems governed by partial differential equations (PDEs). We endow the unknown functional parameters of the PDEs with truncated Gaussian series priors, composed with a link function, and handle the truncation level via both empirical Bayes selection by (possibly penalised) maximum marginal likelihood, which we relate to a natural variational Bayes approach, and hierarchical Bayes modelling with a broad class of hyperpriors. We develop a general theory under abstract forward and inverse stability estimates, showing that, as the sample size increases, the proposed empirical and hierarchical Bayes posteriors contract around the ground truth in forward loss at rates that adapt to its unknown smoothness, and derive corresponding guarantees for the recovery of the parameter itself. We apply our general results to two prototypical examples based on elliptic PDEs, namely Darcy's problem and the recovery of the potential in a time-independent Schr\"odinger equation. For both, we establish new low-regularity Lipschitz inverse stability estimates, which we use to derive adaptive parameter recovery rates that, up to logarithmic factors, match the state of the art for the former and are minimax optimal for the latter. A simulation study for Darcy's problem illustrates the empirical performance of the considered procedures.
}

%



%

\tableofcontents

%
%
%
%
%

\section{Introduction}
\label{Sec:Intro}

Many real-world systems arising in science and engineering can be described mathematically by partial differential equations (PDEs), with applications ranging from medical imaging and geophysics to fluid mechanics, astrophysics and meteorology \citep{kaipio2005statistical,isakov2017inverse,kirsch2021introduction}. In many of these settings, a central task is to infer physical quantities of the system that are not directly accessible to measurement, such as material properties or the internal structure of a medium, from indirect and noisy observations of its state. The study of such `inverse problems' forms an active area of research at the intersection of applied mathematics, statistics and physics.

	Here, we focus on the nonparametric statistical formulation of inverse problems governed by PDEs, where the unknown functional parameters of the underlying equations are to be recovered from noisy observations of their solutions. This task is typically ill-posed, and tackling it requires the deployment of regularisation techniques; see \citet{engl1996regularization,kaltenbacher2008iterative,benning2018modern} for classical and modern accounts of the subject. In this context, Bayesian methods are becoming increasingly popular, as they offer several advantages: they introduce regularisation through the prior distribution placed on the parameter of interest, they allow expert knowledge to be incorporated into the model, and they provide a natural framework for uncertainty quantification; see, for instance, \citet{kaipio2005statistical,stuart2010inverse,dashti2017bayesian,reich2015probabilistic,arridge2019solving}. Gaussian priors play a central role in this approach: they offer ample modelling flexibility while retaining analytical tractability \citep{stein1999interpolation,ghosal2017fundamentals}, they allow for scalable posterior computation, e.g.~by dimension-robust Markov chain Monte Carlo (MCMC) methods \citep{cotter2013mcmc,hairer2014spectral,beskos2017geometric} or Laplace-type approximations \citep{bui2013computational}, and they are also closely connected to the classical Tikhonov regularisation approach \citep{dashti2017bayesian}.

	Despite widespread practical use, a growing number of methodological innovations and readily available software, a framework for deriving rigorous statistical guarantees for nonparametric Bayesian procedures in inverse problems has only recently been established. While early work focused mainly on linear inverse problems \citep{knapik2011bayesian,agapiou2013posterior,kolyan:inverse,knapik2016bayes,monard2019efficient}, analytically and computationally more involved nonlinear PDE-constrained inverse problems have been investigated in the last few years; see, for instance, \citet{nickl2020bernstein,giordano2020consistency,monard2021statistical,nickl2024polynomial,koers2026linear,konen2026data}, and the monograph \citet{nickl2023bayesian}, where additional references can be found. The main body of this emerging literature has focused on the task of deriving, mostly under Gaussian priors, `posterior contraction rates', which quantify the speed at which the posterior distribution concentrates around the unknown functional parameter of interest as the sample size increases, and Bernstein--von Mises theorems, which provide rigorous coverage guarantees for the associated uncertainty quantification.

	A common feature of most of these results is that optimising the posterior contraction rates requires the prior hyperparameters to be precisely tuned to the regularity of the ground truth, which therefore needs to be known in advance. In nonlinear problems, this necessity stems in part from the fact that the available forward and inverse stability estimates, which relate the variations of the forward map to those of the parameter, typically hold only locally, with constants that grow with suitable norms of the latter. In order to analyse the asymptotic behaviour of the posterior distribution, these constants need to be controlled uniformly over sets carrying the bulk of the posterior mass, which then requires showing posterior concentration on suitable norm balls in function space. For Gaussian priors, which have unbounded support, this has mostly been enforced by combining a slight undersmoothing, matching the associated reproducing kernel Hilbert space (RKHS) to the regularity of the ground truth, with shrinkage by an $n$-dependent factor whose exponent is also tuned to the true smoothness \citep[cf.][]{giordano2020consistency,monard2021consistent,kekkonen2022consistency,nickl2024polynomial,konen2026data}. In practice, however, such information is often unavailable, and a data-driven tuning of the Bayesian procedure is needed.

	The two most commonly used approaches for the automatic tuning of the prior are the empirical and hierarchical Bayes ones. In the former, the hyperparameters, e.g.~the prior regularity, scale or truncation level, are estimated from the data, typically by maximising the marginal likelihood, and the `empirical Bayes' posterior distribution is then computed with these set to their empirically selected values. In the latter, the hyperparameters are instead themselves modelled as random and endowed with a `hyperprior' distribution, with the posterior then being based on the resulting hierarchical model. Both methods are widely used in practice \citep[e.g.][Chapter~10]{ghosal2017fundamentals}; empirical Bayes is often computationally more advantageous, while hierarchical Bayes offers an elegant solution fully within the Bayesian paradigm.

	For nonparametric linear inverse problems, the asymptotic properties of empirical and hierarchical Bayes procedures are well understood, with established optimal adaptive posterior contraction rates and, under additional constraints on the regularity of the ground truth, reliability guarantees for uncertainty quantification; see \citet{knapik2016bayes} and \citet{szabo:coverage}, respectively. In the nonlinear case, however, corresponding results have remained largely unavailable, and their derivation constitutes an important open problem in the literature. Indeed, in contrast to the aforementioned rescaled Gaussian priors, whose tuning requires knowledge of the regularity of the ground truth, for empirical and hierarchical Bayes procedures, the tight control on the norms of the posterior draws required in the analysis of nonlinear problems is not readily available \citep[cf.][Section~2.4.2]{nickl2023bayesian}, and establishing it poses substantial technical challenges. To our knowledge, the only exception is given in Section~2.2.3 and Appendix~A.3 of \citet{giordano2020consistency}, where randomly truncated Gaussian wavelet series priors were shown to yield adaptive posterior contraction rates in forward loss, but only suboptimal rates for the recovery of the parameter. We further mention the recent work by \citet{koers2026linear}, where adaptation and coverage guarantees for credible sets were achieved via a conceptually different approach, based on splitting the considered nonlinear statistical inverse problems into a linear statistical step and a nonlinear analytic one, and placing the prior on the Laplacian of the forward solution rather than on the parameter of interest.

%
%
%

\subsection{Our contributions}
\label{Subsec:Contributions}

In this paper we take on the task of deriving adaptive posterior contraction rates for nonparametric empirical and hierarchical Bayes procedures in nonlinear inverse problems. We work in a general framework with random design and a vector-valued forward map, assumed to be uniformly bounded and to satisfy abstract forward and inverse stability estimates, with constants that may grow polynomially in suitable norms of the parameter. This setting is inspired by the one laid down in \citet{nickl2020convergence}, see also \citet{giordano2020consistency} and \citet[Chapters~1 and~2]{nickl2023bayesian}, and covers many nonlinear inverse problems of interest, including the two prototypical elliptic examples studied here, namely Darcy's problem and the recovery of the potential in a time-independent Schr\"odinger equation, cf.~Section \ref{Sec:PDEInvProb}. We endow the unknown parameter with truncated Gaussian series priors built on the eigenbasis of the Dirichlet Laplacian, composed with regular link functions, and consider both empirical Bayes selection of the truncation level via the (possibly penalised) maximum marginal likelihood estimator (MMLE), and hierarchical Bayes models with a broad class of hyperpriors. In fact, the empirical Bayes posterior based on the penalised MMLE coincides with a natural variational Bayes approximation of the hierarchical posterior, as we note in Section~\ref{Subsubsec:VB}.

	In our first main results, presented in Section~\ref{sec:eb:hb:vb:forward}, we show that both the resulting empirical and hierarchical Bayes posteriors contract around the ground truth in forward loss at rates that adapt to its unknown smoothness, up to logarithmic factors. For the hierarchical approach, these findings are in the spirit of the adaptive forward rates obtained in Appendix~A.3 of \citet{giordano2020consistency}, where `localised' randomly truncated Gaussian wavelet series priors with super-exponentially decaying hyperpriors were considered. For the empirical Bayes approach, our results constitute, to our knowledge, the first rigorous adaptive contraction rates in nonlinear inverse problems with priors placed directly on the parameter of interest. Overall, our investigation demonstrates that, in the presence of forward and inverse stability estimates with polynomially growing constants, truncation alone furnishes enough regularisation to handle the nonlinearity, as already hinted at by the findings of \citet{giordano2020consistency}, without the need for rescaling the prior, and thereby enables natural data-driven approaches to adaptation.

	Our proofs build on the general theory for empirical Bayes procedures based on the MMLE developed in \citet{rousseau2017asymptotic}, which characterises the asymptotic behaviour of the MMLE through the `implicit' contraction rates of the posterior distributions with fixed hyperparameters, defined via the prior mass of certain neighbourhoods of the ground truth, cf.~\eqref{Eq:ImplRate} in Appendix~\ref{Subsec:OracleRates}. A major challenge in our setting is that such implicit rates are considerably harder to assess than in the direct and linear models considered in \citet{rousseau2017asymptotic} and \citet{knapik2016bayes}, due to the nonlinearity of the forward map. We derive appropriate upper and lower bounds for them, uniformly over a polynomially growing range of truncation levels. The upper bounds follow from estimating from below the prior probability of decentred small balls in forward loss, for which we build on existing techniques for Gaussian priors in nonlinear inverse problems \citep[cf.][Lemma~20]{giordano2020consistency}. The derivation of the lower bounds is more delicate, requiring a novel argument that relates balls in forward loss to balls for the parameter via the inverse stability estimates, followed by a bound on the prior probability of the latter by means of anti-concentration inequalities for Gaussian measures. This step crucially exploits the polynomial growth of the inverse stability constants, whose degree ultimately dictates the admissible range of truncation levels and, in turn, the range of regularities over which adaptation is achieved; see Appendix~\ref{Subsec:ImplRateBounds}. The analysis of the hierarchical Bayes procedure then builds on that of the MMLE, showing that the posterior distribution of the truncation level concentrates on a set of `oracle' truncation levels identified by the implicit rates. Compared with \citet{giordano2020consistency}, this allows for milder conditions on the hyperprior, covering, e.g., the geometric distribution as well as the uniform distribution on the MMLE search range. Moreover, unlike the localised wavelet priors employed there, our priors do not require knowledge of the support of the ground truth.

Alongside the forward rates, our proofs also show that the MMLE and the hierarchical posterior distribution of the truncation level concentrate, with probability tending to one, below a multiple of the optimal truncation level, which, together with the finite-dimensional structure of the prior and the spectral properties of the Dirichlet Laplacian eigenbasis, yields tight bounds on the norms of the posterior draws. Combined with the inverse stability estimates, these lead to asymptotic recovery of the parameter itself, cf.~Corollary~\ref{Cor:ParamRate}, at a rate determined by the interplay of the regularity of the ground truth, the degree of ill-posedness, the H\"older exponent of the inverse stability estimate and the growth of its constants.

In Section~\ref{Sec:PDEInvProb}, we apply the general theory to Darcy's problem and to the recovery of the potential function in a time-independent Schr\"odinger equation, which have served as benchmark models for assessing the theoretical and empirical performance of inversion methods \citep[e.g.][]{stuart2010inverse,dashti2017bayesian,nickl2023bayesian}, and for which we obtain adaptive and minimax optimal posterior contraction rates in forward loss under both the considered empirical and hierarchical Bayes procedures.

For the recovery of the actual parameters, the stability estimates available in the literature for both inverse problems are of H\"older type, obtained via Sobolev interpolation inequalities and involving higher-order norms of the parameter \citep[cf.][Section~2.1 and Exercise~2.4.1]{nickl2023bayesian}. Their direct application requires uniform control of such norms under the posterior distribution, which our adaptive procedures cannot provide sharply, resulting in suboptimal rates, cf.~the discussion in Section \ref{Subsubsec:DarcyFwd}. Our second main contribution is then to show how this difficulty can be overcome by means of `low-regularity' Lipschitz stability estimates that control the variation of the parameter in a weak norm in terms of the forward loss, with constants only involving lower-order norms that are sharply controlled by our analysis. The resulting `weak' recovery rates can then be lifted to the standard $L^2$-loss by exploiting the finite-dimensional structure of the posterior draws, via Bernstein-type inequalities for the approximation spaces, combined with the aforementioned asymptotic control on the size of the MMLE and on the posterior distribution of the truncation level.

Propositions~\ref{Prop:DarcyStab} and \ref{Prop:SchrStab} establish such estimates for Darcy's problem and the Schr\"odinger equation, respectively, by controlling the ratio between the squared $L^2$-norm and a higher-order Sobolev norm of the variation of the parameter in terms of the forward loss, with constants depending only on the $C^1$- and supremum norms of the parameter. For Darcy's problem, this is achieved by combining the integrating factor argument of \citet[Lemma~24]{nickl2020convergence} with a duality argument. Together with our general theory, these yield adaptive posterior contraction rates in $L^2$-loss that, up to logarithmic factors, match the state-of-the-art rates for Darcy's problem (cf.~Theorem~\ref{Thm:DarcyParam}) and the minimax optimal rates for the Schr\"odinger equation (cf.~Theorem~\ref{Thm:SchrParam}), first obtained in \citet{nickl2020convergence} for (non-adaptive) penalised least squares estimators. See also the related results by \citet{siebel2025convergence} for maximum a posteriori estimators under random design, and by \citet{wang2026global} for PDE-penalised and plug-in M-estimators. In the context of Bayesian methods, minimax optimal rates for the Schr\"odinger equation were previously obtained, non-adaptively, in \citet{nickl2020bernstein} and \citet{nickl2023bayesian}, using uniform wavelet priors with bounded coefficients and truncated and rescaled Gaussian series priors, respectively. For both inverse problems, our adaptive rates further match those obtained in \citet{koers2026linear} via their linearised Bayesian approach. For the white noise version of Darcy's problem, \citet{wang2026darcy} have very recently shown that, locally over small H\"older balls around a constant conductivity, the minimax rate is in fact faster than the state-of-the-art one attained here; whether this faster rate is attainable by our methods, and whether it extends to full smoothness classes, remains to be explored.

The rest of the paper is organised as follows. Section~\ref{Sec:GenInvProb} contains the general setting and results, and Section~\ref{Sec:PDEInvProb} their application to Darcy's problem and the Schr\"odinger equation. In Section~\ref{Sec:Simulations}, we present a simulation study for Darcy's problem on a two-dimensional domain, where we implement the empirical and hierarchical Bayes procedures via approximate marginal likelihood computations and Markov chain Monte Carlo methods, and illustrate their performance for several ground truths and increasing sample sizes. We conclude with a discussion in Section~\ref{Sec:Discussion}. The general oracle contraction rate theorems for empirical and hierarchical Bayes procedures are presented in Appendix~\ref{Sec:GenEBHB}, background material and auxiliary results are collected in Appendices~\ref{Sec:FunctionSpaces} and \ref{sec:GP:background}, and the remaining proofs are given in Appendices~\ref{Sec:GaussProofs} and \ref{Sec:PDEProofs}. Implementation details and additional numerical results are provided in Appendix~\ref{Sec:SimAppendix}.

%
%
%

\subsection{Notation}
\label{Subsec:Notation}

We write $x\cdot y$ and $|x|$ for the Euclidean inner product and norm of vectors $x,y\in\R^v$, $v\in\N$; for $v=1$, $|\cdot|$ is the absolute value.

For a measure space $(\Xcal,\mathfrak X,\mu)$ and $v\in\N$, we denote by $L^p(\Xcal,\mu;\R^v)$, $1\le p\le\infty$, the usual Lebesgue spaces of ($\mu$-equivalence classes of) measurable functions $u:\Xcal\to\R^v$ with integrable $p^{\textnormal{th}}$ power, equipped with the norm
$$
    \|u\|_{L^p(\Xcal,\mu;\R^v)}
    :=\left(\int_\Xcal|u(x)|^p\,d\mu(x)\right)^{1/p},
    \qquad 1\le p<\infty,
$$
replaced by the $\mu$-essential supremum of $|u|$ over $\Xcal$ if $p=\infty$. When $v=1$, we use the shorthand notation $L^p(\Xcal,\mu) = L^p(\Xcal,\mu;\R)$. Further, if $\Xcal\subseteq\R^q$ for some $q\in\N$ and $\mu$ equals the Lebesgue measure $dx$, we write $L^p(\Xcal) = L^p(\Xcal,dx;\R)$, denote its norm by $\|\cdot\|_p$ and the inner product of $L^2(\Xcal)$ by $\langle\cdot,\cdot\rangle_2$.

For a bounded non-empty domain $\Ocal\subset\R^d$ with smooth boundary $\partial\Ocal$, let $C(\overline\Ocal)$ be the space of continuous functions on $\overline\Ocal = \Ocal\cup \partial\Ocal$, equipped with the supremum norm $\|\cdot\|_\infty$, $C^\infty(\overline\Ocal)$ be the space of smooth functions on $\overline\Ocal$, and, for $\alpha\ge0$, $C^\alpha(\overline\Ocal)$ and $H^\alpha(\Ocal)$ be the usual H\"older and Sobolev spaces of regularity $\alpha$, with norms $\|\cdot\|_{C^\alpha}$ and $\|\cdot\|_{H^\alpha}$. Further, for $\alpha>1/2$, we write $H^\alpha_0(\Ocal)$ for the subspace of $H^\alpha(\Ocal)$ of functions with zero trace on $\partial\Ocal$, and we denote by $\|\cdot\|_{(H^\alpha)^*}$ and $\|\cdot\|_{(H^\alpha_0)^*}$ the norms of the dual spaces $(H^\alpha(\Ocal))^*$ and $(H^\alpha_0(\Ocal))^*$. Precise definitions are recalled in Appendix \ref{Sec:FunctionSpaces}.

For a set $\Theta$ equipped with a semimetric $\delta$ and for $\varepsilon>0$, the $\varepsilon$-covering number $N(\varepsilon;\Theta,\delta)$ is defined as the minimal number of balls of $\delta$-radius $\varepsilon$ needed to cover $\Theta$.

For $a\in\R$, we denote its integer part by $\lfloor a\rfloor$ and let $a_+:=\max(a,0)$. For $a,b\in\R$, we write $a\lesssim b$ and $a\gtrsim b$ for inequalities holding up to positive multiplicative constants that are independent of the quantities varying in the argument at hand, and $a\simeq b$ if both $a\lesssim b$ and $a\gtrsim b$ hold. Constants denoted by $c,c',c_1,c_2,\dots$ are local to the statement or proof in which they appear, and may denote different values in different statements or proofs.

%
%
%
%
%

\section{Results for general statistical inverse problems}
\label{Sec:GenInvProb}

In this section, we consider general statistical inverse problems with random covariate design under abstract assumptions on the forward map. We follow the setting laid out in \citet[Chapters~1 and~2]{nickl2023bayesian}; see also \citet[Appendix~A]{giordano2020consistency} and \citet[Section~2]{nickl2020convergence}.

Let $\Ocal\subset\R^d$, $d\in\N$, be a non-empty, open and bounded set with smooth boundary $\partial\Ocal$, and let $(\Xcal,\mathfrak X)$ be a measurable space equipped with a probability measure $\mu$. For some $v\in\N$, $\eta\ge0$ and $f_{\textnormal{min}}\in[0,1)$, we assume that a forward map
$$
    G:\Fcal\times\Xcal\to\R^v,
    \qquad (f,x)\mapsto G_f(x),
$$
is well-defined on a parameter space of the form
\begin{equation}
\label{Eq:ParamSp}
        \Fcal := \left\{ f\in C^\eta(\overline\Ocal) : \min_{x\in\overline\Ocal}f(x)\ge f_{\textnormal{min}}\right\}.
\end{equation}
We consider the following associated statistical inverse problem: for some unknown $f\in\Fcal$, we are given data $D^{(n)}:=(Y_i,X_i)_{i=1}^n$ arising as
\begin{equation}
\label{Eq:Data}
    Y_i \mid X_i \overset{\text{ind}}{\sim} N(G_f(X_i), \sigma^2I_v),
    \qquad X_i\iid \mu,
\end{equation}
for some known $\sigma^2>0$, where $I_v$ is the $v\times v$ identity matrix. In other words, conditionally given $X_i$, the random vector $Y_i$ is generated as $G_f(X_i) + \sigma W_i$, with $W_i\iid N(0,I_v)$, independent of the covariates $(X_i)_{i=1}^n$. We are interested in estimating $f$ based on the observations $D^{(n)}$. For notational convenience, we assume that $\sigma=1$. For $f\in\Fcal$, we denote by $P_f^{(n)}$ the joint law on $(\R^v\times\Xcal)^n$ of the data $D^{(n)}$ from \eqref{Eq:Data}. Then, $P_f^{(n)} = (P_f^{(1)})^{\otimes n}$, with product likelihood $p_f^{(n)}(D^{(n)}) = \prod_{i=1}^n p_f^{(1)}(Y_i,X_i)$, where, with respect to the product of the Lebesgue measure on $\R^v$ and $\mu$,
\begin{equation}
\label{Eq:SingleLik}
    p_f^{(1)}(y,x)
    =
    \frac{1}{(2\pi)^{v/2}}
    \exp\left\{
        -\frac{1}{2}
        \big|y-G_f(x)\big|^2
    \right\},
    \qquad y\in\R^v,\qquad x\in\Xcal.
\end{equation}

We assume throughout that the forward map $G$ satisfies the following conditions. First, we equip $\Fcal$ with the Borel sigma-field inherited from $C^\eta(\overline\Ocal)$ and require that $G$ is jointly measurable with respect to the product of this sigma-field and $\mathfrak X$. Next, for some fixed constant $A_G>0$, we assume that
\begin{equation}
\label{Eq:UnifBound}
    \sup_{x\in\Xcal}|G_f(x)|
    \le A_G,
    \qquad f\in\Fcal,
\end{equation}
so that, in particular, $G_f\in L^2(\Xcal,\mu;\R^v)$ for all $f\in\Fcal$. Denote the $L^2$-forward loss by
$$
	\delta_G(f_1,f_2) := \| G_{f_1} - G_{f_2}\|_{L^2(\Xcal,\mu;\R^v)}, 
	\qquad f_1,f_2\in\Fcal.
$$
We further assume that there exist real numbers $\kappa,\rho,\tau\ge0$ and a constant $B_G>0$ such that for any $f_1,f_2\in \Fcal\cap C^\rho(\overline\Ocal)$,
\begin{equation}
\label{Eq:FwdEstim}
    \delta_G(f_1,f_2)
    \le
    B_G
    \left(
        1+\max\big(\|f_1\|_{C^\rho},\|f_2\|_{C^\rho}\big)^\tau
    \right)
    \|f_1-f_2\|_{(H^\kappa)^*}.
\end{equation}
Lastly, we require that there exist real numbers $\theta\in(0,1]$ and $\zeta,\omega\ge0$ such that for every $f_0\in\Fcal\cap H^\zeta(\Ocal)$ there exists a constant $C_G(f_0)>0$ such that, for all $f\in\Fcal\cap H^\zeta(\Ocal)$ satisfying $f|_{\partial\Ocal}=f_0|_{\partial\Ocal}$,
\begin{equation}
\label{Eq:StabEstim}
    \|f-f_0\|_2
    \le
    C_G(f_0)
    \left(1+\|f\|_{H^\zeta}^{\omega}\right)
    \delta_G(f,f_0)^{\theta}.
\end{equation}
The constant $C_G(f_0)$ may depend on $f_0$, $\Ocal$, $d$ and $\mu$, but not on $f$.

%
%
%

\subsection{A Bayesian approach with truncated Gaussian series priors}
\label{Subsec:BayesAppr}

We adopt the nonparametric Bayesian approach to the aforementioned statistical inverse problem, modelling the unknown $f$ in \eqref{Eq:Data} via a family of Borel probability measures $(\Pi_J)_{J\in\N}$ supported on $\Fcal$.
We construct these priors using truncated Gaussian series based on the Dirichlet-Laplacian eigenpairs $(e_j,\lambda_j)_{j\in\N}$ introduced in Appendix \ref{Subsec:SpectralSobolev}.

Let $\alpha\ge 0$, and let $(Z_j)_{j\in\N}$ be independent and identically distributed (i.i.d.) standard normal random variables. For $J\in\N$, define the random function
\begin{equation}
\label{Eq:FJ}
    F_J(x)
    :=
    \sum_{j=1}^J \lambda_j^{-\alpha/2}Z_je_j(x),
    \qquad x\in\overline\Ocal,
\end{equation}
and denote its law by $\Pi_{F,J}:=\Lcal(F_J)$. Since $e_j\in C^\infty(\overline\Ocal)$ for every $j\in\N$, cf.~Appendix \ref{Subsec:SpectralSobolev}, $\Pi_{F,J}$ defines a Borel probability measure on $C^\eta(\overline\Ocal)$, with support equal to the finite-dimensional approximation space $V_J$ from \eqref{Eq:VJ}. The parameter $\alpha$ in \eqref{Eq:FJ} is kept fixed throughout; the truncation level $J$ is selected empirically or modelled hierarchically, as described below.

To satisfy the positivity constraint in the parameter space \eqref{Eq:ParamSp}, we fix a smooth bijective link function $\Psi:\R\to(f_{\textnormal{min}},\infty)$, with $\Psi(0)=1$, $\Psi'>0$ and uniformly bounded
derivatives of every positive order, and, for $F_J\sim \Pi_{F,J}$ as in \eqref{Eq:FJ}, let
\begin{equation}
\label{Eq:fJ}
    f_J:=\Psi\circ F_J,
    \qquad \Pi_J:=\Lcal(f_J).
\end{equation}
Since $\Psi$ is smooth, we have $f_J\in C^\infty(\overline\Ocal)$ almost surely. Furthermore, $f_J>f_{\textnormal{min}}$ on $\overline\Ocal$, so that $\Pi_J$ defines a Borel probability measure on the parameter space $\Fcal$. The Dirichlet boundary conditions \eqref{Eq:Eigenpairs} imply that $F_J|_{\partial\Ocal}=0 $ and $f_J|_{\partial\Ocal}=\Psi(0) = 1$.

For each fixed $J\in\N$, given data $D^{(n)}$ arising as in \eqref{Eq:Data}, Bayes' formula \citep[e.g.][p.~7]{ghosal2017fundamentals} implies that the posterior associated to the prior $\Pi_J$ from \eqref{Eq:fJ} is given by
\begin{equation}
\label{Eq:JPost}
    \Pi_J(A\mid D^{(n)})
    :=
    \frac{
        \int_A p_f^{(n)}(D^{(n)})\,d\Pi_J(f)
    }{
        m_n(J)
    },
    \qquad A\subseteq\Fcal\ \text{measurable},
\end{equation}
where $p_f^{(n)}$ is the (jointly measurable) likelihood defined just above \eqref{Eq:SingleLik}, and where
\begin{equation}
\label{Eq:MargLik}
    m_n(J)
    :=
    \int_\Fcal p_f^{(n)}(D^{(n)})\,d\Pi_J(f),
    \qquad J\in\N,
\end{equation}
is the marginal likelihood of the data at truncation level $J$. In the empirical Bayes approach, we introduce a measurable $\N$-valued data-dependent selector $\widehat J_n=\widehat J_n(D^{(n)})$ of the truncation level, e.g.~by maximising the marginal likelihoods $m_n(J)$ over a suitable range for $J$ and possibly under penalisation. The corresponding empirical Bayes posterior is $\Pi_{\widehat J_n}(\cdot\mid D^{(n)})$, obtained by substituting $\widehat J_n$ for $J$ in \eqref{Eq:JPost}.

Alternatively, in the hierarchical Bayes approach, we model $J$ as an integer-valued random variable, independent of the Gaussian coefficients $(Z_j)_{j\in\N}$ from \eqref{Eq:FJ}. Let $\pi$ denote its law on $\N$, and, in slight abuse of notation, also its probability mass function (PMF). The resulting prior on $f$ is
\begin{equation}
\label{Eq:HierPrior}
    \Pi:=\sum_{J=1}^\infty\pi(J)\Pi_J,
\end{equation}
and the corresponding posterior distribution of $f|D^{(n)}$ admits the representation
\begin{equation}
\label{Eq:HierPost}
    \Pi(A\mid D^{(n)})
    =
    \sum_{J = 1}^\infty\pi(J\mid D^{(n)})
                  \Pi_J(A\mid D^{(n)}),
    \qquad A\subseteq\Fcal\ \text{measurable},
\end{equation}
where the posterior PMF of $J\mid D^{(n)}$ is given by
\begin{equation}
\label{Eq:PostofJ}
    \pi(J\mid D^{(n)})
    =
    \frac{\pi(J)m_n(J)}
         {\sum_{L=1}^\infty \pi(L)m_n(L)},
         \qquad J\in\N.
\end{equation}

%
%
%

\subsection{Posterior contraction rates in forward loss for empirical and hierarchical Bayes procedures}\label{sec:eb:hb:vb:forward}

We present our main results for the general inverse problem \eqref{Eq:Data}. We assume that the data $D^{(n)}\sim P_{f_0}^{(n)}$ have been generated as in \eqref{Eq:Data} by a fixed ground truth $f_0\in\Fcal$, and study the asymptotic behaviour of the empirical Bayes posterior $\Pi_{\widehat J_n}(\cdot\mid D^{(n)})$ and the hierarchical Bayes posterior $\Pi(\cdot\mid D^{(n)})$ as $n\to\infty$, under suitable choices for the data-dependent selector $\widehat J_n$ and the hyperprior $\pi$, respectively.

%
%
%

\subsubsection{Empirical Bayes procedures based on maximum marginal likelihood}
\label{Subsubsec:EBMMLE}

Starting with the empirical Bayes approach, we let $\widehat J_n$ be the maximum marginal likelihood estimator (MMLE) of $J$ over a range that grows algebraically in $n$, that is, for some $\nu>0$ to be fixed below,
\begin{equation}
\label{Eq:MMLE}
    \widehat J_n\in\argmax_{1\le J\le\lfloor n^\nu\rfloor}m_n(J).
\end{equation}
In case of ties, we take the smallest maximiser. Since \eqref{Eq:MMLE} involves a maximisation over finitely many measurable functions of $D^{(n)}$, $\widehat J_n$ is measurable.

The following theorem shows that, for ground truths $f_0$ of Sobolev regularity $\beta$, the resulting empirical Bayes posterior contracts around $f_0$ in the $L^2$-forward loss at the rate $n^{-(\beta+\kappa)/(2\beta+2\kappa+d)}$, up to logarithmic factors, simultaneously for all $\beta$ in a range determined by $\alpha$, $\nu$ and the constants in the forward and stability estimates \eqref{Eq:FwdEstim} and \eqref{Eq:StabEstim}. Furthermore, the selector $\widehat J_n$ does not exceed a multiple of the optimal truncation level with probability tending to one, and the posterior draws of the parameter satisfy an algebraic bound on their $H^\zeta$-norm.

\begin{theorem}
\label{Thm:EBGauss}
Let $G$ satisfy \eqref{Eq:UnifBound} for some $A_G>0$, \eqref{Eq:FwdEstim} for some $\kappa,\rho,\tau\ge0$ and $B_G>0$, and \eqref{Eq:StabEstim} for some $\theta\in(0,1]$ and $\zeta,\omega\ge0$. Let $(\Pi_J)_{J\in\N}$ be the truncated Gaussian series priors from Section \ref{Subsec:BayesAppr}, with $\alpha\ge\zeta$ and ${\alpha>d/2}$. Let $\widehat J_n$ be the MMLE in \eqref{Eq:MMLE}, with $\nu$ satisfying
\begin{equation}
\label{Eq:EBNuCond}
    0<\nu<\frac{\theta}{2\max(\alpha/d,1)-1+\omega\max(1,\zeta)+\theta}.
\end{equation}
Let $f_0\in\Fcal\cap H^\beta(\Ocal)$ satisfy $\min_{x\in\overline\Ocal}f_0(x)>f_{\textnormal{min}}$ and $f_0=1$ on $\Ocal\setminus K$, for some fixed compact set $K\subset\Ocal$, where 
\begin{equation}
\label{Eq:EBBetaCond}
	\beta\ge\max\left(\alpha-\frac d2,\zeta\right),
	\qquad 
	\beta>\max\{\eta,\rho,\kappa\}+\frac d2,
    	\qquad
   	 \beta>\frac{d}{2\nu}-\frac d2 - \kappa.
\end{equation}
Set
\begin{equation}
\label{Eq:OptimalRate}
    J_n^*:=n^{\frac{d}{2\beta+2\kappa+d}}(\log n)^{\frac{d(\beta+\kappa-1)}{2\beta+2\kappa+d}},
    \qquad
    \varepsilon_n:=n^{-\frac{\beta+\kappa}{2\beta+2\kappa+d}}(\log n)^{\frac{(\beta+\kappa)(d+2)}{2(2\beta+2\kappa+d)}}.
\end{equation}
Then there exists $M>0$ such that, as $n\to\infty$,
$$
    P_{f_0}^{(n)}\big(\widehat J_n\le MJ_n^*\big)\to1
$$
and
\begin{equation}
\label{Eq:EBGaussRate}
    E_{f_0}^{(n)}\Big[\Pi_{\widehat J_n}\big(f:\delta_G(f,f_0)\le M\varepsilon_n,
    \ \|f\|_{H^\zeta}\le M(J_n^*\log n)^{\max(1,\zeta)/2}
    \mid D^{(n)}\big)\Big]\to1.
\end{equation}
\end{theorem}

The proof of Theorem \ref{Thm:EBGauss} is given in Appendix \ref{Subsec:EBGaussProof}. It relies on a general oracle contraction rate theorem for MMLE-based empirical Bayes procedures (Theorem \ref{Thm:EBGeneral}), in the spirit of \citet{rousseau2017asymptotic}.

The optimal truncation level $J_n^*$ in \eqref{Eq:OptimalRate} balances the approximation error associated to the prior and its effective dimension, cf.~Lemma \ref{Lem:ForwardSmallBall}. The rate $\varepsilon_n$ in \eqref{Eq:OptimalRate} coincides, up to logarithmic factors, with the usual $L^2$-rate for estimating a $(\beta+\kappa)$-regular function of $d$ variables, reflecting the $\kappa$-smoothing property of the forward map $G$ implied by the forward estimate \eqref{Eq:FwdEstim}. Theorem \ref{Thm:EBGauss} shows that the empirical Bayes posterior achieves this rate without knowledge of $\beta$, with the result holding simultaneously for all $\beta$ in the half-line identified by \eqref{Eq:EBBetaCond}; see Remark \ref{Rem:BetaRange}.

The $H^\zeta$-norm bound in \eqref{Eq:EBGaussRate} entails that, with posterior probability tending to one, the $H^\zeta$-norm of the posterior draws grows at most at algebraic rate $(J_n^*\log n)^{\max(1,\zeta)/2}$. This crucially allows the application of local stability estimates to deduce posterior contraction rates for the parameter $f$, thereby showing that the proposed Bayesian procedures consistently solve the inverse problem \eqref{Eq:Data}. See Remark \ref{Rem:ParamRecovery} and Section \ref{Sec:PDEInvProb} below.

\begin{remark}[Adaptation range and choice of the hyperparameters]
\label{Rem:BetaRange}
In Theorem \ref{Thm:EBGauss}, the last condition on $\beta$ is equivalent to $d/(2\beta+2\kappa+d)<\nu$, and ensures that the optimal truncation level $J_n^*$ in \eqref{Eq:OptimalRate} lies within the search range in \eqref{Eq:MMLE}. In turn, the upper limit on $\nu$ in \eqref{Eq:EBNuCond} stems from the need to control the complexity of the conditional posteriors at all truncation levels in the search range. The admissible range of $\nu$ is always contained in $(0,\theta/(1+\theta))$, and shrinks as the stability estimate \eqref{Eq:StabEstim} weakens, that is, as $\theta$ decreases or $\omega$ increases. The largest adaptation range is obtained by choosing $\nu$ arbitrarily close to its upper limit, in which case the last condition on $\beta$ in \eqref{Eq:EBBetaCond} becomes
$$
    \beta+\kappa>
    \frac{\max(2\alpha-d,d)+\omega\max(1,\zeta)d}{2\theta}.
$$

The fixed prior regularity hyperparameter $\alpha$ influences the upper limit for $\nu$ in \eqref{Eq:EBNuCond} and the condition $\beta\ge\alpha-d/2$ in \eqref{Eq:EBBetaCond}. Both are least restrictive when $\alpha$ is chosen as small as permitted by the requirements $\alpha\ge\zeta$ and $\alpha>d/2$.
\end{remark}

\begin{remark}[Lower prior regularities]
The assumption $\alpha\ge\zeta$ in Theorem \ref{Thm:EBGauss}
is used to control the $H^\zeta$-norm of the prior draws by a Sobolev norm of order $\alpha$, cf.\ the proof of Lemma \ref{Lem:AntiConc}. When $d/2<\alpha<\zeta$, this can instead be obtained via a spectral Bernstein inequality, at the price of an additional factor that grows algebraically with respect to the truncation level $J$. Theorem \ref{Thm:EBGauss} then holds under the modified upper limit
$$
    0<\nu<
    \frac{\theta}{
        2\max(\alpha/d,1)-1
        +\omega\max(1,\zeta)
        +2\omega(\zeta-\alpha)/d+\theta
    },
$$
and with an algebraically larger bound on the $H^\zeta$-norm of the posterior draws in \eqref{Eq:EBGaussRate}. In the typical nonlinear regime where $\omega\ge1$, the modified upper limit on $\nu$ is no larger than that obtained with $\alpha=\zeta$, which then yields an adaptation range at least as large. We thus omit the details for the case $d/2<\alpha<\zeta$.

The requirement $\alpha>d/2$ serves to control the supremum norm of the prior draws via the Sobolev embedding. The case $\alpha<d/2$ can likewise be tackled via Bernstein inequalities, but, as above, results in no enlargement of the adaptation range obtained by the present argument.
\end{remark}

\begin{remark}[Rates for parameter recovery]
\label{Rem:ParamRecovery}
Combining the posterior contraction rates in $L^2$-forward loss and the $H^\zeta$-norm bound on the posterior draws provided by Theorem \ref{Thm:EBGauss} with the stability estimate \eqref{Eq:StabEstim} shows that the empirical Bayes posterior $\Pi_{\widehat J_n}(\cdot\mid D^{(n)})$ contracts around $f_0$ in $L^2$-loss at rate 
$$
	(J_n^*\log n)^{\frac{\omega\max(1,\zeta)}{2}}\varepsilon_n^\theta
	= n^{-\frac{\theta(\beta+\kappa)-\omega\max(1,\zeta)d/2}{2\beta+2\kappa+d}}\,
	(\log n)^{\frac{(\theta+\omega\max(1,\zeta))(\beta+\kappa)(d+2)}{2(2\beta+2\kappa+d)}}.
$$
The latter tends to zero since, under the assumptions of Theorem \ref{Thm:EBGauss}, $\beta>\frac{(1+\omega\max(1,\zeta))d}{2\theta}-\kappa$. Furthermore, under a more stringent condition on the regularity $\beta$ of $f_0$, a bootstrap argument improves the rate to $\varepsilon_n^\theta$, which equals, up to logarithmic factors, $
n^{-\frac{\theta(\beta+\kappa)}{2\beta+2\kappa+d}}$. The same holds for the hierarchical Bayes and penalised MMLE procedures in Sections \ref{Subsubsec:HB} and \ref{Subsubsec:EBpMMLE} below; see Corollary \ref{Cor:ParamRate} for the precise statements and proofs. In general, these parameter recovery rates are not expected to be sharp, although improving upon them under the stated minimal assumptions on the forward map and the respective regularity conditions on the ground truth imposed here appears non-trivial. On the other hand, for concrete nonlinear inverse problems, stability estimates with a more specific structure can be pursued, and exploited to further improve the rates resulting from the general theory, as we show in the PDE-based examples considered in Section \ref{Sec:PDEInvProb} below.
\end{remark}

%
%
%

\subsubsection{Hierarchical Bayes procedures}
\label{Subsubsec:HB}

Turning to the hierarchical Bayes approach, we consider hyperpriors $\pi=\pi_n$ for the truncation level $J$, possibly depending on $n$, subject to the following two conditions, for some constant $\nu$ satisfying \eqref{Eq:EBNuCond}. First, we require that $\pi_n$ puts sufficient mass on every truncation level in the search range $\{1,\dots,\lfloor n^\nu\rfloor\}$ of the MMLE \eqref{Eq:MMLE}, namely that, for some constant $C_\pi>0$ independent of $n$,
\begin{equation}
\label{Eq:HyperLower}
    \pi_n(J)\ge e^{-{C_\pi}J\log(nJ)}
\end{equation}
for all $1\le J\le\lfloor n^\nu\rfloor$. Second, we assume that the hyperprior mass beyond the search range is exponentially small, namely that
\begin{equation}
\label{Eq:HyperTail}
    \sum_{J>\lfloor n^\nu\rfloor}\pi_n(J)\le e^{-\lfloor n^\nu\rfloor/C_\pi}.
\end{equation}
Examples include the uniform distribution on $\{1,\dots,\lfloor n^\nu\rfloor\}$, as well as geometric distributions and Poisson distributions shifted to $\N$, the latter two satisfying both conditions for every $\nu>0$. See Remark \ref{Rem:HyperTails} for more discussion on these requirements.

The following theorem shows that, for such hyperpriors, the resulting hierarchical Bayes posterior corresponding to the hierarchical prior \eqref{Eq:HierPrior} attains the same contraction rate and $H^\zeta$-norm bound as the empirical Bayes posterior in Theorem \ref{Thm:EBGauss}, while the posterior distribution of $J\mid D^{(n)}$ concentrates below a multiple of the optimal truncation level.

\begin{theorem}
\label{Thm:HBGauss}
Let $G$ and $(\Pi_J)_{J\in\N}$ be as in Theorem \ref{Thm:EBGauss}, let the hyperprior $\pi$ satisfy \eqref{Eq:HyperLower} and \eqref{Eq:HyperTail} with $\nu$ as in \eqref{Eq:EBNuCond}, and let $f_0\in\Fcal\cap H^\beta(\Ocal)$ satisfy $\min_{x\in\overline\Ocal}f_0(x)>f_{\textnormal{min}}$ and $f_0=1$ on $\Ocal\setminus K$, for some fixed compact set $K\subset\Ocal$, where  $\beta\ge\max(\alpha-d/2,\zeta)$, $\beta>\max\{\eta,\rho,\kappa\}+d/2$, and $\beta>d/(2\nu)-d/2-\kappa$, and let $J_n^*$ and $\varepsilon_n$ be as in \eqref{Eq:OptimalRate}. Then there exists $M>0$ such that, as $n\to\infty$,
$$
    E_{f_0}^{(n)}\big[\pi\big(J>MJ_n^*\mid D^{(n)}\big)\big]\to0
$$
and
\begin{equation}
\label{Eq:HBGaussRate}
    E_{f_0}^{(n)}\Big[\Pi\big(f:\delta_G(f,f_0)\le M\varepsilon_n,\ 
	\|f\|_{H^\zeta}\le M(J_n^*\log n)^{\max(1,\zeta)/2}
    \mid D^{(n)}\big)\Big]\to1.
\end{equation}
\end{theorem}

The proof of Theorem \ref{Thm:HBGauss} is given in Appendix \ref{Subsec:HBGauss}. It relies on a general oracle contraction rate theorem for hierarchical Bayes procedures (Theorem \ref{Thm:HBGeneral}), under abstract hyperprior conditions, which are verified under \eqref{Eq:HyperLower} and \eqref{Eq:HyperTail}.

For hyperpriors supported on $\{1,\dots,\lfloor n^\nu\rfloor\}$, Theorem \ref{Thm:HBGauss} yields the same $\nu$-dependent adaptation range for $\beta$ as Theorem \ref{Thm:EBGauss}. On the other hand, for hyperpriors with full support on $\N$ that satisfy \eqref{Eq:HyperLower} and \eqref{Eq:HyperTail} for every $\nu>0$, such as geometric or shifted Poisson distributions, in the proofs we may choose $\nu$ arbitrarily close to its upper limit in \eqref{Eq:EBNuCond}, so that the resulting hierarchical Bayes posterior adapts over the largest range of $\beta$ allowed in Theorem \ref{Thm:EBGauss}, cf.~Remark \ref{Rem:BetaRange}. In either case, the fixed prior regularity $\alpha$ plays the same role as for the MMLE-based empirical Bayes procedure, with $\alpha$ chosen as small as permitted by $\alpha\ge\zeta$ and $\alpha>d/2$ yielding the largest adaptation range, cf.~Remark \ref{Rem:BetaRange}.

\begin{remark}[Hyperprior tails]
\label{Rem:HyperTails}
In the proof of Theorem \ref{Thm:HBGauss}, the truncation levels $J\le\lfloor n^\nu\rfloor$ are controlled through the complexity of the corresponding conditional posteriors, as for the empirical Bayes procedures studied in Section \ref{Subsubsec:EBMMLE}, while the levels $J>\lfloor n^\nu\rfloor$ are controlled by the tail condition. Specifically, since the likelihood ratios $m_n(J)/p_{f_0}^{(n)}(D^{(n)})$ have unit expectation under $P_{f_0}^{(n)}$, their total hyperprior-weighted contribution over $J>\lfloor n^\nu\rfloor$ has expectation at most $e^{-\lfloor n^\nu\rfloor/C_\pi}$, and is thus, with probability tending to one, negligible relative to the normalising constant of the posterior, cf.~the proof of Theorem \ref{Thm:HBGeneral} in Appendix \ref{Subsec:HBGeneral}. This prevents hyperpriors with full support on $\N$ and polynomially decaying tails from being included within our proof arguments. On the other hand, polynomially decaying hyperpriors on the range $\{1,\dots,\lfloor n^\nu\rfloor\}$ are allowed.
\end{remark}

%
%
%

\subsubsection{Empirical Bayes procedures based on penalised maximum marginal likelihood}
\label{Subsubsec:EBpMMLE}

Lastly, we consider an alternative to the plain MMLE \eqref{Eq:MMLE} for the selection of the truncation level, which combines ideas from the empirical and hierarchical Bayes approaches. Given a hyperprior $\pi=\pi_n$ on $\N$, possibly depending on $n$, let $\widehat J_n^\pi$ be the smallest maximiser
\begin{equation}
\label{Eq:PenMMLE}
    \widehat J_n^\pi\in\argmax_{J\in\N}\pi_n(J)m_n(J)
    =\argmax_{J\in\N}\big\{\log m_n(J)+\log\pi_n(J)\big\},
\end{equation}
with the convention $\log0:=-\infty$. That is, $\widehat J_n^\pi$ maximises the logarithm of the marginal likelihood penalised by $-\log\pi_n(J)$, $J\in\N$, and coincides with the mode of the posterior distribution $\pi(\cdot\mid D^{(n)})$ of $J \mid D^{(n)}$ in \eqref{Eq:PostofJ}. The maximiser exists since $m_n(J)\le(2\pi)^{-nv/2}$ for all $J\in\N$ by \eqref{Eq:SingleLik}, while $\pi_n(J)\to0$ as $J\to\infty$. For instance, for the uniform hyperprior on $\{1,\dots,\lfloor n^\nu\rfloor\}$, $\widehat J_n^\pi$ coincides with the plain MMLE \eqref{Eq:MMLE}, while for $\pi_n(J)\propto n^{-J/2}$, $J\in\N$, it maximises the BIC-type criterion $\log m_n(J)-(J/2)\log n$, $J\in\N$. The following theorem shows that, for the hyperpriors from Section \ref{Subsubsec:HB}, the associated empirical Bayes posterior attains the same contraction rate and $H^\zeta$-norm bound as in Theorem \ref{Thm:EBGauss}, while $\widehat J_n^\pi$ does not exceed a multiple of the optimal truncation level with probability tending to one.

\begin{theorem}
\label{Thm:PenGauss}
Let $G$, $(\Pi_J)_{J\in\N}$, $f_0$ and the hyperprior $\pi$ satisfy the assumptions of Theorem \ref{Thm:HBGauss}, and let $\widehat J_n^\pi$ be the penalised MMLE from \eqref{Eq:PenMMLE}. Let $J_n^*$ and $\varepsilon_n$ be as in \eqref{Eq:OptimalRate}. Then there exists $M>0$ such that, as $n\to\infty$,
$$
    P_{f_0}^{(n)}\big(\widehat J_n^\pi\le MJ_n^*\big)\to1
$$
and
\begin{equation}
\label{Eq:PenGaussRate}
    E_{f_0}^{(n)}\Big[\Pi_{\widehat J_n^\pi}\big(f:\delta_G(f,f_0)\le M\varepsilon_n,\ 
	\|f\|_{H^\zeta}
	\le M(J_n^*\log n)^{\max(1,\zeta)/2}
    \mid D^{(n)}\big)\Big]\to1.
\end{equation}
\end{theorem}

The proof of Theorem \ref{Thm:PenGauss} is given in Appendix \ref{Subsec:PenGauss}. It relies on a general oracle contraction rate theorem for empirical Bayes procedures based on penalised MMLE (Theorem \ref{Thm:PenMMLE}). Since the uniform hyperprior on $\{1,\dots,\lfloor n^\nu\rfloor\}$ satisfies \eqref{Eq:HyperLower} and \eqref{Eq:HyperTail}, we note that Theorem \ref{Thm:PenGauss} recovers Theorem \ref{Thm:EBGauss} as a special case. Moreover, the discussion of the adaptation range for $\beta$ following Theorem \ref{Thm:HBGauss} applies here without changes. 

%
%
%

\subsubsection{Connections with variational Bayes}
\label{Subsubsec:VB}

In variational Bayes, a complex posterior distribution is approximated by a simpler, computationally more tractable distribution, providing an alternative to sampling-based inference. As a first step, the user has to choose a class of distributions, referred to as the `variational class', from which the approximation is selected. The posterior is then projected onto this class with respect to the Kullback--Leibler (KL) divergence. The solution of this optimisation problem is called the `variational posterior' and is used as a surrogate for the posterior.

Consider the hierarchical Bayes posterior corresponding to the hierarchical prior on $f$ given in \eqref{Eq:HierPrior}. As an alternative to the marginal likelihood empirical Bayes approach, one can approximate the hierarchical posterior using variational Bayes. For $J\in\N$, let us denote by $\mathcal{P}_J$ the collection of all probability distributions on $\R^J$ that are absolutely continuous with respect to the Lebesgue measure, and define the variational class $\mathcal{Q}_J$ as the collection of the induced laws of the parameter $f=\Psi\circ F$, i.e.
\begin{align*}
\mathcal{Q}_J:=\Big\{\Lcal\big(\Psi\circ F\big):\ F=\sum_{j=1}^J Z_j e_j,\ 
(Z_1,\dots,Z_J)\sim P_J,\ P_J\in\mathcal{P}_J\Big\}.
\end{align*}

Every $Q_J\in\mathcal{Q}_J$ is supported on the set $\Psi(V_J):=\{\Psi\circ F:F\in V_J\}$, and assigns zero mass to the lower-dimensional subsets $\Psi(V_L)\subset\Psi(V_J)$, $L<J$. Since the conditional posteriors $\Pi_J(\cdot\mid D^{(n)})$, $J\in\N$, belong to $\mathcal{Q}_J$, it follows that every $Q_J\in\mathcal{Q}_J$ and $\Pi_L(\cdot\mid D^{(n)})$ are mutually singular for every $L\neq J$. Hence, the KL divergence between the hierarchical posterior $\Pi(\cdot\mid D^{(n)})=\sum_{L=1}^\infty \pi(L\mid D^{(n)})\Pi_{L}(\cdot\mid D^{(n)})$, cf.~\eqref{Eq:HierPost}, and any $Q_J\in \mathcal{Q}_J$, $J\in\N$, is
\begin{align*}
	\mathcal{D}_{KL}\Big(Q_J, \Pi(\cdot\mid D^{(n)})\Big)
	&= \int_{\Fcal} \log \frac{dQ_J(\cdot)}{\sum_{L=1}^\infty \pi(L\mid D^{(n)}) d\Pi_{L}(\cdot\mid D^{(n)})}dQ_J(\cdot)\\
	&=\int_{\Fcal} \log \frac{dQ_J(\cdot)}{\pi(J\mid D^{(n)}) d\Pi_J(\cdot\mid D^{(n)})}dQ_J(\cdot)\\
	&=-\log \pi(J\mid D^{(n)})+\mathcal{D}_{KL}\big(Q_J,\Pi_J(\cdot\mid D^{(n)}) \big).
\end{align*}
The minimum over $\mathcal{Q}_J$ of the above KL divergence is $-\log \pi(J\mid D^{(n)})$ and is attained at $Q_J=\Pi_J(\cdot\mid D^{(n)})$.

Next, let us define the variational approximation of the truncation parameter $J$ as the (smallest, in case of ties) minimiser of the KL divergence over all classes $\mathcal{Q}_J$, $J\in\N$, i.e.
\begin{align*}
	\widehat{J}^{\textnormal{VB}}_n
	&\in\argmin_{J\in\N}\inf_{Q_J\in\mathcal{Q}_J}\mathcal{D}_{KL}\Big(Q_J, \Pi(\cdot\mid D^{(n)})\Big)\\
	&=\argmax_{J\in\N}\log \pi(J\mid D^{(n)})=\argmax_{J\in\N} \big(\log m_n(J)+ \log \pi(J)\big).
\end{align*}
Note that this corresponds exactly to the penalised MMLE $\widehat J_n^\pi$ from \eqref{Eq:PenMMLE}. Hence, the variational Bayes posterior $\Pi_{\widehat{J}_n^{\textnormal{VB}}}(\cdot\mid D^{(n)})$ coincides with the empirical Bayes posterior $\Pi_{\widehat{J}_n^{\pi}}(\cdot\mid D^{(n)})$ based on the penalised MMLE and, under the conditions of Theorem \ref{Thm:PenGauss}, achieves the posterior contraction rates \eqref{Eq:PenGaussRate} in $L^2$-forward loss.

	For additional details and comparisons with other variational approximations of hyperparameters, we refer to \citet{zhang2020convergence} and \citet{nieman2025adaptive}.

\section{Results for PDE-based inverse problems}
\label{Sec:PDEInvProb}

We now apply the general theory from Section \ref{Sec:GenInvProb} to two prototypical nonlinear inverse problems arising with elliptic partial differential equations (PDEs): the recovery of the conductivity in a divergence form equation, which describes steady-state (Darcy) flow in a porous medium (Section \ref{Subsec:Darcy}), and the recovery of the potential in a steady-state Schr\"odinger equation (Section \ref{Subsec:Schrodinger}). In both cases, we show that the empirical and hierarchical Bayes procedures from Section \ref{Sec:GenInvProb} attain adaptive posterior contraction rates in $L^2$-forward loss, and then exploit new stability estimates tailored to the PDE at hand to derive adaptive posterior contraction rates for the parameter.

%
%
%

\subsection{Darcy's problem}
\label{Subsec:Darcy}

Let $\Ocal\subset\R^d$, $d\in\N$, be a non-empty, open and bounded set with smooth boundary, and let $g\in C^\infty(\overline\Ocal)$ be a fixed function satisfying
\begin{equation}
\label{Eq:DarcySource}
	\min_{x\in\overline\Ocal}g(x)\ge g_{\textnormal{min}}
\end{equation}
for some constant $g_{\textnormal{min}}>0$. Let $\Fcal$ be the parameter space from \eqref{Eq:ParamSp}, for some $\eta>1$ and $f_{\textnormal{min}}\in(0,1)$, and, for $f\in\Fcal$, consider the Dirichlet boundary value problem
\begin{equation}
\label{Eq:Darcy}
\begin{cases}
	\nabla\cdot(f\nabla u)=g, & \text{on}\ \Ocal,\\
	u=0, & \text{on}\ \partial\Ocal.
\end{cases}
\end{equation}
Since $f\in C^\eta(\overline\Ocal)$ with $\eta>1$ and $f\ge f_{\textnormal{min}}>0$, the Schauder theory for elliptic PDEs \citep[Theorem~6.14]{gilbarg1998elliptic} implies that \eqref{Eq:Darcy} has a unique classical solution $u = u_f\in C^2(\overline\Ocal)$, which also coincides with the unique weak solution in $H^1_0(\Ocal)$. The inverse problem consists in recovering the conductivity $f$ from noisy point evaluations of $u_f$ at randomly sampled locations in $\Ocal$, which corresponds to the general observation scheme \eqref{Eq:Data} with $\Xcal=\Ocal$, $v=1$ and forward map $G_f(x):=u_f(x)$, $f\in\Fcal$, $x\in\Ocal$. For concreteness, we take $\mu$ to be the uniform distribution on $\Ocal$, and, for notational convenience, we assume that $\textnormal{vol}(\Ocal)=1$, so that $\delta_G(f_1,f_2)=\|G_{f_1}-G_{f_2}\|_2$ for all $f_1,f_2\in\Fcal$. Other design distributions with Lebesgue densities bounded above and away from zero on $\Ocal$ could be accommodated, only affecting the constants in the results below.

%
%
%

\subsubsection{Analytical properties of the forward map}
\label{Subsubsec:DarcyFwd}

We first record known analytical properties of the forward map $G$ required by the general theory in Section \ref{Sec:GenInvProb}. Firstly, we note that the Schauder estimates for elliptic PDEs \citep[Theorem~6.6]{gilbarg1998elliptic} imply that $f\mapsto G_f$ is continuous from $\Fcal$, equipped with the $C^\eta(\overline\Ocal)$-topology, into $C(\overline\Ocal)$. As each $G_f$ is also continuous on the separable space $\Ocal$, it follows that $G$ is jointly measurable.

Next, by \citet[Lemma~20]{nickl2020convergence}, the uniform bound \eqref{Eq:UnifBound} holds with $A_G=c\|g\|_\infty$, for some constant $c>0$ depending only on $\Ocal$, $d$ and $f_{\textnormal{min}}$. Furthermore, by the elliptic regularity estimates in \citet[Lemmas~21 and~22]{nickl2020convergence} and the argument in the proof of their Theorem 9, for all $f_1,f_2\in\Fcal$,
$$
	\|G_{f_1}-G_{f_2}\|_2
	\lesssim (1+\|f_1\|_{C^1})(1+\|f_2\|_{C^1}^2)\|f_1-f_2\|_{(H^1)^*},
$$
for some multiplicative constant depending only on $\Ocal$, $d$, $\|g\|_\infty$ and $f_{\textnormal{min}}$. Thus, the forward estimate \eqref{Eq:FwdEstim} holds with $\kappa=1$, $\rho=1$ and $\tau=3$.

The existence and uniqueness of the solution $G_f$, as well as the preceding properties of the forward map, hold for arbitrary $g\in C^\infty(\overline\Ocal)$, without any sign restriction. The strict positivity assumption \eqref{Eq:DarcySource} provides a sufficient condition for the coercivity property underlying the stability estimates below, and has been imposed from the outset for clarity of exposition. Indeed, the argument underlying
\citet[Proposition~2.1.7]{nickl2023bayesian}, with the dependence of the constants tracked through the elliptic regularity
estimates, shows that, under \eqref{Eq:DarcySource}, for every $\tilde\beta > 1+d/2$ and fixed $f_0\in\Fcal\cap H^{\tilde\beta}(\Ocal)$, there exists $C_{\textnormal{stab}}(f_0)>0$ such that, for all $f\in\Fcal\cap H^{\tilde\beta}(\Ocal)$ satisfying $f|_{\partial\Ocal}=f_0|_{\partial\Ocal}$,
\begin{equation}
\label{Eq:BaseDarcyStab}
    \|f-f_0\|_2
    \le C_{\textnormal{stab}}(f_0)
    \bigl(1+\|f\|_{H^{\tilde\beta}}^{2\tilde\beta+1}\bigr)
    \|G_f-G_{f_0}\|_2^{\frac{\tilde\beta-1}{\tilde\beta+1}}.
\end{equation}
The multiplicative constant $C_{\textnormal{stab}}(f_0)$ depends only on $\Ocal$, $d$, $f_{\textnormal{min}}$, $\tilde\beta$, $g_{\textnormal{min}}$, $\|g\|_{H^{\tilde\beta-1}}$, and $\|f_0\|_{H^{\tilde\beta}}$, but not on $f$. Thus, the stability estimate \eqref{Eq:StabEstim} holds with $\zeta=\tilde\beta$, $\omega=2\tilde\beta+1$ and $\theta=(\tilde\beta-1)/(\tilde\beta+1)$.

The stability estimate \eqref{Eq:BaseDarcyStab} can be used to deduce convergence rates towards the true conductivity $f_0$ in $L^2$-loss for estimators or Bayesian procedures from preliminary rates in $L^2$-forward loss, provided that the $H^{\tilde\beta}$-norm of the estimator remains bounded in probability or, in the Bayesian case, that the posterior draws are uniformly bounded in this norm on sets carrying asymptotically full posterior mass. \citet{giordano2020consistency} pursued this argument for rescaled Gaussian priors with regularity tuned to the ground truth's smoothness $\beta$, obtaining the required norm bounds for regularities $\tilde\beta<\beta-d/2$; see also \citet[Theorem~2.3.3]{nickl2023bayesian}. Through an analogous stability estimate to the one above, they then derived the parameter recovery rate $n^{-(\beta+1)(\tilde\beta-1)/[(2\beta+2+d)(\tilde\beta+1)]}$ in $L^2$-loss. As $\tilde\beta<\beta-d/2$, this turns out to be algebraically slower than the state-of-the-art rate $n^{-(\beta-1)/(2\beta+2+d)}$ attained by the penalised least squares estimators of \citet{nickl2020convergence}; see also \citet{siebel2025convergence,wang2026global,koers2026linear} for related results. We refer to the discussion following Theorem \ref{Thm:DarcyParam} below for a more detailed comparison with the existing literature.

For the empirical and hierarchical Bayes procedures based on truncated Gaussian series priors considered here, a direct application of a stability estimate of the form \eqref{Eq:BaseDarcyStab} would likewise yield rates slower than the benchmark from the literature. To overcome this loss, we establish the following new low-regularity Lipschitz stability estimate for Darcy's problem.

\begin{proposition}
\label{Prop:DarcyStab}
Let $g$ satisfy \eqref{Eq:DarcySource}, and let $f_0\in\Fcal\cap H^2(\Ocal)$. Then there exists a constant $C_{\textnormal{stab}}(f_0)>0$ such that, for all $f\in\Fcal\backslash\{f_0\}$ satisfying $f-f_0\in H^2(\Ocal)$ and $f|_{\partial\Ocal}=f_0|_{\partial\Ocal}$,
\begin{equation}
\label{Eq:DarcyStab}
	\frac{\|f-f_0\|_2^2}{\|f-f_0\|_{H^2}}
	\le
	C_{\textnormal{stab}}(f_0)\,\|f\|_{C^1}\,\|G_f-G_{f_0}\|_2.
\end{equation}
The constant $C_{\textnormal{stab}}(f_0)$ depends only on $\Ocal$, $d$, $f_{\textnormal{min}}$, $g_{\textnormal{min}}$, $\|g\|_\infty$, $\|f_0\|_{C^1}$ and $\|G_{f_0}\|_{C^2}$, but not on $f$.
\end{proposition}

The proof of Proposition \ref{Prop:DarcyStab} is given in Appendix \ref{Subsec:DarcyStabProof}. It is based on the integrating factor argument employed in \citet[Lemma~24]{nickl2020convergence}, which we combine with a duality argument to obtain a Lipschitz dependence on the $L^2$-forward loss in place of the H\"older power
appearing in \eqref{Eq:BaseDarcyStab}. For the procedures considered here, the underlying truncated Gaussian series prior structure allows us to upper bound, on sets carrying asymptotically full posterior mass, the denominator of the left-hand side of \eqref{Eq:DarcyStab} by the $L^2$-norm of $f-f_0$, up to an approximation error and a multiplicative factor growing quadratically with the optimal frequency. This yields a Lipschitz stability estimate for $G$ in $L^2$, with a Lipschitz constant whose growth is controlled by the truncation level, provided that the ground truth is sufficiently smooth. See Theorem \ref{Thm:DarcyParam} and its proof.

We also note that using the new stability estimate from Proposition~\ref{Prop:DarcyStab} in place of the abstract condition \eqref{Eq:StabEstim} assumed in the general theory also allows us to enlarge the smoothness range over which adaptive posterior contraction rates in $L^2$-forward loss are obtained; see Corollary~\ref{Thm:DarcyFwd}.

\begin{remark}[Source condition]
Similarly to the stability estimate \eqref{Eq:BaseDarcyStab} from \citet[Proposition~2.1.7]{nickl2023bayesian}, the assumed source condition \eqref{Eq:DarcySource} in Proposition~\ref{Prop:DarcyStab} can be replaced by the weaker requirement that
$$
    \inf_{x\in\overline\Ocal}
    \left(\frac12\Delta G_{f_0}(x)
    +c|\nabla G_{f_0}(x)|^2\right)\ge c'  >0
$$
for some $c,c'>0$. The stability constant $C_{\textnormal{stab}}(f_0)$ from \eqref{Eq:DarcyStab} then depends on $c$ and $c'$ in place of $g_{\textnormal{min}}$.
\end{remark}

%
%
%

\subsubsection{Posterior contraction rates for Darcy's problem}
\label{Subsubsec:DarcyRates}

We now present the results for the empirical and hierarchical Bayes procedures in Darcy's problem. The following corollary establishes adaptive posterior contraction rates in $L^2$-forward loss and bounds on the truncation level and the $H^2$- and $C^1$-norms of the posterior draws. We provide the statement for the empirical Bayes posterior based on the penalised MMLE \eqref{Eq:PenMMLE} from Section \ref{Subsubsec:EBpMMLE}, and for the hierarchical Bayes posterior from Section \ref{Subsubsec:HB}. The former includes, as a special case, the empirical Bayes posterior based on the plain MMLE \eqref{Eq:MMLE} from Section \ref{Subsubsec:EBMMLE}, via the uniform hyperprior on $\{1,\dots,\lfloor n^\nu\rfloor\}$.

\begin{corollary}
\label{Thm:DarcyFwd}
Let $G$ be the forward map associated to Darcy's problem from Section \ref{Subsec:Darcy}, with source $g$ satisfying \eqref{Eq:DarcySource}. Let $(\Pi_J)_{J\in\N}$ be the truncated Gaussian series priors from Section \ref{Subsec:BayesAppr}, with $\alpha\ge2$ and $\alpha>1+d/2$, and let the hyperprior $\pi$ satisfy \eqref{Eq:HyperLower} and \eqref{Eq:HyperTail} for some $\nu$ such that
\begin{equation}
\label{Eq:DarcyNu}
	0 < \nu <\frac{1}{{4\max(\alpha/d,1)+2}}.
\end{equation}
Let $f_0\in\Fcal\cap H^\beta(\Ocal)$ satisfy $\min_{x\in\overline\Ocal}f_0(x)>f_{\textnormal{min}}$ and $f_0=1$ on $\Ocal\setminus K$, for some fixed compact set $K\subset\Ocal$, where $\beta\ge\alpha-d/2$, $\beta>\eta+d/2$ and $\beta>d/(2\nu)-d/2-1$. Let $\widehat J_n^\pi$ be the penalised MMLE from \eqref{Eq:PenMMLE}. Then the conclusions of Theorems \ref{Thm:HBGauss} and \ref{Thm:PenGauss} hold with $\zeta = 2$ and with
\begin{equation}
\label{Eq:DarcyFwdRate}
\begin{aligned}
	J_n^*
    =n^{\frac{d}{2\beta+2+d}}
    (\log n)^{\frac{d\beta}{2\beta+2+d}},
    \qquad
    \varepsilon_n
    &=n^{-\frac{\beta+1}{2\beta+2+d}}
    (\log n)^{\frac{(\beta+1)(d+2)}{2(2\beta+2+d)}},
\end{aligned}
\end{equation}
and where, in addition, the posterior draws satisfy $\|f\|_{C^1} \le M (J_n^*\log n)^{1/2}$ on the sets in \eqref{Eq:HBGaussRate} and \eqref{Eq:PenGaussRate}.
\end{corollary}

The proof of Corollary \ref{Thm:DarcyFwd} is given in Appendix \ref{Subsec:DarcyRateProof}. It follows the proofs of Theorems \ref{Thm:EBGauss}, \ref{Thm:HBGauss} and \ref{Thm:PenGauss}, with the main modification occurring in the implicit rates lower bound for the conditional posteriors (Lemma \ref{Lem:AntiConc}), where the new Lipschitz stability estimate \eqref{Eq:DarcyStab} is deployed in place of \eqref{Eq:StabEstim}. This yields a larger admissible range for $\nu$ in \eqref{Eq:DarcyNu} compared to the one that would result from the H\"older-type stability estimate \eqref{Eq:BaseDarcyStab}. In turn, in view of the condition $\beta>d/(2\nu)-d/2-1$ in Corollary \ref{Thm:DarcyFwd}, this allows for adaptation at lower smoothness levels $\beta$.

In particular, consistently with Remark \ref{Rem:BetaRange}, the adaptation range for $\beta$ is largest when the prior regularity $\alpha$ is chosen arbitrarily close to $\max(2,1+d/2)$, and when $\nu$ is selected arbitrarily close to the upper limit $1/(2\max(2\alpha/d-1,1)+4)$ in \eqref{Eq:DarcyNu}. In this case, the restrictions on $\beta$ boil down to $\beta>7/2$ for $d=1$, and $\beta>5d/2-1$ for all $d\ge2$.

We next derive recovery rates for the conductivity $f$ in $L^2$-loss, by combining the conclusions of Corollary \ref{Thm:DarcyFwd} with the new stability estimate \eqref{Eq:DarcyStab}.

\begin{theorem}
\label{Thm:DarcyParam}
Let $G$, $(\Pi_J)_{J\in\N}$, $f_0$ and the hyperprior $\pi$ satisfy the assumptions of Corollary \ref{Thm:DarcyFwd}, and let $\widehat J_n^\pi$ be the penalised MMLE from \eqref{Eq:PenMMLE}. If, in addition,
\begin{equation}
\label{Eq:DarcyParamCond}
	\beta>3+\frac{5d}{2},
\end{equation}
then there exists $M>0$ such that, as $n\to\infty$,
\begin{equation}
\label{Eq:DarcyParamRate}
	E_{f_0}^{(n)}\Big[\Pi_{\widehat J_n^\pi}\big(f:\|f-f_0\|_2\le M n^{-\frac{\beta-1}{2\beta+2+d}}(\log n)^{\frac{4\beta+(\beta+1)(d+2)}{2(2\beta+2+d)}}\mid D^{(n)}\big)\Big]\to1.
\end{equation}
The same conclusion holds for the hierarchical Bayes posterior $\Pi(\cdot\mid D^{(n)})$ in place of $\Pi_{\widehat J_n^\pi}(\cdot\mid D^{(n)})$.
\end{theorem}

The proof of Theorem \ref{Thm:DarcyParam} is given in Appendix \ref{Subsec:DarcyRateProof}. The additional regularity condition \eqref{Eq:DarcyParamCond} is used in a preliminary bootstrap step, where it yields a uniform $C^2$-norm bound for the posterior draws on sets carrying asymptotically full posterior mass, allowing us to relate the $H^2$-norm in the denominator of \eqref{Eq:DarcyStab} to the $L^2$-norm in its numerator, up to an approximation error and a multiplicative factor growing quadratically with the truncation frequency. For ground truths with regularity at or below this threshold, this argument is not available. Nevertheless, under the assumptions of Corollary \ref{Thm:DarcyFwd} alone, the proof of Theorem \ref{Thm:DarcyParam} shows that the empirical and hierarchical Bayes posteriors contract around $f_0$ in $L^2$-loss at the slower rate $n^{-\frac{\beta+1-3d/2}{2(2\beta+2+d)}}(\log n)^{\frac{(\beta+1)(d+2)}{2\beta+2+d}}$.

The rate attained in \eqref{Eq:DarcyParamRate} under the additional regularity condition \eqref{Eq:DarcyParamCond} equals, up to logarithmic factors, the aforementioned state-of-the-art rate $n^{-(\beta-1)/(2\beta+2+d)}$. This was obtained for penalised least squares estimators with $H^\beta$-norm penalty by \citet[Theorem~11]{nickl2020convergence} under a white noise observation scheme, and by \citet{siebel2025convergence} under random design. Similarly to our investigation, their analyses also hinge on first obtaining the optimal $L^2$-forward rate $n^{-(\beta+1)/(2\beta+2+d)}$, which agrees, up to logarithmic factors, with the one obtained in Corollary \ref{Thm:DarcyFwd}.
The introduced penalty then supplies a high probability bound for the $H^{\beta}$-norm of the estimator, allowing the application of the stability estimate \eqref{Eq:BaseDarcyStab} with $\tilde\beta=\beta$ and the resulting H\"older exponent $\theta=(\beta-1)/(\beta+1)$.

For the rescaled Gaussian priors considered by \citet{giordano2020consistency}, analogous uniform control of the posterior draws at the ground truth's smoothness $\beta$ is not available from the existing arguments. The stability estimate is instead applied at a lower regularity $\tilde\beta<\beta-d/2$, leading to the algebraically slower parameter rates recalled above. Here we overcome this difficulty by combining the new stability estimate \eqref{Eq:DarcyStab} with the finite-dimensional structure of the truncated Gaussian series priors. This allows us to attain the state-of-the-art parameter recovery rate adaptively, without requiring a uniform $H^\beta$-bound on the posterior draws.

We conclude by mentioning two alternative approaches attaining the same state-of-the-art algebraic parameter recovery rate in related statistical models for Darcy flow: the PDE-penalised and plug-in M-estimators of \citet{wang2026global}, and the linearised Bayesian approach of \citet[Theorem~7.2]{koers2026linear}, which first solves the linear Bayesian inverse problem of recovering the Laplacian of the forward map and then numerically obtains from it the induced posterior for the conductivity $f$ by means of a discretised method of characteristics.

	The minimax optimality of this rate over smoothness classes is itself an important open problem; see \citet[Section~2.5]{nickl2023bayesian} for a discussion. Very recently, \citet{wang2026darcy} have shown that, in a white noise version of Darcy's problem, locally over small H\"older balls of regularity $\beta$ around the constant conductivity $f\equiv1$, the minimax rate is in fact faster and equal to $n^{-\beta/(2\beta+3+d)}$, up to logarithmic factors. Whether the latter is attainable over full smoothness classes remains to be explored.
 
%
%
%

\subsection{Schr\"odinger equation}
\label{Subsec:Schrodinger}

Let $\Ocal\subset\R^d$, $d\in\N$, be a non-empty, open and bounded set with smooth boundary, and let $b\in C^\infty(\partial\Ocal)$ be a fixed function satisfying
\begin{equation}
\label{Eq:SchrBoundary}
	\min_{x\in\partial\Ocal}b(x)\ge b_{\textnormal{min}}
\end{equation}
for some constant $b_{\textnormal{min}}>0$. Let $\Fcal$ be the parameter space from \eqref{Eq:ParamSp}, for some $\eta\ge1$ and $f_{\textnormal{min}}\in[0,1)$, and, for $f\in\Fcal$, consider the Dirichlet boundary value problem
\begin{equation}
\label{Eq:Schrodinger}
\begin{cases}
	\Delta u-2fu=0, & \text{on}\ \Ocal,\\
	u=b, & \text{on}\ \partial\Ocal.
\end{cases}
\end{equation}
Since $f\in C^\eta(\overline\Ocal)$ with $\eta\ge1$ and $f\ge f_{\textnormal{min}}\ge0$, the Schauder theory for elliptic PDEs \citep[Theorem~6.14]{gilbarg1998elliptic} implies that \eqref{Eq:Schrodinger} has a unique classical solution $u=u_f\in C^2(\overline\Ocal)$. The inverse problem consists in recovering the potential $f$ from noisy point evaluations of $u_f$ at randomly sampled locations in $\Ocal$, which corresponds to the general observation scheme \eqref{Eq:Data} with $\Xcal=\Ocal$, $v=1$ and forward map $G_f(x):=u_f(x)$, $f\in\Fcal$, $x\in\Ocal$. As in Section \ref{Subsec:Darcy}, we take $\mu$ to be the uniform distribution on $\Ocal$ and assume that $\textnormal{vol}(\Ocal)=1$.

We recall the analytical properties of the forward map from \citet[Sections~3.3 and~5.3]{nickl2020convergence} and \citet[Section~2.1]{nickl2023bayesian}. As in Section \ref{Subsubsec:DarcyFwd}, $f\mapsto G_f$ is continuous from $\Fcal$ into $C(\overline\Ocal)$, whence $G$ is jointly measurable. Furthermore, we have $\|G_f\|_\infty\le\|b\|_\infty$ for all $f\in\Fcal$, so that the uniform bound \eqref{Eq:UnifBound} holds with $A_G=\|b\|_\infty$, cf.~\citet[eq.~(2.6)]{nickl2023bayesian}. Next, by the elliptic regularity estimate (5.32) and Lemma 27 in \citet{nickl2020convergence}, and the argument in the proof of their Theorem 12, for all $f_1,f_2\in\Fcal$,
$$
	\|G_{f_1}-G_{f_2}\|_2
	\lesssim(1+\|f_1\|_\infty)(1+\|f_2\|_\infty)\|f_1-f_2\|_{(H^2_0)^*},
$$
for some multiplicative constant depending only on $\Ocal$, $d$ and $b$. Thus, the forward estimate \eqref{Eq:FwdEstim} holds with $\kappa=2$, $\rho=0$ and $\tau=2$. Lastly, we recall the stability estimate from \citet[Lemma~28]{nickl2020convergence}: if $f,f_0\in\Fcal\cap H^{\tilde\beta}(\Ocal)$ for some $\tilde\beta>d/2$, then
$$
	\|f-f_0\|_2
	\le ce^{c'(\|f\|_\infty+\|f_0\|_\infty)}\|G_f-G_{f_0}\|_{H^2},
$$
for some $c,c'>0$ depending only on $\Ocal$, $d$ and $b$. Combining this with the Sobolev interpolation inequality and elliptic regularity estimates yields a H\"older-type stability estimate similar in form to \eqref{Eq:StabEstim}, but with multiplicative constants growing exponentially in $\|f\|_\infty$, cf.~\citet[Exercise~2.4.1]{nickl2023bayesian}. We instead establish the following low-regularity Lipschitz stability estimate with linearly growing constant.

\begin{proposition}
\label{Prop:SchrStab}
Let $b$ satisfy \eqref{Eq:SchrBoundary}, and let $f_0\in\Fcal$. Then there exists $C_{\textnormal{stab}}(f_0)>0$ such that, for all $f\in\Fcal$,
\begin{equation}
\label{Eq:SchrStab}
	\|f-f_0\|_{(H^2_0)^*}
	\le
	C_{\textnormal{stab}}(f_0)\,(1+\|f\|_\infty)\,\|G_f-G_{f_0}\|_2.
\end{equation}
The constant $C_{\textnormal{stab}}(f_0)$ depends only on $\Ocal$, $d$, $b$, $\|f_0\|_\infty$ and $\|G_{f_0}\|_{C^2}$, but not on $f$.
\end{proposition}

The proof of Proposition \ref{Prop:SchrStab} is given in Appendix \ref{Subsec:SchrProofs}. Combined with the above forward estimate, it shows that $G$ is locally bi-Lipschitz from $(H^2_0)^*$ into $L^2$, with stability constant depending on $f$ only through the linear factor $1+\|f\|_\infty$. Similarly to the result for Darcy's problem from Proposition \ref{Prop:DarcyStab}, for the procedures considered here, the underlying truncated Gaussian series prior structure allows us to upper bound, on sets carrying asymptotically full posterior mass, the $L^2$-norm of $f-f_0$ by its $(H^2_0)^*$-norm, up to an approximation error and a multiplicative factor growing quadratically with the optimal frequency. This yields a Lipschitz stability estimate for $G$ in $L^2$, with a Lipschitz constant whose growth is controlled by the truncation level, provided that the ground truth is sufficiently smooth. See Theorem \ref{Thm:SchrParam} and its proof.

We now present the results for the empirical and hierarchical Bayes procedures in the Schr\"odinger problem, which parallel those for Darcy's problem from Section \ref{Subsubsec:DarcyRates}.

\begin{corollary}
\label{Thm:SchrFwd}
Let $G$ be the forward map associated to the Schr\"odinger equation \eqref{Eq:Schrodinger}, with boundary values $b$ satisfying \eqref{Eq:SchrBoundary}. Let $(\Pi_J)_{J\in\N}$ be the truncated Gaussian series priors from Section \ref{Subsec:BayesAppr}, with $\alpha\ge2$ and $\alpha>d/2$, and let the hyperprior $\pi$ satisfy \eqref{Eq:HyperLower} and \eqref{Eq:HyperTail} with $\nu$ as in \eqref{Eq:DarcyNu}. Let $f_0\in\Fcal\cap H^\beta(\Ocal)$ satisfy $\min_{x\in\overline\Ocal}f_0(x)>f_{\textnormal{min}}$ and $f_0=1$ on $\Ocal\setminus K$, for some fixed compact set $K\subset\Ocal$, where $\beta\ge\alpha-d/2$, $\beta>\max(\eta,2)+d/2$ and $\beta>d/(2\nu)-d/2-2$.
Let $\widehat J_n^\pi$ be the penalised MMLE from \eqref{Eq:PenMMLE}. Then the conclusions of Theorems \ref{Thm:HBGauss} and \ref{Thm:PenGauss} hold with $\zeta=2$ and with
\begin{equation}
\label{Eq:SchrFwdRate}
	J_n^*
    =n^{\frac{d}{2\beta+4+d}}
    (\log n)^{\frac{d(\beta+1)}{2\beta+4+d}},
    \qquad
    \varepsilon_n
    =n^{-\frac{\beta+2}{2\beta+4+d}}
    (\log n)^{\frac{(\beta+2)(d+2)}{2(2\beta+4+d)}},
\end{equation}
and where, in addition, the posterior draws satisfy $\|f\|_\infty\le M(J_n^*\log n)^{1/2}$ on the sets in \eqref{Eq:HBGaussRate} and \eqref{Eq:PenGaussRate}.
\end{corollary}

The proof of Corollary \ref{Thm:SchrFwd} is given in Appendix \ref{Subsec:SchrProofs}, and follows the one of Corollary \ref{Thm:DarcyFwd}, with the low-regularity stability estimate \eqref{Eq:SchrStab} in place of \eqref{Eq:DarcyStab}. Since the former only involves the supremum norm of $f$, the milder requirement $\alpha>d/2$ suffices.

The admissible range \eqref{Eq:DarcyNu} for $\nu$ coincides with the one for Darcy's problem. Indeed, the constraint on $\nu$ arises from the lower bound on the implicit rates for the conditional posteriors, cf.~Lemma \ref{Lem:DarcyAntiConc}, and only depends on the structure of the stability estimate on the sets where the latent Gaussian random function is bounded in norm. This structure is shared by the two inverse problems, cf.~\eqref{Eq:DarcyStab} and \eqref{Eq:SchrRatio}. In contrast, the smoothing degree $\kappa$ of the forward map only influences the condition that the optimal truncation level lies within the search range, which leads to the different admissible ranges for $\beta$.

In particular, choosing $\alpha$ arbitrarily close to $\max(2,d/2)$ and $\nu$ arbitrarily close to its upper limit in \eqref{Eq:DarcyNu}, the restrictions on $\beta$ boil down to $\beta>5/2$ for $d=1$, and $\beta>5d/2-2$ for all $d\ge2$.

\begin{theorem}
\label{Thm:SchrParam}
Let $G$, $(\Pi_J)_{J\in\N}$, $f_0$ and the hyperprior $\pi$ satisfy the assumptions of Corollary \ref{Thm:SchrFwd}, and let $\widehat J_n^\pi$ be the penalised MMLE from \eqref{Eq:PenMMLE}. If, in addition,
\begin{equation}
\label{Eq:SchrParamCond}
	\beta>2+\frac{5d}{2},
\end{equation}
then there exists $M>0$ such that, as $n\to\infty$,
\begin{equation}
\label{Eq:SchrParamRate}
	E_{f_0}^{(n)}\Big[\Pi_{\widehat J_n^\pi}\big(f:\|f-f_0\|_2\le M n^{-\frac{\beta}{2\beta+4+d}}(\log n)^{\frac{4(\beta+1)+(\beta+2)(d+2)}{2(2\beta+4+d)}}\mid D^{(n)}\big)\Big]\to1.
\end{equation}
The same conclusion holds for the hierarchical Bayes posterior $\Pi(\cdot\mid D^{(n)})$ in place of $\Pi_{\widehat J_n^\pi}(\cdot\mid D^{(n)})$.
\end{theorem}

The proof of Theorem \ref{Thm:SchrParam} is given in Appendix \ref{Subsec:SchrProofs}. As for Theorem \ref{Thm:DarcyParam}, the additional regularity condition \eqref{Eq:SchrParamCond} is used in a preliminary bootstrap step, where it yields a uniform $C^2$-norm bound for the posterior draws on sets carrying asymptotically full posterior mass. For ground truths with regularity at or below this threshold, the proof of Theorem \ref{Thm:SchrParam} shows that, under the assumptions of Corollary \ref{Thm:SchrFwd} alone, the empirical and hierarchical Bayes posteriors contract around $f_0$ in $L^2$-loss at the slower rate $n^{-\frac{\beta+2-3d/2}{2(2\beta+4+d)}}(\log n)^{\frac{(\beta+2)(d+2)}{2\beta+4+d}}$.

The rate in \eqref{Eq:SchrParamRate} coincides, up to logarithmic factors, with the minimax rate $n^{-\beta/(2\beta+4+d)}$ for the recovery of the potential in Schr\"odinger equation in $L^2$-loss, see \citet[Proposition~2]{nickl2020bernstein}. This rate was previously attained by \citet{nickl2020convergence} with penalised least squares estimators with $H^\beta$-norm penalty, by \citet{wang2026global} with PDE-penalised and plug-in M-estimators, and, within the Bayesian framework, by \citet{nickl2020bernstein} with the posterior distributions arising from uniform wavelet series priors with bounded coefficients. It was also obtained, adaptively, by the linearised Bayesian approach of \citet{koers2026linear}, based on placing a Gaussian prior on $\Delta G_f$. Theorem \ref{Thm:SchrParam} shows that adaptive and minimax optimal (up to logarithmic factors) recovery rates can also be achieved by empirical and hierarchical Bayes procedures with natural truncated Gaussian series priors placed directly on the potential, cf.~the discussion in \citet[Section~3.3]{nickl2020bernstein}.

%
%
%
%
%

\section{Numerical simulations}
\label{Sec:Simulations}

In this section, we illustrate our theoretical results through simulation studies. We focus on Darcy's problem investigated in Section \ref{Subsec:Darcy}, implementing empirical and hierarchical Bayes procedures based on the truncated Gaussian series priors from Section \ref{Subsec:BayesAppr} via approximate marginal likelihood computations and Markov chain Monte Carlo (MCMC) methods. We consider four ground truths and increasing sample sizes, obtaining numerical approximations of the posterior means for the conductivity, and of the MMLEs and the hierarchical posterior distributions for the truncation level. All computations are carried out in MATLAB (R2026a) on a MacBook Pro laptop with an Apple M1 processor and 8GB of RAM. The code is available at \url{https://github.com/MattGiord/AdaptiveEllipticInverseProblems}. Here, we describe the setup of the numerical experiments, including the data generation routine, the considered ground truths and the employed prior specification, and present the obtained inferential results. Implementation details, convergence diagnostics and additional empirical results are deferred to Appendix \ref{Sec:SimAppendix}.

%
%
%

\subsection{Setup}
\label{Subsec:SimSetup}

\subsubsection{Domain, ground truths, forward map and data generation}

Throughout, we take $\Ocal\subset\R^2$ to be the disk of unit area centred at the origin, and fix the source function in \eqref{Eq:Darcy} to
\[
    g(x) := e^{-(8.85x_1-2.50)^2-(8.85x_2)^2}
    + e^{-(13.30x_1)^2-(4.45x_2)^2}
    + e^{-(8.85x_1+2.50)^2-(8.85x_2)^2},
\]
for $x=(x_1,x_2)\in\overline\Ocal$. Under this specification, $g$ is smooth and strictly positive on
$\overline\Ocal$. We consider four conductivities defined, for
$x\in\overline\Ocal$, by
\begin{align*}
    f_0^{(1)}(x)
    &:= 1 + e^{-(7.10x_1-1.75)^2-(7.10x_2-1)^2}
          + e^{-(7.10x_1+1.75)^2-(7.10x_2+1)^2},\\
    f_0^{(2)}(x)
    &:= 1 + e^{-(7.10x_1-2)^2-(4.45x_2)^2}
          + e^{-(7.10x_1+2)^2-(7.10x_2)^2},\\
    f_0^{(3)}(x)
    &:= 1 + \sum_{s_1,s_2\in\{-1,1\}}
          e^{-(8.85x_1-2s_1)^2-(8.85x_2-2s_2)^2},\\
    f_0^{(4)}(x)
    &:= 1 + 0.9\,e^{-(5.30x_1-1)^2-(5.30x_2-1)^2}
          - 0.9\,e^{-(5.30x_1+1)^2-(5.30x_2+1)^2},
\end{align*}
which are smooth, bounded away from zero, and approximately equal to 1 at the boundary of the domain. The first is displayed in Figure~\ref{Fig:SimTruths} (left panel), while the others are shown in Figure~\ref{Fig:SimOther} in Appendix \ref{Sec:SimAppendix} (top row).

For each ground truth $f_0 = f_0^{(k)}$, $k\in\{1,\dots,4\}$, we compute a numerical approximation of the solution $u_{f_0}$ of \eqref{Eq:Darcy} with $f=f_0$ via MATLAB Partial Differential Equation Toolbox, based on the finite element method with piecewise quadratic elements, on a triangulation of the domain $\Ocal$ comprising $7611$ nodes and maximal mesh size $0.025$. The design points $X_1,\dots,X_n$ are drawn uniformly at random on $\Ocal$, and the data $D^{(n)}=(Y_i,X_i)_{i=1}^n$ are generated according to \eqref{Eq:Data} with $G_{f_0}(X_i)=u_{f_0}(X_i)$ and noise level $\sigma=10^{-3}$, chosen so that, across all the considered ground truths, the signal-to-noise ratio $\|u_{f_0}\|_2/\sigma$ is between $9$ and $11$. To assess the improvement in the reconstruction quality as the sample size increases, we consider values $n\in\{500,1000,5000\}$. Noisy observations of the PDE solution corresponding to the first conductivity $f_0^{(1)}$ are shown in Figure \ref{Fig:SimTruths} (right panel), for $n=5000$.

\begin{figure}[ht]
\centering
\begin{subfigure}{0.4\textwidth}\centering
\includegraphics[width=\linewidth]{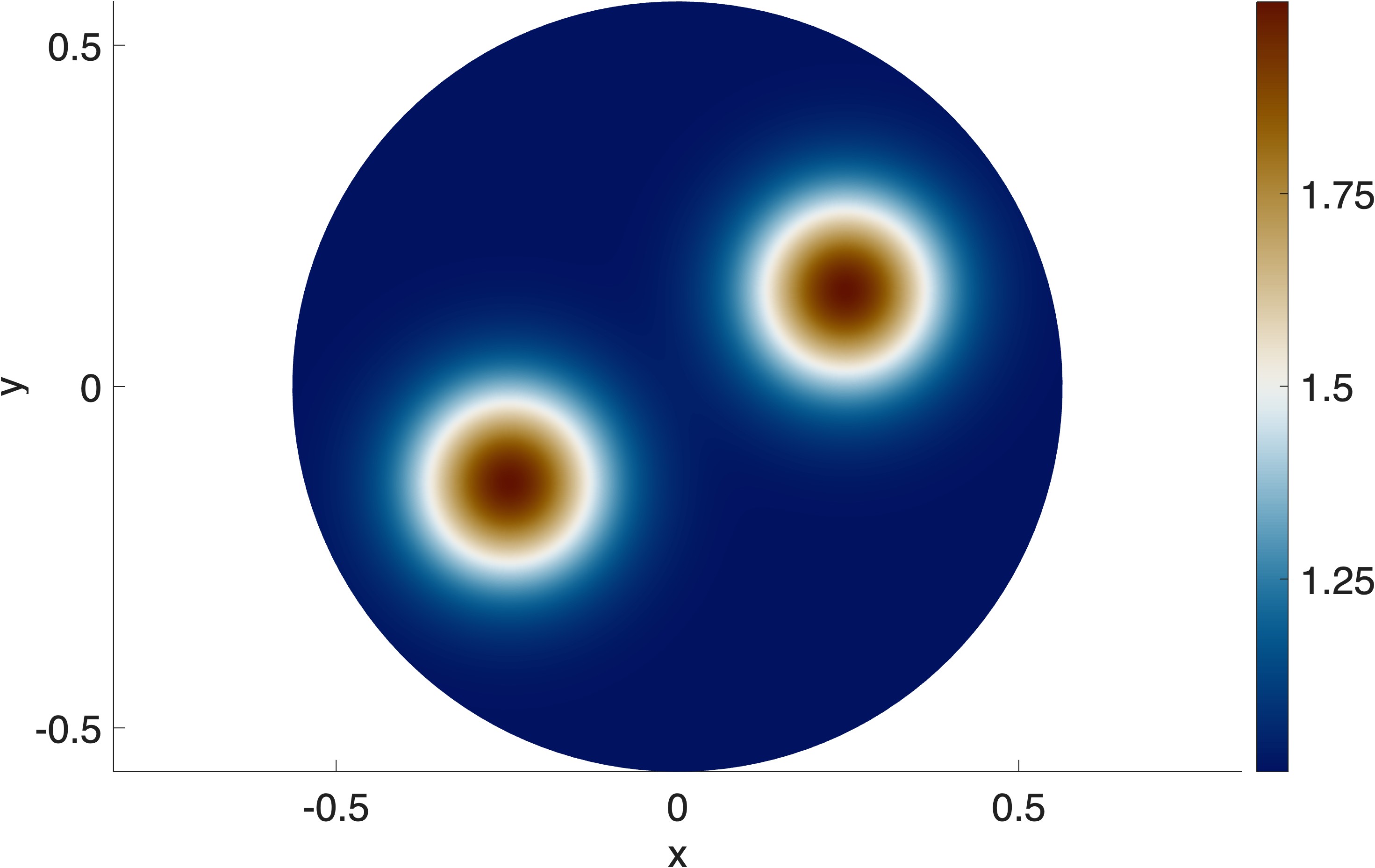}
\caption{Ground truth $f_0^{(1)}$}
\end{subfigure}\qquad
\begin{subfigure}{0.4\textwidth}\centering
\includegraphics[width=\linewidth]{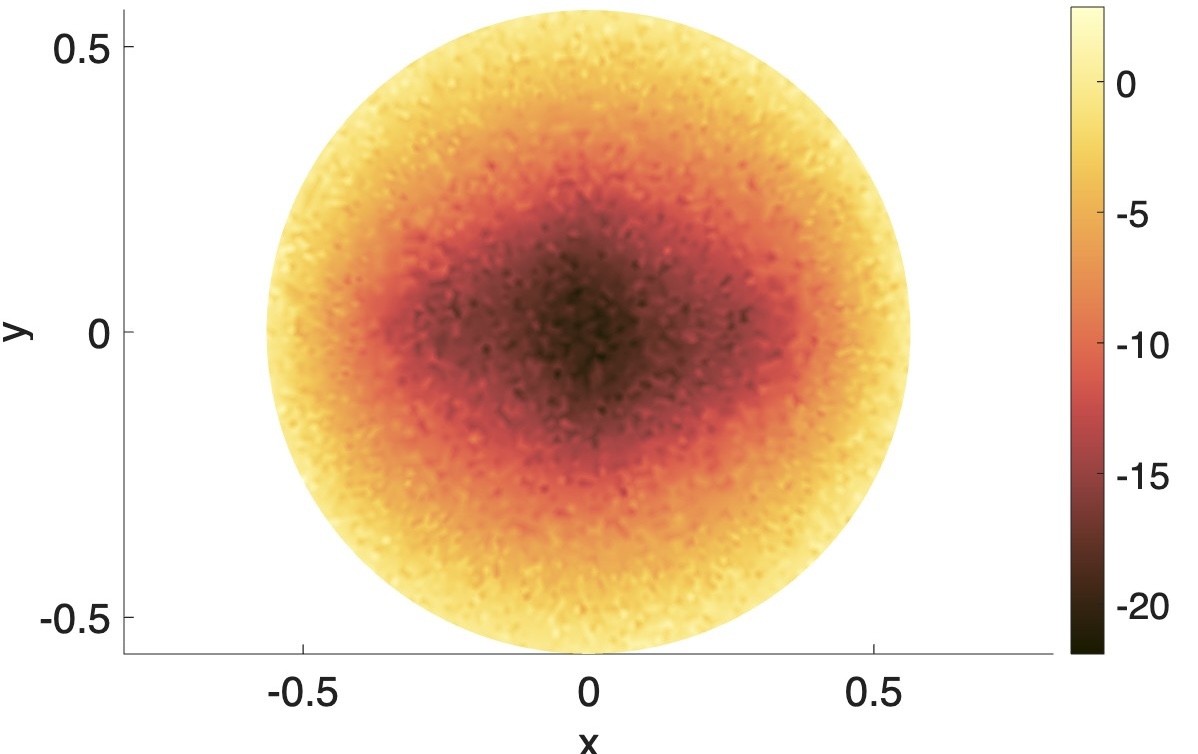}
\caption{Observations $(Y_i,X_i)_{i=1}^n$, $n=5000$}
\end{subfigure}
\caption{Left: the ground truth conductivity $f_0^{(1)}$. Right: noisy observations $Y_i=u_{f_0^{(1)}}(X_i)+\sigma W_i$, $i=1,\dots,n$, $n=5000$, of the corresponding PDE solution, plotted at the random design points $X_1,\dots,X_n$.}
\label{Fig:SimTruths}
\end{figure}

%

\subsubsection{Prior specification}

We employ the truncated Gaussian series priors from Section \ref{Subsec:BayesAppr}, numerically computing, before inference, the Dirichlet-Laplacian eigenpairs on $\Ocal$ by the finite element method on a coarser triangulation ($1902$ nodes, maximal mesh size $0.05$). We fix the prior regularity to $\alpha=2.01$, which satisfies $\alpha>\max(2,1+d/2)=2$, as required in Corollary \ref{Thm:DarcyFwd}. We use the shifted and rescaled softplus link function
$$
    \Psi(t)=0.01+0.99\,\frac{\log\left(1+e^{10t-2}\right)}{\log\left(1+e^{-2}\right)},
    \qquad t\in\R,
$$
which is a smooth and strictly increasing bijection from $\R$ onto $(0.01,\infty)$, with $\Psi(0)=1$, $\Psi'(t)=9.9\,(1+e^{2-10t})^{-1}/\log\left(1+e^{-2}\right)>0$ for all $t\in\R$, and with uniformly bounded derivatives on $\R$ of all positive order, and thus satisfies the requirements of Section \ref{Subsec:BayesAppr}, with $f_{\textnormal{min}}=0.01$. The slope parameter $10$ is chosen to broadly calibrate the prior to the scale of the ground truths.

	For both the empirical and hierarchical Bayes procedures, we restrict $J$ to the range $\Jcal:=\{J_{\textnormal{min}},\dots,J_{\textnormal{max}}\}$ with $J_{\textnormal{min}}=10$ and $J_{\textnormal{max}}=100$, chosen so as not to constrain the procedures in practice. In particular, across all experiments, the $L^2$-projection errors at $J=J_{\textnormal{max}}$ are negligible compared to the estimation errors (e.g.~$0.43\%$ for $f_0^{(1)}$), while the obtained approximate MMLEs $\widehat J_n$ and hierarchical posterior distributions of the truncation level are concentrated away from the upper endpoint of $\Jcal$; cf.~Table \ref{Tab:SimErrors} and Figure \ref{Fig:SimJ}.

	In the hierarchical Bayes procedure, we use a Poisson hyperprior for the truncation level, restricted to $\Jcal$, with mean parameter $15$, namely $\pi(J)\propto 15^{J}/J!$, $J\in\Jcal$.

%

\subsubsection{Implementation}

Given synthetic data $D^{(n)}=(Y_i,X_i)_{i=1}^n$ arising as above, evaluating the likelihood  $p_f^{(n)}(D^{(n)})=\prod_{i=1}^n p_f^{(1)}(Y_i,X_i)$ of a given conductivity $f$, where $p_f^{(1)}$ is as in \eqref{Eq:SingleLik} (with the noise variance $\sigma^2$ reinstated), requires the values $u_f(X_1),\dots,u_f(X_n)$ of the PDE solution corresponding to $f$ at the design points. These are computed by solving \eqref{Eq:Darcy} numerically, via the finite element method based on a computational grid of the same size as the one used in the data generation routine.

	For the empirical Bayes procedure, the marginal likelihoods $m_n(J)$, $J\in\Jcal$, from \eqref{Eq:MargLik} are not available in closed form, since the forward map is nonlinear. For each fixed $J\in\Jcal$, we compute a Laplace approximation of $m_n(J)$ \citep{tierney1986accurate,kass1995bayes} centred at the posterior mode of the $J$-th model, via Gauss--Newton iterations, as is common in PDE-constrained Bayesian inverse problems \citep[e.g.][]{bui2013computational,schillings2020convergence}. We then take $\widehat J_n$ to be the maximiser over $\Jcal$ of the resulting approximate marginal likelihoods, which provides a numerical counterpart of the MMLE \eqref{Eq:MMLE} in the spirit of the `evidence approximation' of \citet{mackay1992bayesian}. As a by-product, this step also yields a numerical approximation of the maximum a posteriori (MAP) estimator $\hat f_n^{\textnormal{MAP}}:=\Psi\circ\hat F_n^{\textnormal{MAP}}$ associated with the empirical Bayes posterior $\Pi_{\widehat J_n}(\cdot\mid D^{(n)})$, where $\hat F_n^{\textnormal{MAP}}$ is the regularised least squares estimator of $F_0 :=\Psi^{-1}\circ f_0$ over the approximation space $V_{\widehat J_n}$, with penalty given by the squared RKHS norm of the Gaussian prior $\Pi_{F,\widehat J_n}$ \citep[cf.][]{nickl2020convergence}. We report its estimation errors alongside those of the posterior means, cf.~Table \ref{Tab:SimErrors}. After this empirical Bayes selection step, we sample from the posterior $\Pi_{\widehat J_n}(\cdot\mid D^{(n)})$ by the preconditioned Crank--Nicolson (pCN) algorithm \citep{cotter2013mcmc}, which is a Metropolis--Hastings method widely used in nonparametric Bayesian inverse problems with Gaussian priors \citep[Section~5]{stuart2010inverse} due to its robustness properties relative to the discretisation dimension \citep{hairer2014spectral}. The pCN proposals are reversible with respect to the Gaussian prior, so that their acceptance probabilities only involve likelihood ratios, which are numerically evaluated as described above. Both the Laplace approximation of the marginal likelihoods and the pCN algorithm are described in detail in Appendix \ref{Subsec:EBImpl}.

	For the hierarchical Bayes procedure, we approximately sample from the joint posterior distribution of the truncation level and the series coefficients by a Metropolis-within-Gibbs MCMC algorithm. Instead of trans-dimensional moves, as in reversible jump MCMC \citep{green1995reversible}, we follow the product-space approach of \citet{carlin1995bayesian}, augmenting the active coefficients with the inactive ones up to $J_{\textnormal{max}}$, so that the state space has fixed dimension. The algorithm combines pCN updates of the active coefficients for fixed $J$, as in the empirical Bayes procedure, with local Metropolis--Hastings moves of the truncation level to $J\pm1$ for fixed coefficients, attempted every few iterations. The inactive coefficients, which do not enter the likelihood, are refreshed from the prior at each iteration and serve as proposals when $J$ increases. See Appendix \ref{Subsec:HBImpl} for details.

	The empirical and hierarchical Bayes samplers are deployed, in each instance, with three independent chains of $100{,}000$ iterations, started from different initial states. The first half of each chain is discarded as burn-in, during which the pCN step size is adapted to stabilise the acceptance rate of the coefficient updates around a prescribed value, and the remaining iterates are pooled. The initialisations and the step size adaptation are detailed in Appendix \ref{Subsec:SimDiagnostics}, where convergence diagnostics are also provided.

	As point estimators of the conductivity, we report the posterior means $\bar f_n$, approximated by the Monte Carlo averages over the retained iterates, pooled across the three MCMC chains employed for each run, and, for the empirical Bayes procedure, also the approximate MAP estimator $\hat f_n^{\textnormal{MAP}}$ obtained from the Gauss--Newton iterations. Their accuracy is measured by the relative $L^2$-estimation errors, e.g.~$\|\bar f_n-f_0\|_2/\|f_0\|_2$, computed by numerical integration. For the truncation level, we record the approximate MMLE $\widehat J_n$, as well as the mode and the central $90\%$ credible interval of the MCMC approximation of the hierarchical posterior distribution.
	
%
%
%

\subsection{Results}
\label{Subsec:SimResults}

\begin{figure}[ht]
\centering
\begin{subfigure}{0.32\textwidth}\centering
\includegraphics[width=\linewidth]{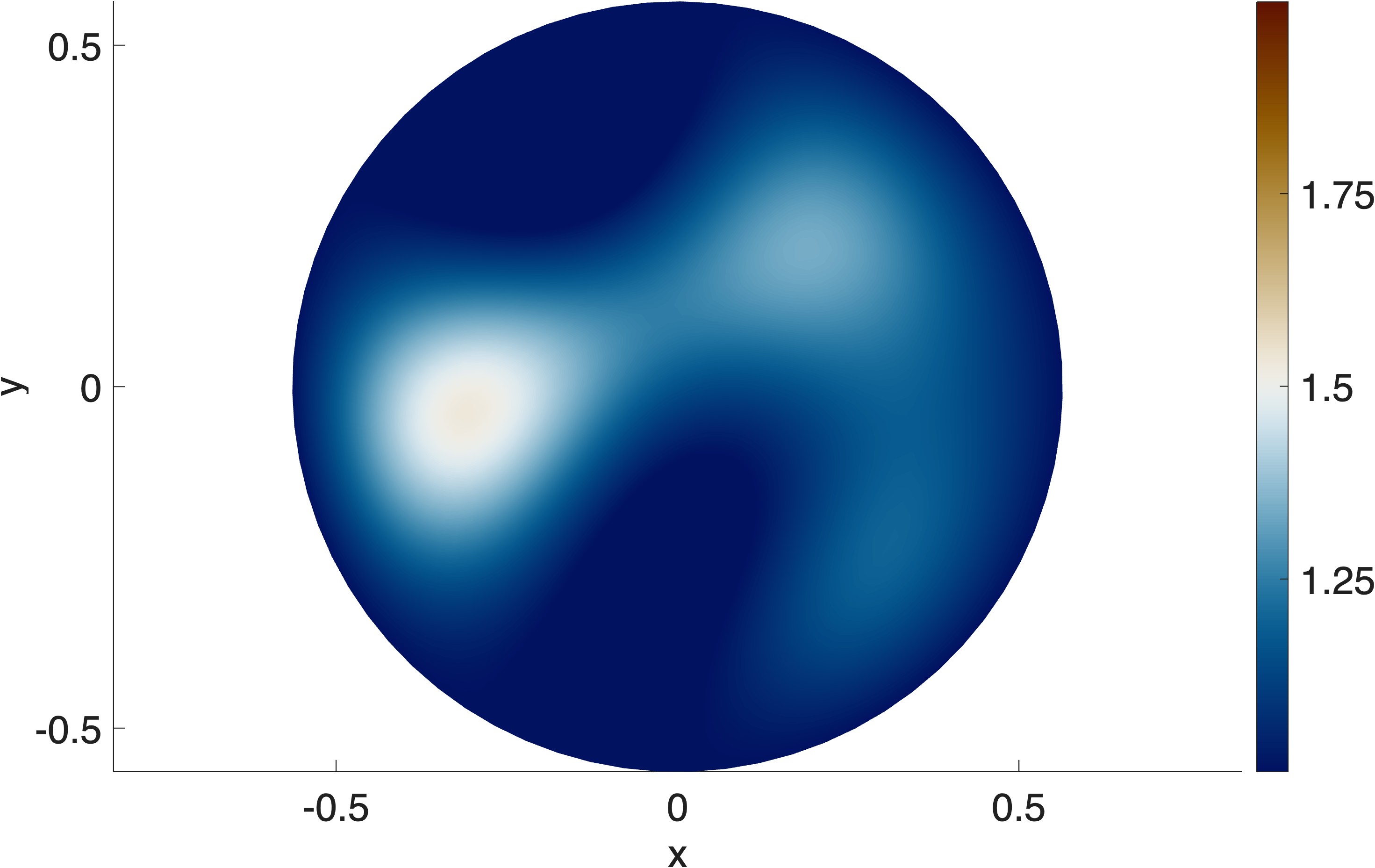}
\caption{EB, $n=500$}
\end{subfigure}\hfill
\begin{subfigure}{0.32\textwidth}\centering
\includegraphics[width=\linewidth]{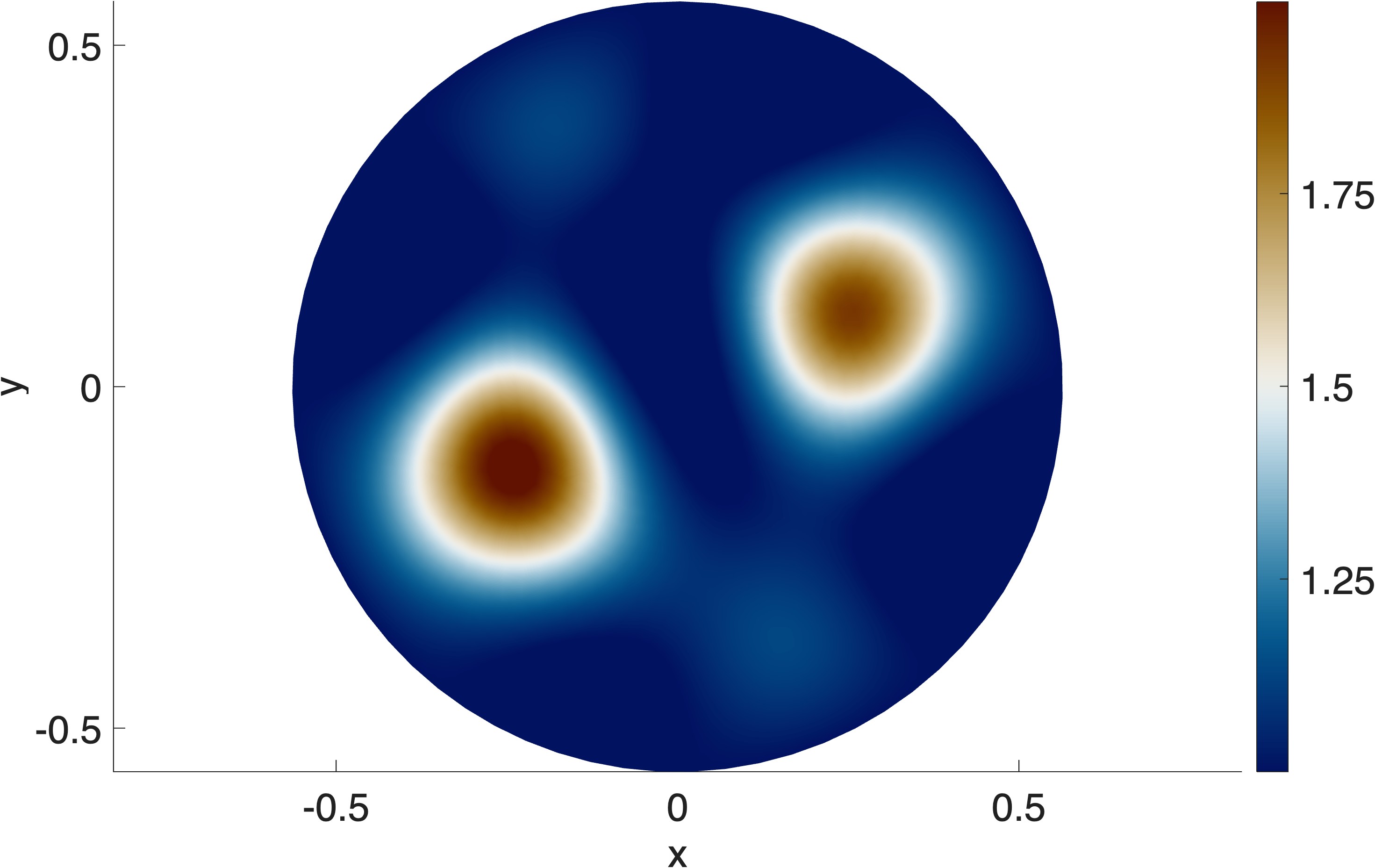}
\caption{EB, $n=1000$}
\end{subfigure}\hfill
\begin{subfigure}{0.32\textwidth}\centering
\includegraphics[width=\linewidth]{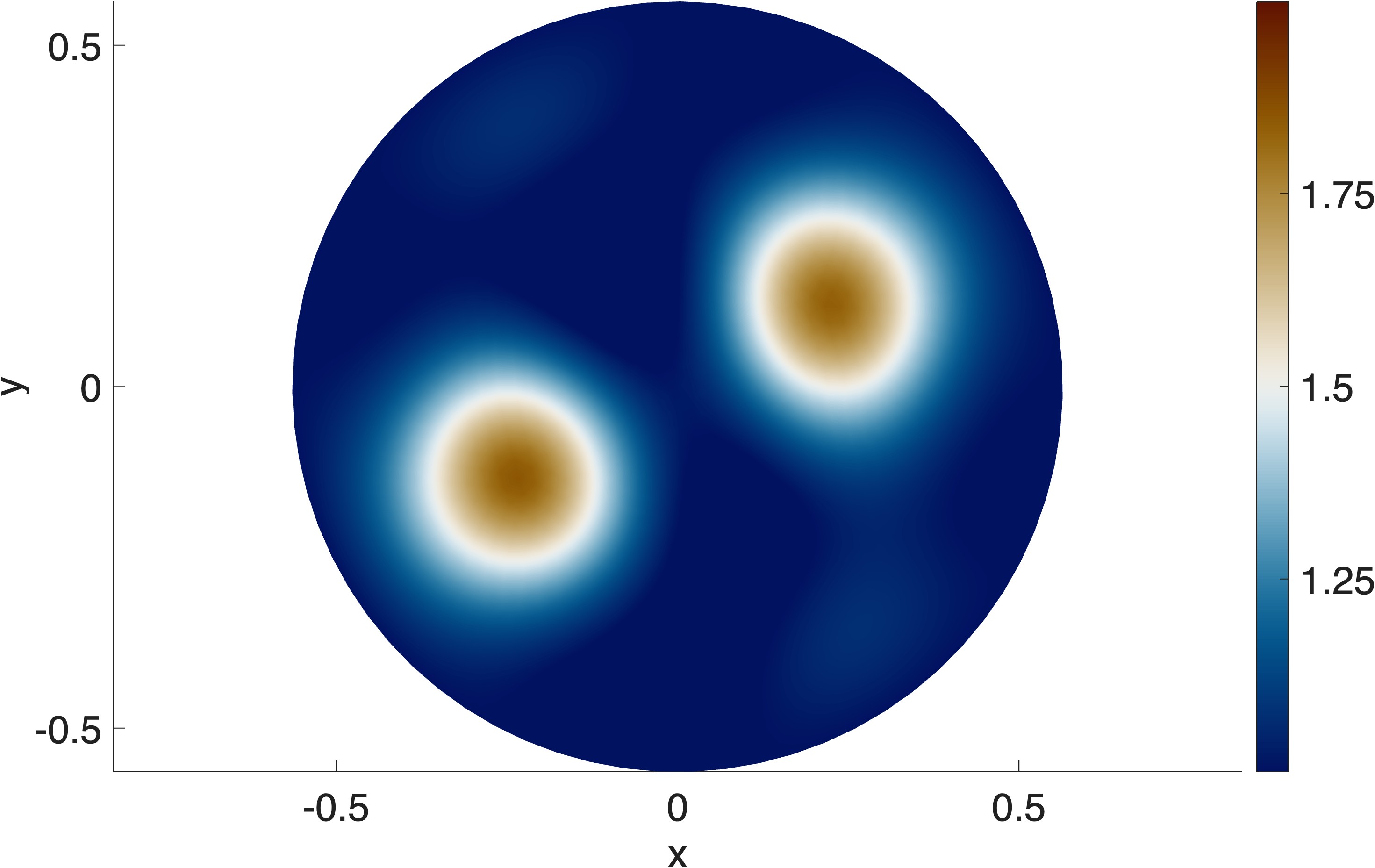}
\caption{EB, $n=5000$}
\end{subfigure}
\medskip

\begin{subfigure}{0.32\textwidth}\centering
\includegraphics[width=\linewidth]{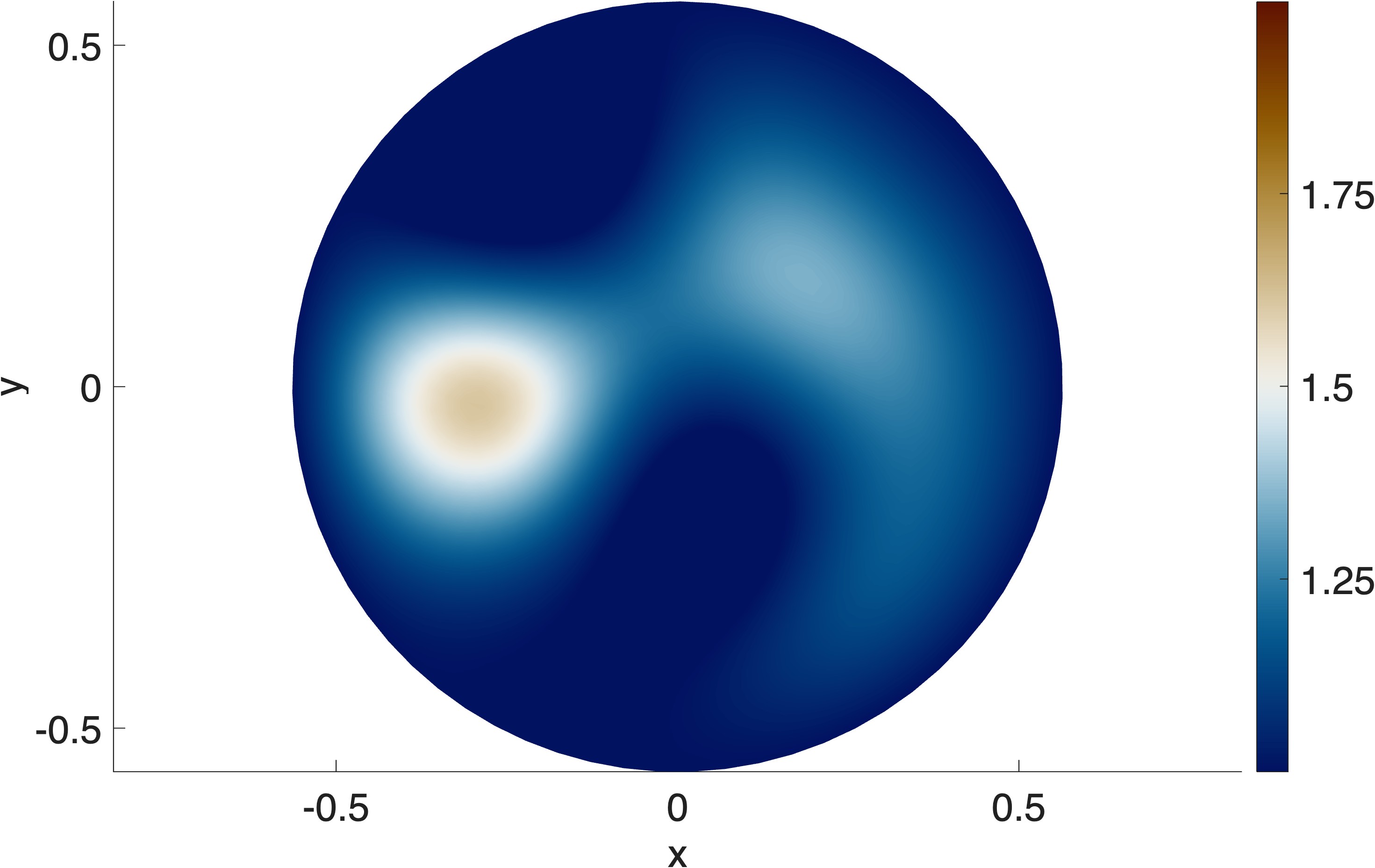}
\caption{HB, $n=500$}
\end{subfigure}\hfill
\begin{subfigure}{0.32\textwidth}\centering
\includegraphics[width=\linewidth]{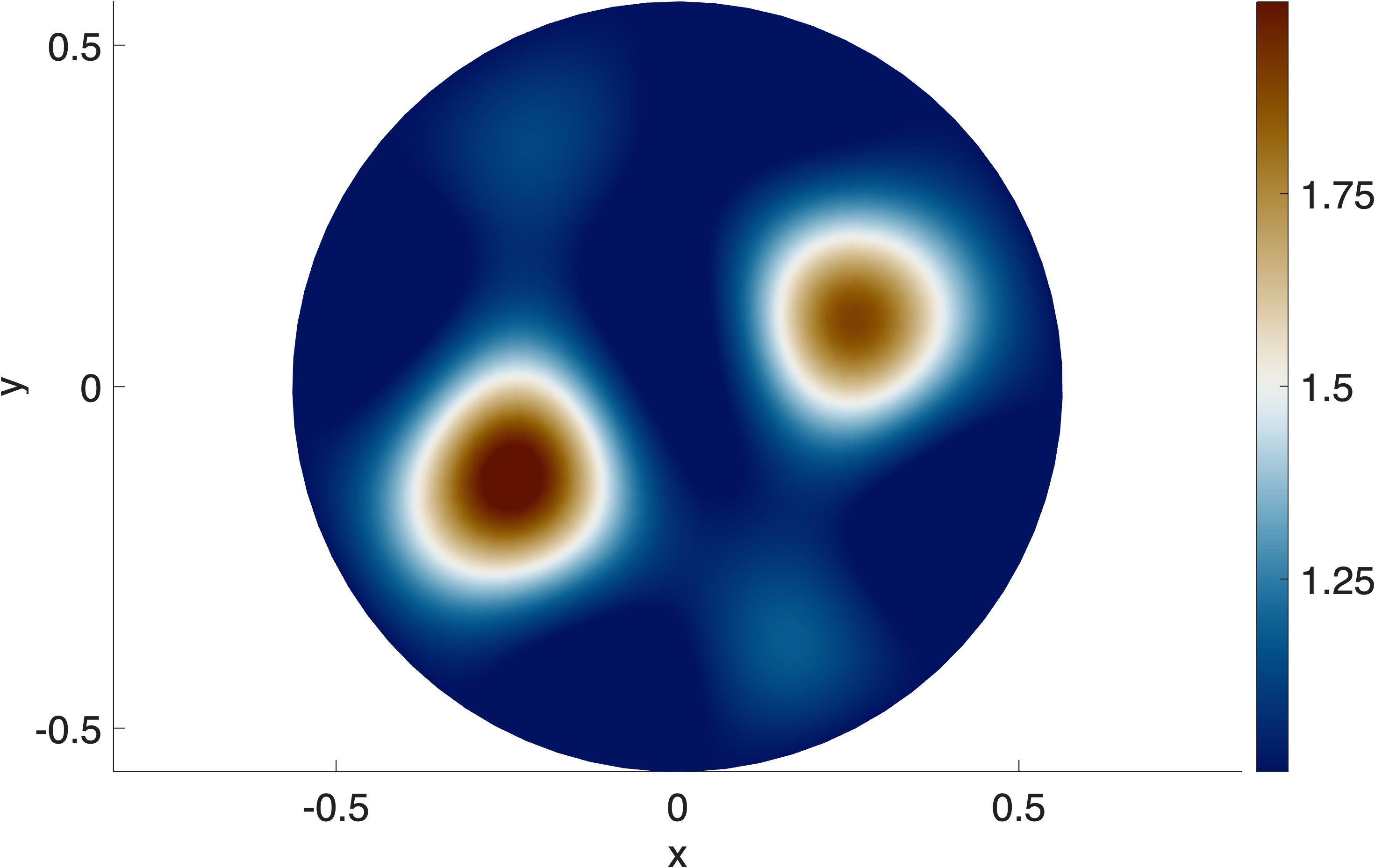}
\caption{HB, $n=1000$}
\end{subfigure}\hfill
\begin{subfigure}{0.32\textwidth}\centering
\includegraphics[width=\linewidth]{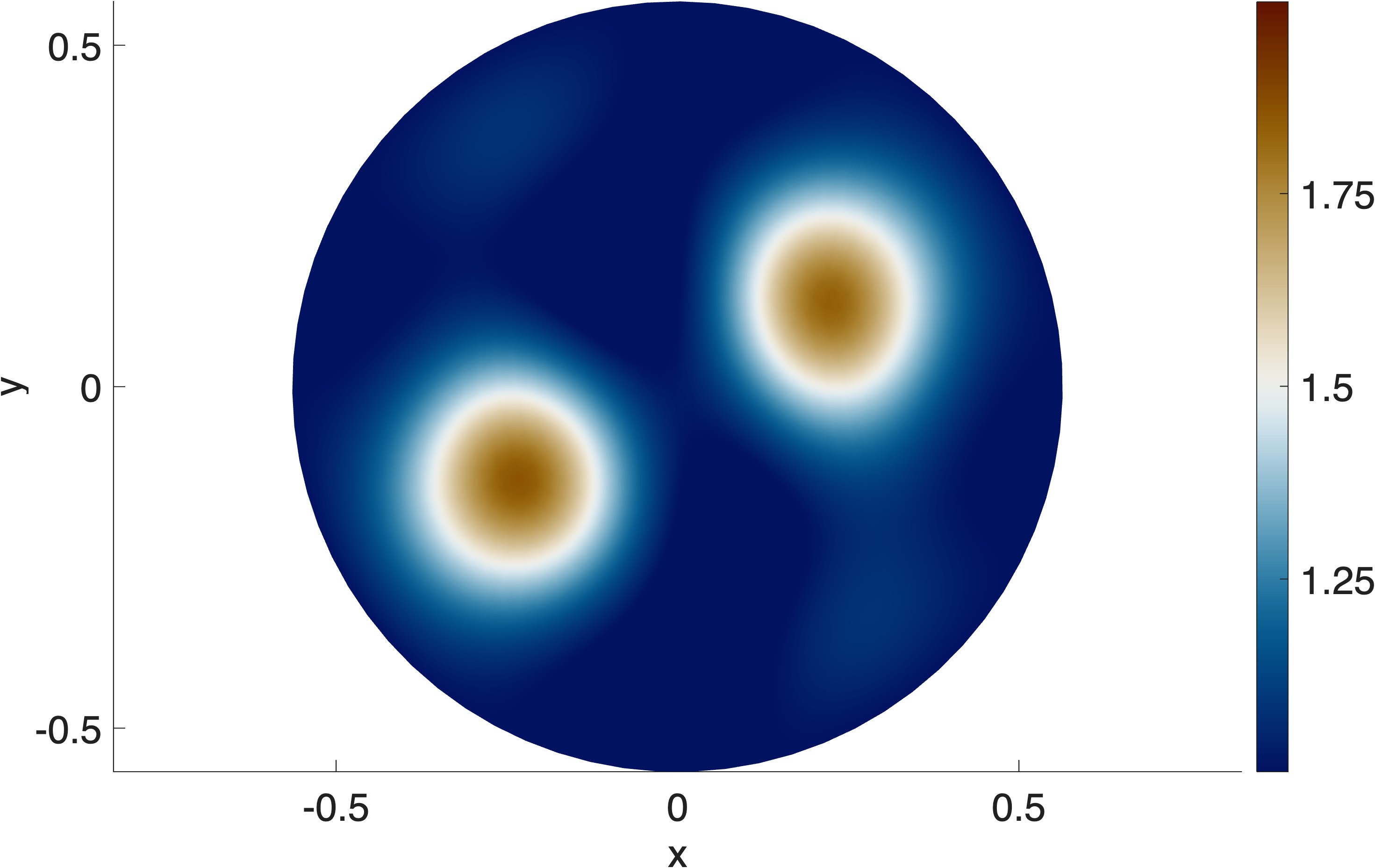}
\caption{HB, $n=5000$}
\end{subfigure}
\caption{Top row: Reconstructions $\bar f_n$ of the ground truth $f_0^{(1)}$ (Figure \ref{Fig:SimTruths}, left) obtained with the empirical Bayes (EB) procedure, for $n=500$, $1000$ and $5000$. Bottom row: Reconstructions obtained with the hierarchical Bayes (HB) procedure.}
\label{Fig:SimRecon}
\end{figure}

Figure \ref{Fig:SimRecon} shows the empirical and hierarchical Bayes posterior means for the ground truth $f_0^{(1)}$ at increasing sample sizes. Table \ref{Tab:SimErrors} reports the estimation errors of the posterior means and of the MAP estimator for all four ground truths, alongside the approximate MMLEs of the truncation level and summaries of its hierarchical posterior distributions. Reconstructions of $f_0^{(2)}$, $f_0^{(3)}$ and $f_0^{(4)}$ for $n=5000$ are shown in Figure \ref{Fig:SimOther} in Appendix \ref{Subsec:SimAdditional}.

\begin{table}[ht]
\centering
\small
\begin{tabular}{ll|ccc|ccc}
\hline
 & & \multicolumn{3}{c|}{Empirical Bayes} & \multicolumn{3}{c}{Hierarchical Bayes}\\
\cline{3-5}\cline{6-8}
Truth & $n$ & $\widehat J_n$ & \begin{tabular}[c]{@{}c@{}}Post.~mean\\error\end{tabular} & MAP error & Mode of $J$ & $90\%$ cred.~int. & \begin{tabular}[c]{@{}c@{}}Post.~mean\\error\end{tabular}\\
\hline
$f_0^{(1)}$ & 500  & 10 & 15.18\% & 15.42\% & 10 & $[10,17]$ & 14.89\%\\
            & 1000 & 15 & 7.19\%  & 7.04\%  & 15 & $[15,18]$ & 7.92\%\\
            & 5000 & 15 & 4.73\%  & 4.84\%  & 15 & $[15,16]$ & 4.96\%\\
\hline
$f_0^{(2)}$ & 500  & 15 & 10.55\% & 10.64\% & 17 & $[14,46]$ & 9.90\%\\
            & 1000 & 15 & 6.32\%  & 6.49\%  & 15 & $[15,39]$ & 6.51\%\\
            & 5000 & 15 & 4.70\%  & 4.86\%  & 28 & $[15,43]$ & 4.17\%\\
\hline
$f_0^{(3)}$ & 500  & 15 & 16.96\% & 16.26\% & 17 & $[14,46]$ & 16.19\%\\
            & 1000 & 31 & 10.05\% & 9.40\%  & 30 & $[15,44]$ & 10.05\%\\
            & 5000 & 30 & 6.30\%  & 6.10\%  & 30 & $[27,47]$ & 6.16\%\\
\hline
$f_0^{(4)}$ & 500  & 14 & 12.91\% & 13.01\% & 22 & $[17,51]$ & 11.17\%\\
            & 1000 & 27 & 9.68\%  & 9.98\%  & 27 & $[23,50]$ & 9.08\%\\
            & 5000 & 42 & 6.34\%  & 6.08\%  & 42 & $[34,52]$ & 5.71\%\\
\hline
\end{tabular}
\caption{Relative $L^2$-estimation errors of the empirical and hierarchical Bayes posterior means, and of the MAP estimator under the empirical Bayes approach, approximate MMLE $\widehat J_n$ of the truncation level, and posterior mode and central $90\%$ credible interval for it under the hierarchical approach, for increasing sample sizes.}
\label{Tab:SimErrors}
\end{table}

	For all the ground truths, the estimation errors resulting from both approaches decrease as the sample size increases, consistently with Corollary \ref{Thm:DarcyFwd} and Theorem \ref{Thm:DarcyParam}. The performances of the empirical and hierarchical Bayes posterior means are very close, with relative $L^2$-estimation errors differing by less than $2\%$ across all experimental settings. Furthermore, the MAP estimator $\hat f_n^{\textnormal{MAP}}$ performs very similarly to the empirical Bayes posterior mean, with errors differing by less than $1\%$, despite the nonlinearity of the forward map and the possible multimodality of the empirical Bayes posterior $\Pi_{\widehat J_n}(\cdot\mid D^{(n)})$.

\begin{figure}[ht]
\centering
\begin{subfigure}{0.32\textwidth}\centering
\includegraphics[width=\linewidth]{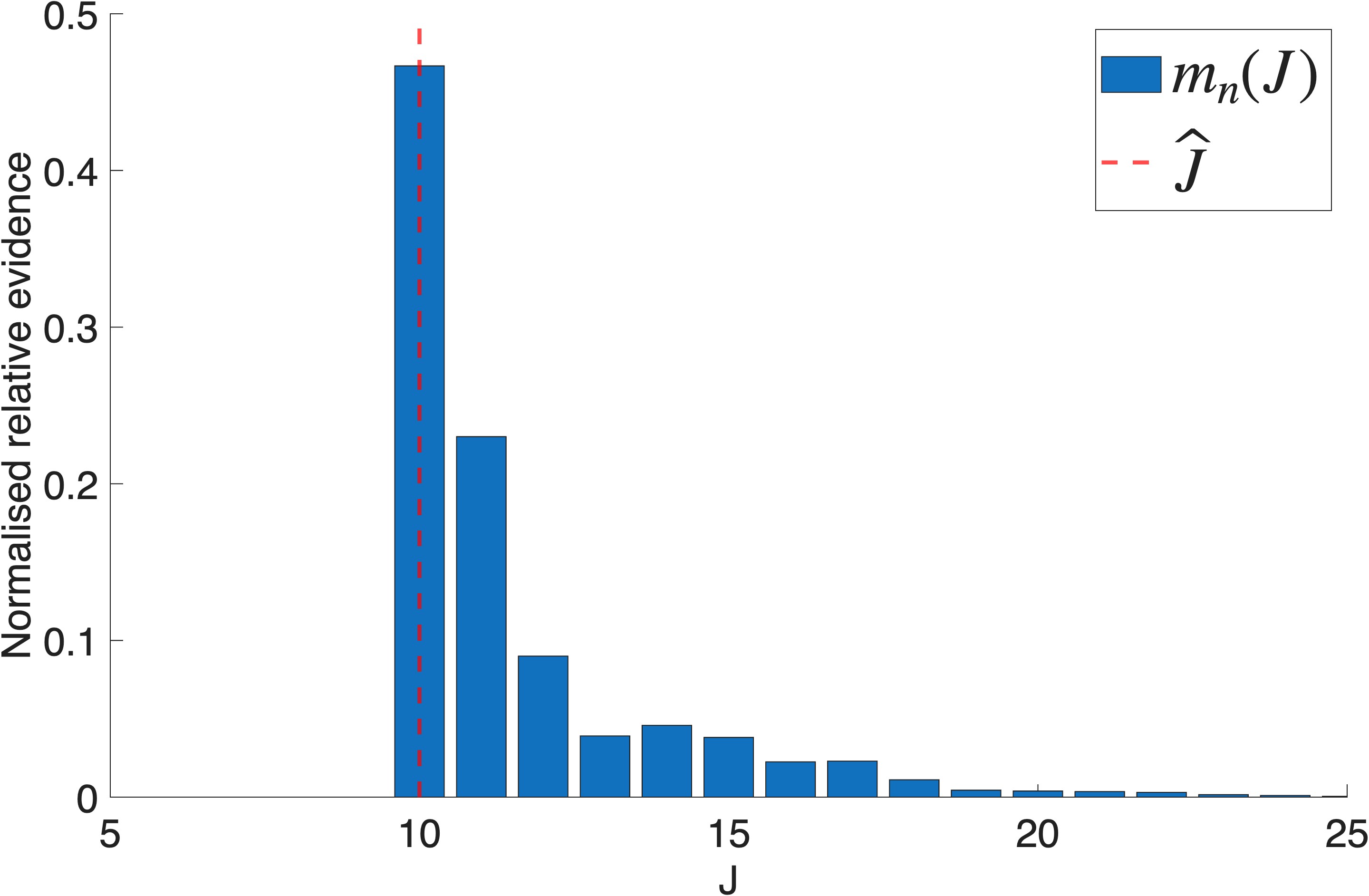}
\caption{EB, $n=500$}
\end{subfigure}\hfill
\begin{subfigure}{0.32\textwidth}\centering
\includegraphics[width=\linewidth]{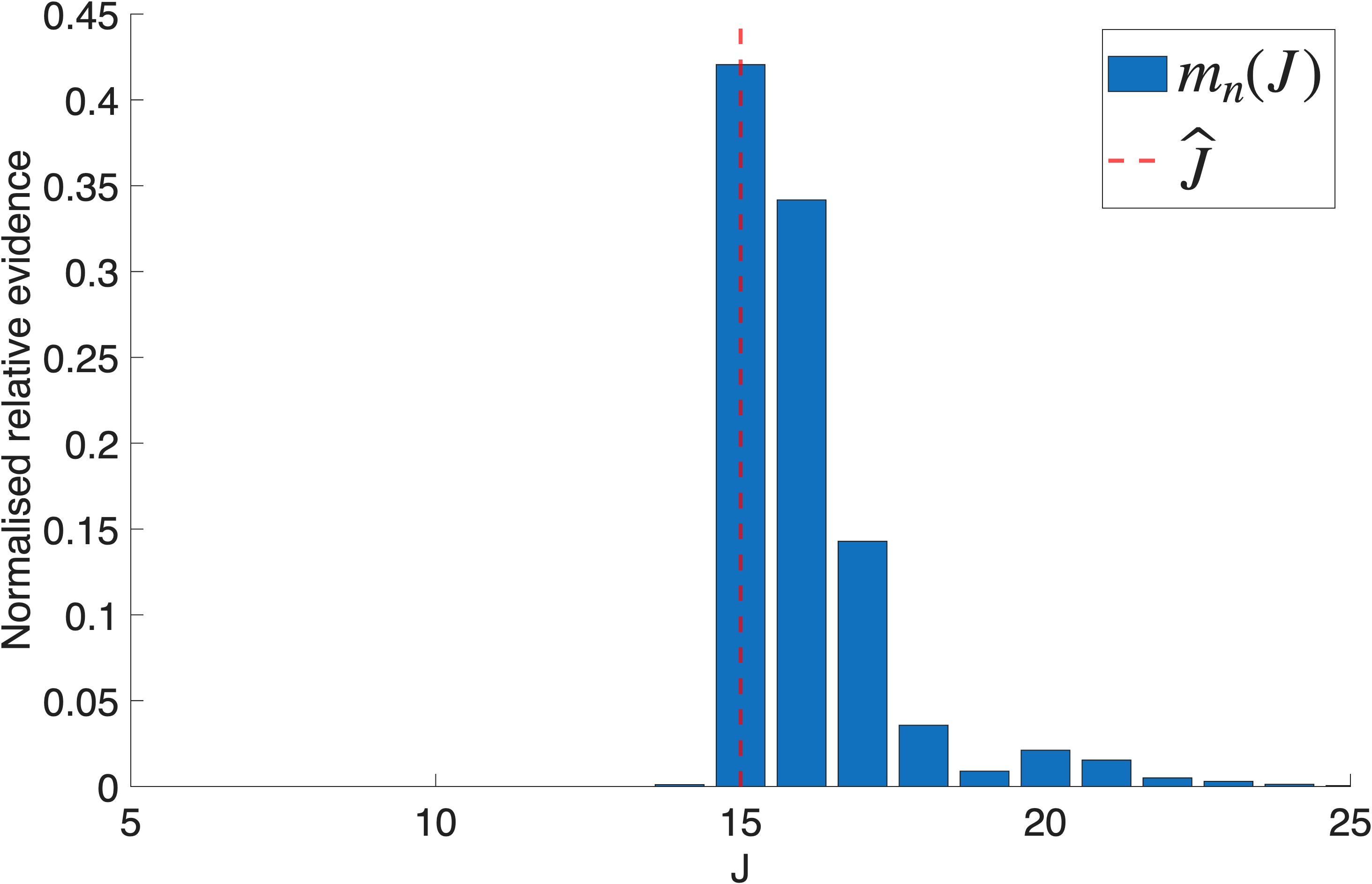}
\caption{EB, $n=1000$}
\end{subfigure}\hfill
\begin{subfigure}{0.32\textwidth}\centering
\includegraphics[width=\linewidth]{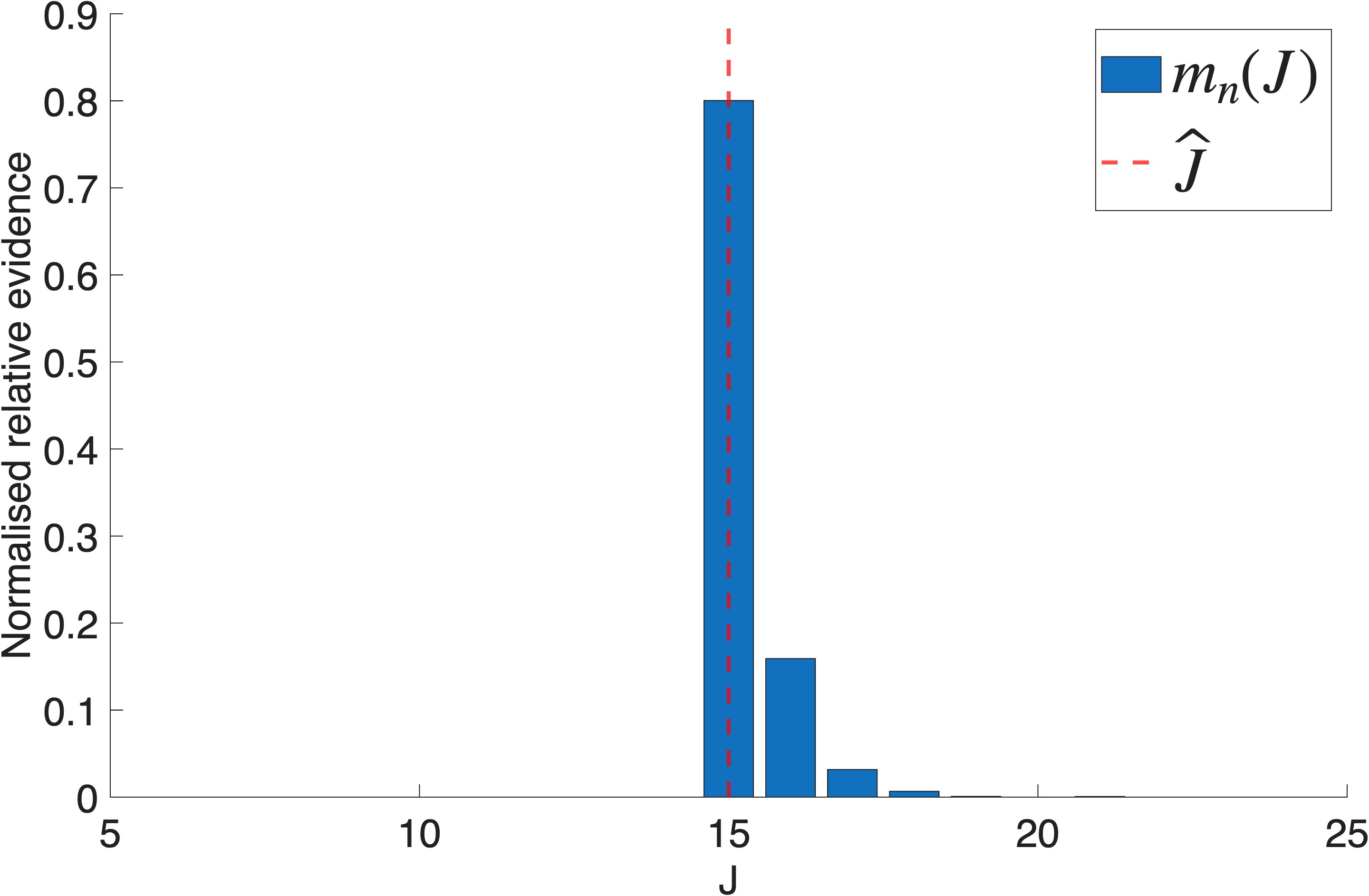}
\caption{EB, $n=5000$}
\end{subfigure}

\medskip

\begin{subfigure}{0.32\textwidth}\centering
\includegraphics[width=\linewidth]{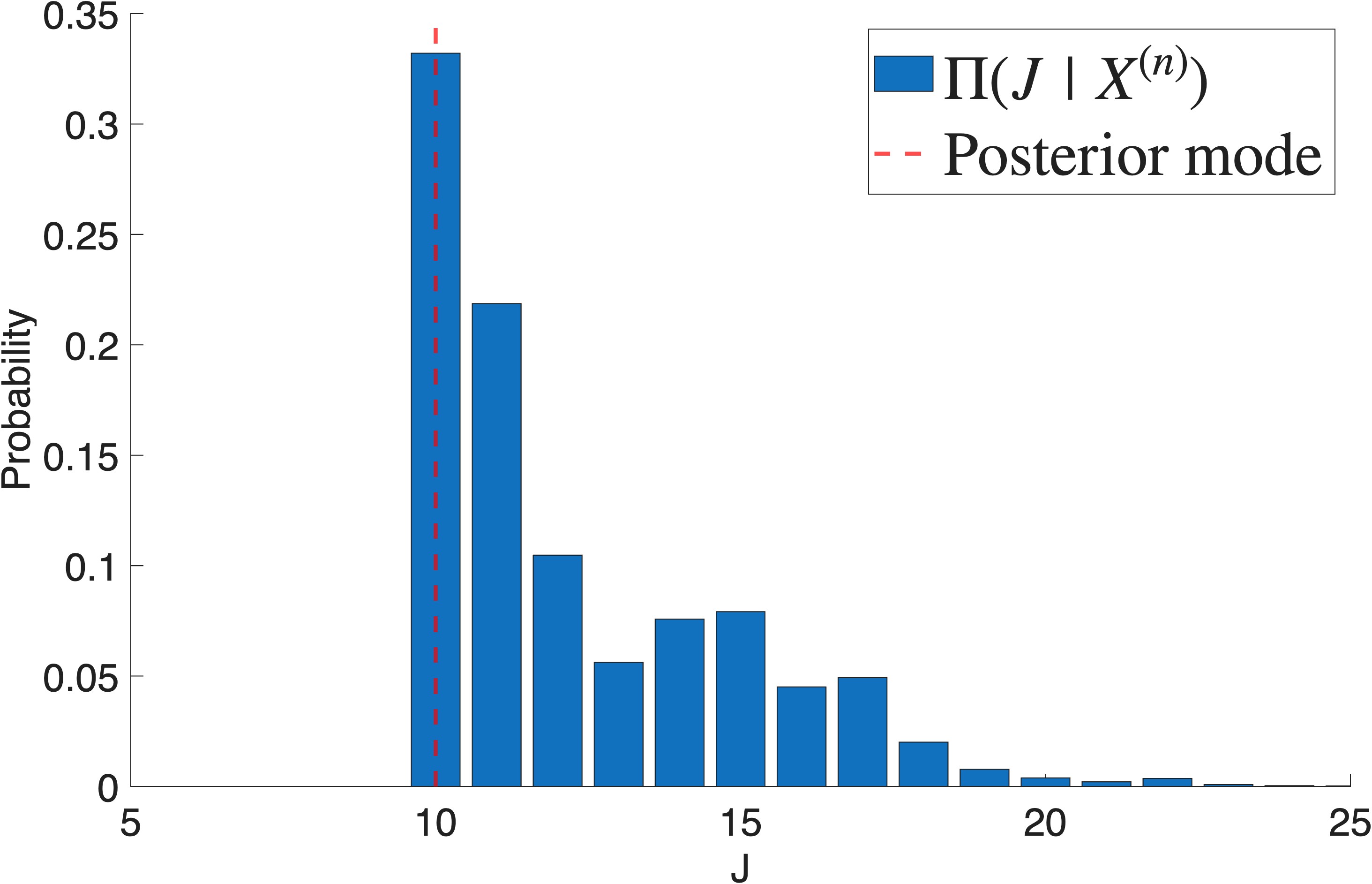}
\caption{HB, $n=500$}
\end{subfigure}\hfill
\begin{subfigure}{0.32\textwidth}\centering
\includegraphics[width=\linewidth]{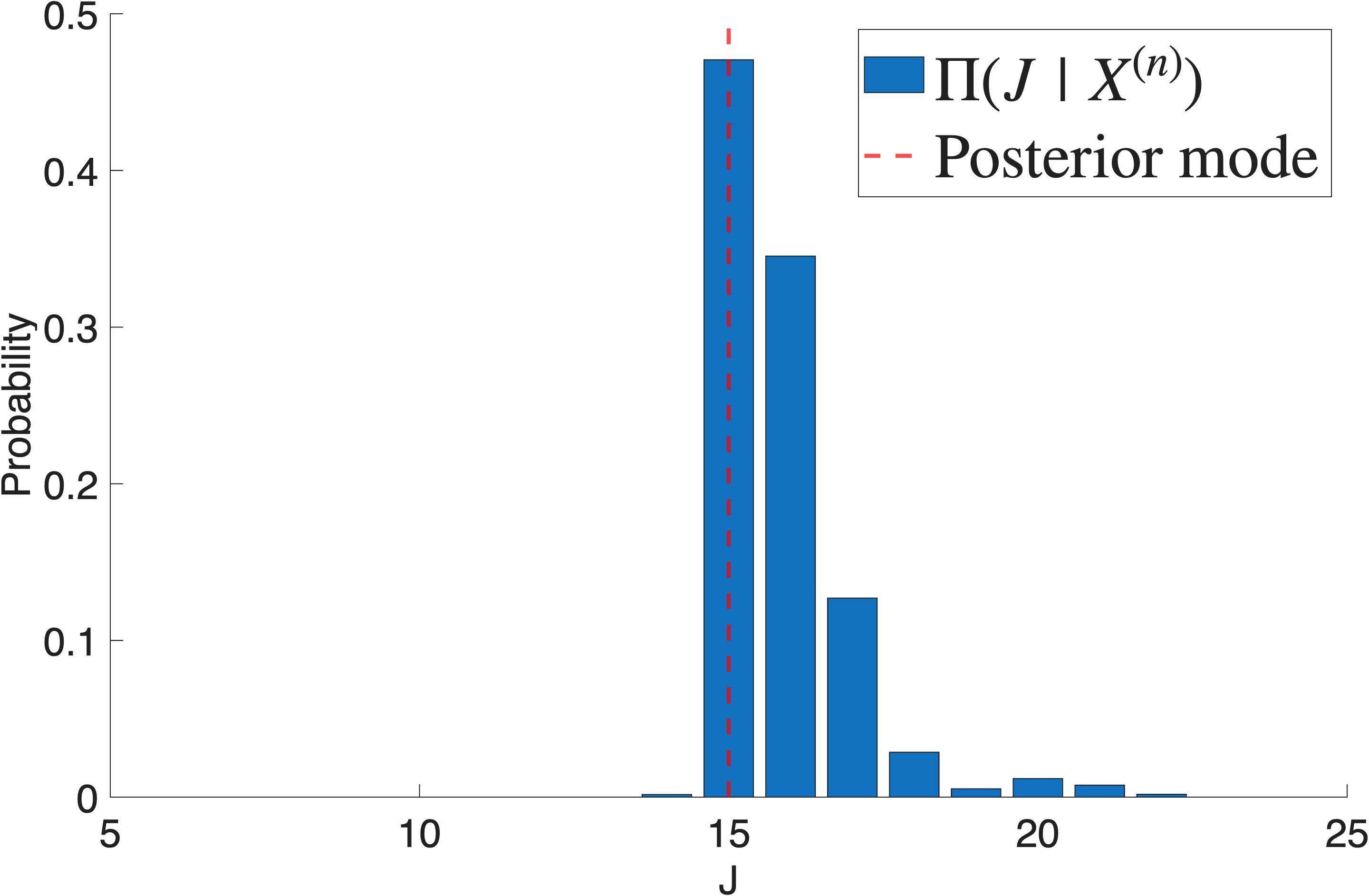}
\caption{HB, $n=1000$}
\end{subfigure}\hfill
\begin{subfigure}{0.32\textwidth}\centering
\includegraphics[width=\linewidth]{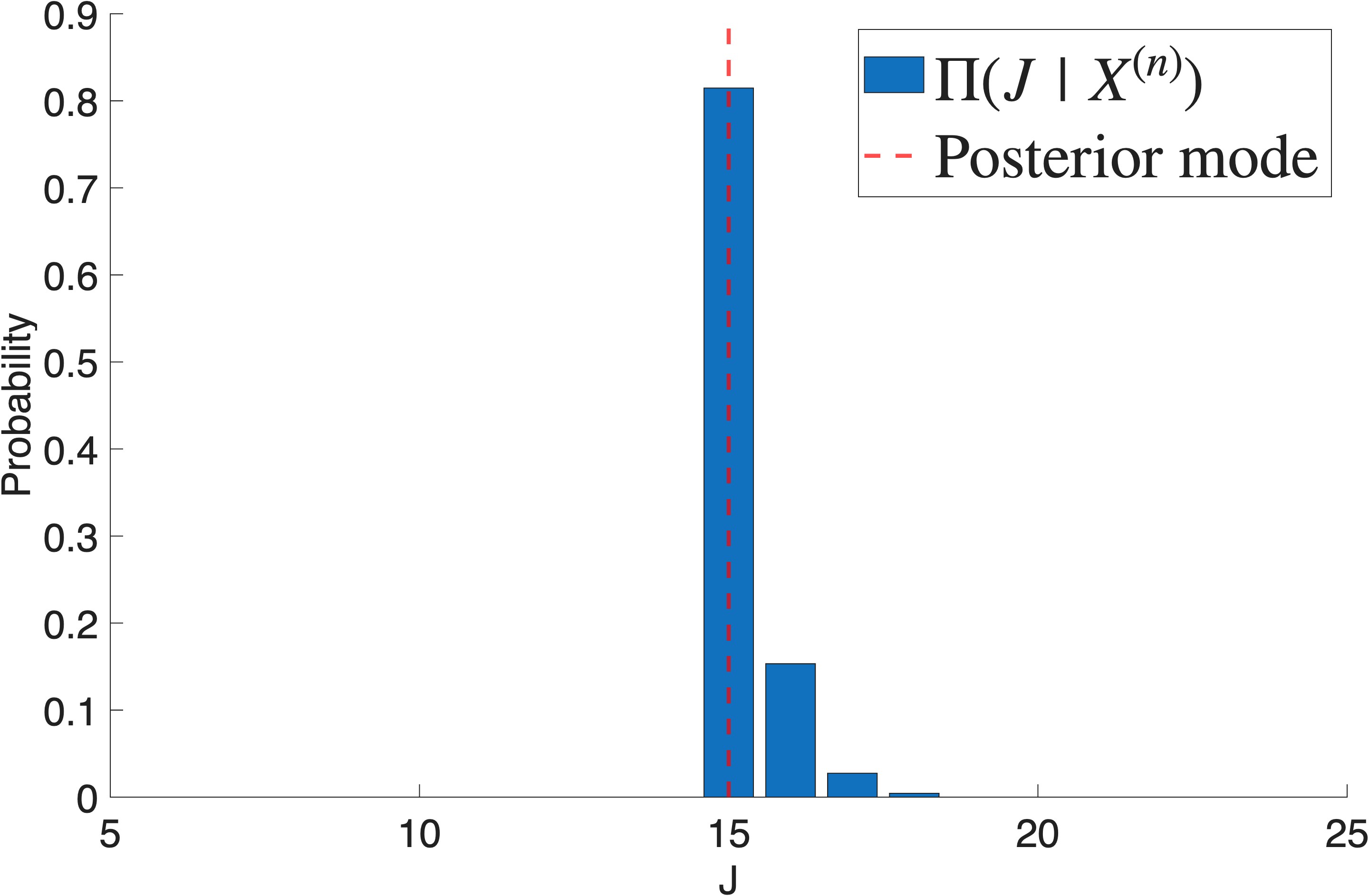}
\caption{HB, $n=5000$}
\end{subfigure}
\caption{Top row: normalised Laplace approximations of the marginal likelihoods over the range $\Jcal=\{10,\dots,100\}$, and the approximate MMLE $\widehat J_n$ (red dashed line). Bottom row: posterior probabilities $\pi(J\mid D^{(n)})$, $J\in\Jcal$, under the hierarchical posterior, approximated via the Metropolis-within-Gibbs algorithm, and the approximate posterior mode (red dashed line).}
\label{Fig:SimJ}
\end{figure}

	The approximate MMLEs $\widehat J_n$ of the truncation levels reflect the different complexity in the shape of the ground truths, with larger values being obtained for $f_0^{(3)}$ and $f_0^{(4)}$ as the sample size increases. The posterior distributions of the truncation level in the hierarchical approach display, for larger $n$, increasing concentration around the posterior mode (with the exception of $f_0^{(2)}$ at $n=5000$), cf.~the $90\%$ credible intervals for $J$ in Table \ref{Tab:SimErrors}. The posterior modes themselves coincide with or are close to the approximate MMLEs in most cases. This is illustrated, for $f_0^{(1)}$, in Figure \ref{Fig:SimJ}, which displays the (normalised) approximate marginal likelihoods used for the empirical Bayes choice of $J$ (top row), alongside the posterior distribution of the truncation level under the hierarchical approach (bottom row).

Computationally, the empirical Bayes procedure involves a relatively intensive step for computing the Laplace approximations of the marginal likelihoods and of the approximate MMLE, which is then followed by a run of three chains of the pCN algorithm at the fixed truncation level $\widehat J_n$. In contrast, the hierarchical procedure explores the truncation levels jointly with the series coefficients within a single Metropolis-within-Gibbs MCMC algorithm on the product space (also run with three chains), at the price of a longer transient phase to reach stationarity from dispersed initial truncation levels, and of an additional forward solve at each proposed move of $J$. Once stationarity is reached, the mixing of the series coefficients appears to be comparable for the two procedures, cf.~Appendix \ref{Subsec:SimDiagnostics}. Computation times range between $132$ and $152$ minutes for the empirical Bayes procedure (including about $6$ minutes for the Laplace approximations of the marginal likelihoods), and between $148$ and $157$ minutes for the hierarchical one, with roughly $0.08$ and $0.09$ seconds per MCMC iteration, respectively. In both cases, the computational cost is dominated by the finite element solution of the forward problem, required once at each pCN step and, for the hierarchical procedure, also once at each proposed move of $J$. MCMC trace plots and convergence diagnostics are given in Appendix \ref{Subsec:SimDiagnostics}.

%
%
%
%
%

\section{Discussion}
\label{Sec:Discussion}

In this paper, we have studied nonparametric empirical and hierarchical Bayes procedures based on truncated Gaussian series priors in PDE-constrained nonlinear statistical inverse problems. For general forward maps, we have obtained optimal adaptive posterior contraction rates in forward loss, up to logarithmic factors, together with a tight control on the dimension of the posterior draws. Combined with newly established `low-regularity' stability estimates, this yields adaptive posterior contraction rates in $L^2$-loss for Darcy's problem and the Schr\"odinger equation which, up to logarithmic factors, match the state-of-the-art rates for the former and the minimax optimal rates for the latter. We conclude by outlining some directions for future research.

	Our general theory for empirical and hierarchical Bayes procedures in Appendix~\ref{Sec:GenEBHB} relies on regularity and stability properties of the forward map with polynomially growing constants, and is therefore applicable beyond the two examples considered here, for instance to parabolic PDEs \citep{kekkonen2022consistency}. Deriving suitable `low-regularity' stability estimates in such inverse problems would yield novel adaptive posterior contraction rates.

	Another important direction is the frequentist validity of the uncertainty quantification based on the empirical and hierarchical Bayes posteriors considered here, since contraction rates do not by themselves imply the frequentist validity of credible sets. For adaptive procedures in direct models, including regression, density estimation and classification, \citet{rousseau2020asymptotic} established coverage guarantees for credible sets arising from sieve priors with data-driven truncation, building on the general theory of \citet{rousseau2017asymptotic}. Further, Bernstein--von Mises theorems for posterior distributions arising from fixed (non-adaptive) priors were established for the Schr\"odinger equation in \citet{nickl2020bernstein} and \citet{monard2021statistical}, whereas \citet{nickl2022some} showed that such Gaussian approximations may fail for Darcy's problem. In \citet{ray:adaptive:bvm} Bernstein-von Mises theorems were derived for the empirical and hierarchical Bayes procedures in context of the Gaussian white noise model. Investigating such guarantees for adaptive procedures in nonlinear inverse problems is a natural next step.

	Finally, \citet{nickl2023bayesian} and \citet{nickl2024polynomial} provided polynomial-time computational guarantees for gradient-based MCMC methods sampling from posterior distributions arising from fixed Gaussian priors, given suitable initialisers. Extending these results to the computation of the (penalised) MMLE in the empirical Bayes approach, and to sampling from the hierarchical Bayes posterior, is a natural question for future research.

\subsubsection*{Acknowledgements}

The authors would like to thank Richard Nickl for helpful discussions. M.~G. is also affiliated to Collegio Carlo Alberto, and gratefully acknowledges the partial financial support of the ``de Castro'' Statistics Initiative. Part of the research presented in this paper was conducted while M.~G.~was on a research visit to Université Paris Dauphine, supported by a Campus France research grant for visiting scholars. The research leading to these results was cofunded by the European Union (ERC, BigBayesUQ, project number: 101041064). Views and opinions expressed are, however, those of the authors only and
do not necessarily reflect those of the European Union or the European Research Council.
Neither the European Union nor the granting authority can be held responsible for them.

\subsubsection*{Declaration of generative AI and AI-assisted technologies}

During the preparation of this paper, the authors used Claude Opus 5.5 (Anthropic) to assist in drafting and refactoring code for the numerical simulations presented in Section~\ref{Sec:Simulations} and Appendix~\ref{Sec:SimAppendix}. The authors thoroughly reviewed, validated and tested all scripts, and take full responsibility for the accuracy of the computational results and the content of the paper.

\appendix

\section{General posterior contraction rate theorems for empirical and hierarchical Bayes procedures}
\label{Sec:GenEBHB}

Our main results are based on a general theory for empirical and hierarchical Bayes procedures in nonlinear inverse problems, which we develop in this section. We consider a general family $(\Pi_J)_{J\in\N}$ of Borel prior probability measures on the parameter space $\Fcal$ from \eqref{Eq:ParamSp}, with associated posterior distributions $\Pi_J(\cdot\mid D^{(n)})$ and marginal likelihoods $m_n(J)$ defined as in \eqref{Eq:JPost} and \eqref{Eq:MargLik}, respectively. Assuming that the data $D^{(n)}\sim P_{f_0}^{(n)}$ from \eqref{Eq:Data} have been generated by a fixed ground truth $f_0\in\Fcal$, we study the asymptotic behaviour, as $n\to\infty$, of empirical and hierarchical Bayes procedures with data-driven selection of the index $J$.

%
%
%

\subsection{Oracle posterior contraction rates}
\label{Subsec:OracleRates}

Following ideas from \citet{rousseau2017asymptotic}, for a fixed constant $\tilde C>0$ and $J,n\in\N$, and with $\delta_G$ the $L^2$-forward loss, define the implicit rate
\begin{equation}
\label{Eq:ImplRate}
    \tilde\varepsilon_{J,n}
    :=\inf\Big\{\varepsilon>0:\ \Pi_J\big(f:\delta_G(f,f_0)\le\tilde C\varepsilon\big)\ge e^{-n\varepsilon^2}\Big\}.
\end{equation}
By \eqref{Eq:UnifBound}, $\Pi_J(f:\delta_G(f,f_0)\le 2{A_G})=1$, so that $\tilde\varepsilon_{J,n}\le 2{A_G}/\tilde C$ for all $J,n\in\N$. Moreover, $\tilde\varepsilon_{J,n}>0$ whenever $\Pi_J(f:\delta_G(f,f_0)=0)<1$.

We record some immediate facts about $\tilde\varepsilon_{J,n}$. Since the map $\varepsilon \mapsto \Pi_J(f:\delta_G(f,f_0)\le \tilde C\varepsilon)-e^{-n\varepsilon^2}$ is strictly increasing and right-continuous on $(0,\infty)$, we have that
\begin{equation}
\label{Eq:ImplRateMon}
    \Pi_J\big(f:\delta_G(f,f_0)\le \tilde C\varepsilon\big)\ge e^{-n\varepsilon^2}
\end{equation}
if and only if $\varepsilon\ge\tilde\varepsilon_{J,n}$. In particular,
\begin{equation}
\label{Eq:ImplRateOpen}
    \Pi_J\big(f:\delta_G(f,f_0)<\tilde C\tilde\varepsilon_{J,n}\big)
    \le e^{-n\tilde\varepsilon_{J,n}^2}
    \le\Pi_J\big(f:\delta_G(f,f_0)\le\tilde C\tilde\varepsilon_{J,n}\big).
\end{equation}
We note that if $\Pi_J(f:\delta_G(f,f_0)=\tilde C\tilde\varepsilon_{J,n})=0$, for instance when the map $\varepsilon\mapsto\Pi_J(f:\delta_G(f,f_0)\le\varepsilon)$ is continuous, then $\tilde\varepsilon_{J,n}$ is the unique solution of $\Pi_J(f:\delta_G(f,f_0)\le\tilde C\varepsilon)=e^{-n\varepsilon^2}$, which recovers the definition in  \citet[eq.~(2.1)]{rousseau2017asymptotic}.

Let $\nu>0$, let $w_n\to\infty$ be an arbitrary fixed sequence satisfying $w_n\log (n)/n\to0$ as $n\to\infty$, and let ${M_{\textnormal{o}}}\ge1$ be a constant to be chosen below. We define the oracle rate by
\begin{equation}
\label{Eq:OracleRate}
    \tilde\varepsilon_{\textnormal{o},n}^2
    :={\max\Big(\min_{1\le J\le\lfloor n^\nu\rfloor}\tilde\varepsilon_{J,n}^2,\
      \frac{w_n\log n}{n}\Big)},
\end{equation}
and the oracle set of indices by
\begin{equation}
\label{Eq:OracleJ}
    \Jcal_{\textnormal{o}}:=\big\{1\le J\le\lfloor n^\nu\rfloor:\ \tilde\varepsilon_{J,n}\le {M_{\textnormal{o}}}\tilde\varepsilon_{\textnormal{o},n}\big\}.
\end{equation}
Further, let $J_{\textnormal{o}}$ be the smallest minimiser of $\tilde\varepsilon_{J,n}$ over $1\le J\le\lfloor n^\nu\rfloor$. Then $\tilde\varepsilon_{J_{\textnormal{o}},n}\le\tilde\varepsilon_{\textnormal{o},n}$ and, since ${M_{\textnormal{o}}}\ge1$, $J_{\textnormal{o}}\in\Jcal_{\textnormal{o}}$.

We are now ready to state the main results of this section, namely posterior contraction rate theorems for general empirical Bayes and hierarchical Bayes posteriors at the oracle rate $\tilde\varepsilon_{\textnormal{o},n}$. Their conditions require the existence of sieves with small prior remaining mass and of tests with exponentially small error probabilities at the implicit rates; cf.~\citet{rousseau2017asymptotic}. We first present the result for the empirical Bayes posterior $\Pi_{\widehat J_n}(\cdot\mid D^{(n)})$, where $\widehat J_n$ is the MMLE from \eqref{Eq:MMLE}, with $\nu$ as in \eqref{Eq:OracleRate}.

\begin{theorem}
\label{Thm:EBGeneral}
Let $G$ satisfy \eqref{Eq:UnifBound} for some ${A_G}>0$, and let $\tilde\varepsilon_{J,n}$ and $\tilde\varepsilon_{\textnormal{o},n}$ be defined as in \eqref{Eq:ImplRate} and \eqref{Eq:OracleRate}, respectively, for some $\tilde C,\nu>0$ and an arbitrary sequence $w_n\to\infty$ satisfying $w_n\log n/n\to0$ as $n\to\infty$. Suppose that there exist constants ${B_{\textnormal{o}}}>0$, ${A_{\textnormal{o}}}>1+\tilde C^2/2$ and $n_0\in\N$ such that, for all $n\ge n_0$ and $1\le J\le\lfloor n^\nu\rfloor$, there exists a measurable set $\Fcal_{n,J}\subseteq\Fcal$ such that
\begin{equation}
\label{Eq:CondSieve}
    \Pi_J(\Fcal_{n,J}^c)
    \le e^{-{A_{\textnormal{o}}}\,n\,{\max\big(\tilde\varepsilon_{J,n}^2,\tilde\varepsilon_{\textnormal{o},n}^2\big)}},
\end{equation}
and, for every $\varepsilon\ge\tilde\varepsilon_{J,n}$, a measurable test $\phi_{n,J,\varepsilon}:(\R^v\times\Xcal)^n\to\{0,1\}$ such that
\begin{equation}
\label{Eq:CondTest}
    E_{f_0}^{(n)}[\phi_{n,J,\varepsilon}]\le e^{-{B_{\textnormal{o}}}n\varepsilon^2},
    \qquad
    \sup_{f\in\Fcal_{n,J}:\,\delta_G(f,f_0)\ge\tilde C\varepsilon}
    E_f^{(n)}[1-\phi_{n,J,\varepsilon}]\le e^{-{B_{\textnormal{o}}}n\varepsilon^2}.
\end{equation}
Then there exists a sufficiently large constant ${M_{\textnormal{o}}}\ge1$, depending only on $\tilde C$, ${A_{\textnormal{o}}}$ and ${B_{\textnormal{o}}}$, such that, with $\Jcal_{\textnormal{o}}$ defined as in \eqref{Eq:OracleJ} for this ${M_{\textnormal{o}}}$, as $n\to\infty$,
$$
    P_{f_0}^{(n)}\big(\widehat J_n\in\Jcal_{\textnormal{o}}\big)\to1,
$$
and
$$
    E_{f_0}^{(n)}\Big[\Pi_{\widehat J_n}\big(f\in\Fcal_{n,\widehat J_n}:\delta_G(f,f_0)\le\tilde C{M_{\textnormal{o}}}\tilde\varepsilon_{\textnormal{o},n}\mid D^{(n)}\big)\Big]\to1.
$$
\end{theorem}

Turning to the hierarchical Bayes posterior $\Pi(\cdot\mid D^{(n)})$ from \eqref{Eq:HierPost}, let $\pi=\pi_n$ be the hyperprior on $J$, possibly depending on $n$, and assume that there exist $\nu>0$ and ${C_{\textnormal{o}}}>0$ such that, with $\tilde\varepsilon_{\textnormal{o},n}$ the oracle rate and $J_{\textnormal{o}}$ the oracle index defined as above for this value of $\nu$, for all $n$ large enough,
\begin{equation}
\label{Eq:HBMass1}
    \pi(J_{\textnormal{o}})\ge e^{-{C_{\textnormal{o}}} n\tilde\varepsilon_{\textnormal{o},n}^2},
\end{equation}
and, for every $C>0$,
\begin{equation}
\label{Eq:HBMass2}
    e^{Cn\tilde\varepsilon_{\textnormal{o},n}^2}\sum_{J>\lfloor n^\nu\rfloor}\pi(J)\to0,
    \qquad n\to\infty.
\end{equation}
Condition \eqref{Eq:HBMass1} requires the hyperprior to put sufficient mass on the oracle index $J_{\textnormal{o}}$, while \eqref{Eq:HBMass2} requires the hyperprior mass of the indices $J>\lfloor n^\nu\rfloor$ to be negligible.

\begin{remark}[Hyperprior conditions]
\label{Rem:HyperClasses}
Note that conditions \eqref{Eq:HyperLower} and \eqref{Eq:HyperTail} imply \eqref{Eq:HBMass1} and \eqref{Eq:HBMass2}. Indeed, the prior mass lower bound holds at $J=J_{\textnormal{o}}\le\lfloor n^\nu\rfloor$. In view of Lemma \ref{Lem:AntiConc} below,  $J_{\textnormal{o}}\log(nJ_{\textnormal{o}})\le C_*^{-1} n\tilde\varepsilon_{\textnormal{o},n}^2$ for all $n$ large enough, yielding condition \eqref{Eq:HBMass1} with ${C_{\textnormal{o}}}:=C_\pi/C_*$.
Furthermore, the tail condition \eqref{Eq:HyperTail} implies condition \eqref{Eq:HBMass2} since, for the choice $w_n=\log n$ made below, the oracle rate upper bound \eqref{Eq:OracleUpper} and the restriction $d/(2\beta+2\kappa+d)<\nu$ yield $n\tilde\varepsilon_{\textnormal{o},n}^2\lesssim n^{\frac{d}{2\beta+2\kappa+d}}(\log n)^{\frac{(\beta+\kappa)(d+2)}{2\beta+2\kappa+d}}=o(n^\nu)$.
\end{remark}

Under the above conditions on the hyperprior, the hierarchical Bayes posterior attains the same oracle contraction rate as the empirical Bayes posterior in Theorem \ref{Thm:EBGeneral}, while the posterior distribution of the index concentrates on the oracle set $\Jcal_{\textnormal{o}}$.

\begin{theorem}
\label{Thm:HBGeneral}
Let $G$ satisfy \eqref{Eq:UnifBound} for some ${A_G}>0$, and let $\tilde\varepsilon_{J,n}$ and $\tilde\varepsilon_{\textnormal{o},n}$ be defined as in \eqref{Eq:ImplRate} and \eqref{Eq:OracleRate}, respectively, for some $\tilde C,\nu>0$ and an arbitrary sequence $w_n\to\infty$ satisfying $w_n\log (n)/n\to0$ as $n\to\infty$. Let the hyperprior $\pi$ satisfy \eqref{Eq:HBMass1} and \eqref{Eq:HBMass2} for this $\nu$ and some ${C_{\textnormal{o}}}>0$. Suppose that there exist constants ${B_{\textnormal{o}}}>0$, ${A_{\textnormal{o}}}>1+\tilde C^2/2+{C_{\textnormal{o}}}$ and $n_0\in\N$ such that, for all $n\ge n_0$ and $1\le J\le\lfloor n^\nu\rfloor$, there exists a measurable set $\Fcal_{n,J}\subseteq\Fcal$ satisfying \eqref{Eq:CondSieve} and, for every $\varepsilon\ge\tilde\varepsilon_{J,n}$, a measurable test $\phi_{n,J,\varepsilon}:(\R^v\times\Xcal)^n\to\{0,1\}$ satisfying \eqref{Eq:CondTest}.
Then there exists a sufficiently large constant ${M_{\textnormal{o}}}\ge1$, depending only on $\tilde C$, ${A_{\textnormal{o}}}$, ${B_{\textnormal{o}}}$ and ${C_{\textnormal{o}}}$, such that, with $\Jcal_{\textnormal{o}}$ defined as in \eqref{Eq:OracleJ} for this ${M_{\textnormal{o}}}$, as $n\to\infty$,
$$
    E_{f_0}^{(n)}\big[\pi\big(\Jcal_{\textnormal{o}}^c\mid D^{(n)}\big)\big]\to0,
$$
and
\begin{equation}
\label{Eq:HBGenRate}
    E_{f_0}^{(n)}\left[\Pi\left(f\in\bigcup_{J\in\Jcal_{\textnormal{o}}}\Fcal_{n,J}:\delta_G(f,f_0)\le\tilde C{M_{\textnormal{o}}}\tilde\varepsilon_{\textnormal{o},n}\ \Big|\ D^{(n)}\right)\right]\to1.
\end{equation}
\end{theorem}

The proofs of Theorems \ref{Thm:EBGeneral} and \ref{Thm:HBGeneral} are given in Sections \ref{Subsec:EBProof} and \ref{Subsec:HBGeneral} below, respectively.

%
%
%

\subsection{Proof of Theorem \ref{Thm:EBGeneral}}
\label{Subsec:EBProof}

Throughout, we write
$$
    R_n(f):=\frac{p_f^{(n)}(D^{(n)})}{p_{f_0}^{(n)}(D^{(n)})},
    \qquad
    \bar m_n(J):=\frac{m_n(J)}{p_{f_0}^{(n)}(D^{(n)})}
    =\int_\Fcal R_n(f)\,d\Pi_J(f),
    \qquad J\in\N,
$$
so that, for all measurable $A\subseteq\Fcal$, $\Pi_J(A\mid D^{(n)})=\int_AR_n(f)\,d\Pi_J(f)/\bar m_n(J)$. Since $p_{f_0}^{(n)}(D^{(n)})>0$ does not depend on $J$, the MMLE $\widehat J_n$ in \eqref{Eq:MMLE} also maximises $\bar m_n(J)$ over $1\le J\le\lfloor n^\nu\rfloor$.

We first provide a lower bound for the normalised marginal likelihood at the oracle level, in the {form} of the typical evidence lower bounds for the asymptotic analysis of posterior distributions.

\begin{lemma}
\label{Lem:Denominator}
For all $J,n\in\N$, $\varepsilon>0$ and $L>0$,
$$
    P_{f_0}^{(n)}\left(
        \bar m_n(J)\le\Pi_J\big(f:\delta_G(f,f_0)\le\varepsilon\big)\,
        e^{-(1/2+L)n\varepsilon^2}
    \right)
    \le\frac{{A_G}^2+1}{L^2n\varepsilon^2}.
$$
In particular, setting $C_{\textnormal{D}}:=1+(1/2+L)\tilde C^2$,
\begin{equation}
\label{Eq:OracleDenom}
   P_{f_0}^{(n)}\left( \bar m_n(J_{\textnormal{o}})
    \ge e^{- C_{\textnormal{D}}n\tilde\varepsilon_{\textnormal{o},n}^2}
    \right)\ge 
    1-\frac{{A_G}^2+1}{L^2\tilde C^2\,n\tilde\varepsilon_{\textnormal{o},n}^2}.
\end{equation}
\end{lemma}

\begin{proof}
We start by proving the first claim, following the proof of Lemma~8.1 in \citet{ghosal2000convergence}; see also Lemma~8.10 in \citet{ghosal2017fundamentals}. Fix $J,n\in\N$, $\varepsilon>0$ and $L>0$, and let $A:=\{f\in\Fcal:\delta_G(f,f_0)\le\varepsilon\}$. If $\Pi_J(A)=0$, the claim is trivial since $\bar m_n(J)>0$. Otherwise, let $\Pi_A:=\Pi_J(\cdot\cap A)/\Pi_J(A)$ be the normalised restriction of $\Pi_J$ to $A$. For $i=1,\dots,n$ and $f\in\Fcal$, write
$$
    r_i(f):=\log\frac{p_{f_0}^{(1)}(Y_i,X_i)}{p_f^{(1)}(Y_i,X_i)},
    \qquad
    Z_i:=\int_Ar_i(f)\,d\Pi_A(f),
$$
so that $R_n(f) = \exp\{-\sum_{i=1}^nr_i(f)\}$. Recalling that $\bar m_n(J)=\int_\Fcal R_n(f)\,d\Pi_J(f)$, restricting the integral to $A$ and applying Jensen's inequality to the logarithm, we obtain
$$
    \log\bar m_n(J)
    \ge\log\Pi_J(A)+\log\int_AR_n(f)\,d\Pi_A(f)
    \ge\log\Pi_J(A)-\sum_{i=1}^nZ_i.
$$
The variables $Z_1,\dots,Z_n$ are i.i.d.~under $P_{f_0}^{(n)}$. By Fubini's theorem and Lemma \ref{Lem:KL},
$$
    E_{f_0}^{(n)}[Z_1]
    =\int_AK(f|f_0)\,d\Pi_A(f)
    \le\frac{\varepsilon^2}{2},
$$
and, similarly, also using Jensen's inequality,
$$
    E_{f_0}^{(n)}[Z_1^2]
    \le\int_AV(f|f_0)\,d\Pi_A(f)
    \le({A_G}^2+1)\varepsilon^2.
$$
The first claim then follows by Chebyshev's inequality, since
$$
\begin{aligned}
    P_{f_0}^{(n)}\left(
        \bar m_n(J)\le\Pi_J(A)\,e^{-(1/2+L)n\varepsilon^2}
    \right)
    &\le P_{f_0}^{(n)}\left(
        \sum_{i=1}^nZ_i\ge\Big(\frac12+L\Big)n\varepsilon^2
    \right)\\
    &\le P_{f_0}^{(n)}\left(
        \sum_{i=1}^n\big(Z_i-E_{f_0}^{(n)}[Z_i]\big)\ge Ln\varepsilon^2
    \right)\\
    &\le\frac{nE_{f_0}^{(n)}[Z_1^2]}{L^2n^2\varepsilon^4}
    \le\frac{{A_G}^2+1}{L^2n\varepsilon^2}.
\end{aligned}
$$

To deduce \eqref{Eq:OracleDenom}, we apply the first claim at $J=J_{\textnormal{o}}$ with $\varepsilon=\tilde C\tilde\varepsilon_{\textnormal{o},n}$ and note that, since $\tilde\varepsilon_{\textnormal{o},n}\ge\tilde\varepsilon_{J_{\textnormal{o}},n}$, \eqref{Eq:ImplRateMon} gives $\Pi_{J_{\textnormal{o}}}(f:\delta_G(f,f_0)\le \tilde C\tilde\varepsilon_{\textnormal{o},n})\ge e^{-n\tilde\varepsilon_{\textnormal{o},n}^2}$.
\end{proof}

For the rest of the proof, we fix $L:=({A_{\textnormal{o}}}-1-\tilde C^2/2)/(2\tilde C^2)>0$, so that $C_{\textnormal{D}}=1+(1/2+L)\tilde C^2=({A_{\textnormal{o}}}+1+\tilde C^2/2)/2<{A_{\textnormal{o}}}$, and take ${M_{\textnormal{o}}}:=\big(2\max(C_{\textnormal{D}},C_{\textnormal{D}}/{B_{\textnormal{o}}})\big)^{1/2}\ge1$ in \eqref{Eq:OracleJ}. We note that, since $n\tilde\varepsilon_{\textnormal{o},n}^2\ge w_n\log n$ by definition, cf.~\eqref{Eq:OracleRate}, Lemma \ref{Lem:Denominator} implies that, with this choice of $L$,
\begin{equation}
\label{Eq:DenomEvent}
    P_{f_0}^{(n)}\Big(\bar m_n(J_{\textnormal{o}})<e^{-C_{\textnormal{D}}n\tilde\varepsilon_{\textnormal{o},n}^2}\Big)
    \le\frac{{A_G}^2+1}{L^2\tilde C^2w_n\log n}{=o(1)}.
\end{equation}

The next result shows that the MMLE $\widehat J_n$ belongs, with probability tending to one, to the oracle set of indices $\Jcal_{\textnormal{o}}$.

\begin{lemma}
\label{Lem:Selection}
{Under the conditions of Theorem \ref{Thm:EBGeneral},} as $n\to\infty$,
$$
    P_{f_0}^{(n)}\big(\widehat J_n\in\Jcal_{\textnormal{o}}\big)\to1.
$$
\end{lemma}

\begin{proof}
Write $\Jcal_n:=\{1,\dots,\lfloor n^\nu\rfloor\}$, and let $n\ge n_0$. We start by showing that with probability tending to one $\bar m_n(J)<e^{-C_{\textnormal{D}}n\tilde\varepsilon_{\textnormal{o},n}^2}$ for all $J\in\Jcal_n\setminus\Jcal_{\textnormal{o}}$. For such $J$, let $\phi_{n,J}:=\phi_{n,J,\tilde\varepsilon_{J,n}}$ be the test from \eqref{Eq:CondTest} with $\varepsilon=\tilde\varepsilon_{J,n}$. Applying the union bound, Markov's inequality and splitting the domain of integration, we get
\begin{align*}
    	P_{f_0}^{(n)}&\Big(\max_{J\in\Jcal_n\setminus\Jcal_{\textnormal{o}}}\bar m_n(J)
	\ge e^{-C_{\textnormal{D}}n\tilde\varepsilon_{\textnormal{o},n}^2}\Big)\\
    	&\le\sum_{J\in\Jcal_n\setminus\Jcal_{\textnormal{o}}}
	P_{f_0}^{(n)}\Big(\bar m_n(J)\ge e^{-C_{\textnormal{D}}n\tilde\varepsilon_{\textnormal{o},n}^2}\Big)\\
    	&\le\sum_{J\in\Jcal_n\setminus\Jcal_{\textnormal{o}}}\Big[E_{f_0}^{(n)}[\phi_{n,J}]
    	+e^{C_{\textnormal{D}}n\tilde\varepsilon_{\textnormal{o},n}^2}
	E_{f_0}^{(n)}\int_{\delta_G(f,f_0)<\tilde C\tilde\varepsilon_{J,n}}R_n(f)\,d\Pi_J(f)\\
    	&\qquad+e^{C_{\textnormal{D}}n\tilde\varepsilon_{\textnormal{o},n}^2}E_{f_0}^{(n)}\int_{\delta_G(f,f_0)
	\ge\tilde C\tilde\varepsilon_{J,n}}R_n(f)(1-\phi_{n,J})\,d\Pi_J(f)\Big].
\end{align*}
We bound the three terms on the right hand side separately, recalling that $\tilde\varepsilon_{J,n}>{M_{\textnormal{o}}}\tilde\varepsilon_{\textnormal{o},n}$, that $n\tilde\varepsilon_{\textnormal{o},n}^2\ge w_n\log n$ and noting that
$|\Jcal_n|\le n^\nu$. In view of \eqref{Eq:CondTest} applied with $\varepsilon=\tilde\varepsilon_{J,n}$, the first term is bounded from above by 
$$
	n^\nu\max_{J\in\Jcal_n\setminus\Jcal_{\textnormal{o}}}
	e^{-{B_{\textnormal{o}}}n\tilde\varepsilon_{J,n}^2}
	\le n^\nu e^{-{B_{\textnormal{o}}}{M_{\textnormal{o}}}^2n\tilde\varepsilon_{\textnormal{o},n}^2}
	=o(1).
$$ 
The second term satisfies, in view of Fubini's theorem, the identity $E_{f_0}^{(n)}[R_n(f)]=1$ for all $f\in\Fcal$, and the first inequality in \eqref{Eq:ImplRateOpen},
\begin{align*}
    	\sum_{J\in\Jcal_n\setminus\Jcal_{\textnormal{o}}}&
	e^{C_{\textnormal{D}}n\tilde\varepsilon_{\textnormal{o},n}^2}E_{f_0}^{(n)}
	\int_{\delta_G(f,f_0)<\tilde C\tilde\varepsilon_{J,n}}R_n(f)\,d\Pi_J(f)\\
    	&=\sum_{J\in\Jcal_n\setminus\Jcal_{\textnormal{o}}}
	e^{C_{\textnormal{D}}n\tilde\varepsilon_{\textnormal{o},n}^2}\,\Pi_J\big(f:\delta_G(f,f_0)
	<\tilde C\tilde\varepsilon_{J,n}\big)\\
    	&\le\sum_{J\in\Jcal_n\setminus\Jcal_{\textnormal{o}}}
	e^{C_{\textnormal{D}}n\tilde\varepsilon_{\textnormal{o},n}^2-n\tilde\varepsilon_{J,n}^2}
   	\le n^\nu e^{-({M_{\textnormal{o}}}^2-C_{\textnormal{D}})n\tilde\varepsilon_{\textnormal{o},n}^2}=o(1),
\end{align*}
since ${M_{\textnormal{o}}}^2>C_{\textnormal{D}}$. Finally, for the third term we split the domain of integration $\{f:\delta_G(f,f_0)\ge\tilde C\tilde\varepsilon_{J,n}\}$ into its intersections with $\Fcal_{n,J}$ and with $\Fcal_{n,J}^c$. Using again Fubini's theorem, the identity $E_{f_0}^{(n)}[R_n(f)]=1$, the sieve condition \eqref{Eq:CondSieve}, and the fact that $0\le1-\phi_{n,J}\le1$, the contribution of the intersection with $\Fcal_{n,J}^c$ is bounded from above by
$$
    	e^{C_{\textnormal{D}}n\tilde\varepsilon_{\textnormal{o},n}^2}\sum_{J\in\Jcal_n\setminus\Jcal_{\textnormal{o}}}
	\Pi_J(\Fcal_{n,J}^c)
    	\le e^{C_{\textnormal{D}}n\tilde\varepsilon_{\textnormal{o},n}^2}\sum_{J\in\Jcal_n\setminus\Jcal_{\textnormal{o}}}e^{-	{A_{\textnormal{o}}}n\tilde\varepsilon_{J,n}^2}
    	\le n^\nu e^{-({A_{\textnormal{o}}}{M_{\textnormal{o}}}^2-C_{\textnormal{D}})n\tilde\varepsilon_{\textnormal{o},n}^2}=o(1),
$$
since ${M_{\textnormal{o}}}^2\ge 1 > C_{\textnormal{D}}/{A_{\textnormal{o}}}$. Furthermore, by the testing condition \eqref{Eq:CondTest} applied with $\varepsilon=\tilde\varepsilon_{J,n}$, the contribution of the intersection with $\Fcal_{n,J}$ is bounded by
\begin{align*}
    	e^{C_{\textnormal{D}}n\tilde\varepsilon_{\textnormal{o},n}^2}\sum_{J\in\Jcal_n\setminus\Jcal_{\textnormal{o}}}
	\int_{f\in\Fcal_{n,J}:\,\delta_G(f,f_0)\ge\tilde C\tilde\varepsilon_{J,n}}E_f^{(n)}[1-\phi_{n,J}]\,d\Pi_J(f)
    	&\le e^{C_{\textnormal{D}}n\tilde\varepsilon_{\textnormal{o},n}^2}\sum_{J\in\Jcal_n\setminus\Jcal_{\textnormal{o}}}
	e^{-{B_{\textnormal{o}}}n\tilde\varepsilon_{J,n}^2}\\
    	&\le n^\nu e^{-({B_{\textnormal{o}}}{M_{\textnormal{o}}}^2-C_{\textnormal{D}})n\tilde\varepsilon_{\textnormal{o},n}^2}=o(1),
\end{align*}
since ${M_{\textnormal{o}}}^2 > C_{\textnormal{D}}/{B_{\textnormal{o}}}$. Thus, a combination of the above displays yields
\begin{equation}
\label{Eq:MLOutside}
    P_{f_0}^{(n)}\Big(\max_{J\in\Jcal_n\setminus\Jcal_{\textnormal{o}}}\bar m_n(J)\ge e^{-C_{\textnormal{D}}n\tilde\varepsilon_{\textnormal{o},n}^2}\Big)=o(1).
\end{equation}

Since $J_{\textnormal{o}}\in\Jcal_{\textnormal{o}}$ and $\widehat J_n$ maximises $\bar m_n(J)$ over $\Jcal_n$, the statement of the lemma follows by combining \eqref{Eq:MLOutside} with \eqref{Eq:DenomEvent}.
\end{proof}

We conclude with the derivation of the oracle posterior contraction rate for the empirical Bayes posterior.

\begin{proof}[Proof of Theorem \ref{Thm:EBGeneral}]
The first statement of the theorem is provided by Lemma \ref{Lem:Selection}. For the second, we follow the standard proof technique of \citet{ghosal2000convergence}, combined with the above derived asymptotic behaviour of the MMLE $\widehat J_n$. Let ${M_{\textnormal{o}}}$ be as fixed before \eqref{Eq:DenomEvent}, and denote by
$$
    {\Ecal_n}:=\big\{f\in\Fcal:\delta_G(f,f_0)\le\tilde C{M_{\textnormal{o}}}\tilde\varepsilon_{\textnormal{o},n}\big\},
    \qquad
    H_n(J):=\int_{{\Ecal_n}^c\cup\Fcal_{n,J}^c}R_n(f)\,d\Pi_J(f),
$$
so that $\Pi_J(({\Ecal_n}\cap\Fcal_{n,J})^c\mid D^{(n)})=H_n(J)/\bar m_n(J)$ for $1\le J\le\lfloor n^\nu\rfloor$. Since $\tilde\varepsilon_{J,n}\le {M_{\textnormal{o}}}\tilde\varepsilon_{\textnormal{o},n}$ for $J\in\Jcal_{\textnormal{o}}$, we may consider the tests $\phi_{n,J}:=\phi_{n,J,{M_{\textnormal{o}}}\tilde\varepsilon_{\textnormal{o},n}}$ from \eqref{Eq:CondTest} with $\varepsilon={M_{\textnormal{o}}}\tilde\varepsilon_{\textnormal{o},n}$, and set $\phi_n:=\max_{J\in\Jcal_{\textnormal{o}}}\phi_{n,J}$. Note that
\begin{equation}
\label{Eq:TestCombType1}
    E_{f_0}^{(n)}[\phi_n]
    \le\sum_{J\in\Jcal_{\textnormal{o}}}E_{f_0}^{(n)}[\phi_{n,J}]
    \le n^\nu e^{-{B_{\textnormal{o}}}{M_{\textnormal{o}}}^2n\tilde\varepsilon_{\textnormal{o},n}^2}=o(1).
\end{equation}
Then, since $\bar m_n(\widehat J_n)\ge\bar m_n(J_{\textnormal{o}})$, and since $1-\phi_n\le1-\phi_{n,\widehat J_n}$ whenever $\widehat J_n\in\Jcal_{\textnormal{o}}$, we get that
\begin{align*}
    E_{f_0}^{(n)}\big[\Pi_{\widehat J_n}(({\Ecal_n}\cap\Fcal_{n,\widehat J_n})^c\mid D^{(n)})\big]
    &=E_{f_0}^{(n)}\Big[\frac{H_n(\widehat J_n)}{\bar m_n(\widehat J_n)}\Big]\\
    &\le P_{f_0}^{(n)}(\widehat J_n\notin\Jcal_{\textnormal{o}})+E_{f_0}^{(n)}[\phi_n]
    +P_{f_0}^{(n)}\Big(\bar m_n(J_{\textnormal{o}})<e^{-C_{\textnormal{D}}n\tilde\varepsilon_{\textnormal{o},n}^2}\Big)\\
    &\quad+e^{C_{\textnormal{D}}n\tilde\varepsilon_{\textnormal{o},n}^2}E_{f_0}^{(n)}
    \Big[\max_{J\in\Jcal_{\textnormal{o}}}H_n(J)(1-\phi_{n,J})\Big].
\end{align*}
By Lemma \ref{Lem:Selection}, \eqref{Eq:TestCombType1} and \eqref{Eq:DenomEvent}, the first three terms on the right hand side are $o(1)$. For the last term, we bound the maximum by the sum over $J\in\Jcal_{\textnormal{o}}$, and use Fubini's theorem, the identity $E_{f_0}^{(n)}[R_n(f)(1-\phi_{n,J})]=E_f^{(n)}[1-\phi_{n,J}]$, and the fact that $0\le1-\phi_{n,J}\le1$, splitting the domain of integration ${\Ecal_n}^c\cup\Fcal_{n,J}^c$ into ${\Ecal_n}^c\cap\Fcal_{n,J}$ and $\Fcal_{n,J}^c$. Then, applying the testing condition \eqref{Eq:CondTest} with $\varepsilon={M_{\textnormal{o}}}\tilde\varepsilon_{\textnormal{o},n}$ and the sieve condition \eqref{Eq:CondSieve}, and recalling that $|\Jcal_{\textnormal{o}}|\le n^\nu$, we obtain
\begin{align*}
    	e^{C_{\textnormal{D}}n\tilde\varepsilon_{\textnormal{o},n}^2}E_{f_0}^{(n)}&
    	\Big[\max_{J\in\Jcal_{\textnormal{o}}}H_n(J)(1-\phi_{n,J})\Big]\\
    	&\le e^{C_{\textnormal{D}}n\tilde\varepsilon_{\textnormal{o},n}^2}\sum_{J\in\Jcal_{\textnormal{o}}}
    	\Big[\int_{{\Ecal_n}^c\cap\Fcal_{n,J}}E_f^{(n)}[1-\phi_{n,J}]\,d\Pi_J(f)+\Pi_J(\Fcal_{n,J}^c)\Big]\\
    	&\le e^{C_{\textnormal{D}}n\tilde\varepsilon_{\textnormal{o},n}^2}
	\sum_{J\in\Jcal_{\textnormal{o}}}\Big[e^{-{B_{\textnormal{o}}}{M_{\textnormal{o}}}^2n\tilde\varepsilon_{\textnormal{o},n}^2}
	+e^{-{A_{\textnormal{o}}}n\tilde\varepsilon_{\textnormal{o},n}^2}\Big]\\
    	&\le n^\nu\Big[e^{-({B_{\textnormal{o}}}{M_{\textnormal{o}}}^2-C_{\textnormal{D}})n\tilde\varepsilon_{\textnormal{o},n}^2}+e^{-
	({A_{\textnormal{o}}}-C_{\textnormal{D}})n\tilde\varepsilon_{\textnormal{o},n}^2}\Big]=o(1),
\end{align*}
since ${M_{\textnormal{o}}}^2>C_{\textnormal{D}}/{B_{\textnormal{o}}}$ and ${A_{\textnormal{o}}}>C_{\textnormal{D}}$, and $n\tilde\varepsilon_{\textnormal{o},n}^2\ge w_n\log n$ with $w_n\to\infty$. This concludes the proof of the theorem.
\end{proof}

%
%
%

\subsection{Proof of Theorem \ref{Thm:HBGeneral}}
\label{Subsec:HBGeneral}

Write $\Jcal_n:=\{1,\dots,\lfloor n^\nu\rfloor\}$ and $\bar m_n^\pi:=\sum_{J\in\N}\pi(J)\bar m_n(J)$, and let $n\ge n_0$. In this proof, we apply Lemma \ref{Lem:Denominator} with the choice $L:=\frac{{A_{\textnormal{o}}}-1-\tilde C^2/2-{C_{\textnormal{o}}}}{2\tilde C^2}$, for which the constant $C_{\textnormal{D}}=1+(1/2+L)\tilde C^2$ from Lemma \ref{Lem:Denominator} satisfies
$$
    C_{\textnormal{D}}+{C_{\textnormal{o}}}
    =\frac{{A_{\textnormal{o}}}+1+\tilde C^2/2+{C_{\textnormal{o}}}}{2}
    <{A_{\textnormal{o}}}.
$$
Further, we fix, in \eqref{Eq:OracleJ},
$$
	{M_{\textnormal{o}}}
	:=\big(2\max\{C_{\textnormal{D}}+{C_{\textnormal{o}}}+1,
	(C_{\textnormal{D}}+{C_{\textnormal{o}}}+1)/{B_{\textnormal{o}}},
	(C_{\textnormal{D}}+{C_{\textnormal{o}}}+1)/{A_{\textnormal{o}}}\}\big)^{1/2}
	\ge1.
$$ 

We start with a lower bound for the denominator $\bar m_n^\pi$ of the hierarchical posterior. By \eqref{Eq:HBMass1}, $\pi(J_{\textnormal{o}})\ge e^{-{C_{\textnormal{o}}} n\tilde\varepsilon_{\textnormal{o},n}^2}$ for all $n$ large enough. Hence, by Lemma \ref{Lem:Denominator} and since $n\tilde\varepsilon_{\textnormal{o},n}^2\ge w_n\log n$,
\begin{equation}\label{eq:hier:evidence}
    P_{f_0}^{(n)}\Big(\bar m_n^\pi<e^{-(C_{\textnormal{D}}+{C_{\textnormal{o}}})n\tilde\varepsilon_{\textnormal{o},n}^2}\Big)
    \le P_{f_0}^{(n)}\Big(\bar m_n(J_{\textnormal{o}})<e^{-C_{\textnormal{D}}n\tilde\varepsilon_{\textnormal{o},n}^2}\Big)
    \le\frac{{A_G}^2+1}{L^2\tilde C^2w_n\log n}=o(1).
\end{equation}

We next show that the posterior mass of $\Jcal_{\textnormal{o}}^c$ vanishes, splitting $\sum_{J\notin\Jcal_{\textnormal{o}}}\pi(J)\bar m_n(J)$ over $J\in\Jcal_n\setminus\Jcal_{\textnormal{o}}$ and $J>\lfloor n^\nu\rfloor$. For the former, since $\sum_J\pi(J)\le1$,
$$
    \sum_{J\in\Jcal_n\setminus\Jcal_{\textnormal{o}}}\pi(J)\bar m_n(J)
    \le\max_{J\in\Jcal_n\setminus\Jcal_{\textnormal{o}}}\bar m_n(J),
$$
and the proof of Lemma \ref{Lem:Selection}, with $C_{\textnormal{D}}$ replaced by $C:=C_{\textnormal{D}}+{C_{\textnormal{o}}}+1$, shows that the right hand side is smaller than $e^{-Cn\tilde\varepsilon_{\textnormal{o},n}^2}$ with probability tending to one. Indeed, by the above choice of ${M_{\textnormal{o}}}$, the exponents appearing in that proof satisfy ${M_{\textnormal{o}}}^2 > C$, ${M_{\textnormal{o}}}^2 > C/{B_{\textnormal{o}}}$ and ${M_{\textnormal{o}}}^2 > C/{A_{\textnormal{o}}}$. For the sum over $J>\lfloor n^\nu\rfloor$, Fubini's theorem and the identity $E_{f_0}^{(n)}[R_n(f)]=1$ give $E_{f_0}^{(n)}[\bar m_n(J)]=1$ for all $J\in\N$, so that, by Markov's inequality and the hyperprior tail condition \eqref{Eq:HBMass2}
$$
   	 P_{f_0}^{(n)}\left(\sum_{J>\lfloor n^\nu\rfloor}\pi(J)\bar m_n(J)\ge e^{-Cn\tilde\varepsilon_{\textnormal{o},n}^2}\right)
    	\le e^{Cn\tilde\varepsilon_{\textnormal{o},n}^2}\sum_{J>\lfloor n^\nu\rfloor}\pi(J)
    	=o(1).
$$
Therefore, recalling from \eqref{Eq:PostofJ} that $\pi(J\mid D^{(n)})=\pi(J)\bar m_n(J)/\bar m_n^\pi$, and applying the union bound, we get with probability tending to one,
$$
    \pi\big(\Jcal_{\textnormal{o}}^c\mid D^{(n)}\big)
    =\frac{\sum_{J\notin\Jcal_{\textnormal{o}}}\pi(J)\bar m_n(J)}{\bar m_n^\pi}
    \le\frac{2e^{-Cn\tilde\varepsilon_{\textnormal{o},n}^2}}{e^{-(C_{\textnormal{D}}+{C_{\textnormal{o}}})n\tilde\varepsilon_{\textnormal{o},n}^2}}
    =2e^{-n\tilde\varepsilon_{\textnormal{o},n}^2}{=o(1)}.
$$
Since $\pi(\Jcal_{\textnormal{o}}^c\mid D^{(n)})\le1$, splitting its posterior expectation and applying the previous estimates, we then obtain
\begin{equation}
E_{f_0}^{(n)}\big[\pi\big(\Jcal_{\textnormal{o}}^c\mid D^{(n)}\big)\big]=o(1).\label{eq:hyp:post:mass}
\end{equation}
%

We conclude by proving the contraction rate. Let ${\Ecal_n}$, $H_n(J)$ and the tests $\phi_{n,J}$, $J\in\Jcal_{\textnormal{o}}$, and $\phi_n:=\max_{J\in\Jcal_{\textnormal{o}}}\phi_{n,J}$ be as in the proof of Theorem \ref{Thm:EBGeneral}, with the present choice of ${M_{\textnormal{o}}}$. By \eqref{Eq:HierPost} and \eqref{Eq:PostofJ}, splitting over the events $\bar m_n^\pi < e^{-(C_{\textnormal{D}}+{C_{\textnormal{o}}})n\tilde\varepsilon_{\textnormal{o},n}^2}$ and $\bar m_n^\pi\ge e^{-(C_{\textnormal{D}}+{C_{\textnormal{o}}})n\tilde\varepsilon_{\textnormal{o},n}^2}$, and using that ${\Ecal_n}\cap\Fcal_{n,J}\subseteq {\Ecal_n}\cap\bigcup_{L\in\Jcal_{\textnormal{o}}}\Fcal_{n,L}$ and $1-\phi_n\le1-\phi_{n,J}$ for all $J\in\Jcal_{\textnormal{o}}$,
$$
\begin{aligned}
    &E_{f_0}^{(n)}\Big[\Pi\Big(\Big({\Ecal_n}\cap\bigcup_{J\in\Jcal_{\textnormal{o}}}\Fcal_{n,J}\Big)^c\ \Big|\ D^{(n)}\Big)\Big]\\
    &\qquad\le E_{f_0}^{(n)}\big[\pi(\Jcal_{\textnormal{o}}^c\mid D^{(n)})\big]
    +E_{f_0}^{(n)}[\phi_n]
    +P_{f_0}^{(n)}\Big(\bar m_n^\pi<e^{-(C_{\textnormal{D}}+{C_{\textnormal{o}}})n\tilde\varepsilon_{\textnormal{o},n}^2}\Big)\\
    &\qquad\quad+e^{(C_{\textnormal{D}}+{C_{\textnormal{o}}})n\tilde\varepsilon_{\textnormal{o},n}^2}\sum_{J\in\Jcal_{\textnormal{o}}}\pi(J)\,E_{f_0}^{(n)}\big[H_n(J)(1-\phi_{n,J})\big].
\end{aligned}
$$
The first and third terms are $o(1)$ in view of \eqref{eq:hyp:post:mass} and \eqref{eq:hier:evidence}, respectively. The second term is $o(1)$ by \eqref{Eq:TestCombType1}, which holds with the same proof for the present choice of ${M_{\textnormal{o}}}$. For the last term, arguing as in the proof of Theorem \ref{Thm:EBGeneral} and using $\sum_J\pi(J)\le1$, we have
\begin{align*}
    e^{(C_{\textnormal{D}}+{C_{\textnormal{o}}})n\tilde\varepsilon_{\textnormal{o},n}^2}&\sum_{J\in\Jcal_{\textnormal{o}}}\pi(J)\,E_{f_0}^{(n)}\big[H_n(J)(1-\phi_{n,J})\big]\\
    &\le e^{-({B_{\textnormal{o}}}{M_{\textnormal{o}}}^2-C_{\textnormal{D}}-{C_{\textnormal{o}}})n\tilde\varepsilon_{\textnormal{o},n}^2}
    +e^{-({A_{\textnormal{o}}}-C_{\textnormal{D}}-{C_{\textnormal{o}}})n\tilde\varepsilon_{\textnormal{o},n}^2}
    =o(1),
\end{align*}
since ${M_{\textnormal{o}}}^2>(C_{\textnormal{D}}+{C_{\textnormal{o}}})/{B_{\textnormal{o}}}$ and ${A_{\textnormal{o}}}>C_{\textnormal{D}}+{C_{\textnormal{o}}}$ by the choice of ${M_{\textnormal{o}}}$ and $L$, and since $n\tilde\varepsilon_{\textnormal{o},n}^2\to\infty$. This proves \eqref{Eq:HBGenRate}.\qed

%
%
%

\subsection{Empirical Bayes procedures based on penalised marginal maximum likelihood}

We conclude by considering the penalised MMLE $\widehat J_n^\pi$ from \eqref{Eq:PenMMLE}, with $\pi = \pi_n$ a (possibly $n$-dependent) hyperprior on $\N$ satisfying the same mild conditions \eqref{Eq:HBMass1} and \eqref{Eq:HBMass2} assumed in Theorem \ref{Thm:HBGeneral}. Since $p_{f_0}^{(n)}(D^{(n)})>0$ does not depend on $J$, $\widehat J_n^\pi$ equivalently maximises $\pi(J)\bar m_n(J)$ over $J\in\N$, and it coincides with the mode of the posterior distribution $\pi(\cdot\mid D^{(n)})$ from \eqref{Eq:PostofJ}. For instance, if $\pi$ is the uniform hyperprior on $\{1,\dots,\lfloor n^\nu\rfloor\}$, which is within the scope of the above assumptions, cf.~Remark \ref{Rem:HyperClasses}, then $\widehat J_n^\pi$ coincides with the MMLE \eqref{Eq:MMLE}.

The next result shows that the penalised MMLE belongs, with probability tending to one, to the oracle set of indices $\Jcal_{\textnormal{o}}$, and that the associated empirical Bayes posterior attains the oracle contraction rate.

\begin{theorem}
\label{Thm:PenMMLE}
Let $G$ satisfy \eqref{Eq:UnifBound} for some ${A_G}>0$, and let $\tilde\varepsilon_{J,n}$ and $\tilde\varepsilon_{\textnormal{o},n}$ be defined as in \eqref{Eq:ImplRate} and \eqref{Eq:OracleRate}, respectively, for some $\tilde C,\nu>0$ and an arbitrary sequence $w_n\to\infty$ satisfying $w_n\log (n)/n\to0$ as $n\to\infty$. Let the hyperprior $\pi$ satisfy \eqref{Eq:HBMass1} and \eqref{Eq:HBMass2} for this $\nu$ and some ${C_{\textnormal{o}}}>0$, and let $\widehat J_n^\pi$ be the penalised MMLE from \eqref{Eq:PenMMLE}. Suppose that there exist constants ${B_{\textnormal{o}}}>0$, ${A_{\textnormal{o}}}>1+\tilde C^2/2+{C_{\textnormal{o}}}$ and $n_0\in\N$ such that, for all $n\ge n_0$ and $1\le J\le\lfloor n^\nu\rfloor$, there exists a measurable set $\Fcal_{n,J}\subseteq\Fcal$ satisfying \eqref{Eq:CondSieve} and, for every $\varepsilon\ge\tilde\varepsilon_{J,n}$, a measurable test $\phi_{n,J,\varepsilon}:(\R^v\times\Xcal)^n\to\{0,1\}$ satisfying \eqref{Eq:CondTest}. {For $J>\lfloor n^\nu\rfloor$, we set $\Fcal_{n,J}:=\Fcal$.}
Then there exists a sufficiently large constant ${M_{\textnormal{o}}}\ge1$, depending only on $\tilde C$, ${A_{\textnormal{o}}}$, ${B_{\textnormal{o}}}$ and ${C_{\textnormal{o}}}$, such that, with $\Jcal_{\textnormal{o}}$ defined as in \eqref{Eq:OracleJ} for this ${M_{\textnormal{o}}}$, as $n\to\infty$,
$$
    P_{f_0}^{(n)}\big(\widehat J_n^\pi\in\Jcal_{\textnormal{o}}\big)\to1
$$
and
$$
    E_{f_0}^{(n)}\Big[\Pi_{\widehat J_n^\pi}\big(f\in\Fcal_{n,\widehat J_n^\pi}:\delta_G(f,f_0)\le\tilde C{M_{\textnormal{o}}}\tilde\varepsilon_{\textnormal{o},n}\mid D^{(n)}\big)\Big]\to1.
$$
\end{theorem}

\begin{proof}
Let $L$ and ${M_{\textnormal{o}}}$ be as in the proof of Theorem \ref{Thm:HBGeneral}, and set $C:=C_{\textnormal{D}}+{C_{\textnormal{o}}}+1$. By \eqref{Eq:HBMass1} and Lemma \ref{Lem:Denominator}, and by the bounds on the sums over $J\in\Jcal_n\setminus\Jcal_{\textnormal{o}}$ and $J>\lfloor n^\nu\rfloor$ derived in the proof of Theorem \ref{Thm:HBGeneral}, with probability tending to one,
$$
    \pi(J_{\textnormal{o}})\bar m_n(J_{\textnormal{o}})
    \ge e^{-(C_{\textnormal{D}}+{C_{\textnormal{o}}})n\tilde\varepsilon_{\textnormal{o},n}^2},
    \qquad
    \sum_{J\notin\Jcal_{\textnormal{o}}}\pi(J)\bar m_n(J)\le2e^{-Cn\tilde\varepsilon_{\textnormal{o},n}^2}.
$$
On these events, every $J\notin\Jcal_{\textnormal{o}}$ satisfies $\pi(J)\bar m_n(J)\le 2e^{-n\tilde\varepsilon_{\textnormal{o},n}^2}\pi(J_{\textnormal{o}})\bar m_n(J_{\textnormal{o}})<\pi(J_{\textnormal{o}})\bar m_n(J_{\textnormal{o}})$ for all $n$ large enough, whence $\widehat J_n^\pi\in\Jcal_{\textnormal{o}}$. This proves the first claim.

Now let ${\Ecal_n}$, $H_n(J)$, $\phi_{n,J}$, $J\in\Jcal_{\textnormal{o}}$, and $\phi_n$ be as in the proof of Theorem \ref{Thm:EBGeneral}, with the present choice of ${M_{\textnormal{o}}}$. Since $\pi(\widehat J_n^\pi)\le1$, we have $\bar m_n(\widehat J_n^\pi)\ge\pi(\widehat J_n^\pi)\bar m_n(\widehat J_n^\pi)\ge\pi(J_{\textnormal{o}})\bar m_n(J_{\textnormal{o}})$. Hence, arguing as in the proof of Theorem \ref{Thm:EBGeneral},
$$
\begin{aligned}
    E_{f_0}^{(n)}\big[\Pi_{\widehat J_n^\pi}(({\Ecal_n}\cap\Fcal_{n,\widehat J_n^\pi})^c\mid D^{(n)})\big]
    &\le P_{f_0}^{(n)}(\widehat J_n^\pi\notin\Jcal_{\textnormal{o}})+E_{f_0}^{(n)}[\phi_n]\\
    &\quad+P_{f_0}^{(n)}\Big(\pi(J_{\textnormal{o}})\bar m_n(J_{\textnormal{o}})<e^{-(C_{\textnormal{D}}+{C_{\textnormal{o}}})n\tilde\varepsilon_{\textnormal{o},n}^2}\Big)\\
    &\quad+e^{(C_{\textnormal{D}}+{C_{\textnormal{o}}})n\tilde\varepsilon_{\textnormal{o},n}^2}E_{f_0}^{(n)}
    \Big[\max_{J\in\Jcal_{\textnormal{o}}}H_n(J)(1-\phi_{n,J})\Big].
\end{aligned}
$$
The first term is $o(1)$ as observed in the first part of the proof. The second term is $o(1)$ by \eqref{Eq:TestCombType1}, which holds with the same proof for the present choice of ${M_{\textnormal{o}}}$. The third term is $o(1)$ since, by \eqref{Eq:HBMass1}, it is bounded by $P_{f_0}^{(n)}\big(\bar m_n(J_{\textnormal{o}})<e^{-C_{\textnormal{D}}n\tilde\varepsilon_{\textnormal{o},n}^2}\big)$ for all $n$ large enough, which {is $o(1)$} by Lemma \ref{Lem:Denominator}. Lastly, by the same computation as in the proof of Theorem \ref{Thm:EBGeneral}, the fourth term is bounded by
$$
    n^\nu\Big[e^{-({B_{\textnormal{o}}}{M_{\textnormal{o}}}^2-C_{\textnormal{D}}-{C_{\textnormal{o}}})n\tilde\varepsilon_{\textnormal{o},n}^2}
    +e^{-({A_{\textnormal{o}}}-C_{\textnormal{D}}-{C_{\textnormal{o}}})n\tilde\varepsilon_{\textnormal{o},n}^2}\Big]=o(1),
$$
since ${M_{\textnormal{o}}}^2>(C_{\textnormal{D}}+{C_{\textnormal{o}}})/{B_{\textnormal{o}}}$ and ${A_{\textnormal{o}}}>C_{\textnormal{D}}+{C_{\textnormal{o}}}$ by the choice of ${M_{\textnormal{o}}}$ and $L$, and since $n\tilde\varepsilon_{\textnormal{o},n}^2\ge w_n\log n$ with $w_n\to\infty$.
\end{proof}

%
%
%
%
%

\section{Function spaces and analytical background}
\label{Sec:FunctionSpaces}

We provide definitions and recall basic background for the function spaces appearing in the paper. We follow the exposition and notation of Appendix A in \cite{nickl2023bayesian}.

%
%
%

\subsection{Standard H\"older and Sobolev spaces}
\label{Subsec:StandardSobolev}

Let $\Ocal\subset\R^d$ be a non-empty, open and bounded set with smooth boundary. For any $\alpha\ge 0$, let $C^\alpha(\overline\Ocal)$ be the usual H\"older space of $\lfloor \alpha \rfloor$ times continuously differentiable functions with $(\alpha - \lfloor \alpha \rfloor)$-H\"older continuous partial derivatives of order $\lfloor \alpha \rfloor$, with norm 
$$
	\|u\|_{C^\alpha}
	:=\sum_{| \iota |\le \lfloor \alpha \rfloor }\|D^\iota u\|_\infty
	+\sum_{|\iota|=\lfloor \alpha \rfloor}[D^\iota u]_{C^{\alpha - \lfloor \alpha \rfloor}},
	\ \
	[D^\iota u]_{C^{\alpha - \lfloor \alpha \rfloor}}:=\sup_{x\neq y}\frac{|D^\iota u(x)-D^\iota u(y)|}
	{|x-y|^{\alpha - \lfloor \alpha \rfloor}},
$$
where $\iota$ ranges over multi-indices, the supremum is over $x,y\in\overline\Ocal$, and the second sum is absent if $\alpha$ is a nonnegative integer. We use the convention $C^0(\overline\Ocal) = C(\overline\Ocal)$, $\|\cdot\|_{C^0} = \|\cdot\|_\infty$. Let $C^\infty(\overline\Ocal) = \cap_{\alpha>0}C^\alpha(\overline\Ocal)$, and let $C^\infty_c(\Ocal)$ be the linear subspace of all smooth functions compactly supported in $\Ocal$.

For any $\alpha\ge0$, let $H^\alpha(\Ocal)$ be the standard Hilbert-Sobolev space of functions with weak partial derivatives in $L^2(\Ocal)$ up to order $\lfloor\alpha\rfloor$ and finite norm
\begin{equation}
\label{Eq:SobNorm}
    \|u\|_{H^\alpha}^2
    :=
    \sum_{|\iota|\le\lfloor\alpha\rfloor}\|D^\iota u\|_2^2
    +
    \sum_{|\iota|=\lfloor\alpha\rfloor}[D^\iota u]_{H^{\alpha - \lfloor \alpha \rfloor}}^2,
     \end{equation}
where the second sum is absent if $\alpha$ is a nonnegative integer and where
$$
	[D^\iota u]^2_{H^{\alpha - \lfloor \alpha \rfloor}}:=
	    \int_\Ocal\int_\Ocal
	    \frac{|D^\iota u(x)-D^\iota u(y)|^2}
	     {|x-y|^{d+2(\alpha-\lfloor\alpha\rfloor)}}\,dx\,dy.
$$
We note that $L^2(\Ocal)=H^0(\Ocal)$, with the same inner product and norm. Recall the continuous Sobolev embeddings $H^\alpha(\Ocal)\hookrightarrow C^\beta(\overline\Ocal)$ holding for all $\beta\in[0,\alpha-d/2)$ \citep[e.g.,][Chapter~5]{evans2010partial}.

For $\alpha>1/2$, we denote the (closed) zero-trace subspaces of $H^\alpha(\Ocal)$ by $H_0^\alpha(\Ocal):=\{u\in H^\alpha(\Ocal) : u|_{\partial\Ocal}=0\}$, where the condition $u|_{\partial\Ocal}=0$ is in the trace sense if $\alpha\in(1/2,d/2]$ \citep[cf.][Chapter~5]{evans2010partial}. We also employ the dual $(H^\alpha(\Ocal))^*$ of the Sobolev spaces $H^\alpha(\Ocal)$, $\alpha\ge0$, with $L^2(\Ocal)$ as pivot. For any $u\in L^2(\Ocal)$, the corresponding dual norm is $\|u\|_{(H^\alpha)^*}:=\sup_{\|\varphi\|_{H^\alpha}\le1}|\langle u,\varphi\rangle_2|$. Analogously, for $\alpha>1/2$, we write $\|u\|_{(H^\alpha_0)^*}:=\sup_{\varphi\in H^\alpha_0(\Ocal),\,\|\varphi\|_{H^\alpha}\le1}|\langle u,\varphi\rangle_2|$.

%
%
%

\subsection{Spectrally-defined Sobolev spaces}
\label{Subsec:SpectralSobolev}

Let $(e_j,\lambda_j)_{j\in\N}$ be the Dirichlet-Laplacian eigenpairs, satisfying
\begin{equation}
\label{Eq:Eigenpairs}
	-\Delta e_j=\lambda_j e_j, \ \text{on}\ \Ocal,
	\qquad
	e_j|_{\partial\Ocal}=0,
	\qquad j=1,2,\dots
\end{equation}
with $(e_j)_{j\in\N}\subset H^1_0(\Ocal)$ (in fact, $e_j\in C^\infty(\overline\Ocal)\cap H^1_0(\Ocal)$ since $\partial\Ocal$ is smooth, e.g.~\citet[Chapter~6]{evans2010partial}). The eigenfunctions can be chosen to form an orthonormal basis of $L^2(\Ocal)$, and we have $(\lambda_j)_{j\in\N}\subset (0,\infty)$. In particular, when ordered nondecreasingly and counted with multiplicity, the eigenvalues satisfy Weyl's asymptotics:
\begin{equation}
\label{Eq:Weyl}
	\lambda_j\simeq j^{2/d}, \qquad \text{as}\ j\to\infty,
\end{equation}
with multiplicative constants depending only on $\Ocal$ and $d$; see, e.g., \citet[Corollary~8.3.5]{taylor2011partial2}. The Hilbert scale generated by the Dirichlet-Laplacian eigenpairs is
$$
	\widetilde H^\alpha(\Ocal)
	:=
	\Bigl\{
 	u=\sum_{j=1}^\infty u_je_j:
 	\sum_{j=1}^\infty \lambda_j^\alpha|u_j|^2<\infty
	\Bigr\},
	\qquad \alpha\ge0.
$$

Each space is equipped with the inner product and norm
$$
	\langle u,v\rangle_{\widetilde H^\alpha}
	:=\sum_{j=1}^\infty \lambda_j^\alpha u_jv_j,
	\qquad
	\|u\|_{\widetilde H^\alpha(\Ocal)}^2
	:=
	\sum_{j=1}^\infty \lambda_j^\alpha|u_j|^2.
$$
For any $\alpha\ge0$, we have $\widetilde H^\alpha(\Ocal)\subseteq L^2(\Ocal)$, and for $u\in\widetilde H^\alpha(\Ocal)$, we may write $u=\sum_{j=1}^\infty u_je_j = \sum_{j=1}^\infty \langle u,e_j\rangle_2e_j,$
with convergence in $L^2(\Ocal)$ and in $\widetilde H^\alpha(\Ocal)$. We define the negative-order spectral Sobolev spaces by duality, with $L^2(\Ocal)$ as pivot, setting, for $\alpha > 0$, $\widetilde H^{-\alpha}(\Ocal):=\bigl(\widetilde H^\alpha(\Ocal)\bigr)^*$. For $u\in L^2(\Ocal)$, the corresponding norm is equal to $\|u\|_{\widetilde H^{-\alpha}}^2=\sum_{j=1}^\infty\lambda_j^{-\alpha}|\langle u,e_j\rangle_2|^2$, which is finite since, under the ordering $\lambda_1\le \lambda_2\le \dots $, $\|u\|_{\widetilde H^{-\alpha}} \le \lambda_1^{-\alpha/2}\|u\|_2$. This shows that  $L^2(\Ocal)\hookrightarrow \widetilde H^{-\alpha}(\Ocal)$. See \citet[Section~2.1]{fefferman2022simultaneous}. Arguing as in \citet[Section~5.A]{taylor2011partial1}, the following relationships to the standard Sobolev spaces from Section \ref{Subsec:StandardSobolev} are obtained. For any $\alpha\ge0$, $\widetilde H^\alpha(\Ocal)\hookrightarrow H^\alpha(\Ocal)$. In particular,
$$
    \widetilde H^1(\Ocal)=H_0^1(\Ocal),
    \qquad
    \widetilde H^2(\Ocal)
    =H^2(\Ocal)\cap H_0^1(\Ocal)
    =H_0^2(\Ocal),
$$
with equivalence of the spectral and classical Sobolev norms. A partial converse for compactly supported functions is available.

\begin{remark}[Compactly supported functions]
\label{Rem:CompSupp}
For any fixed compact set $K\subset\Ocal$ and any $\alpha\ge0$, every $u\in H^\alpha(\Ocal)$ with $\operatorname{supp}u\subset K$ belongs to $\widetilde H^\alpha(\Ocal)$ and satisfies $\|u\|_{\widetilde H^\alpha}\simeq\|u\|_{H^\alpha}$. The multiplicative constants may depend on $\alpha$, $\Ocal$ and $K$, but not on $u$. See \citet[p.~474]{taylor2011partial1}.
\end{remark}

We recall the following interpolation inequality for the spectral Sobolev norms, which follows directly from H\"older's inequality applied to the weighted coefficient sums: for any $\alpha<\beta$, $\theta\in[0,1]$,
$$
    \|u\|_{\widetilde H^{(1-\theta)\alpha+\theta\beta}}
    \le
    \|u\|_{\widetilde H^\alpha}^{1-\theta}
    \|u\|_{\widetilde H^\beta}^{\theta},
    \qquad u\in\widetilde H^\beta(\Ocal).
$$
In particular, for any $\beta,\kappa>0$ and every
$u\in\widetilde H^\beta(\Ocal)$, we have
$$
    \|u\|_{L^2}
    \le
    \|u\|_{\widetilde H^{-\kappa}}^{\beta/(\beta+\kappa)}
    \|u\|_{\widetilde H^\beta}^{\kappa/(\beta+\kappa)}.
$$

Given the eigenpairs $(e_j,\lambda_j)_{j\in\N}$, we define the finite-dimensional approximation spaces
\begin{equation}
\label{Eq:VJ}
	V_J:=\operatorname{span}\{e_1,\dots,e_J\},
	\qquad J\in\N.
\end{equation}
Then, $V_J\subset \widetilde H^\alpha(\Ocal)$ for all $\alpha\in\R$, and for every $u\in V_J$, $\alpha<\beta$, we have the Bernstein inequality $\|u\|_{\widetilde H^\beta}\leq\lambda_J^{(\beta-\alpha)/2}\|u\|_{\widetilde H^\alpha}$. Recalling Weyl's asymptotics \eqref{Eq:Weyl}, this gives, as $J\to\infty$, with multiplicative constant that may depend on $\alpha$, $\beta$ and $\Ocal$, but not on $J$ or $u$, 
$$
	\|u\|_{\widetilde H^\beta}\lesssim J^{(\beta-\alpha)/d}\|u\|_{\widetilde H^\alpha}.
$$
Let $P_J:L^2(\Ocal)\to V_J$ denote the orthogonal projection operator onto $V_J$,
\begin{equation}
\label{Eq:SpectProj}
    P_Ju:=\sum_{j=1}^J\langle u,e_j\rangle_2e_j,
    \qquad J\in\N.
\end{equation}
Then, for any $J\in\N$, $\beta\ge0$, $\alpha\le\beta$, and $u\in\widetilde H^\beta(\Ocal)$, using again Weyl's asymptotics
\eqref{Eq:Weyl},
$$
    \|u-P_Ju\|_{\widetilde H^\alpha}
    \le
    \lambda_{J+1}^{-(\beta-\alpha)/2}
    \|u\|_{\widetilde H^\beta}
    \lesssim
    J^{-(\beta-\alpha)/d}
    \|u\|_{\widetilde H^\beta}.
$$

%
%
%

\subsection{Compositions with regular link functions}

We record some standard estimates for compositions $\Psi\circ F$ of functions $F:\overline\Ocal\to\R$ and $\Psi:\R\to\R$. These apply in particular with the regular link function $\Psi :\R\to (f_{\textnormal{min}},\infty)$ employed for the prior specification in Section \ref{Subsec:BayesAppr}. See \citet[Lemma~29]{nickl2020convergence} for related estimates at integer orders.

\begin{lemma}
\label{Lem:Composition}
Let $\Psi:\R\to\R$ be smooth with uniformly bounded derivatives
of every positive order. For every $\rho\ge0$, there exists
$A_\Psi>0$, depending only on $\rho,\Ocal,\Psi$, such that,
for all $F\in C^\rho(\overline\Ocal)$,
\begin{equation}
\label{Eq:CompNorm}
    \|\Psi\circ F\|_{C^\rho}
    \le A_\Psi
    \bigl(1+\|F\|_{C^\rho}\bigr)^{\max(1,\rho)}.
\end{equation}
Moreover, for every $\zeta\ge0$, there exists $B_\Psi>0$,
depending only on $\zeta,\Ocal,\Psi$, such that, for all
$F\in H^\zeta(\Ocal)\cap L^\infty(\Ocal)$,
\begin{equation}
\label{Eq:CompSobolev}
    \|\Psi\circ F\|_{H^\zeta}
    \le B_\Psi\left[
        1+(1+\|F\|_\infty)^{\max(\zeta-1,0)}
        \|F\|_{H^\zeta}
    \right].
\end{equation}
\end{lemma}

\begin{proof}

By the fundamental theorem of calculus, for all $x,y\in\Ocal$,
\begin{equation}\label{eq:help:LemB2:pointwise}
    |\Psi(F(x))|
    \le|\Psi(0)|+\|\Psi'\|_\infty|F(x)|,
    \qquad
    |\Psi(F(x))-\Psi(F(y))|
    \le\|\Psi'\|_\infty|F(x)-F(y)|.
\end{equation}
In view of the boundedness of $\Psi'$, the first estimate gives $\|\Psi\circ F\|_\infty\lesssim1+\|F\|_\infty$, and if $\rho\in(0,1)$, the second implies that $[\Psi\circ F]_{C^\rho}\lesssim [F]_{C^\rho}$. This proves \eqref{Eq:CompNorm} for $\rho\in[0,1)$.

Let now $\rho\ge1$. By the chain rule, for every multi-index $\iota$ with $1\le|\iota|\le\lfloor\rho\rfloor$, $D^\iota(\Psi\circ F)$ is a linear combination, with coefficients depending only on $\iota$, of terms of the form
\begin{equation}
\label{Eq:ChainRuleTerms}
    \Psi^{(l)}(F)\prod_{i=1}^lD^{\iota_i}F,
    \qquad 1\le l\le|\iota|,\qquad \iota_i\neq0,\qquad \iota_1+\dots+\iota_l=\iota.
\end{equation}
In view of the boundedness of the derivatives of $\Psi$, each such term is upper bounded in supremum norm by a constant times $\|F\|_{C^\rho}^l\le (1+\|F\|_{C^\rho})^{\lfloor\rho\rfloor}$. Summing over the finitely many chain-rule terms, we obtain $\sum_{|\iota|\le\lfloor\rho\rfloor}\|D^\iota(\Psi\circ F)\|_\infty{\lesssim}(1+\|F\|_{C^\rho})^{\lfloor\rho\rfloor}$. This proves \eqref{Eq:CompNorm} for integer $\rho\ge1$.

If $\rho>1$ is not an integer, it remains to bound the H\"older seminorm of order $\rho-\lfloor\rho\rfloor$ of each of the above terms with $|\iota|=\lfloor\rho\rfloor$. We use the fact that 
\begin{equation}
\label{Eq:SemiNormProd}
	[gh]_{C^{\rho-\lfloor\rho\rfloor}}\le[g]_{C^{\rho-\lfloor\rho\rfloor}}\|h\|_\infty+\|g\|_\infty[h]_{C^{\rho-\lfloor\rho\rfloor}},
	\qquad g,h\in C^{\rho-\lfloor\rho\rfloor}(\overline\Ocal),
\end{equation}
applied iteratively to the finitely many factors of each term, and that, since $\Ocal$ is bounded with smooth boundary, {$|u(x)-u(y)|\lesssim\|u\|_{C^1}|x-y|$} for all $u\in C^1(\overline\Ocal)$ and $x,y\in\overline\Ocal$. Hence, we obtain, for all $x,y\in\overline\Ocal$ and $1\le l\le\lfloor\rho\rfloor$,
$$
    |\Psi^{(l)}(F(x))-\Psi^{(l)}(F(y))|
    {\lesssim\min\big(1,\|F\|_{C^1}|x-y|\big)}
    \le {(1+\|F\|_{C^\rho})^{\rho-\lfloor\rho\rfloor}|x-y|^{\rho-\lfloor\rho\rfloor}},
$$
where the last upper bound follows from the elementary inequality $\min(a,bt)\le a^{1-\theta}(bt)^\theta$ for all $a,b,t\ge0$ and $\theta\in[0,1]$. Similarly, if $|\iota_i|<\lfloor\rho\rfloor$, then $D^{\iota_i}F\in C^1(\overline\Ocal)$ with $\|D^{\iota_i}F\|_{C^1}\le\|F\|_{C^\rho}$, so that 
$$
	|D^{\iota_i}F(x)-D^{\iota_i}F(y)|
	{\lesssim\min\big(\|F\|_{C^\rho},\|F\|_{C^\rho}|x-y|\big)}
	\le{\|F\|_{C^\rho}|x-y|^{\rho-\lfloor\rho\rfloor}}.
$$
If instead $|\iota_i|=\lfloor\rho\rfloor$, then $[D^{\iota_i}F]_{C^{\rho-\lfloor\rho\rfloor}}\le\|F\|_{C^\rho}$ by definition. Applying iteratively the product estimate \eqref{Eq:SemiNormProd} to the $l+1$ factors of each chain-rule term in \eqref{Eq:ChainRuleTerms}, and using the above bounds together with $\|\Psi^{(l)}(F)\|_\infty\lesssim1$ and $\|D^{\iota_i}F\|_\infty\le\|F\|_{C^\rho}$, we obtain
$$
\begin{aligned}
    \Big[\Psi^{(l)}(F)&\prod_{i=1}^lD^{\iota_i}F\Big]_{C^{\rho-\lfloor\rho\rfloor}}\\
    &\le[\Psi^{(l)}(F)]_{C^{\rho-\lfloor\rho\rfloor}}\prod_{i=1}^l\|D^{\iota_i}F\|_\infty
    +\|\Psi^{(l)}(F)\|_\infty\sum_{k=1}^l[D^{\iota_k}F]_{C^{\rho-\lfloor\rho\rfloor}}\prod_{i\neq k}\|D^{\iota_i}F\|_\infty\\
    &\lesssim(1+\|F\|_{C^\rho})^{\rho-\lfloor\rho\rfloor}\|F\|_{C^\rho}^l+\|F\|_{C^\rho}^l
    \lesssim(1+\|F\|_{C^\rho})^{l+\rho-\lfloor\rho\rfloor}
    \le(1+\|F\|_{C^\rho})^{\rho},
\end{aligned}
$$
since $l\le\lfloor\rho\rfloor$. Summing over the finitely many chain-rule terms \eqref{Eq:ChainRuleTerms} proves \eqref{Eq:CompNorm} for noninteger $\rho>1$.

We now prove \eqref{Eq:CompSobolev}. Squaring and integrating the first bound in \eqref{eq:help:LemB2:pointwise} gives $\|\Psi\circ F\|_2\lesssim1+\|F\|_2$. For $\zeta\in(0,1)$, inserting the second bound in \eqref{eq:help:LemB2:pointwise} into the seminorm in \eqref{Eq:SobNorm} further gives $[\Psi\circ F]_{H^\zeta}\le\|\Psi'\|_\infty[F]_{H^\zeta}$, whence $\|\Psi\circ F\|_{H^\zeta}\lesssim1+\|F\|_{H^\zeta}$. This proves \eqref{Eq:CompSobolev} for $\zeta\in[0,1)$.

Let now $\zeta\ge1$, and suppose first that $\zeta$ is an integer. For each chain rule term \eqref{Eq:ChainRuleTerms} with $1\le|\iota|\le\zeta$ and $1\le l\le |\iota|$, boundedness of the derivatives of $\Psi$, H\"older's inequality and the Gagliardo--Nirenberg inequalities \citep[Theorem~1(A)]{brezis2018gagliardo} give
$$
\begin{aligned}
    \left\|
        \Psi^{(l)}(F)\prod_{i=1}^lD^{\iota_i}F
    \right\|_2
    &\lesssim
    \prod_{i=1}^l
        \|D^{\iota_i}F\|_{2|\iota|/|\iota_i|}\\
    &\lesssim
    \prod_{i=1}^l
    \left[
        (1+\|F\|_\infty)^{1-|\iota_i|/|\iota|}
        \|F\|_{H^{|\iota|}}^{|\iota_i|/|\iota|}
    \right]\\
    &=
    (1+\|F\|_\infty)^{l-1}\|F\|_{H^{|\iota|}}
    \le
    (1+\|F\|_\infty)^{\zeta-1}\|F\|_{H^\zeta}.
\end{aligned}
$$
Combining this with the preceding $L^2$-bound and summing over the finitely many chain-rule terms gives $\|\Psi\circ F\|_{H^\zeta}^2 =\sum_{|\iota|\le\zeta}\|D^\iota(\Psi\circ F)\|_2^2 \lesssim 1+(1+\|F\|_\infty)^{2(\zeta-1)} \|F\|_{H^\zeta}^2$, proving \eqref{Eq:CompSobolev} for $\zeta\in\N$.

Finally, if $\zeta>1$ is noninteger, it remains to bound the Sobolev seminorm of order $\zeta-\lfloor\zeta\rfloor$ of each of the above terms with $|\iota|=\lfloor\zeta\rfloor$. By the fractional product and interpolation estimates of
\citet[Lemma~4.1 and Corollary~3.2(b)]{brezis2001gagliardo},
applied on $\Ocal$ using the extension operator from
\citet[Proposition~2.3]{brezis2018gagliardo}, and the boundedness of $\Psi^{(l)}$,
$$
\begin{aligned}
    &\left[
        \Psi^{(l)}(F)\prod_{i=1}^lD^{\iota_i}F
    \right]_{H^{\zeta-\lfloor\zeta\rfloor}}\\
    &\quad\lesssim
    \left\|\prod_{i=1}^lD^{\iota_i}F\right\|_{H^{\zeta-\lfloor\zeta\rfloor}}
    +
    \left(1+\|\nabla(\Psi^{(l)}(F))\|_{2\zeta}\right)^{\zeta - \lfloor\zeta\rfloor}
    \left\|\prod_{i=1}^lD^{\iota_i}F\right\|_{2\zeta/\lfloor\zeta\rfloor}\\
    &\quad\lesssim
    (1+\|F\|_\infty)^{l-1}\|F\|_{H^\zeta}
    +
    \left(1+\|\nabla(\Psi^{(l)}(F))\|_{2\zeta}\right)^{\zeta - \lfloor\zeta\rfloor}
    (1+\|F\|_\infty)^{l-\lfloor\zeta\rfloor/\zeta}
    \|F\|_{H^\zeta}^{\lfloor\zeta\rfloor/\zeta},
\end{aligned}
$$
where, for the second inequality, both product norms are bounded via H\"older's inequality and the Gagliardo--Nirenberg inequalities as in the integer case, for $l\ge2$ applying once more the product estimate to $\prod_{i=1}^lD^{\iota_i}F$.

By the chain rule, boundedness of $\Psi^{(l+1)}$ and Theorem 1(A) of \citet{brezis2018gagliardo},
$$
    \|\nabla(\Psi^{(l)}(F))\|_{2\zeta}
    \lesssim
    \|\nabla F\|_{2\zeta}
    \lesssim
    (1+\|F\|_\infty)^{1-1/\zeta}
    \|F\|_{H^\zeta}^{1/\zeta}.
$$
Substituting this into the preceding bound and recalling that $l\le \lfloor\zeta\rfloor$ yields
$$
\begin{aligned}
    \left[
        \Psi^{(l)}(F)\prod_{i=1}^lD^{\iota_i}F
    \right]_{H^{\zeta-\lfloor\zeta\rfloor}}
    &\lesssim
    (1+\|F\|_\infty)^{\zeta-1}\|F\|_{H^\zeta}
    +
    \left[
        (1+\|F\|_\infty)^{\zeta-1}\|F\|_{H^\zeta}
    \right]^{\lfloor\zeta\rfloor/\zeta}\\
    &\lesssim
    1+(1+\|F\|_\infty)^{\zeta-1}\|F\|_{H^\zeta}.
\end{aligned}
$$
Summing over the finitely many chain-rule terms and combining with the bounds for derivatives up to order $\lfloor \zeta \rfloor$ proves \eqref{Eq:CompSobolev}.

\end{proof}

As an immediate corollary of Lemma \ref{Lem:Composition} we show that any ground truth $f_0$ satisfying the assumptions of Theorem \ref{Thm:EBGauss} can be expressed as the composition $f_0=\Psi\circ F_0$, for a compactly supported latent function $F_0$ with the same Sobolev regularity as $f_0$.

\begin{corollary}
\label{Cor:TruthLink}
Let $\Psi:\R\to(f_{\textnormal{min}},\infty)$ be a fixed smooth bijective function with $\Psi(0)=1$, $\Psi'>0$ and uniformly bounded derivatives of every positive order, let $K\subset\Ocal$ be compact, and let $\beta>d/2$. Then, $f_0\in H^\beta(\Ocal)$ satisfies $\min_{x\in\overline\Ocal}f_0(x)>f_{\textnormal{min}}$ and $f_0=1$ on $\Ocal\setminus K$ if and only if $f_0=\Psi\circ F_0$ for some $F_0\in H^\beta(\Ocal)$ with $\operatorname{supp}F_0\subseteq K$. In this case, $F_0=\Psi^{-1}\circ f_0$, and $\|F_0\|_{H^\beta}$ is bounded by a constant depending only on $\|f_0\|_{H^\beta}$, $\min_{x\in\overline\Ocal}f_0(x)$, $\beta$, $\Ocal$ and $\Psi$.
\end{corollary}

\begin{proof}
Suppose first that $f_0=\Psi\circ F_0$ for some $F_0\in H^\beta(\Ocal)$ with $\operatorname{supp}F_0\subseteq K$. Then $F_0$ is continuous by the Sobolev embedding, so that $f_0$ is continuous on $\overline\Ocal$ with values in $(f_{\textnormal{min}},\infty)$, whence $\min_{x\in\overline\Ocal}f_0(x)>f_{\textnormal{min}}$. Furthermore, $f_0=\Psi(0)=1$ on $\Ocal\setminus K$, and $f_0\in H^\beta(\Ocal)$ by Lemma \ref{Lem:Composition}.

Conversely, let $f_0$ be as in the statement, and let $[a,b]\subset(f_{\textnormal{min}},\infty)$ be a compact interval containing the range of $f_0$ and the value $1$. Since $\Psi$ is a smooth bijection onto $(f_{\textnormal{min}},\infty)$ with $\Psi'>0$, its inverse $\Psi^{-1}$ is smooth on $(f_{\textnormal{min}},\infty)$. Let $\Phi:=\chi\,\Psi^{-1}(1+\cdot):\R\to\R$ for a smooth cut-off function $\chi$ with compact support in $(f_{\textnormal{min}}-1,\infty)$ and equal to one on $[a-1,b-1]$. Then $\Phi$ is smooth and has uniformly bounded derivatives of every positive order, and we have $F_0:=\Psi^{-1}\circ f_0=\Phi\circ(f_0-1)$. Lemma \ref{Lem:Composition}, applied to $\Phi$ and $f_0-1$, then gives $F_0\in H^\beta(\Ocal)$ with the claimed norm bound, upon noting that $a$ and $b$ can be chosen depending only on $\min_{x\in\overline\Ocal}f_0(x)$ and $\|f_0\|_\infty\lesssim\|f_0\|_{H^\beta}$. Lastly, $F_0=\Psi^{-1}(1)=0$ on $\Ocal\setminus K$.
\end{proof}

The next lemma bounds the difference $\Psi\circ F-\Psi\circ H$ of two compositions in terms of $F-H$, in $L^2(\Ocal)$, in $H^\kappa(\Ocal)$ and in the dual Sobolev norm $\|\cdot\|_{(H^\kappa)^*}$ appearing in the forward estimate \eqref{Eq:FwdEstim}. The dual-norm bound extends Lemma 29 of \citet{nickl2020convergence}, where it was derived for $\kappa\in\{1,2\}$, to arbitrary $\kappa\ge0$.

\begin{lemma}
\label{Lem:CompLip}
Let $\Psi:\R\to\R$ be smooth with uniformly bounded derivatives of every positive order. Then, for all bounded measurable $F,H:\Ocal\to\R$,
\begin{equation}
\label{Eq:CompLipL2}
    \|\Psi\circ F-\Psi\circ H\|_2\le\|\Psi'\|_\infty\|F-H\|_2.
\end{equation}
Moreover, let $\kappa\ge0$, $\gamma>\kappa$ and $R>0$. Then there exists ${B_\Psi}>0$, depending only on $\kappa,\gamma,R,\Ocal,\Psi$, such that for all $F,H\in C^\gamma(\overline\Ocal)$ with $\|F\|_{C^\gamma},\|H\|_{C^\gamma}\le R$,
\begin{equation}
\label{Eq:CompLipSob}
    \|\Psi\circ F-\Psi\circ H\|_{H^\kappa}
    \le {B_\Psi}\|F-H\|_{H^\kappa}
\end{equation}
and
\begin{equation}
\label{Eq:CompLipDual}
    \|\Psi\circ F-\Psi\circ H\|_{(H^\kappa)^*}
    \le {B_\Psi}\|F-H\|_{(H^\kappa)^*}.
\end{equation}
\end{lemma}

\begin{proof}
The bound \eqref{Eq:CompLipL2} follows from the mean value theorem applied pointwise. For \eqref{Eq:CompLipSob} and \eqref{Eq:CompLipDual}, the fundamental theorem of calculus gives $\Psi\circ F(x)-\Psi\circ H(x)=A(x)(F(x)-H(x))$, $x\in\overline\Ocal$, where
$$
    A(x):=\int_0^1\Psi'\big(H_t(x)\big)\,dt,
    \qquad H_t(x):=H(x)+t(F(x)-H(x)),
    \qquad x\in\overline\Ocal.
$$
For every $t\in[0,1]$, $\|H_t\|_{C^\gamma}\le R$.
\begingroup Since $\Psi'$ is smooth with uniformly bounded derivatives of every positive order, Lemma \ref{Lem:Composition} applied to $\Psi'$ gives $\|\Psi'\circ H_t\|_{C^\gamma}\lesssim(1+R)^{\max(1,\gamma)}$. Differentiating under the integral sign, we deduce $\|A\|_{C^\gamma}\le\sup_{t\in[0,1]}\|\Psi'\circ H_t\|_{C^\gamma}\lesssim(1+R)^{\max(1,\gamma)}$. Now fix a noninteger $\gamma'\in(\kappa,\gamma]$. Then multiplication by $A$ is bounded on $H^\kappa(\Ocal)$, with $\|A\varphi\|_{H^\kappa}\lesssim\|A\|_{C^{\gamma'}}\|\varphi\|_{H^\kappa}\lesssim\|A\|_{C^\gamma}\|\varphi\|_{H^\kappa}$, cf.~\citet[Section~5.1]{nickl2020convergence}. Taking $\varphi=F-H$, which belongs to $H^\kappa(\Ocal)$ since $F,H\in C^\gamma(\overline\Ocal)$ and $\gamma>\kappa$, proves \eqref{Eq:CompLipSob}. Moreover, for all $\varphi\in H^\kappa(\Ocal)$ with $\|\varphi\|_{H^\kappa}\le1$,
\begin{align*}
    |\langle\Psi\circ F-\Psi\circ H,\varphi\rangle_2|
    &=|\langle F-H,A\varphi\rangle_2|\\
    &\le\|F-H\|_{(H^\kappa)^*}\|A\varphi\|_{H^\kappa}
    \lesssim(1+R)^{\max(1,\gamma)}\|F-H\|_{(H^\kappa)^*},
\end{align*}
and taking the supremum over $\varphi$ proves \eqref{Eq:CompLipDual}. In both cases, $B_\Psi$ is a constant multiple of $(1+R)^{\max(1,\gamma)}$.
\endgroup
\end{proof}

Lastly, for strictly increasing $\Psi$, we provide a converse to \eqref{Eq:CompLipL2}, controlling $\|F-H\|_2$ by $\|\Psi\circ F-\Psi\circ H\|_2$ for fixed and bounded $H$, up to a factor that grows linearly in $\|F\|_\infty$.

\begin{lemma}
\label{Lem:InverseLink}
Let $\Psi:\R\to\R$ be continuously differentiable with $\Psi'>0$, let $R>0$ and set
$$
    {C_\Psi}:=\frac{1+R}{\min_{|t|\le R+1}\Psi'(t)}.
$$
Then, for all bounded measurable $F,H:\Ocal\to\R$ with $\|H\|_\infty\le R$,
\begin{equation}
\label{Eq:InvLink}
    \|F-H\|_2
    \le {C_\Psi}\big(1+\|F\|_\infty\big)
    \|\Psi\circ F-\Psi\circ H\|_2.
\end{equation}
\end{lemma}

\begin{proof}
Let $c:=\min_{|t|\le R+1}\Psi'(t)$, which is positive since $\Psi'>0$ is continuous. We show that for all $s\in\R$ and $|t|\le R$,
\begin{equation}
\label{Eq:PointwiseLink}
    |s-t|\le {C_\Psi}(1+|s|)|\Psi(s)-\Psi(t)|,
\end{equation}
from which \eqref{Eq:InvLink} follows by taking $s=F(x)$, $t=H(x)$, squaring and integrating over $x\in\Ocal$. If $|s-t|\le1$, the mean value theorem gives $|\Psi(s)-\Psi(t)|\ge c|s-t|$, which implies \eqref{Eq:PointwiseLink}. If $s>t+1$, then by monotonicity and the mean value theorem $\Psi(s)-\Psi(t)\ge\Psi(t+1)-\Psi(t)\ge c$, and similarly $\Psi(t)-\Psi(s)\ge c$ if $s<t-1$. Since $|s-t|\le|s|+R\le(1+R)(1+|s|)$, in both cases $|s-t|\le(1+R)(1+|s|)\,c^{-1}|\Psi(s)-\Psi(t)|$, which proves \eqref{Eq:PointwiseLink}.
\end{proof}

%
%
%

\section{Auxiliary results for truncated Gaussian series priors}\label{sec:GP:background}

We collect auxiliary results for the truncated Gaussian series priors $(\Pi_J)_{J\in\N}$ from Section \ref{Subsec:BayesAppr}, used in the proofs of the main results.

%
%
%

\subsection{Approximation properties and small ball lower bound}

In this section we derive lower bounds for the decentred prior small ball probabilities $\Pi_J(f:\delta_G(f,f_0)\le\varepsilon)$ in $L^2$-forward loss, for fixed $J\in\N$, which enter the definition of the implicit rates \eqref{Eq:ImplRate}. As a first step, we construct approximations of the latent function $F_0=\Psi^{-1}\circ f_0$ in the finite-dimensional support $V_J$ of $\Pi_{F,J}$, with quantitative approximation error bounds in the full dual norm $\|\cdot\|_{(H^\kappa)^*}$ appearing in the forward estimate \eqref{Eq:FwdEstim}. In contrast to Section 2.2.3 of \citet{giordano2020consistency}, where the prior was built on a basis adapted to the support of $F_0$, the spaces $V_J$ only impose standard zero Dirichlet boundary conditions. This makes the direct spectral truncation of $F_0$ insufficient for our purposes, since its approximation error is generally of the right order only in the weaker spectral dual norm $\|\cdot\|_{\widetilde H^{-\kappa}}$. We therefore first obtain smoothed versions of $F_0$ via the heat semigroup
\begin{equation*}
    H_t u
    :=\sum_{j=1}^\infty e^{-t\lambda_j}\langle u,e_j\rangle_2e_j,
    \qquad u\in L^2(\Ocal),\qquad t>0,
\end{equation*}
where $(\lambda_j,e_j)_{j\in\N}$ are the Dirichlet-Laplacian eigenpairs from Appendix \ref{Subsec:SpectralSobolev}. Since such smoothed versions are exponentially small away from the support of $F_0$, cf.~\eqref{Eq:HeatLocalisationError} below, the error of their spectral truncations as approximations of $F_0$ can be localised in the interior of $\Ocal$, where the two dual norms are comparable. This construction addresses a difficulty, concerning the approximation theory for the Dirichlet Laplacian eigenbasis, pointed out in \citet[Section~2.2.3]{nickl2024polynomial}.

\begin{lemma}
\label{Lem:FullDualApproximation}
Let $\beta>0$, $\kappa\ge0$, and let $F_0\in H^\beta(\Ocal)$ have support contained in a fixed compact set $K\subset\Ocal$. Set
\begin{equation}
\label{Eq:QuantitiesForApprox}
    m:=\lfloor (\beta+\kappa)/2\rfloor+1,
    \qquad {T}:=2+(\beta+\kappa)/d,
    \qquad t_J:=\frac{{T}\log J}{\lambda_J},
    \qquad J\ge2,
\end{equation}
and define the approximations
$$
	v_J:=P_J\left[\bigl[I-(I-H_{t_J})^m\bigr]F_0\right]
	=
	\sum_{j=1}^J
        \left[1-\left(1-e^{-t_J\lambda_j}\right)^m\right]
        \langle F_0,e_j\rangle_2e_j
	 \in V_J,
    	\qquad J\ge2.
$$

Then there exists $C_{\textnormal{approx}}>0$, depending only on $\beta,\kappa,\Ocal,d,K$, such that, for every $J\ge2$,
\begin{equation}
\label{Eq:FullDualApproximation}
    \|F_0-v_J\|_{(H^\kappa)^*}
    \le
    C_{\textnormal{approx}}\|F_0\|_{H^\beta}
    (\log J)^{(\beta+\kappa)/2}
    J^{-(\beta+\kappa)/d}.
\end{equation}
Moreover,
\begin{equation}
\label{Eq:ApproximationSobolevBound}
    \|v_J\|_{\widetilde H^\beta}
    \le\|F_0\|_{\widetilde H^\beta}
    \lesssim\|F_0\|_{H^\beta},
\end{equation}
and, for every $b\in[0,\beta)$, $v_J\to F_0$ in $\widetilde H^b(\Ocal)$ (and hence also in $H^b(\Ocal)$) as $J\to\infty$.\end{lemma}

\begin{proof}
Since $F_0$ is supported in $K$, Remark \ref{Rem:CompSupp} implies that $F_0\in\widetilde H^\beta(\Ocal)$ and $\|F_0\|_{\widetilde H^\beta}\lesssim\|F_0\|_{H^\beta}$. Write $F_{0,j}:=\langle F_0,e_j\rangle_2$ and, for $t>0$,  $v_J = P_J w_{t_J}$, where
$$
    w_t:=[I-(I-H_t)^m]F_0
    =\sum_{j=1}^\infty
        \left[1-(1-e^{-t\lambda_j})^m\right]F_{0,j}e_j.
$$

We start by bounding the norm of the smoothing error $F_0-w_t$. Since $2m>\beta+\kappa$ and $1-e^{-x}\le\min(x,1)$ for all $x\ge0$, we have $(1-e^{-t\lambda_j})^{2m}\le(t\lambda_j)^{\beta+\kappa}$ for all $j\in\N$. Consequently,
\begin{equation}
\label{Eq:HeatSpectralError}
\begin{split}
    \|F_0-w_t\|_{\widetilde H^{-\kappa}}^2
    &=\sum_{j=1}^\infty
        \lambda_j^{-\kappa}(1-e^{-t\lambda_j})^{2m}
        |F_{0,j}|^2
    \le t^{\beta+\kappa}
        \sum_{j=1}^\infty\lambda_j^\beta|F_{0,j}|^2
    =t^{\beta+\kappa}\|F_0\|_{\widetilde H^\beta}^2.
\end{split}
\end{equation}

We lift this estimate to the full dual Sobolev norm $\|\cdot\|_{(H^\kappa)^*}$. Fix $\chi\in C_c^\infty(\Ocal)$, with $0\le\chi\le1$, equal to one on a neighbourhood of $K$. Multiplication by $\chi$ is bounded on $H^\kappa(\Ocal)$, cf.~\citet[Section~5.1, equation~(5.2)]{nickl2020convergence}. Then, for any fixed test function $\varphi\in H^\kappa(\Ocal)$, since $\chi\varphi$ is supported in the fixed compact set $\operatorname{supp}\chi\subset\Ocal$, Remark \ref{Rem:CompSupp}, applied with the compact set $\operatorname{supp}\chi$, gives
\begin{equation}
\label{Eq:LocalisedTestBound}
    \|\chi\varphi\|_{\widetilde H^\kappa}
    \lesssim\|\chi\varphi\|_{H^\kappa}
    \lesssim\|\varphi\|_{H^\kappa}.
\end{equation}
We also need to control $w_t$ outside the region where $\chi=1$. By the positivity of the integral kernel of $H_t$, we have $|H_tF_0|\le H_t|F_0|$. Comparing the latter with the solution of the free heat equation on $\R^d$ with initial condition equal to the zero extension of $|F_0|$, cf.~\citet[Section~2.1]{davies1989heat}, then gives
$$
    |H_tF_0(x)|
    \le(4\pi t)^{-d/2}
       \int_K e^{-|x-y|^2/(4t)}|F_0(y)|\,dy,
    \qquad x\in\Ocal,\qquad t>0.
$$

The distance $\upsilon$ between $K$ and the set where $1-\chi$ is nonzero is strictly positive. The preceding Gaussian bound therefore implies for each $\ell=1,\dots,m$,
$$
	|(1-\chi(x))H_{\ell t}F_0(x)|
	\lesssim t^{-d/2}e^{-\upsilon^2/(4mt)}
	\|F_0\|_1,
$$
whence, using the fact that $\|F_0\|_1\lesssim\|F_0\|_2$,
$$
    \|(1-\chi)H_{\ell t}F_0\|_2
    \lesssim e^{-c/t}\|F_0\|_2,
    \qquad t\in(0,1],
$$
where $c:=\upsilon^2/(8m)$. By the semigroup property and the binomial formula,
$$
    w_t=\sum_{\ell=1}^m(-1)^{\ell+1}
        \binom{m}{\ell}H_{\ell t}F_0.
$$
Hence, by the triangle inequality,
\begin{equation}
	\label{Eq:HeatLocalisationError}
	\|(1-\chi)w_t\|_2
	\le
	\sum_{\ell=1}^m\binom m\ell
	\|(1-\chi)H_{\ell t}F_0\|_2
	\lesssim (2^m-1)e^{-c/t}\|F_0\|_2
	\lesssim e^{-c/t}\|F_0\|_2.
\end{equation}

Now for any $\varphi\in H^\kappa(\Ocal)$, the identity $(1-\chi)F_0=0$ gives
\begin{align*}
    \langle F_0-P_Jw_t,\varphi\rangle_2
    =\langle F_0-w_t,\chi\varphi\rangle_2
    -\langle(1-\chi)w_t,\varphi\rangle_2
     +\langle w_t-P_Jw_t,\varphi\rangle_2.
\end{align*}
Then, taking the supremum over $\varphi\in H^\kappa(\Ocal)$ such that $\|\varphi\|_{H^\kappa} \le 1$, and applying \eqref{Eq:LocalisedTestBound} to the first term and the Cauchy--Schwarz inequality to the other two, yields, for all     $t\in(0,1]$,
\begin{align*}
    \|F_0-P_Jw_t\|_{(H^\kappa)^*}
    &\lesssim
    \|F_0-w_t\|_{\widetilde H^{-\kappa}}
    +\|(1-\chi)w_t\|_2
    +\|w_t-P_Jw_t\|_2\\
    &\lesssim 
    t^{(\beta+\kappa)/2}\|F_0\|_{\widetilde H^\beta} + e^{-c/t}\|F_0\|_2 + \|w_t-P_Jw_t\|_2,
\end{align*}
the latter inequality following from \eqref{Eq:HeatSpectralError} and \eqref{Eq:HeatLocalisationError}. Using that $0\le1-(1-e^{-x})^m\le m e^{-x}$ for all $x\ge0$, the last term satisfies
$$
\begin{aligned}
	\|w_t-P_Jw_t\|_2^2
	\le m^2\sum_{j=J+1}^\infty e^{-2t\lambda_j}|F_{0,j}|^2
	\le m^2e^{-2t\lambda_{J+1}}
       \sum_{j=J+1}^\infty|F_{0,j}|^2
	\le m^2e^{-2t\lambda_{J+1}}\|F_0\|_2^2,
\end{aligned}
$$
whence it follows that, for all $t\in (0,1]$,
$$
    \|F_0-P_Jw_t\|_{(H^\kappa)^*}
    \lesssim
    \left(t^{(\beta+\kappa)/2}
          +e^{-c/t}+e^{-t\lambda_{J+1}}\right)
          \|F_0\|_{\widetilde H^\beta}.
$$

Set $t=t_J$, defined as in \eqref{Eq:QuantitiesForApprox}. By Weyl's asymptotics \eqref{Eq:Weyl}, $t_J\to0$ and
$$
    t_J^{(\beta+\kappa)/2}
    \lesssim(\log J)^{(\beta+\kappa)/2}J^{-(\beta+\kappa)/d},
    \qquad
    e^{-t_J\lambda_{J+1}}\le J^{-{T}}.
$$
Also, $e^{-c/t_J}$ is smaller than every fixed negative power of $J$. Since ${T}>(\beta+\kappa)/d$, all three terms are bounded by the approximation rate in \eqref{Eq:FullDualApproximation} for sufficiently large $J$, proving \eqref{Eq:FullDualApproximation}.

Finally, since $0\le 1-\left(1-e^{-t_J\lambda_j}\right)^m\le 1$ for all $j\in\N$, we have that
$$
	\|v_J\|_{\widetilde H^\beta}^2
	=\sum_{j=1}^J\lambda_j^\beta \left[1-\left(1-e^{-t_J\lambda_j}\right)^m\right]^2 |F_{0,j}|^2
	\le\sum_{j =1}^\infty\lambda_j^\beta|F_{0,j}|^2
	=\|F_0\|_{\widetilde H^\beta}^2,
$$
which proves \eqref{Eq:ApproximationSobolevBound} since $\|F_0\|_{\widetilde H^\beta}\lesssim\|F_0\|_{H^\beta}$ by Remark \ref{Rem:CompSupp}. Furthermore, for all $b\in[0,\beta)$,
$$
	\|v_J-F_0\|_{\widetilde H^b}^2
	=\sum_{j=1}^J\lambda_j^b \left(1-e^{-t_J\lambda_j}\right)^{2m} |F_{0,j}|^2
	+\sum_{j=J+1}^\infty\lambda_j^b  |F_{0,j}|^2,
$$
where, for each fixed $j\in\N$, $(1-e^{-t_J\lambda_j})^m\to 0$ as $J\to\infty$. Since $\lambda_j^b \left(1-e^{-t_J\lambda_j}\right)^{2m} |F_{0,j}|^2\le \lambda_j^b |F_{0,j}|^2$ for each $j\in\N$ and $\sum_{j\ge1} \lambda_j^b |F_{0,j}|^2 = \|F_0\|^2_{\widetilde H^b}\lesssim \|F_0\|^2_{\widetilde H^\beta} <\infty$, the {discrete version of the} dominated convergence theorem implies that $\|v_J-F_0\|_{\widetilde H^b}^2\to 0$ as $J\to\infty$, concluding the proof.
\end{proof}

Using the approximations from Lemma \ref{Lem:FullDualApproximation}, we next derive a small ball probability lower bound in the $L^2$-forward loss. Since the general theory of Appendix \ref{Sec:GenEBHB} requires control of the implicit rates \eqref{Eq:ImplRate} simultaneously over a growing range of truncation levels, we carefully keep track of the dependence of the bound on both $J$ and $n$, with constants independent of them.

\begin{lemma}
\label{Lem:ForwardSmallBall}
Let $G$ satisfy \eqref{Eq:FwdEstim} for some $\kappa,\rho,\tau\ge0$ and ${B_G}>0$, and let $(\Pi_J)_{J\in\N}$ be the truncated Gaussian series priors from Section \ref{Subsec:BayesAppr}, with $\alpha\ge0$. Let $f_0\in H^\beta(\Ocal)$ satisfy $\min_{x\in\overline\Ocal}f_0(x)>f_{\textnormal{min}}$ and $f_0=1$ on $\Ocal\setminus K$, for some fixed compact set $K\subset\Ocal$, where $\beta\ge\alpha-d/2$ and $\beta>\max\{\eta,\rho,\kappa\}+d/2$. For $n\ge3$ and $J\ge2$, define
\begin{equation}
\label{Eq:ConditionalConcentrationRate}
    \bar\varepsilon_{J,n}^2
    :=
    (\log J)^{\beta+\kappa}J^{-2(\beta+\kappa)/d}
    +\frac{J\log(nJ)}{n}.
\end{equation}
Then there exists ${C_\Pi}>0$, depending only on $\alpha$, $\beta$, $\|f_0\|_{H^\beta}$, $\min_{x\in\overline\Ocal}f_0(x)$, $K$, $\Ocal$, $d$, $\eta$, $\kappa$, $\rho$, $\tau$, ${B_G}$ and $\Psi$, such that for all $n\ge3$, $J\ge2$,
\begin{equation}
\label{Eq:ConditionalRateSmallBall}
    \Pi_J\left(
        f:\delta_G(f,f_0)\le {C_\Pi}\bar\varepsilon_{J,n}
    \right)
    \ge e^{-{C_\Pi} n\bar\varepsilon_{J,n}^2}.
\end{equation}
\end{lemma}

\begin{proof}
By Corollary \ref{Cor:TruthLink}, $f_0=\Psi\circ F_0$ with $F_0:=\Psi^{-1}\circ f_0\in H^\beta(\Ocal)$ supported in $K$, and $\|F_0\|_{H^\beta}$ bounded by a constant depending only on $\|f_0\|_{H^\beta}$, $\min_{x\in\overline\Ocal}f_0(x)$, $\beta$, $\Ocal$ and $\Psi$. Let $v_J\in V_J$ be the approximation of $F_0$ from Lemma \ref{Lem:FullDualApproximation}. We first prove the corresponding approximation error bound under the link $\Psi$. Choose $\gamma\in({\max(\rho,\kappa)},\beta-d/2)$. By \eqref{Eq:ApproximationSobolevBound}, the approximations $v_J$ are uniformly bounded in $H^\beta(\Ocal)$, so that, by the Sobolev embedding, $\max(\|v_J\|_{C^\gamma},\|F_0\|_{C^\gamma})\lesssim1$. Hence, Lemma \ref{Lem:Composition} gives $\max(\|\Psi\circ v_J\|_{C^\rho},\|f_0\|_{C^\rho})\lesssim1$, and Lemma \ref{Lem:CompLip} yields
$$
    \|\Psi\circ v_J-f_0\|_{(H^\kappa)^*}
    \lesssim\|v_J-F_0\|_{(H^\kappa)^*}.
$$
Combining this with the forward estimate \eqref{Eq:FwdEstim} and the approximation error bound from Lemma \ref{Lem:FullDualApproximation} then implies
$$
    \delta_G(\Psi\circ v_J,f_0)
    \lesssim
    (\log J)^{(\beta+\kappa)/2}J^{-(\beta+\kappa)/d}.
$$

Now fix $b\in(\max\{\eta,\rho,\kappa\}+d/2,\beta)$. By \eqref{Eq:ApproximationSobolevBound} and the Sobolev embedding, every $F\in V_J$ with $\|F-v_J\|_{\widetilde H^b}\le1$ satisfies $\|F\|_{C^\rho}\lesssim1$, whence $\|\Psi\circ F\|_{C^\rho}\lesssim1$ by Lemma \ref{Lem:Composition}. Thus, by \eqref{Eq:FwdEstim}, the continuous embeddings $\widetilde H^b(\Ocal)\hookrightarrow L^2(\Ocal)\hookrightarrow (H^\kappa(\Ocal))^*$ and \eqref{Eq:CompLipL2}, for all such $F$,
$$
    \delta_G(\Psi\circ F,\Psi\circ v_J)
    \lesssim\|\Psi\circ F-\Psi\circ v_J\|_{(H^\kappa)^*}
    \lesssim\|F-v_J\|_2
    \lesssim\|F-v_J\|_{\widetilde H^b}.
$$
Then, since $(\log J)^{(\beta+\kappa)/2}J^{-(\beta+\kappa)/d}\le\bar\varepsilon_{J,n}$, the triangle inequality implies that for some fixed sufficiently large $c_1>0$ and for $F_J\sim \Pi_{F,J}$ as in \eqref{Eq:FJ},
\begin{equation}
\label{Eq:SmallBallReduction}
    \Pi_J\left(
        f:\delta_G(f,f_0)\le c_1\bar\varepsilon_{J,n}
    \right)
    \ge
    \Pr\left(
        \|F_J-v_J\|_{\widetilde H^b}
        \le{\min(1,\bar\varepsilon_{J,n})}
    \right).
\end{equation}

We proceed by lower bounding the latter probability. Write $z_{J,j}:=\lambda_j^{\alpha/2}\langle v_J,e_j\rangle_2$, $j=1,\dots,J$. Then, by Weyl's asymptotics \eqref{Eq:Weyl},
$$
    \|F_J-v_J\|_{\widetilde H^b}^2
    =\sum_{j=1}^J\lambda_j^{b-\alpha}(Z_j-z_{J,j})^2
    \lesssim
    J^{2(b-\alpha)_+/d}\sum_{j=1}^J(Z_j-z_{J,j})^2.
$$
Thus, letting, for a sufficiently small fixed $c_2>0$, $h_{J,n}:= c_2{\min(1,\bar\varepsilon_{J,n})}J^{-1/2-(b-\alpha)_+/d}\le1$, we have by independence
$$
    \Pr\left(\|F_J-v_J\|_{\widetilde H^b}\le{\min(1,\bar\varepsilon_{J,n})}\right)
    \ge\prod_{j=1}^J
        \Pr\left(|Z_j-z_{J,j}|\le h_{J,n}\right).
$$
For $Z\sim N(0,1)$, it holds for every $z\in\R$ and $0<h\le1$ that
$$
    \Pr(|Z-z|\le h)
    \ge\frac{2h}{\sqrt{2\pi}}e^{-z^2-1},
$$
since $(z+u)^2/2\le z^2+1$ for $|u|\le h\le1$. By \eqref{Eq:ConditionalConcentrationRate}, $\bar\varepsilon_{J,n}\ge n^{-1/2}$, so that
$$
    \log\frac{1}{h_{J,n}}
    \le \log\frac{1}{c_2}
        +\frac12\log n
        +\left(\frac12+\frac{(b-\alpha)_+}{d}\right)\log J
    \lesssim\log(nJ).
$$
A combination of the last three displays therefore gives, for some $c_3>0$,
$$
    \Pr\left(
        \|F_J-v_J\|_{\widetilde H^b}
        \le{\min(1,\bar\varepsilon_{J,n})}
    \right)
    \ge
    \exp\left\{
        -c_3 J\log(nJ)
        -\sum_{j=1}^J z_{J,j}^2
    \right\}.
$$
By \eqref{Eq:ApproximationSobolevBound} and the properties of the spectral Sobolev norms,
$$
    \sum_{j=1}^J z_{J,j}^2
    =\|v_J\|_{\widetilde H^\alpha}^2
    \lesssim
    J^{2(\alpha-\beta)_+/d}\|F_0\|_{H^\beta}^2
    \lesssim J,
$$
where the last inequality uses $\beta\ge\alpha-d/2$. Combining these bounds with \eqref{Eq:SmallBallReduction} and the fact that $J\log(nJ)\le n\bar\varepsilon_{J,n}^2$ proves \eqref{Eq:ConditionalRateSmallBall}, after choosing the constant ${C_\Pi}$ in the statement sufficiently large.
\end{proof}

%
%
%

\subsection{Construction of the sieves}
\label{Subsec:SpectralSieves}

We construct sieves for the truncated Gaussian series priors $(\Pi_J)_{J\in\N}$ from Section \ref{Subsec:BayesAppr}, namely subsets of the parameter space $\Fcal$ containing the bulk of the prior mass, and bound their metric entropy with respect to the $L^2$-forward loss, keeping careful track of the truncation level $J$ and the sieve radius. This is required to verify the sieve and testing conditions of Appendix \ref{Sec:GenEBHB} uniformly in $1\le J\le\lfloor n^\nu\rfloor$.

\begin{lemma}
\label{Lem:SpectralSieve}
Let $(\Pi_J)_{J\in\N}$ be the truncated Gaussian series priors from Section \ref{Subsec:BayesAppr}, with $\alpha\ge0$.
For $J\in\N$ and $R>0$, define
$$
    \Bcal_{J,R}
    :=
    \left\{
        F\in V_J:\|F\|_{\widetilde H^\alpha}\le R
    \right\},
    \qquad
    \Fcal_{J,R}
    :=
    \left\{
        f=\Psi\circ F:F\in\Bcal_{J,R}
    \right\}.
$$
Then
\begin{equation}
\label{Eq:ConditionalSieveComplement}
    \Pi_J(\Fcal_{J,R}^c)
    \le
    \exp\left\{\frac{J}{2}\log 2-\frac{R^2}{4}\right\}.
\end{equation}

Moreover, if $G$ satisfies \eqref{Eq:FwdEstim}
for some real numbers $\kappa,\rho,\tau\ge0$ and ${B_G}>0$,
then there exist constants ${C_{\textnormal{sieve}}}>0$ and ${a_{\textnormal{sieve}}},{b_{\textnormal{sieve}}}\ge0$, depending
only on $\alpha,\Ocal,d,\kappa,\rho,\tau,{B_G},\Psi$, such that,
for every $J\in\N$, $R>0$ and $\varepsilon>0$,
\begin{equation}
\label{Eq:SpectralSieveEntropy}
    \log N\left(
        \varepsilon;\Fcal_{J,R},\delta_G
    \right)
    \le
    J\log\left(
        1+
        \frac{{C_{\textnormal{sieve}}}R(1+J^{{a_{\textnormal{sieve}}}}R)^{{b_{\textnormal{sieve}}}}}{\varepsilon}
    \right).
\end{equation}
\end{lemma}

\begin{proof}
We first prove the upper bound on the prior probability of the sieve complement. By \eqref{Eq:FJ}, for $F_J\sim \Pi_{F,J}$, $ \|F_J\|_{\widetilde H^\alpha}^2 = \sum_{j=1}^J \lambda_j^\alpha \left(\lambda_j^{-\alpha/2}Z_j\right)^2 = \sum_{j=1}^J Z_j^2$ with $Z_j\iid N(0,1)$. Since $F_J\in V_J$, we have
$$
    \Pi_J(\Fcal_{J,R}^c)
    \le
    \Pr\left(\sum_{j=1}^J Z_j^2>R^2\right).
$$
Markov's inequality and independence then yield \eqref{Eq:ConditionalSieveComplement}, since
$$
    \Pr\left(\sum_{j=1}^J Z_j^2>R^2\right)
    \le
    e^{-R^2/4}\prod_{j=1}^J E[e^{Z_j^2/4}]
    =
    \exp\left\{\frac{J}{2}\log 2-\frac{R^2}{4}\right\}.
$$

We now prove the metric entropy bound \eqref{Eq:SpectralSieveEntropy}. Set $m:=\max(1,\lceil\rho\rceil)$ and fix any integer $k>m+d/2$. By the Sobolev embedding, the comparison between classical and spectral Sobolev norms, and the spectral Bernstein inequality from Appendix \ref{Subsec:SpectralSobolev}, for every $F\in\Bcal_{J,R}$,
$$
    \|F\|_{C^m}
    \lesssim
    \|F\|_{\widetilde H^k}
    \lesssim
    J^{(k-\alpha)_+/d}
    \|F\|_{\widetilde H^\alpha}
    \le
    J^{(k-\alpha)_+/d}R.
$$
Let ${a_{\textnormal{sieve}}}:=(k-\alpha)_+/d$. By the continuous embedding $C^m(\overline\Ocal)\hookrightarrow C^\rho(\overline\Ocal)$ and Lemma \ref{Lem:Composition},
$$
    1+\|\Psi\circ F\|_{C^\rho}
    \lesssim
    (1+\|F\|_{C^\rho})^{\max(1,\rho)}
    \lesssim
    (1+J^{{a_{\textnormal{sieve}}}}R)^{\max(1,\rho)}.
$$
Moreover, for $F,H\in\Bcal_{J,R}$, the continuous embedding $L^2(\Ocal)\hookrightarrow(H^\kappa(\Ocal))^*$ and \eqref{Eq:CompLipL2} give
$$
    \|\Psi\circ F-\Psi\circ H\|_{(H^\kappa)^*}
    \lesssim
    \|\Psi\circ F-\Psi\circ H\|_2
    \le
    \|\Psi'\|_\infty\|F-H\|_2.
$$
Consequently, by the forward estimate \eqref{Eq:FwdEstim},
\begin{equation}
\label{Eq:SieveForwardLipschitz}
    \delta_G(\Psi\circ F,\Psi\circ H)
    \lesssim
    (1+J^{{a_{\textnormal{sieve}}}}R)^{\max(1,\rho)\tau}\|F-H\|_2,
    \qquad F,H\in\Bcal_{J,R}.
\end{equation}

To bound the covering number, write $F_z:=\sum_{j=1}^J\lambda_j^{-\alpha/2}z_je_j$, $z\in\R^J$.
Then $\Bcal_{J,R}= \{F_z:|z|\le R\}$ and for all $z,z'\in\R^J$, $\|F_z-F_{z'}\|_2\le \lambda_1^{-\alpha/2}|z - z'|$. Thus, \eqref{Eq:SieveForwardLipschitz} entails that the map $z\mapsto\Psi\circ F_z$ is Lipschitz from the Euclidean ball of radius $R$ into $\Fcal_{J,R}$ equipped with the semimetric $\delta_G$, with Lipschitz constant at most $c(1+J^{{a_{\textnormal{sieve}}}}R)^{\max(1,\rho)\tau}$ for some $c>0$. The usual volume comparison for Euclidean balls \citep[Proposition~4.3.34]{gine2016mathematical} therefore yields
$$
    \log N\left(
        \varepsilon;\Fcal_{J,R},\delta_G
    \right)
    \le
    J\log\left(
        1+
        \frac{2cR(1+J^{{a_{\textnormal{sieve}}}}R)^{\max(1,\rho)\tau}}{\varepsilon}
    \right).
$$
This proves \eqref{Eq:SpectralSieveEntropy}, with ${b_{\textnormal{sieve}}}=\max(1,\rho)\tau$ and ${C_{\textnormal{sieve}}}=2c$.
\end{proof}

%
%
%

\subsection{Information inequalities and tests}

Recall the Hellinger distance
$$
    h^2(f,f_0):=
    \int_{\R^v\times\Xcal}
    \left(
        \sqrt{p_f^{(1)}(y,x)}-\sqrt{p_{f_0}^{(1)}(y,x)}
    \right)^2dy\,d\mu(x),
    \qquad f,f_0\in\Fcal,
$$
and the Kullback--Leibler (KL) divergence and variation,
$$
    K(f|f_0)
    :=
    E_{f_0}^{(1)}
    \left[
        \log\frac{p_{f_0}^{(1)}(Y,X)}{p_f^{(1)}(Y,X)}
    \right],
    \qquad
    V(f|f_0)
    :=
    E_{f_0}^{(1)}
    \left[\left(
        \log\frac{p_{f_0}^{(1)}(Y,X)}{p_f^{(1)}(Y,X)}
    \right)^2\right],
    \qquad f,f_0\in\Fcal.
$$

In view of the uniform upper bound \eqref{Eq:UnifBound} on $G$, the Hellinger distance is equivalent to the $L^2$-forward loss. In particular, for all $f,f_0\in\Fcal$,
\begin{equation}
\label{Eq:Hellinger}
    \frac{1-e^{-{A_G}^2/2}}{2{A_G}^2}
    \delta_G(f,f_0)^2
    \le
    h^2(f,f_0)
    \le
    \frac{1}{4}\delta_G(f,f_0)^2;
\end{equation}
see \citet[Proposition~1.3.1]{nickl2023bayesian}. For the KL divergence and variation, we use the following result, whose proof is similar to that of \citet[Proposition~1.3.1]{nickl2023bayesian}, with a slightly improved multiplicative constant in the upper bound for $V(f|f_0)$.

\begin{lemma}
\label{Lem:KL}
Let $G$ satisfy \eqref{Eq:UnifBound} for some ${A_G}>0$. Then, for all $f,f_0\in\Fcal$,
$$
    K(f|f_0)
    =
    \frac{1}{2}
    \delta_G(f,f_0)^2,
    \qquad
    V(f|f_0)
    \le
    \left(
        {A_G}^2
        +
        1
    \right)
    \delta_G(f,f_0)^2.
$$
\end{lemma}

\begin{proof}
Write $w(x):=G_f(x)-G_{f_0}(x)\in\R^v$, $x\in\Xcal$. Under $P_{f_0}^{(1)}$, we have $Y=G_{f_0}(X)+W$, $W\sim N(0,I_v)$, independent of $X\sim\mu$. Hence
\begin{align*}
    \log\frac{p_{f_0}^{(1)}(Y,X)}{p_f^{(1)}(Y,X)}
    &=
    \frac{1}{2}
    \left\{
        |Y-G_f(X)|^2-|Y-G_{f_0}(X)|^2
    \right\} \\
    &=
    \frac{1}{2}
    \left\{
        |W-w(X)|^2-|W|^2
    \right\}
    =
    \frac{|w(X)|^2}{2}
    -
    W\cdot w(X).
\end{align*}
Taking expectation under $P_{f_0}^{(1)}$, under which $X\sim \mu$ and $E^{(1)}_{f_0}[W]=0$, gives
$$
    K(f|f_0)
    =
    \frac{1}{2}
    E^{(1)}_{f_0}[|w(X)|^2]
    =
    \frac{1}{2}
    \delta_G(f,f_0)^2.
$$

For the KL-variation, proceeding similarly,
\begin{align*}
    V(f|f_0)
    &=
    E_{f_0}^{(1)}
    \left[\left(
        \frac{|w(X)|^2}{2}
        -
        W\cdot w(X)
    \right)^2\right]
    =
    \frac{1}{4}
    E^{(1)}_{f_0}[|w(X)|^4]
    +
    E^{(1)}_{f_0}[|w(X)|^2].
\end{align*}
By \eqref{Eq:UnifBound}, $\sup_{x\in\Xcal}|w(x)|\le 2{A_G}$.
Therefore,
$$
    E^{(1)}_{f_0}[|w(X)|^4]
    \le
    4{A_G}^2
    E^{(1)}_{f_0}[|w(X)|^2]
    =
    4{A_G}^2
    \delta_G(f,f_0)^2,
$$
and
$$
    V(f|f_0)
    \le
    \left(
        {A_G}^2
        +
        1
    \right)
    \delta_G(f,f_0)^2,
$$
which proves the claim.
\end{proof}

In our last auxiliary result, we construct tests for fixed ground truths $f_0\in\Fcal$ against alternatives separated from $f_0$ in the $L^2$-forward loss. The construction uses the Hellinger comparison \eqref{Eq:Hellinger} and the robust tests between Hellinger balls from \citet[Theorem~7.1.2 and Corollary~7.1.3]{gine2016mathematical}.

\begin{lemma}
\label{Lem:ForwardTests}
Let $G$ satisfy \eqref{Eq:UnifBound} for some ${A_G}>0$, and fix $f_0\in\Fcal$. For $n,J\in\N$, let $\xi_{J,n}>0$ and let $\Fcal_{n,J}\subseteq\Fcal$ be a measurable set satisfying
\begin{equation}
\label{Eq:TestingEntropy}
    \log N\left(
        \xi_{J,n};
        \Fcal_{n,J},\delta_G
    \right)
    \le
    {C_{\textnormal{ent}}} n \xi_{J,n}^2,
\end{equation}
for some constant ${C_{\textnormal{ent}}}>0$ independent of $n,J$. Then there exist constants $C_{\textnormal{test}},M_{\textnormal{test}}>0$, depending only on ${C_{\textnormal{ent}}},{A_G}$, such that, for every $n,J\in\N$, $\varepsilon\ge \xi_{J,n}$ and $M\ge M_{\textnormal{test}}$, we can construct a measurable test $\phi_{n,J,\varepsilon,M}:(\R^v\times\Xcal)^n\to\{0,1\}$ satisfying
\begin{equation}
\label{Eq:ForwardTests}
\begin{split}
    E_{f_0}^{(n)}[\phi_{n,J,\varepsilon,M}]
    &\le e^{-C_{\textnormal{test}}M^2n\varepsilon^2},
    \qquad
    \sup_{\substack{f\in\Fcal_{n,J}:\\
                     \delta_G(f,f_0)\ge M\varepsilon}}
        E_f^{(n)}[1-\phi_{n,J,\varepsilon,M}]
    \le e^{-C_{\textnormal{test}}M^2n\varepsilon^2}.
\end{split}
\end{equation}
\end{lemma}

\begin{proof}
By \eqref{Eq:Hellinger}, for all $f,g\in\Fcal$,
$$
    c\delta_G(f,g)\le h(f,g)\le \frac{1}{2}\delta_G(f,g),
    \qquad
    c:=\left(\frac{1-e^{-{A_G}^2/2}}{2{A_G}^2}\right)^{1/2}.
$$
Fix $n,J\in\N$, $\varepsilon\ge \xi_{J,n}$ and $M\ge M_{\textnormal{test}}$, with $M_{\textnormal{test}}$ to be chosen below. Write $\phi_n:= \phi_{n,J,\varepsilon,M}$ for the test to be constructed. Set $\Acal_n:=\{f\in\Fcal_{n,J}:\delta_G(f,f_0)\ge M\varepsilon\}$. If $\Acal_n$ is empty, take $\phi_n=0$. Otherwise, by \eqref{Eq:TestingEntropy} and monotonicity of covering numbers, for all $\varepsilon\ge \xi_{J,n}$,
$$
    \log N(\varepsilon;\Fcal_{n,J},\delta_G)
    \le
    \log N(\xi_{J,n};\Fcal_{n,J},\delta_G)
    \le {C_{\textnormal{ent}}} n \xi_{J,n}^2
    \le {C_{\textnormal{ent}}} n\varepsilon^2.
$$
Thus we can cover $\Fcal_{n,J}$ by $N_n\le e^{{C_{\textnormal{ent}}} n\varepsilon^2}$ balls of $\delta_G$-radius $\varepsilon$. Discard balls that do not intersect $\Acal_n$, and choose a point in the intersection of each remaining ball
with $\Acal_n$. There are $\widetilde N_n\le N_n$ such points, which we index as $f_1,\dots,f_{\widetilde N_n}$. By the triangle inequality, the collection of balls of $\delta_G$-radius $2\varepsilon$ centred at $f_1,\dots,f_{\widetilde N_n}$ is a covering of $\Acal_n$.

For $\ell=1,\dots,\widetilde N_n$, let $d_\ell:=h(f_\ell,f_0)\ge cM\varepsilon$. Every $f\in\Fcal$ with $\delta_G(f,f_\ell)\le2\varepsilon$ satisfies
$$
    h(f,f_\ell)\le \varepsilon\le d_\ell/4,
$$
provided that $M\ge4/c$. By Corollary 7.1.3 of \citet{gine2016mathematical}, applied to the densities $p_{f_0}^{(1)}$ and $p_{f_\ell}^{(1)}$, there exists a measurable test $\phi_{n,\ell}:(\R^v\times\Xcal)^n\to\{0,1\}$ satisfying
$$
    E_{f_0}^{(n)}[\phi_{n,\ell}]
    \le e^{-nd_\ell^2/12},
    \qquad
    \sup_{\substack{f\in\Fcal:h(f,f_\ell)\le d_\ell/4}}
        E_f^{(n)}[1-\phi_{n,\ell}]
    \le e^{-nd_\ell^2/12}.
$$
Since $d_\ell\ge cM\varepsilon$, both the above error probabilities for the local tests are bounded by $e^{-(c^2/12)M^2n\varepsilon^2}$.

We combine the local tests by setting $\phi_n:=\max_{1\le\ell\le\widetilde N_n}\phi_{n,\ell}$. By the union bound and the fact that $\widetilde N_n\le N_n\le e^{{C_{\textnormal{ent}}} n\varepsilon^2}$ by construction,
$$
    E_{f_0}^{(n)}[\phi_n]
    \le
    N_n e^{-(c^2/12)M^2n\varepsilon^2}
    \le
    e^{-((c^2/12)M^2-{C_{\textnormal{ent}}})n\varepsilon^2}.
$$
Every $f\in\Acal_n$ belongs to one of the covering balls, and $1-\phi_n\le1-\phi_{n,\ell}$ for its corresponding centre. Hence
$$
    \sup_{f\in\Acal_n}E_f^{(n)}[1-\phi_n]
    \le e^{-(c^2/12)M^2n\varepsilon^2}.
$$
Choose
\[
    C_{\textnormal{test}}:=\frac{c^2}{24},
    \qquad
    M_{\textnormal{test}}:=\max\left(
        \frac{4}{c},
        \sqrt{\frac{24{C_{\textnormal{ent}}}}{c^2}}
    \right).
\]
Then, for every $M\ge M_{\textnormal{test}}$, we have $(c^2/12)M^2-{C_{\textnormal{ent}}}\ge C_{\textnormal{test}}M^2$, which proves \eqref{Eq:ForwardTests}.
\end{proof}

%

%
%
%
%
%

\section{Proofs for Section \ref{Sec:GenInvProb} and general parameter recovery rates}
\label{Sec:GaussProofs}

In this section, we apply the general theory from Appendix \ref{Sec:GenEBHB} to the empirical and hierarchical Bayes procedures based on the truncated Gaussian series priors from Section \ref{Subsec:BayesAppr}, thereby proving the main results of Section \ref{Sec:GenInvProb}. We also provide the full statement and proof for the parameter recovery rates discussed in Remark \ref{Rem:ParamRecovery}.

%
%
%

\subsection{Bounds on the implicit rates}
\label{Subsec:ImplRateBounds}

For $f_0$ as in the statement of Theorem \ref{Thm:EBGauss}, and for some $\tilde C\ge {C_\Pi}^{1/2}$ to be fixed below, where ${C_\Pi}>0$ is the constant from Lemma \ref{Lem:ForwardSmallBall}, let $\tilde\varepsilon_{J,n}$ be the implicit rates from \eqref{Eq:ImplRate} associated with the truncated Gaussian series priors $\Pi_J$ from Section \ref{Subsec:BayesAppr}. We derive upper and lower bounds on $\tilde\varepsilon_{J,n}$ in terms of $J$ and $n$.

For all $J\ge2$ and $n\ge3$, taking $\varepsilon=\tilde C\bar\varepsilon_{J,n}$, with $\bar\varepsilon_{J,n}$ as in \eqref{Eq:ConditionalConcentrationRate}, we have
$$
    \Pi_J\big(f:\delta_G(f,f_0)\le \tilde C\varepsilon\big)
    \ge\Pi_J\big(f:\delta_G(f,f_0)\le {C_\Pi}\bar\varepsilon_{J,n}\big)
    \ge e^{-{C_\Pi}n\bar\varepsilon_{J,n}^2}
    \ge e^{-n\varepsilon^2}.
$$
Hence, by \eqref{Eq:ImplRateMon}, it follows that
\begin{equation}
\label{Eq:ImplRateUB}
    \tilde\varepsilon_{J,n}\le \tilde C\bar\varepsilon_{J,n},
    \qquad J\ge2,\qquad n\ge3.
\end{equation}
In particular, for the oracle rate in \eqref{Eq:OracleRate}, as soon as $\lfloor n^\nu\rfloor\ge2$,
\begin{equation}
\label{Eq:OracleUpper}
    \tilde\varepsilon_{\textnormal{o},n}
    \le {\max\Big(\tilde C\min_{2\le J\le\lfloor n^\nu\rfloor}\bar\varepsilon_{J,n},\
         \Big(\frac{w_n\log n}{n}\Big)^{1/2}\Big)}.
\end{equation}

We complement the upper bound \eqref{Eq:ImplRateUB} with the following key lower bound, valid over the polynomially growing range of truncation levels in \eqref{Eq:MMLE}, provided that $\nu$ is small enough.

\begin{lemma}
\label{Lem:AntiConc}
Let $G$ satisfy \eqref{Eq:StabEstim} for some $\theta\in(0,1]$ and $\zeta,\omega\ge0$, and let $(\Pi_J)_{J\in\N}$ be the truncated Gaussian series priors from Section \ref{Subsec:BayesAppr}, with $\alpha\ge\zeta$ and ${\alpha>d/2}$. Let $f_0\in\Fcal\cap H^\beta(\Ocal)$ satisfy $\min_{x\in\overline\Ocal}f_0(x)>f_{\textnormal{min}}$ and $f_0=1$ on $\Ocal\setminus K$, for some fixed compact set $K\subset\Ocal$, where $\beta\ge\zeta$ and $\beta>d/2$, and let $\nu$ satisfy \eqref{Eq:EBNuCond}. Then there exist $C_*>0$, depending only on $\alpha,d,\nu,\theta,\omega,\zeta$, and $n_*\in\N$ such that, for all $n\ge n_*$ and $1\le J\le\lfloor n^\nu\rfloor$,
\begin{equation}
\label{Eq:AntiConc}
    n\tilde\varepsilon_{J,n}^2\ge C_*\,J\log(nJ).
\end{equation}
\end{lemma}

\begin{proof}
Let $n\ge4$ and $1\le J\le\lfloor n^\nu\rfloor$, and, for $C_*>0$ to be chosen below, let
$$
    \varepsilon_*:=\Big(\frac{C_*J\log(nJ)}{n}\Big)^{1/2}.
$$
By \eqref{Eq:ImplRateMon}, it suffices to show that, for all $n$ large enough,
\begin{equation}
\label{Eq:AntiConcTarget}
    \Pi_J\big(f:\delta_G(f,f_0)\le\tilde C\varepsilon_*\big)
    <e^{-n\varepsilon_*^2}=e^{-C_*J\log(nJ)},
\end{equation}
since then necessarily $\varepsilon_*<\tilde\varepsilon_{J,n}$. Write $f=\Psi\circ F$ with $F=\sum_{j=1}^J \lambda_j^{-\alpha/2}Z_je_j$ as in \eqref{Eq:FJ}, so that $\|F\|_{\widetilde H^\alpha}=|Z|$, the Euclidean norm of $Z=(Z_1,\dots,Z_J)$. Then, for $R\ge1$ to be chosen below,
\begin{equation}
\label{Eq:AntiConcSplit}
    \Pi_J\big(f:\delta_G(f,f_0)\le\tilde C\varepsilon_*\big)
    \le\Pr(|Z|>R)+\Pr\big(|Z|\le R,\ \delta_G(f,f_0)\le\tilde C\varepsilon_*\big).
\end{equation}

We start by bounding the first term on the right hand side of \eqref{Eq:AntiConcSplit}, which dictates the choice of $R$. Since $\Psi$ is injective, $|Z|>R$ if and only if $f\notin\Fcal_{J,R}$, where $\Fcal_{J,R}$ is the set from Lemma \ref{Lem:SpectralSieve}. Thus, by \eqref{Eq:ConditionalSieveComplement},
$$
    \Pr(|Z|>R) = \Pi_J(\Fcal_{J,R}^c) \le\exp\Big\{\frac J2\log2-\frac{R^2}{4}\Big\}.
$$
With the choice $R:=(2J\log n)^{1/2}\ge1$, we then obtain, for all $n\ge4$,
$$
	  \Pr(|Z|>R)\le e^{-J\log n/4}.
$$

\begingroup
We next turn to the second term in \eqref{Eq:AntiConcSplit}. By Corollary \ref{Cor:TruthLink}, $f_0=\Psi\circ F_0$ with $F_0:=\Psi^{-1}\circ f_0\in H^\beta(\Ocal)$ supported in $K$. We first show that there exists $c>0$, independent of $n$ and $J$, such that, for all $n$ large enough, uniformly in $1\le J\le\lfloor n^\nu\rfloor$,
\begin{equation}
\label{Eq:AntiConcInclusion}
    \big\{|Z|\le R,\ \delta_G(f,f_0)\le\tilde C\varepsilon_*\big\}
    \subseteq
    \big\{\|F-F_0\|_2\le r\big\},
    \qquad
    r:=cR^{\omega\max(1,\zeta)}(\tilde C\varepsilon_*)^\theta.
\end{equation}
Indeed, on the event on the left hand side, $F\in V_J$ with $\|F\|_{\widetilde H^\alpha}\le R$. Since $\alpha\ge\zeta$ and $\alpha>d/2$, the continuous embeddings $\widetilde H^\alpha(\Ocal)\hookrightarrow\widetilde H^\zeta(\Ocal)\hookrightarrow H^\zeta(\Ocal)$ and $\widetilde H^\alpha(\Ocal)\hookrightarrow H^\alpha(\Ocal)\hookrightarrow C(\overline\Ocal)$ from Appendix \ref{Sec:FunctionSpaces} give $\|F\|_{H^\zeta}\lesssim R$ and $\|F\|_\infty\lesssim R$, so that $\|f\|_{H^\zeta}\lesssim R^{\max(1,\zeta)}$ by the composition estimate \eqref{Eq:CompSobolev}, since $R\ge1$. Moreover, $f_0\in\Fcal\cap H^\zeta(\Ocal)$ since $\beta\ge\zeta$. Noting that $f|_{\partial\Ocal}=\Psi(0) = 1 =f_0|_{\partial\Ocal}$, since $F|_{\partial\Ocal}=0$, the stability estimate \eqref{Eq:StabEstim} yields
$$
    \|f-f_0\|_2\lesssim R^{\omega\max(1,\zeta)}\,\delta_G(f,f_0)^\theta.
$$
To transfer this bound to $\|F-F_0\|_2$, fix $\tilde\beta\in(d/2,\beta]$  such that
$$
    \nu\Big(\frac{2\tilde\beta}{d}+\omega\max(1,\zeta)+\theta\Big)<\theta,
$$
which is possible by \eqref{Eq:EBNuCond}.

Since $F-P_JF_0=P_J(F-F_0)\in V_J$, with $P_J$ the orthogonal projection from \eqref{Eq:SpectProj}, the spectral Bernstein inequality from Appendix \ref{Subsec:SpectralSobolev}, Weyl's asymptotics \eqref{Eq:Weyl} and the continuous embeddings $\widetilde H^{\tilde\beta}(\Ocal)\hookrightarrow H^{\tilde\beta}(\Ocal)\hookrightarrow C(\overline\Ocal)$ give $\|F-P_JF_0\|_\infty\lesssim J^{\tilde\beta/d}\|F-F_0\|_2$. Moreover, by Remark \ref{Rem:CompSupp} and since $\tilde\beta\le\beta$, $\|P_JF_0\|_\infty\lesssim\|P_JF_0\|_{\widetilde H^{\tilde\beta}}\le\|F_0\|_{\widetilde H^{\tilde\beta}}\lesssim1$. Hence, Lemma \ref{Lem:InverseLink}, applied with $H=F_0$ and with $\|F_0\|_\infty$ in place of $R$, yields
\begin{equation}\label{eq:help:LemD1}
    \|F-F_0\|_2\lesssim\big(1+J^{\tilde\beta/d}\|F-F_0\|_2\big)\|f-f_0\|_2.
\end{equation}
Since $J\le n^\nu\le n$, we have $\log(nJ)\le2\log n$, and hence $\varepsilon_*^2\le2C_*J\log (n)/n$. Using this, the fact that $R^2=2J\log n$, and the above choice of $\tilde\beta$, we obtain, on the event on the left hand side of \eqref{Eq:AntiConcInclusion},
$$
    J^{\tilde\beta/d}\|f-f_0\|_2
    \lesssim n^{\nu(\tilde\beta/d+\omega\max(1,\zeta)/2+\theta/2)-\theta/2}(\log n)^{(\omega\max(1,\zeta)+\theta)/2}
    \to0,
$$
uniformly in $1\le J\le\lfloor n^\nu\rfloor$, with the implicit constant depending on $\tilde C$ and $C_*$. Hence, for all $n$ large enough, the second summand in \eqref{eq:help:LemD1} can be absorbed into its left hand side, and we obtain, as required, $\|F-F_0\|_2\lesssim\|f-f_0\|_2\lesssim R^{\omega\max(1,\zeta)}(\tilde C\varepsilon_*)^\theta$, with implicit constants independent of $n$, $J$.
\endgroup

By \eqref{Eq:AntiConcInclusion}, the second term on the right hand side of \eqref{Eq:AntiConcSplit} is bounded by $\Pi_{F,J}(\|F-F_0\|_2\le r)$. We proceed by upper bounding this prior probability. For any $F\in V_J$, we have $\|F-F_0\|_2\ge\|F-P_JF_0\|_2$. Since $\Pi_{F,J}$  is a centred Gaussian measure on $V_J$ and the ball $\{\|F-P_JF_0\|_2\le r\}$ is convex and symmetric about $P_JF_0$, Anderson's inequality \citep[e.g.,][Lemma~K.12]{ghosal2017fundamentals} and Markov's inequality give
$$
\begin{aligned}
    \Pi_{F,J}\big(\|F-F_0\|_2\le r\big)
    &\le\Pi_{F,J}\big(\|F\|_2\le r\big)\\
    &\le\Pr\big(|Z|^2\le\lambda_J^\alpha r^2\big)
    \le\inf_{t>0}e^{t\lambda_J^\alpha r^2}E\big[e^{-t|Z|^2}\big]
    =\inf_{t>0}e^{t\lambda_J^\alpha r^2}(1+2t)^{-J/2},
\end{aligned}
$$
the second inequality following from $\|F\|_2^2=\sum_{j=1}^J \lambda_j^{-\alpha}Z_j^2\ge\lambda_J^{-\alpha}|Z|^2$. Provided that $\lambda_J^\alpha r^2<J$, the right hand side is minimised at $t=(J-\lambda_J^\alpha r^2)/(2\lambda_J^\alpha r^2)>0$, yielding
$$
	\Pi_{F,J}\big(\|F-F_0\|_2\le r\big)
    	\le\left(\frac{\lambda_J^\alpha r^2}{J}\right)^{J/2}e^{(J-\lambda_J^\alpha r^2)/2} 
	\le \left(\frac{e\lambda_J^\alpha r^2}{J}\right)^{J/2}.
$$

It remains to bound $\lambda_J^\alpha r^2/J$. Recall that $r={c}R^{\omega\max(1,\zeta)}(\tilde C\varepsilon_*)^\theta$ with $R=(2J\log n)^{1/2}$. By Weyl's asymptotics \eqref{Eq:Weyl}, $\lambda_J{\lesssim}J^{2/d}$. Recall also that $\varepsilon_*^2\le2C_*J\log (n)/n$. Hence, using $J\le n^\nu$,
$$
    \frac{\lambda_J^\alpha r^2}{J}
    {\lesssim} J^{\frac{2\alpha}d-1+\omega\max(1,\zeta)+\theta}\frac{(\log n)^{\omega\max(1,\zeta)+\theta}}{n^\theta}
    \le (\log n)^{\omega\max(1,\zeta)+\theta}n^{-\gamma},
$$
where $\gamma:=\theta-\nu(2\alpha/d-1+\omega\max(1,\zeta)+\theta)$, which is positive in view of the restriction \eqref{Eq:EBNuCond} on $\nu$. Consequently, $\lambda_J^\alpha r^2/J\le e^{-1}n^{-\gamma/2}$ for all $n$ large enough, depending on $\tilde C$ and $C_*$. Combined with the second to last display, this implies 
$$
    \Pi_{F,J}\big(\|F-F_0\|_2\le r\big)
    \le n^{-\gamma J/4}=e^{-(\gamma/4)J\log n}.
$$

Finally, since $\gamma<\theta\le1$, the obtained bounds for the two terms in \eqref{Eq:AntiConcSplit} jointly give, for all $n$ large enough,
$$
    \Pi_J\big(f:\delta_G(f,f_0)\le\tilde C\varepsilon_*\big)
    \le e^{-J\log n/4}+e^{-(\gamma/4)J\log n}
    \le2e^{-(\gamma/4)J\log n}
    < e^{-(\gamma/8)J\log n}.
$$
Now choose $C_*:=\gamma/16$. Then $e^{-C_*J\log(nJ)}\ge e^{-2C_*J\log n}=e^{-(\gamma/8)J\log n}$. In view of the preceding display, this proves \eqref{Eq:AntiConcTarget}, and hence \eqref{Eq:AntiConc}, for all $n$ large enough.
\end{proof}

%
%
%

\subsection{Proof of Theorem \ref{Thm:EBGauss}}
\label{Subsec:EBGaussProof}

We verify the sieve and testing conditions \eqref{Eq:CondSieve} and \eqref{Eq:CondTest} of Theorem \ref{Thm:EBGeneral} for the truncated Gaussian series priors $(\Pi_J)_{J\in\N}$ from Section \ref{Subsec:BayesAppr}, for suitable constants $\tilde C, {A_{\textnormal{o}}}>0$, and express the oracle rate $\tilde\varepsilon_{\textnormal{o},n}$ and the oracle set $\Jcal_{\textnormal{o}}$ in terms of the quantities $\varepsilon_n$ and $J_n^*$ defined in \eqref{Eq:OptimalRate}.

We start with the construction of the sieves. For ${C_\Pi}>0$ the constant from Lemma \ref{Lem:ForwardSmallBall}, and for $\tilde C\ge {C_\Pi}^{1/2}$ and ${A_{\textnormal{o}}}>1+\tilde C^2/2$ to be fixed below, let $\tilde\varepsilon_{J,n}$, $J,n\in\N$, be the implicit rates defined in \eqref{Eq:ImplRate}, and let $\tilde\varepsilon_{\textnormal{o},n}$ be the associated oracle rate from \eqref{Eq:OracleRate}, for a suitable sequence $w_n\to\infty$ with $w_n\log (n)/n\to0$ to be specified. Set
$$
    \Fcal_{n,J}:=\Fcal_{J,R_{J,n}},
    \qquad
    R_{J,n}^2:=4{A_{\textnormal{o}}}\,n{\max\big(\tilde\varepsilon_{J,n}^2,\tilde\varepsilon_{\textnormal{o},n}^2\big)}+2J\log2,
$$
with $\Fcal_{J,R}$, $R>0$, the sets from Lemma \ref{Lem:SpectralSieve}. Then \eqref{Eq:ConditionalSieveComplement} directly gives, for all $n,J\in\N$,
$$
    \Pi_J(\Fcal_{n,J}^c)
    \le\exp\Big\{\frac J2\log2-\frac{R_{J,n}^2}{4}\Big\}
    =e^{-{A_{\textnormal{o}}}n\,{\max\big(\tilde\varepsilon_{J,n}^2,\tilde\varepsilon_{\textnormal{o},n}^2\big)}},
$$
which verifies \eqref{Eq:CondSieve}. Next, since $\tilde\varepsilon_{J,n},\tilde\varepsilon_{\textnormal{o},n}\le2{A_G}/\tilde C$, cf.~Section \ref{Subsec:OracleRates}, and $J\le n$, we have $R_{J,n}^2{\lesssim n}$ for all $1\le J\le\lfloor n^\nu\rfloor$, {with the implicit constant depending on $\tilde C$ and $A_{\textnormal{o}}$}. Moreover, by Lemma \ref{Lem:AntiConc}, there exist $C_*>0$ and $n_*\in\N$ such that, for all $n\ge n_*$ and all $1\le J\le\lfloor n^\nu\rfloor$, $\tilde\varepsilon_{J,n}^2\ge C_*J\log(nJ)/n\ge C_*\log (n)/n$. Hence, the entropy bound \eqref{Eq:SpectralSieveEntropy} yields, for all such $n$ and $J$,
\begin{align*}
    \log N\big(\tilde\varepsilon_{J,n};\Fcal_{n,J},\delta_G\big)
    &\le J\log\Big(1+{C_{\textnormal{sieve}}}{R_{J,n}}
    \big(1+n^{\nu {a_{\textnormal{sieve}}}}{R_{J,n}}\big)^{{b_{\textnormal{sieve}}}}\Big(\frac{n}{C_*\log n}\Big)^{1/2}\Big)\\
    &\le {c}J\log n
\end{align*}
for all $n$ large enough, depending on $\tilde C$ and ${A_{\textnormal{o}}}$, where ${c}:=2(1+{b_{\textnormal{sieve}}}(\nu {a_{\textnormal{sieve}}}+1/2))$. Using Lemma \ref{Lem:AntiConc} once more, we conclude that
\begin{equation}
\label{Eq:GaussSieveEntropy}
    \log N\big(\tilde\varepsilon_{J,n};\Fcal_{n,J},\delta_G\big)
    \le {C_{\textnormal{ent}}}\,n\tilde\varepsilon_{J,n}^2,
    \qquad
    {C_{\textnormal{ent}}}:={c}/C_*.
\end{equation}
We remark that the above constant ${C_{\textnormal{ent}}}$ depends neither on $\tilde C$ nor on ${A_{\textnormal{o}}}$, since ${C_{\textnormal{sieve}}},{a_{\textnormal{sieve}}}$, ${b_{\textnormal{sieve}}}$ from Lemma \ref{Lem:SpectralSieve} and $C_*$ from Lemma \ref{Lem:AntiConc} do not.

Let $C_{\textnormal{test}},M_{\textnormal{test}}>0$ be the constants from Lemma \ref{Lem:ForwardTests} corresponding to the choice of ${C_{\textnormal{ent}}}$ from \eqref{Eq:GaussSieveEntropy}. Set $\tilde C:=\max\big({C_\Pi}^{1/2},M_{\textnormal{test}}\big)$, ${A_{\textnormal{o}}}:=2+\tilde C^2/2$, and $w_n:=\log n$.
Then, the sieves $\Fcal_{n,J}$ satisfy condition \eqref{Eq:TestingEntropy} with $\xi_{J,n}:=\tilde\varepsilon_{J,n}$ and the constant ${C_{\textnormal{ent}}}$ from \eqref{Eq:GaussSieveEntropy}, for all $n$ large enough and all $1\le J\le \lfloor n^\nu\rfloor$. For each such $n$ and $J$, Lemma \ref{Lem:ForwardTests}, applied with $\tilde C\ge M_{\textnormal{test}}$ in place of $M$, then provides, for every $\varepsilon\ge\tilde\varepsilon_{J,n}$, a test $\phi_{n,J,\varepsilon}$ satisfying \eqref{Eq:CondTest} with ${B_{\textnormal{o}}}:=C_{\textnormal{test}}\tilde C^2$. This concludes the verification of all the assumptions of Theorem \ref{Thm:EBGeneral}. Hence, there exists a sufficiently large constant ${M_{\textnormal{o}}}\ge1$ such that, with $\Jcal_{\textnormal{o}}$ defined as in \eqref{Eq:OracleJ} for this ${M_{\textnormal{o}}}$, as $n\to\infty$,
$$
	   P_{f_0}^{(n)}\big(\widehat J_n\in\Jcal_{\textnormal{o}}\big)\to1,
$$
and
\begin{equation}
\label{Eq:GaussGenConcl}
    E_{f_0}^{(n)}\Big[\Pi_{\widehat J_n}\big(f\in\Fcal_{n,\widehat J_n}:\delta_G(f,f_0)\le\tilde C{M_{\textnormal{o}}}\tilde\varepsilon_{\textnormal{o},n}\mid D^{(n)}\big)\Big]\to1.
\end{equation}

We conclude by relating $\tilde\varepsilon_{\textnormal{o},n}$ and $\Jcal_{\textnormal{o}}$ to the quantities $\varepsilon_n$ and $J_n^*$ defined in \eqref{Eq:OptimalRate}. The restriction $\beta>\frac d{2\nu}-\frac d2-\kappa$ is equivalent to $d/(2\beta+2\kappa+d)<\nu$, so that $2\le\lceil J_n^*\rceil\le\lfloor n^\nu\rfloor$ for all $n$ large enough. A direct computation shows that, for $J:=\lceil J_n^*\rceil$, the quantity $\bar\varepsilon_{J,n}$ from \eqref{Eq:ConditionalConcentrationRate} satisfies
$$
    \bar\varepsilon_{J,n}^2
    =(\log J)^{\beta+\kappa}J^{-2(\beta+\kappa)/d}+\frac{J\log(nJ)}{n}
    \le\varepsilon_n^2+\frac{4J_n^*\log n}{n}
    =5\varepsilon_n^2,
$$
having used $J_n^*\le J\le2J_n^*$, $\log J\le\log n$, $\log(nJ)\le2\log n$, and the identities $(\log n)^{\beta+\kappa}$ $(J_n^*)^{-2(\beta+\kappa)/d}=\varepsilon_n^2$ and $n\varepsilon_n^2=J_n^*\log n$. Furthermore, $w_n\log (n)/n=\log^2(n)/n\le\varepsilon_n^2$ for all $n$ large enough. Therefore, \eqref{Eq:OracleUpper} implies that $\tilde\varepsilon_{\textnormal{o},n}{\lesssim}\varepsilon_n$ for all $n$ large enough.

\begingroup
Consequently, using $n\varepsilon_n^2=J_n^*\log n$, every $J\in\Jcal_{\textnormal{o}}$ satisfies
$$
    n\tilde\varepsilon_{J,n}^2\le M_{\textnormal{o}}^2n\tilde\varepsilon_{\textnormal{o},n}^2\lesssim J_n^*\log n.
$$
By Lemma \ref{Lem:AntiConc}, and since $\log n\le\log(nJ)$, this yields, for all $n$ large enough and all $J\in\Jcal_{\textnormal{o}}$,
$$
    J\lesssim J_n^*,
    \qquad
    R_{J,n}^2\le4A_{\textnormal{o}}M_{\textnormal{o}}^2n\tilde\varepsilon_{\textnormal{o},n}^2+2J\log2\lesssim J_n^*\log n.
$$
In particular, $\widehat J_n\lesssim J_n^*$ on the event $\{\widehat J_n\in\Jcal_{\textnormal{o}}\}$, whose probability tends to one. Moreover, since $\alpha\ge\zeta$ and $\alpha>d/2$, arguing as in the proof of Lemma \ref{Lem:AntiConc}, the composition estimate \eqref{Eq:CompSobolev} implies, for all $f=\Psi\circ F\in\Fcal_{n,J}$ with $J\in\Jcal_{\textnormal{o}}$, that
$$
    \|f\|_{H^\zeta}
    \lesssim\big(1+R_{J,n}\big)^{\max(1,\zeta)}
    \lesssim(J_n^*\log n)^{\max(1,\zeta)/2}.
$$
Combined with \eqref{Eq:GaussGenConcl} and $\tilde\varepsilon_{\textnormal{o},n}\lesssim\varepsilon_n$, this proves \eqref{Eq:EBGaussRate}, and concludes the proof of Theorem \ref{Thm:EBGauss}.\qed
\endgroup

%
%
%

\subsection{Proof of Theorem \ref{Thm:HBGauss}}
\label{Subsec:HBGauss}

We verify the assumptions of Theorem \ref{Thm:HBGeneral} by following the proof of Theorem \ref{Thm:EBGauss} in Section \ref{Subsec:EBGaussProof}, with $\nu$ as in the hyperprior conditions \eqref{Eq:HyperLower} and \eqref{Eq:HyperTail}, which satisfies \eqref{Eq:EBNuCond}. Together with $\beta>d/(2\nu)-d/2-\kappa$, the assumptions of Theorem \ref{Thm:EBGauss} then hold for this $\nu$, and all the results of Section \ref{Subsec:ImplRateBounds} apply.

Let $C_*>0$ and $n_*\in\N$ be the constants from Lemma \ref{Lem:AntiConc}, and set ${C_{\textnormal{o}}}:={C_\pi}/C_*$, with ${C_\pi}$ the constant from \eqref{Eq:HyperLower}. We then proceed as in Section \ref{Subsec:EBGaussProof}, the only change being that the sieve constant is now taken equal to ${A_{\textnormal{o}}}:=2+\tilde C^2/2+{C_{\textnormal{o}}}$. Since ${C_{\textnormal{o}}}$ does not depend on $\tilde C$ and ${A_{\textnormal{o}}}$, and since the constant ${C_{\textnormal{ent}}}$ in \eqref{Eq:GaussSieveEntropy} depends neither on $\tilde C$ nor on ${A_{\textnormal{o}}}$, the sieve and testing conditions \eqref{Eq:CondSieve} and \eqref{Eq:CondTest} hold with the same $\tilde C$, ${B_{\textnormal{o}}}$ and $w_n=\log n$ as in Section \ref{Subsec:EBGaussProof}. Moreover, the bound derived there remains valid, namely $\tilde\varepsilon_{\textnormal{o},n}{\lesssim}\varepsilon_n$ for all $n$ large enough.

By Remark \ref{Rem:HyperClasses}, the hyperprior conditions \eqref{Eq:HBMass1} and \eqref{Eq:HBMass2} hold, with ${C_{\textnormal{o}}}={C_\pi}/C_*$. Since ${A_{\textnormal{o}}}>1+\tilde C^2/2+{C_{\textnormal{o}}}$, Theorem \ref{Thm:HBGeneral} applies, and there exists ${M_{\textnormal{o}}}\ge1$ such that, with $\Jcal_{\textnormal{o}}$ defined as in \eqref{Eq:OracleJ} for this ${M_{\textnormal{o}}}$, as $n\to\infty$, $E_{f_0}^{(n)}[\pi(\Jcal_{\textnormal{o}}^c\mid D^{(n)})]\to0$ and
$$
    E_{f_0}^{(n)}\Big[\Pi\Big(f\in\bigcup_{J\in\Jcal_{\textnormal{o}}}\Fcal_{n,J}:\delta_G(f,f_0)\le\tilde C{M_{\textnormal{o}}}\tilde\varepsilon_{\textnormal{o},n}\ \Big|\ D^{(n)}\Big)\Big]\to1.
$$

\begingroup
Lastly, arguing as in the last paragraph of Section \ref{Subsec:EBGaussProof}, with the present choice of $A_{\textnormal{o}}$, for all $n$ large enough, every $J\in\Jcal_{\textnormal{o}}$ satisfies $J\lesssim J_n^*$, and every $f\in\Fcal_{n,J}$ with $J\in\Jcal_{\textnormal{o}}$ satisfies $\|f\|_{H^\zeta}\lesssim(J_n^*\log n)^{\max(1,\zeta)/2}$. Hence, for $M>0$ large enough, $\pi(J>MJ_n^*\mid D^{(n)})\le\pi(\Jcal_{\textnormal{o}}^c\mid D^{(n)})$, and the last display, combined with $\tilde\varepsilon_{\textnormal{o},n}\lesssim\varepsilon_n$, yields \eqref{Eq:HBGaussRate}. This concludes the proof of Theorem \ref{Thm:HBGauss}.\qed
\endgroup

%
%
%

\subsection{Proof of Theorem \ref{Thm:PenGauss}}
\label{Subsec:PenGauss}

The assumptions of Theorem \ref{Thm:PenMMLE} coincide with those of Theorem \ref{Thm:HBGeneral}, which were verified in Section \ref{Subsec:HBGauss} for the hyperpriors satisfying \eqref{Eq:HyperLower} and \eqref{Eq:HyperTail}, with the choices of $\nu$, ${C_{\textnormal{o}}}$, $\tilde C$, ${A_{\textnormal{o}}}$, ${B_{\textnormal{o}}}$ and $w_n=\log n$ made there. Hence, Theorem \ref{Thm:PenMMLE} applies, and there exists ${M_{\textnormal{o}}}\ge1$ such that, with $\Jcal_{\textnormal{o}}$ defined as in \eqref{Eq:OracleJ} for this ${M_{\textnormal{o}}}$, as $n\to\infty$, $P_{f_0}^{(n)}(\widehat J_n^\pi\in\Jcal_{\textnormal{o}})\to1$ and
$$
    E_{f_0}^{(n)}\Big[\Pi_{\widehat J_n^\pi}\big(f\in\Fcal_{n,\widehat J_n^\pi}:\delta_G(f,f_0)\le\tilde C{M_{\textnormal{o}}}\tilde\varepsilon_{\textnormal{o},n}\mid D^{(n)}\big)\Big]\to1.
$$

\begingroup
Lastly, arguing as in Section \ref{Subsec:HBGauss}, we have that $\tilde\varepsilon_{\textnormal{o},n}\lesssim\varepsilon_n$, that $\widehat J_n^\pi\lesssim J_n^*$ on the event $\{\widehat J_n^\pi\in\Jcal_{\textnormal{o}}\}$, whose probability tends to one, and that $\|f\|_{H^\zeta}\lesssim(J_n^*\log n)^{\max(1,\zeta)/2}$ for all $f\in\Fcal_{n,J}$, $J\in\Jcal_{\textnormal{o}}$. The last display then yields \eqref{Eq:PenGaussRate}, concluding the proof of Theorem \ref{Thm:PenGauss}.\qed
\endgroup

%
%
%

\subsection{Parameter recovery for empirical and hierarchical Bayes procedures}
\label{Subsec:GenParamRates}

We here provide full details for the parameter recovery rates discussed in Remark \ref{Rem:ParamRecovery}. These are obtained by combining the posterior contraction rates in $L^2$-forward loss and the $H^\zeta$-norm bounds for the posterior draws from Theorems \ref{Thm:EBGauss}, \ref{Thm:HBGauss} and \ref{Thm:PenGauss} with the stability estimate \eqref{Eq:StabEstim}. We state the result for the empirical Bayes posterior based on the penalised MMLE \eqref{Eq:PenMMLE} employed in Theorem \ref{Thm:PenGauss}, and for the hierarchical Bayes posterior from Theorem \ref{Thm:HBGauss}. Since the result for penalised MMLE allows for the uniform hyperprior on the MMLE range $\{1,\dots,\lfloor n^\nu\rfloor\}$, this includes the empirical Bayes posterior $\Pi_{\widehat J_n}(\cdot\mid D^{(n)})$ based on the plain MMLE \eqref{Eq:MMLE}, under the assumptions of Theorem \ref{Thm:EBGauss}.

\begin{corollary}
\label{Cor:ParamRate}
Let $G$, $(\Pi_J)_{J\in\N}$, $f_0$ and the hyperprior $\pi$ satisfy the assumptions of Theorem \ref{Thm:HBGauss}, and let $\widehat J_n^\pi$ be the penalised MMLE from \eqref{Eq:PenMMLE}. Let $J_n^*$ and $\varepsilon_n$ be as in \eqref{Eq:OptimalRate}. Then there exists $M>0$ such that, as $n\to\infty$,
\begin{equation}
\label{Eq:ParamRate}
    E_{f_0}^{(n)}\Big[\Pi_{\widehat J_n^\pi}\big(f:\|f-f_0\|_2
    \le M\varepsilon_n^\theta(J_n^*\log n)^{\omega\max(1,\zeta)/2}\mid D^{(n)}\big)\Big]\to1.
\end{equation}
If, in addition,
\begin{equation}
\label{Eq:BootCond}
   \beta>\frac{1}{\theta}\left(\max\Big(\zeta,\frac d2\Big)+\frac{\omega\max(1,\zeta)d}{2}\right) - \kappa,
\end{equation}
then there exists $M>0$ such that, as $n\to\infty$,
\begin{equation}
\label{Eq:ParamRateBoot}
    E_{f_0}^{(n)}\Big[\Pi_{\widehat J_n^\pi}\big(f:\|f-f_0\|_2\le M\varepsilon_n^\theta\mid D^{(n)}\big)\Big]\to1.
\end{equation}
The same conclusions hold for the hierarchical Bayes posterior $\Pi(\cdot\mid D^{(n)})$ in place of $\Pi_{\widehat J_n^\pi}(\cdot\mid D^{(n)})$.
\end{corollary}

\begin{proof}

We give the proof for the empirical Bayes posterior $\Pi_{\widehat J_n^\pi}(\cdot\mid D^{(n)})$; the proof for the hierarchical Bayes posterior is identical, upon replacing Theorem \ref{Thm:PenGauss} by Theorem \ref{Thm:HBGauss}. Let $M>0$ be the constant from Theorem \ref{Thm:PenGauss}, and define the sets ${\Acal_n}:=\big\{\Psi\circ F:\ F\in V_{\lfloor MJ_n^*\rfloor}\big\}$ and
$$
    {\Ecal_n}
    :=\big\{f\in\Fcal:\ \delta_G(f,f_0)\le M\varepsilon_n,\ \|f\|_{H^\zeta}\le M(J_n^*\log n)^{\max(1,\zeta)/2}\big\}.
$$
Since $\Pi_J$ is supported on $\{\Psi\circ F:F\in V_J\}$ and the spaces $V_J$ are nested, $\Pi_{\widehat J_n^\pi}({\Acal_n}^c\mid D^{(n)})=0$ on the event $\{\widehat J_n^\pi\le MJ_n^*\}$. Hence, by Theorem \ref{Thm:PenGauss},
$$
    E_{f_0}^{(n)}\big[\Pi_{\widehat J_n^\pi}({\Acal_n}\cap {\Ecal_n}\mid D^{(n)})\big]
    \ge 1-P_{f_0}^{(n)}\big(\widehat J_n^\pi>MJ_n^*\big)
    -E_{f_0}^{(n)}\big[\Pi_{\widehat J_n^\pi}({\Ecal_n}^c\mid D^{(n)})\big]\to1.
$$
For the hierarchical Bayes posterior, the same holds with $P_{f_0}^{(n)}(\widehat J_n^\pi>MJ_n^*)$ replaced by $E_{f_0}^{(n)}[\pi(J>MJ_n^*\mid D^{(n)})]$, by Theorem \ref{Thm:HBGauss}. It therefore suffices to show that the respective bounds on $\|f-f_0\|_2$ in \eqref{Eq:ParamRate} and \eqref{Eq:ParamRateBoot} hold for all $f\in {\Acal_n}\cap {\Ecal_n}$ and all $n$ large enough.

We start with \eqref{Eq:ParamRate}. Recall that $F_0:=\Psi^{-1}\circ f_0\in H^\beta(\Ocal)$ is supported in $K$. Since $\beta\ge\zeta$, we have $f_0\in\Fcal\cap H^\zeta(\Ocal)$. Moreover, every $f\in {\Acal_n}$ satisfies $f|_{\partial\Ocal}=1=f_0|_{\partial\Ocal}$. Hence, for $f\in {\Acal_n}\cap {\Ecal_n}$, the stability estimate \eqref{Eq:StabEstim} yields
\begin{equation}
\label{Eq:ParamFirstPass}
    \|f-f_0\|_2
    \le {C_G}(f_0)\big(1+M^\omega(J_n^*\log n)^{\omega\max(1,\zeta)/2}\big)M^\theta\varepsilon_n^\theta
    {\lesssim} r_n,
\end{equation}
where $r_n:=(J_n^*\log n)^{\omega\max(1,\zeta)/2}\varepsilon_n^\theta$, since $J_n^*\log n\ge1$. This proves \eqref{Eq:ParamRate}.

We now turn to \eqref{Eq:ParamRateBoot}, and show that, under the more stringent regularity condition \eqref{Eq:BootCond}, the above crude posterior contraction rate in $L^2$-loss for $f$ can be leveraged to prove that the $H^\zeta$-norms of all $f\in {\Acal_n}\cap {\Ecal_n}$ are in fact uniformly bounded in $n$. Bootstrapping the previous argument then yields \eqref{Eq:ParamRateBoot}.

By \eqref{Eq:BootCond}, and since $\beta\ge\zeta$ and $\beta>d/2$, we may fix $\tilde\beta\in[\zeta,\beta]$ with $\tilde\beta>d/2$ such that $\theta(\beta+\kappa)>\tilde\beta+\omega\max(1,\zeta)d/2$. Let $f=\Psi\circ F\in {\Acal_n}\cap {\Ecal_n}$, with $F\in V_J$ and $J:=\lfloor MJ_n^*\rfloor$. Since $F-P_JF_0=P_J(F-F_0)\in V_J$, with $P_J$ the orthogonal projection from \eqref{Eq:SpectProj}, the spectral Bernstein inequality from Appendix \ref{Subsec:SpectralSobolev}, Weyl's asymptotics \eqref{Eq:Weyl}, the continuous embeddings $\widetilde H^{\tilde\beta}(\Ocal)\hookrightarrow H^{\tilde\beta}(\Ocal)\hookrightarrow C(\overline\Ocal)$ and $\widetilde H^{\tilde\beta}(\Ocal)\hookrightarrow\widetilde H^{\zeta}(\Ocal)\hookrightarrow H^{\zeta}(\Ocal)$, Remark \ref{Rem:CompSupp} and $\tilde\beta\le\beta$ give
\begingroup
\begin{equation}
\label{Eq:BootHzeta}
\begin{aligned}
    \|F\|_\infty+\|F\|_{H^\zeta}
    &\le \|P_JF_0\|_\infty+\|P_JF_0\|_{H^\zeta}+\|F-P_JF_0\|_\infty+\|F-P_JF_0\|_{H^\zeta}\\
    &\lesssim 1+J^{\tilde\beta/d}\|F-F_0\|_2.
\end{aligned}
\end{equation}
Now, Lemma \ref{Lem:InverseLink}, applied with $H=F_0$ and with $\|F_0\|_\infty$ in place of $R$, together with \eqref{Eq:BootHzeta} and the crude posterior contraction rate \eqref{Eq:ParamFirstPass}, yields 
$$
    \|F-F_0\|_2\lesssim\big(1+J^{\tilde\beta/d}\|F-F_0\|_2\big)\|f-f_0\|_2
    \lesssim r_n\big(1+J^{\tilde\beta/d}\|F-F_0\|_2\big).
$$
Recalling \eqref{Eq:OptimalRate} and that $J\le MJ_n^*$, the term $J^{\tilde\beta/d}r_n$ is, up to a constant and logarithmic factors, bounded by $n^{-(\theta(\beta+\kappa)-\tilde\beta-\omega\max(1,\zeta)d/2)/(2\beta+2\kappa+d)}$, which tends to zero by the choice of $\tilde\beta$. Hence, for all $n$ large enough, uniformly in $f\in\Acal_n\cap\Ecal_n$, the second summand in the last display can be absorbed into its left hand side, giving $\|F-F_0\|_2\lesssim r_n$, and hence $J^{\tilde\beta/d}\|F-F_0\|_2\lesssim J^{\tilde\beta/d}r_n\to0$. Inserting this into \eqref{Eq:BootHzeta}, we obtain $\|F\|_\infty+\|F\|_{H^\zeta}\lesssim1$, so that $\|f\|_{H^\zeta}\lesssim1$ by the composition estimate \eqref{Eq:CompSobolev}. Lastly, applying the stability estimate \eqref{Eq:StabEstim} once more, now with this improved bound on $\|f\|_{H^\zeta}$, we conclude that, for all $f\in\Acal_n\cap\Ecal_n$ and all $n$ large enough, $\|f-f_0\|_2\lesssim\varepsilon_n^\theta$, which proves \eqref{Eq:ParamRateBoot}.
\endgroup
\end{proof}

%
%
%

\section{Proofs for Section \ref{Sec:PDEInvProb}}
\label{Sec:PDEProofs}

We prove the new low-regularity stability estimate for Darcy's problem from Proposition \ref{Prop:DarcyStab}, and then combine it with the general theory from Appendices \ref{Sec:GenEBHB} and \ref{Sec:GaussProofs} to derive the posterior contraction rates in Corollary \ref{Thm:DarcyFwd} and Theorem \ref{Thm:DarcyParam}. We then proceed analogously for the Schr\"odinger equation, proving Proposition \ref{Prop:SchrStab}, Corollary \ref{Thm:SchrFwd} and Theorem \ref{Thm:SchrParam} in Appendix \ref{Subsec:SchrProofs}.

%

\subsection{Proof of Proposition \ref{Prop:DarcyStab}}
\label{Subsec:DarcyStabProof}

Write $h:=f-f_0$. Since $f,f_0\in\Fcal\subset C^\eta(\overline\Ocal)$ with $\eta>1$, we have $G_f,G_{f_0}\in C^2(\overline\Ocal)$, cf.~Section \ref{Subsec:Darcy}. Moreover, $h\in H^2(\Ocal)\cap C(\overline\Ocal)$ vanishes on $\partial\Ocal$, so that $h\in H^2_0(\Ocal)$. Define the operator $T_{f_0}:H^1_0(\Ocal)\to L^2(\Ocal)$, $T_{f_0}(h):=\nabla\cdot(h\nabla G_{f_0})$. We provide upper and lower bounds for
$$
	\|T_{f_0}(h)\|_{(H_0^2)^*}
	:=\sup_{\varphi\in H^2_0(\Ocal):\|\varphi\|_{H^2}\le 1}\left|\langle T_{f_0}(h),\varphi\rangle_2\right|.
$$

We start with the lower bound. Under \eqref{Eq:DarcySource}, there exist $c_1,c_2>0$ such that
\begin{equation}
\label{Eq:DarcyCoerc}
	\inf_{x\in\Ocal}\left\{\frac12\Delta G_{f_0}(x)+c_1|\nabla G_{f_0}(x)|^2\right\}\ge c_2;
\end{equation}
see the discussion after \citet[eq.~(2.17)]{nickl2023bayesian}. Let $\varphi_h:=he^{-2c_1G_{f_0}}$. Since $e^{-2c_1G_{f_0}}\in C^2(\overline\Ocal)$, the Leibniz rule implies that $\varphi_h\in H^2_0(\Ocal)$, with $\|\varphi_h\|_{H^2}\le c_3\|h\|_{H^2}$, so that
$$
	\|T_{f_0}(h)\|_{(H_0^2)^*}
	\ge\frac{|\langle T_{f_0}(h),\varphi_h\rangle_2|}{c_3\|h\|_{H^2}}.
$$
We estimate the numerator from below. Since $T_{f_0}(h)=h\Delta G_{f_0}+\nabla h\cdot\nabla G_{f_0}$,
$$
	\langle T_{f_0}(h),\varphi_h\rangle_2
	=\int_\Ocal h^2e^{-2c_1G_{f_0}}\Delta G_{f_0}dx
	+\frac12\int_\Ocal e^{-2c_1G_{f_0}}\nabla(h^2)\cdot\nabla G_{f_0}dx.
$$
Using that $h|_{\partial\Ocal}=0$, integration by parts shows that the second integral equals
$$
	-\frac12\int_\Ocal h^2\,\nabla\cdot\big(e^{-2c_1G_{f_0}}\nabla G_{f_0}\big)dx
	=-\frac12\int_\Ocal h^2e^{-2c_1G_{f_0}}\Delta G_{f_0}dx
	+c_1\int_\Ocal h^2e^{-2c_1G_{f_0}}|\nabla G_{f_0}|^2dx.
$$
Consequently, by \eqref{Eq:DarcyCoerc} and recalling that $\|G_{f_0}\|_\infty\le A_G$,
$$
	\langle T_{f_0}(h),\varphi_h\rangle_2
	=\int_\Ocal h^2e^{-2c_1G_{f_0}}\Big(\frac12\Delta G_{f_0}+c_1|\nabla G_{f_0}|^2\Big)dx
	\ge c_2e^{-2c_1A_G}\|h\|_2^2.
$$
Combining the last two displays yields
\begin{equation}
\label{Eq:DarcyLower}
	\|T_{f_0}(h)\|_{(H_0^2)^*}
	\ge c_4\frac{\|h\|_2^2}{\|h\|_{H^2}},
	\qquad c_4:=c_2e^{-2c_1A_G}/c_3.
\end{equation}

We next provide an upper bound for $\|T_{f_0}(h)\|_{(H_0^2)^*}$ in terms of $\|G_f-G_{f_0}\|_2$. Since $\nabla\cdot(f\nabla G_f)=g=\nabla\cdot(f_0\nabla G_{f_0})$ on $\Ocal$, we have
$$
	T_{f_0}(h)
	=\nabla\cdot(f\nabla G_{f_0})-\nabla\cdot(f_0\nabla G_{f_0})
	=\nabla\cdot\big(f\nabla(G_{f_0}-G_f)\big).
$$
Fix any $\varphi\in H^2_0(\Ocal)$ with $\|\varphi\|_{H^2}\le1$. Since $G_{f_0}-G_f$ and $\varphi$ vanish on $\partial\Ocal$, two integrations by parts give $\langle T_{f_0}(h),\varphi\rangle_2=\langle G_{f_0}-G_f,\nabla\cdot(f\nabla\varphi)\rangle_2$. Hence, by the Cauchy--Schwarz inequality,
$$
	|\langle T_{f_0}(h),\varphi\rangle_2|
	\le\|G_f-G_{f_0}\|_2\big(\|f\Delta\varphi\|_2+\|\nabla f\cdot\nabla\varphi\|_2\big)
	\le c_5\|f\|_{C^1}\|G_f-G_{f_0}\|_2,
$$
whence
\begin{equation}
\label{Eq:DarcyUpper}
	\|T_{f_0}(h)\|_{(H_0^2)^*}
	\le c_5\|f\|_{C^1}\|G_f-G_{f_0}\|_2.
\end{equation}
Combining \eqref{Eq:DarcyLower} and \eqref{Eq:DarcyUpper} proves \eqref{Eq:DarcyStab} with $C_{\textnormal{stab}}(f_0):=c_5/c_4$. \qed

%
%
%

\subsection{Proof of posterior contraction rates for Darcy's problem}
\label{Subsec:DarcyRateProof}

The proofs of Theorems \ref{Thm:EBGauss}, \ref{Thm:HBGauss} and \ref{Thm:PenGauss} in Appendices \ref{Subsec:EBGaussProof}--\ref{Subsec:PenGauss} use the stability estimate \eqref{Eq:StabEstim} and the restriction \eqref{Eq:EBNuCond} on $\nu$ only through the lower bound on the implicit rates in Lemma \ref{Lem:AntiConc}. For Darcy's problem, we can replace the former with the new low-regularity Lipschitz stability estimate from Proposition \ref{Prop:DarcyStab}, which allows for a weaker restriction on $\nu$ and, in turn, a larger adaptation range for $\beta$. Throughout, $\tilde\varepsilon_{J,n}$ are the implicit rates from \eqref{Eq:ImplRate}, with $\tilde C>0$ as in Appendix \ref{Subsec:ImplRateBounds}.

\begin{lemma}
\label{Lem:DarcyAntiConc}
Let $G$ be the forward map associated to Darcy's problem from Section \ref{Subsec:Darcy}, with source $g$ satisfying \eqref{Eq:DarcySource}, and let $(\Pi_J)_{J\in\N}$ be the truncated Gaussian series priors from Section \ref{Subsec:BayesAppr}, with $\alpha\ge2$ and $\alpha>1+d/2$. Let $f_0\in\Fcal\cap H^\beta(\Ocal)$ satisfy $\min_{x\in\overline\Ocal}f_0(x)>f_{\textnormal{min}}$ and $f_0=1$ on $\Ocal\setminus K$, for some fixed compact set $K\subset\Ocal$, where $\beta\ge2$ and $\beta>d/2$, and let $\nu$ satisfy \eqref{Eq:DarcyNu}. Then there exist $C_*>0$, depending only on $\alpha$, $d$ and $\nu$, and $n_*\in\N$ such that, for all $n\ge n_*$ and $1\le J\le\lfloor n^\nu\rfloor$,
$$
    n\tilde\varepsilon_{J,n}^2\ge C_*\,J\log(nJ).
$$
\end{lemma}

\begin{proof}
We follow the proof of Lemma \ref{Lem:AntiConc}, with the same notation, and only detail the main changes. Let $n\ge4$, $1\le J\le\lfloor n^\nu\rfloor$, and let $\varepsilon_*:=(C_*J\log(nJ)/n)^{1/2}$ for $C_*>0$ to be chosen below. As in \eqref{Eq:AntiConcSplit}, with $R:=(2J\log n)^{1/2}$,
$$
    \Pi_J\big(f:\delta_G(f,f_0)\le\tilde C\varepsilon_*\big)
    \le e^{-J\log n/4}+\Pr\big(|Z|\le R,\ \delta_G(f,f_0)\le\tilde C\varepsilon_*\big).
$$

We show that there exists $c>0$, independent of $n$ and $J$, such that, for all $n$ large enough, uniformly in $1\le J\le\lfloor n^\nu\rfloor$,
\begin{equation}
\label{Eq:DarcyAntiConcInclusion}
    \big\{|Z|\le R,\ \delta_G(f,f_0)\le\tilde C\varepsilon_*\big\}
    \subseteq
    \big\{\|F-F_0\|_2\le r\big\},
    \qquad
    r:=cR^{3/2}(\tilde C\varepsilon_*)^{1/2}.
\end{equation}
On the event on the left hand side, arguing as in the proof of Lemma \ref{Lem:AntiConc} and using that $\alpha>1+d/2$ and $\alpha\ge2$, we have $\|f\|_{C^1}\lesssim R$ and $\|f\|_{H^2}\lesssim R^2$. Furthermore, $f_0\in\Fcal\cap H^2(\Ocal)$ since $\beta\ge2$. Hence, Proposition \ref{Prop:DarcyStab} {together with the triangle inequality} yields
$$
	\|f-f_0\|_2^2
	\lesssim\|f\|_{C^1}\big(\|f\|_{H^2}+\|f_0\|_{H^2}\big)\delta_G(f,f_0)
	\lesssim R^3\tilde C\varepsilon_*.
$$
To transfer this bound to $\|F-F_0\|_2$, fix $\tilde\beta\in(d/2,\beta]$ such that $\nu(2\tilde\beta/d+2)<1/2$, which is possible since $\nu<1/6$ by \eqref{Eq:DarcyNu}. We then obtain
$$
    \|F-F_0\|_2\lesssim\big(1+J^{\tilde\beta/d}\|F-F_0\|_2\big)\|f-f_0\|_2,
$$
and, using $\varepsilon_*^2\le2C_*J\log n/n$ and $R^2=2J\log n$,
$$
    J^{\tilde\beta/d}\|f-f_0\|_2
    \lesssim J^{\tilde\beta/d}R^{3/2}\varepsilon_*^{1/2}
    \lesssim n^{{\nu(\tilde\beta/d+1)-1/4}}\log n
    \to0,
$$
uniformly in $1\le J\le\lfloor n^\nu\rfloor$. This gives $\|F-F_0\|_2\lesssim\|f-f_0\|_2\lesssim R^{3/2}(\tilde C\varepsilon_*)^{1/2}$, with implicit constants independent of $n$ and $J$, which proves \eqref{Eq:DarcyAntiConcInclusion}.

By \eqref{Eq:DarcyAntiConcInclusion} and the Gaussian small ball probability upper bound in the proof of Lemma \ref{Lem:AntiConc}, provided that $\lambda_J^\alpha r^2<J$,
$$
	\Pr\big(|Z|\le R,\ \delta_G(f,f_0)\le\tilde C\varepsilon_*\big)
	\le\Pi_{F,J}\big(\|F-F_0\|_2\le r\big)
	\le\left(\frac{e\lambda_J^\alpha r^2}{J}\right)^{J/2}.
$$
By Weyl's asymptotics \eqref{Eq:Weyl}, $R^2=2J\log n$, $\varepsilon_*^2\le2C_*J\log (n)/n$ and $J\le n^\nu$,
$$
    \frac{\lambda_J^\alpha r^2}{J}
    \lesssim J^{\frac{2\alpha}d-1}R^3\varepsilon_*
    \lesssim J^{\frac{2\alpha}d+1}\frac{(\log n)^2}{n^{1/2}}
    \le(\log n)^2n^{-\gamma},
$$
where $ \gamma:=\frac12-\nu(\frac{2\alpha}d+1)>0$ since $\nu<1/(4\alpha/d+2)$ by \eqref{Eq:DarcyNu}. The proof is now concluded exactly as the one of Lemma \ref{Lem:AntiConc}, with $C_*:=\gamma/16$, noting that $\gamma<1/2$.
\end{proof}

With Lemma \ref{Lem:DarcyAntiConc} at hand, we now derive the posterior contraction rates in $L^2$-forward loss for Darcy's problem in Corollary \ref{Thm:DarcyFwd} by following the proofs of the general results from Appendix \ref{Sec:GaussProofs}, only detailing the required modifications.

\begin{proof}[Proof of Corollary \ref{Thm:DarcyFwd}]
As observed in Section \ref{Subsubsec:DarcyFwd}, the forward map of Darcy's problem satisfies the uniform upper bound \eqref{Eq:UnifBound}, as well as the forward estimate \eqref{Eq:FwdEstim} with $\kappa=\rho=1$ and $\tau=3$. Under the assumptions of Corollary \ref{Thm:DarcyFwd}, we further have $\beta\ge\alpha-d/2$ and $\beta>\max\{\eta,\rho,\kappa\}+d/2=\eta+d/2$, which are the requirements on $f_0$ in Lemma \ref{Lem:ForwardSmallBall}. Moreover, the conditions on $\beta$ in Corollary \ref{Thm:DarcyFwd} imply $\beta>2\alpha+d/2-1>3$, cf.~\eqref{Eq:DarcyNu}, so that $f_0$ satisfies the assumptions of Lemma \ref{Lem:DarcyAntiConc}.

We then follow the proofs of Theorems \ref{Thm:HBGauss} and \ref{Thm:PenGauss} in Appendices \ref{Subsec:HBGauss} and \ref{Subsec:PenGauss}, with Lemma \ref{Lem:DarcyAntiConc} and \eqref{Eq:DarcyNu} in place of Lemma \ref{Lem:AntiConc} and \eqref{Eq:EBNuCond}, and with the $H^\zeta$-norm bound derived in the last part of the proofs of Theorems \ref{Thm:HBGauss} and \ref{Thm:PenGauss} holding with $\zeta=2$, since $\alpha\ge2$ and $\alpha>d/2$. The additional $C^1$-norm bound in Corollary \ref{Thm:DarcyFwd} is obtained from the same steps using $\alpha>1+d/2$ and \eqref{Eq:CompNorm}, since $(J_n^*\log n)^{1/2}=n^{\frac{d}{2(2\beta+2+d)}}(\log n)^{\frac{(\beta+1)(d+2)}{2(2\beta+2+d)}}$ by \eqref{Eq:DarcyFwdRate}.
\end{proof}

Finally, we derive the state-of-the-art parameter recovery rates for Darcy's problem in Theorem \ref{Thm:DarcyParam} following the proof of Corollary \ref{Cor:ParamRate}, replacing the abstract stability estimate \eqref{Eq:StabEstim} with the new low-regularity stability estimate \eqref{Eq:DarcyStab}, and employing the posterior contraction rates in $L^2$-forward loss and the norm bounds provided by Corollary \ref{Thm:DarcyFwd}.

\begin{proof}[Proof of Theorem \ref{Thm:DarcyParam}]
With $M>0$ the constant from Corollary \ref{Thm:DarcyFwd}, let $\Acal_n$ be defined as in the proof of Corollary \ref{Cor:ParamRate}, and let
$$
	\Ecal_n:=\big\{f\in\Fcal:\ \delta_G(f,f_0)\le M\varepsilon_n,\ \|f\|_{H^2}\le MR_n^2,\ \|f\|_{C^1}\le MR_n\big\},
	\quad R_n:=(J_n^*\log n)^{1/2},
$$
with $\varepsilon_n$ and $J^*_n$ as in \eqref{Eq:DarcyFwdRate}. By Corollary \ref{Thm:DarcyFwd}, $\Ecal_n$ carries asymptotically full posterior mass. As in the proof of Corollary \ref{Cor:ParamRate}, it then suffices to prove the claimed bounds on $\|f-f_0\|_2$ uniformly in $f\in\Acal_n\cap\Ecal_n$, for all $n$ large enough. Recall that $F_0:=\Psi^{-1}\circ f_0\in H^\beta(\Ocal)$ is supported in $K$, cf.~Corollary \ref{Cor:TruthLink}, and that $f_0\in\Fcal\cap H^2(\Ocal)$ since $\beta>3$. Proposition \ref{Prop:DarcyStab} gives, for all $f\in\Acal_n\cap\Ecal_n$,
$$
	\|f-f_0\|_2^2
	\lesssim\|f\|_{C^1}\big(\|f\|_{H^2}+\|f_0\|_{H^2}\big)\delta_G(f,f_0)
	\lesssim R_n^3\varepsilon_n,
$$
that is, $\|f-f_0\|_2\lesssim r_n:=R_n^{3/2}\varepsilon_n^{1/2}$. This only requires the assumptions of Corollary \ref{Thm:DarcyFwd}, and proves the slower rate mentioned after Theorem \ref{Thm:DarcyParam}.

Next, by \eqref{Eq:DarcyParamCond}, we may fix $\tilde\beta\in(2+d/2,\beta]$ such that $\beta+1>2\tilde\beta+3d/2$, so that $(J_n^*)^{\tilde\beta/d}r_n\to0$. For any fixed $\gamma\in(2,\tilde\beta-d/2)$, the bootstrap step of the proof of Corollary \ref{Cor:ParamRate}, with $C^\gamma(\overline\Ocal)$ in place of $H^\zeta(\Ocal)$ and the present $r_n$, then yields $\|F-F_0\|_2\lesssim r_n$ and $\|F\|_{C^\gamma}\lesssim1$, whence $\|f\|_{C^1}\lesssim1$ by \eqref{Eq:CompNorm}.

Lastly, in place of the abstract stability estimate \eqref{Eq:StabEstim}, we use Proposition \ref{Prop:DarcyStab} as follows. Since $\|F\|_{C^\gamma}\lesssim1$ and $F_0\in H^\beta(\Ocal)\subset C^\gamma(\overline\Ocal)$, Lemmas \ref{Lem:InverseLink} and \ref{Lem:CompLip} give $\|F-F_0\|_2\lesssim\|f-f_0\|_2$ and $\|f-f_0\|_{H^2}\lesssim\|F-F_0\|_{H^2}$. Moreover, with $J:=\lfloor MJ_n^*\rfloor$, by the spectral Bernstein inequality, Weyl's asymptotics, and the approximation properties of $P_J$ from Appendix \ref{Subsec:SpectralSobolev}, and by Remark \ref{Rem:CompSupp},
$$
	\|F-F_0\|_{H^2}
	\lesssim\|F-P_JF_0\|_{\widetilde H^2}+\|F_0-P_JF_0\|_{\widetilde H^2}
	\lesssim J^{2/d}\|F-F_0\|_2+J^{-(\beta-2)/d}.
$$
Combining the above bounds with Proposition \ref{Prop:DarcyStab}, and using that $\|f\|_{C^1}\lesssim1$ and $\delta_G(f,f_0)\le M\varepsilon_n$, we obtain
$$
	\|f-f_0\|_2^2
	\lesssim\|f-f_0\|_{H^2}\,\delta_G(f,f_0)
	\lesssim\varepsilon_n\big(J^{2/d}\|f-f_0\|_2+J^{-(\beta-2)/d}\big),
$$
whence, by Young's inequality and since $J_n^*\le J\le MJ_n^*$ and $J^{-(\beta+2)/d}\le\varepsilon_n$ by \eqref{Eq:DarcyFwdRate},
$$
	\|f-f_0\|_2
	\lesssim\varepsilon_nJ^{2/d}+\big(\varepsilon_nJ^{-(\beta-2)/d}\big)^{1/2}
	\lesssim(J_n^*)^{2/d}\varepsilon_n 
	= n^{-\frac{\beta-1}{2\beta+2+d}}(\log n)^{\frac{4\beta+(\beta+1)(d+2)}{2(2\beta+2+d)}},
$$
which proves \eqref{Eq:DarcyParamRate}.
\end{proof}

%
%
%

\subsection{Proofs for the Schr\"odinger equation}
\label{Subsec:SchrProofs}

We begin by proving the low-regularity Lipschitz stability estimate for the Schr\"odinger equation from Proposition \ref{Prop:SchrStab}. Based on this, the proofs of the posterior contraction rates in Corollary \ref{Thm:SchrFwd} and Theorem \ref{Thm:SchrParam} follow the same steps as the ones for Darcy's problem in Appendix \ref{Subsec:DarcyRateProof}, and we only point out the required modifications.

\begin{proof}[Proof of Proposition \ref{Prop:SchrStab}]

Recall that $G_{f_0}\in C^2(\overline\Ocal)$. Furthermore, we have $\inf_{x\in\Ocal}G_{f_0}(x)\ge b_{\textnormal{min}}e^{-c_1\|f_0\|_\infty}>0$ for some $c_1>0$ depending only on $\Ocal$ and $d$, cf.~\citet[eq.~(5.36)]{nickl2020convergence}. It follows that $G_{f_0}^{-1}\in C^2(\overline\Ocal)$, with $\|G_{f_0}^{-1}\|_{C^2}\le c_2$ for some $c_2>0$ depending only on $\Ocal$, $d$, $b$, $\|f_0\|_\infty$ and $\|G_{f_0}\|_{C^2}$.

Write $h:=f-f_0$ and $w:=G_f-G_{f_0}$. Since $\Delta G_f=2fG_f$ and $\Delta G_{f_0}=2f_0G_{f_0}$ on $\Ocal$, and $G_f=G_{f_0}=b$ on $\partial\Ocal$, we have
$$
	\Delta w-2fw=2hG_{f_0},
	\ \textnormal{on}\ \Ocal,
	\qquad
	w|_{\partial\Ocal}=0,
$$
which yields the identity $h=\frac12\,\Delta w\,G_{f_0}^{-1}-f\,w\,G_{f_0}^{-1}$. Hence, by the triangle inequality,
\begin{equation}
\label{Eq:SchrTriangle}
	\|h\|_{(H^2_0)^*}
	\le
	\frac12\big\|\Delta w\,G_{f_0}^{-1}\big\|_{(H^2_0)^*}
	+\big\|f\,w\,G_{f_0}^{-1}\big\|_{(H^2_0)^*}.
\end{equation}

We proceed by estimating the first term in \eqref{Eq:SchrTriangle}. Let $\varphi\in H^2_0(\Ocal)$ satisfy $\|\varphi\|_{H^2}\le1$. Then, by the multiplicative inequality \citet[eq.~(A.3)]{nickl2023bayesian}, $G_{f_0}^{-1}\varphi\in H^2_0(\Ocal)$ and $\|G_{f_0}^{-1}\varphi\|_{H^2}\lesssim\|G_{f_0}^{-1}\|_{C^2}\|\varphi\|_{H^2}\le c_2$. Since $w$ and $G_{f_0}^{-1}\varphi$ both vanish on $\partial\Ocal$, Green's identity and the Cauchy--Schwarz inequality give
$$
	\big|\big\langle\Delta w\,G_{f_0}^{-1},\varphi\big\rangle_2\big|
	=\big|\big\langle w,\Delta\big(G_{f_0}^{-1}\varphi\big)\big\rangle_2\big|
	\le\|w\|_2\big\|G_{f_0}^{-1}\varphi\big\|_{H^2}
	\lesssim\|w\|_2.
$$
For the second term in \eqref{Eq:SchrTriangle}, we have, straightforwardly,
$$
	\big|\big\langle f\,w\,G_{f_0}^{-1},\varphi\big\rangle_2\big|
	\le\|f\|_\infty\big\|G_{f_0}^{-1}\big\|_\infty\|w\|_2\|\varphi\|_2
	\le c_2\|f\|_\infty\|w\|_2.
$$
Taking the supremum over all such $\varphi$ and combining the last two displays with \eqref{Eq:SchrTriangle} proves \eqref{Eq:SchrStab}.
\end{proof}

For the proofs of Corollary \ref{Thm:SchrFwd} and Theorem \ref{Thm:SchrParam}, we use the low-regularity Lipschitz stability estimate \eqref{Eq:SchrStab} in the following ratio form, which follows from the definition of $\|\cdot\|_{(H^2_0)^*}$ whenever $f-f_0\in H^2_0(\Ocal)\backslash\{0\}$:
\begin{equation}
\label{Eq:SchrRatio}
	\frac{\|f-f_0\|_2^2}{\|f-f_0\|_{H^2}}
	\le\|f-f_0\|_{(H^2_0)^*}
	\le C_{\textnormal{stab}}(f_0)\,(1+\|f\|_\infty)\,\|G_f-G_{f_0}\|_2.
\end{equation}
We note that the resulting bound has the same structure as the novel stability estimate \eqref{Eq:DarcyStab} for Darcy's problem, with the factor $1+\|f\|_\infty$ in place of $\|f\|_{C^1}$.

\begin{proof}[Proof of Corollary \ref{Thm:SchrFwd}]
As observed in Section \ref{Subsec:Schrodinger}, the forward map of the Schr\"odinger problem satisfies the uniform upper bound \eqref{Eq:UnifBound}, as well as the forward estimate \eqref{Eq:FwdEstim} with $\kappa=2$, $\rho=0$ and $\tau=2$. Under the assumptions of Corollary \ref{Thm:SchrFwd}, we further have $\beta\ge\alpha-d/2$ and $\beta>\max\{\eta,\rho,\kappa\}+d/2$, which are the requirements on $f_0$ in Lemma \ref{Lem:ForwardSmallBall}. Moreover, the conditions on $\beta$ in Corollary \ref{Thm:SchrFwd} imply $\beta>2\alpha+d/2-2>2$, cf.~\eqref{Eq:DarcyNu}, so that $f_0\in\Fcal\cap H^2(\Ocal)$.

The lower bound on the implicit rates from Lemma \ref{Lem:DarcyAntiConc} then holds for the forward map of the Schr\"odinger equation, with $\alpha>d/2$ in place of $\alpha>1+d/2$. Indeed, in its proof, it suffices to replace \eqref{Eq:DarcyStab} with \eqref{Eq:SchrRatio}, which applies since $f-f_0\in H^2_0(\Ocal)$ for all $f$ in the support of $\Pi_J$, and to replace the bound $\|f\|_{C^1}\lesssim R$ with $\|f\|_\infty\lesssim R$, which holds on the event $\{|Z|\le R\}$ since $\alpha>d/2$, by the Sobolev embedding and the composition estimate \eqref{Eq:CompNorm}. This yields the same inclusion \eqref{Eq:DarcyAntiConcInclusion}, and the rest of the proof of Lemma \ref{Lem:DarcyAntiConc} goes through unchanged.

With this analogue of Lemma \ref{Lem:DarcyAntiConc}, the proof of Corollary \ref{Thm:SchrFwd} is concluded as the one of Corollary \ref{Thm:DarcyFwd}, with the supremum norm bound obtained in place of the $C^1$-norm bound, using $\alpha>d/2$ and \eqref{Eq:CompNorm}.
\end{proof}

\begin{proof}[Proof of Theorem \ref{Thm:SchrParam}]
We follow the proof of Theorem \ref{Thm:DarcyParam}, with $J_n^*$ and $\varepsilon_n$ as in \eqref{Eq:SchrFwdRate}, and with the condition $\|f\|_{C^1}\le MR_n$ in the definition of $\Ecal_n$ replaced by $\|f\|_\infty\le MR_n$, so that $\Ecal_n$ carries asymptotically full posterior mass by Corollary \ref{Thm:SchrFwd}. The ratio-form stability estimate \eqref{Eq:SchrRatio} then gives, for all $f\in\Acal_n\cap\Ecal_n$,
$$
	\|f-f_0\|_2^2
	\lesssim(1+\|f\|_\infty)\big(\|f\|_{H^2}+\|f_0\|_{H^2}\big)\delta_G(f,f_0)
	\lesssim R_n^3\varepsilon_n,
$$
that is, $\|f-f_0\|_2\lesssim r_n:=R_n^{3/2}\varepsilon_n^{1/2}$. Next, by \eqref{Eq:SchrParamCond}, we may fix $\tilde\beta\in(2+d/2,\beta]$ such that $\beta+2>2\tilde\beta+3d/2$, so that $(J_n^*)^{\tilde\beta/d}r_n\to0$. For any fixed $\gamma\in(2,\tilde\beta-d/2)$, the bootstrap step of the proof of Corollary \ref{Cor:ParamRate}, with $C^\gamma(\overline\Ocal)$ in place of $H^\zeta(\Ocal)$ and the present $r_n$, then yields $\|F\|_{C^\gamma}\lesssim1$, whence $\|f\|_\infty\lesssim1$ by \eqref{Eq:CompNorm}. The remainder of the proof is identical to the last step of the proof of Theorem \ref{Thm:DarcyParam}, with \eqref{Eq:SchrRatio} in place of \eqref{Eq:DarcyStab}, and noting that $J^{-(\beta+2)/d}\le\varepsilon_n$ by \eqref{Eq:SchrFwdRate}. This yields $\|f-f_0\|_2\lesssim(J_n^*)^{2/d}\varepsilon_n$ for all $f\in\Acal_n\cap\Ecal_n$ and all $n$ large enough, which proves \eqref{Eq:SchrParamRate}.
\end{proof}

%
%
%
%
%

\section{Implementation details and additional numerical results}
\label{Sec:SimAppendix}

In this section, we describe the algorithms used in the simulation studies of Section \ref{Sec:Simulations}, present convergence diagnostics and provide additional numerical results. Following the general framework for the prior specification in Section \ref{Subsec:BayesAppr}, we parametrise functions $F:\overline\Ocal\to\R$ and conductivities $f:=\Psi\circ F:\overline\Ocal\to (f_{\textnormal{min}},\infty)$ by their coefficients in the Dirichlet-Laplacian eigenbasis, setting, for $J\in\Jcal=\{J_{\textnormal{min}},\dots,J_{\textnormal{max}}\}$ and $\theta=(\theta_1,\dots,\theta_J)^T\in\R^J$,
$$
    F_{J,\theta}:=\sum_{j=1}^J\theta_je_j,
    \qquad
    f_{J,\theta}:=\Psi\circ F_{J,\theta}.
$$
Then, for $\Pi_{F,J}$ the truncated Gaussian series prior in \eqref{Eq:FJ}, we have $F_{J,\theta}\sim\Pi_{F,J}$ if and only if $\theta\sim N(0,\Lambda_J^2)$, where $\Lambda_J:=\textnormal{diag}(\lambda_1^{-\alpha/2},\dots,\lambda_J^{-\alpha/2})\in\R^{J\times J}$. With $Y:=(Y_1,\dots,Y_n)^T$, the log-likelihood of the pairs $(J,\theta)$ is given, up to an additive constant, by
\begin{equation}
\label{Eq:SimLogLik}
    \ell_n(J,\theta)
    :=-\frac{1}{2\sigma^2}\sum_{i=1}^n\big(Y_i-u_{f_{J,\theta}}(X_i)\big)^2,
\end{equation}
where $u_{f_{J,\theta}}$ is the solution of \eqref{Eq:Darcy} with $f=f_{J,\theta}$, numerically approximated via a finite element method as described in Section \ref{Subsec:SimSetup}. 

%

\subsection{Empirical Bayes implementation}
\label{Subsec:EBImpl}

The empirical Bayes procedure consists of two stages. First, we compute Laplace approximations of the marginal likelihoods $m_n(J)$, $J\in\Jcal$, from \eqref{Eq:MargLik}, and locate their maximiser $\widehat J_n$, which serves as a numerical counterpart of the MMLE from \eqref{Eq:MMLE}. To this end, we combine standard methods for the computation of posterior modes and Laplace approximations in Bayesian inverse problems \citep[e.g.][]{bui2013computational} with the idea, going back to \citet{mackay1992bayesian}, of selecting hyperparameters by maximising Laplace approximations of the marginal likelihoods; see also \citet{barajas2019approximate} for a related empirical Bayes approach in PDE models. Second, we approximately sample from the empirical Bayes posterior $\Pi_{\widehat J_n}(\cdot\mid D^{(n)})$ via the pCN algorithm \citep{cotter2013mcmc}.

%

\subsubsection{Posterior modes}

For fixed $J\in\Jcal$, we work in the whitened coordinates $\vartheta\in\R^J$ given by $\theta=\Lambda_J\vartheta$, under which the prior on the coefficients becomes the standard Gaussian $N(0,I_J)$, with $I_J$ the identity matrix of $\R^{J\times J}$. For $\vartheta\in\R^J$, writing $\Gcal_J(\vartheta):=(u_{f_{J,\Lambda_J\vartheta}}(X_1),\dots,u_{f_{J,\Lambda_J\vartheta}}(X_n))^T$, the negative log-posterior density is, up to an additive constant,
\begin{equation*}
    Q_J(\vartheta)
    :=\frac{1}{2\sigma^2}|Y-\Gcal_J(\vartheta)|^2+\frac12|\vartheta|^2.
\end{equation*}
We compute a minimiser $\hat\vartheta_J$ of $Q_J$ by damped Gauss--Newton iterations \citep[Chapter~10]{nocedal2006numerical}. Denote by $\mathbf G_J(\vartheta)\in\R^{n\times J}$ the Jacobian matrix of $\Gcal_J$ at $\vartheta$. Then, the gradient of $Q_J$ and its Gauss--Newton approximation of the Hessian, obtained by neglecting the second derivatives of $\Gcal_J$, are given by
\begin{equation}
\label{Eq:EBGNHessian}
    \nabla Q_J(\vartheta)=\vartheta-\frac{1}{\sigma^2}\mathbf G_J(\vartheta)^T\big(Y-\Gcal_J(\vartheta)\big),
    \qquad
    H_J(\vartheta):=I_J+\frac{1}{\sigma^2}\mathbf G_J(\vartheta)^T\mathbf G_J(\vartheta).
\end{equation}
Starting from an initial point $\vartheta^{(0)}$, the iterates are defined by
\begin{equation}
\label{Eq:GNIteration}
    \vartheta^{(m+1)}
    :=\vartheta^{(m)}-s_m H_J(\vartheta^{(m)})^{-1}\nabla Q_J(\vartheta^{(m)}),
    \qquad m=0,1,2,\dots,
\end{equation}
where the step length $s_m\in(0,1]$ is chosen by a backtracking line search \citep[Chapter~3]{nocedal2006numerical}. The optimisation routine is stopped when the predicted decrease of $Q_J$ or the norm of $\nabla Q_J$ falls below $10^{-4}$ (with at most $40$ iterations).

Each iteration \eqref{Eq:GNIteration} requires, besides the evaluation of the PDE solution $u_{f_{J,\Lambda_J\vartheta^{(m)}}}$ at the design, the Jacobian $\mathbf G_J(\vartheta^{(m)})$, which we compute exploiting the `sensitivity equations'. Specifically, for $k=1,\dots,J$, the derivative of $\vartheta\mapsto u_{f_{J,\Lambda_J\vartheta}}$ in the direction of the $k$-th coordinate vector is the solution $w_k$ of the linearised problem
$$
\begin{cases}
	\nabla\cdot(f\nabla w_k)=-\nabla\cdot\big(\Psi'(F)\,\lambda_k^{-\alpha/2}e_k\nabla u_f\big), & \text{on}\ \Ocal,\\
	w_k=0, & \text{on}\ \partial\Ocal,
\end{cases}
$$
with $F=F_{J,\Lambda_J\vartheta}$ and $f=\Psi\circ F$, so that $(\mathbf G_J(\vartheta))_{ik}=w_k(X_i)$ for $i=1,\dots,n$. Since these $J$ problems share the differential operator of the forward problem, the Cholesky factorisation of the finite element system computed for it can be reused, reducing the cost of the numerical evaluation of the Jacobian.

	The above minimisation routines are performed sequentially over $J\in\Jcal$: for $J=J_{\textnormal{min}}$, we take $\vartheta^{(0)}=0$, while for $J+1$ we take $\vartheta^{(0)}=(\hat\vartheta_J^T,0)^T$, exploiting the nested structure of the approximation spaces. In all our experiments, the iterations terminated by the predicted-decrease criterion for every $J\in\Jcal$.

%

\subsubsection{Laplace approximation of the marginal likelihood, MMLE and MAP}\label{Subsec:LapApprox}

In the whitened coordinates, for each $J\in\Jcal$, $m_n(J)=(2\pi)^{-J/2}\int_{\R^J}e^{-Q_J(\vartheta)}d\vartheta$, up to a multiplicative constant independent of $J$. A second order expansion of $Q_J$ around the above minimiser $\hat\vartheta_J$, with the Hessian replaced by its Gauss--Newton approximation from \eqref{Eq:EBGNHessian}, yields, up to an additive constant independent of $J$, the Laplace approximation \citep[e.g.][]{schillings2020convergence}
\begin{equation}
\label{Eq:EBLaplace}
    \log m_n(J)
    \approx \tilde\ell_n(J):=
    -Q_J(\hat\vartheta_J)-\frac12\log\det H_J(\hat\vartheta_J).
\end{equation}
Our numerical counterpart of the MMLE \eqref{Eq:MMLE} is then defined as $\widehat J_n\in\argmax_{J\in\Jcal}\tilde\ell_n(J)$. In Figure \ref{Fig:SimJ}, the approximate marginal likelihoods $e^{\tilde\ell_n(J)}$, $J\in\Jcal$, are displayed normalised to sum to one.

	Once the approximate MMLE $\widehat J_n$ is identified, we readily obtain a numerical approximation of the MAP estimator of the empirical Bayes posterior $\Pi_{\widehat J_n}(\cdot\mid D^{(n)})$ from the corresponding whitened posterior mode $\hat\vartheta_{\widehat J_n}$, setting $\hat f_n^{\textnormal{MAP}}:=f_{\widehat J_n,\Lambda_{\widehat J_n}\hat\vartheta_{\widehat J_n}}$. The associated coefficients $\Lambda_{\widehat J_n}\hat\vartheta_{\widehat J_n}$ can serve as initialisation for the pCN algorithm below to sample from $\Pi_{\widehat J_n}(\cdot\mid D^{(n)})$.

\subsubsection{Posterior sampling via the pCN algorithm}

Given the approximate MMLE $\widehat J_n$, we sample from $\Pi_{\widehat J_n}(\cdot\mid D^{(n)})$ via the pCN algorithm \citep{cotter2013mcmc}. Given a step size $\delta\in(0,1/2)$, and the current coefficients $\theta\in\R^{\widehat J_n}$, we generate the proposal
\begin{equation}
\label{Eq:pCNProposal}
    \theta'
    =\sqrt{1-2\delta}\,\theta+\sqrt{2\delta}\,\xi,
    \qquad
    \xi\sim N(0,\Lambda_{\widehat J_n}^2),
\end{equation}
and accept it with probability $\min\{1,\exp(\ell_n(\widehat J_n,\theta')-\ell_n(\widehat J_n,\theta))\}$, where $\ell_n$ is the log-likelihood from \eqref{Eq:SimLogLik}. This coincides with the standard Metropolis--Hastings acceptance probability for the posterior distribution $\Pi_{\widehat J_n}(\cdot\mid D^{(n)})$, wherein the prior and the proposal densities cancel in view of the reversibility of the pCN proposal \eqref{Eq:pCNProposal} with respect to the Gaussian prior \citep[Proposition~1.2.2]{nickl2023bayesian}; in particular, the resulting Markov chain has invariant distribution $\Pi_{\widehat J_n}(\cdot\mid D^{(n)})$.

Algorithm \ref{Alg:EB} summarises the resulting approximate implementation of the empirical Bayes procedure.

\begin{algorithm}[ht]
\caption{Implementation of the empirical Bayes procedure}
\label{Alg:EB}
\KwInputs{Data $D^{(n)}$, truncation level range $\Jcal$, pCN step size $\delta$, number of pCN iterations $T$.}
\underline{\textbf{Stage 1: approximate MMLE}}\\
Set $\vartheta^{(0)}=0\in\R^{J_{\textnormal{min}}}$\;
\For{$J=J_{\textnormal{min}},\dots,J_{\textnormal{max}}$}{
    Compute $\hat\vartheta_J\approx\argmin_{\vartheta\in\R^J} Q_J(\vartheta)$ by the damped Gauss--Newton iterations from \eqref{Eq:GNIteration} started at $\vartheta^{(0)}$\;
    Compute $\tilde\ell_n(J)$ from \eqref{Eq:EBLaplace}\;
    Set $\vartheta^{(0)}=(\hat\vartheta_J^T,0)^T$\;
}
Set $\widehat J_n\in\argmax_{J\in\Jcal}\tilde\ell_n(J)$\;
\underline{\textbf{Stage 2: posterior sampling}}\\
Initialise $\theta^{(0)}\in\R^{\widehat J_n}$ (e.g.~at the MAP coefficients $\Lambda_{\widehat J_n}\hat\vartheta_{\widehat J_n}$)\;
\For{$t=1,\dots,T$}{
    Draw $\theta'$ according to \eqref{Eq:pCNProposal}, with $\theta=\theta^{(t-1)}$\;
    Set $\theta^{(t)}=\theta'$ with probability $\min\{1,\exp(\ell_n(\widehat J_n,\theta')-\ell_n(\widehat J_n,\theta^{(t-1)}))\}$, and $\theta^{(t)}=\theta^{(t-1)}$ otherwise\;
}
\end{algorithm}

%
%
%

\subsection{Hierarchical Bayes implementation}
\label{Subsec:HBImpl}

For the hierarchical Bayes procedure, we approximately sample from the joint posterior distribution of $(J,\theta)$, with $J$ restricted to $\Jcal$. To avoid trans-dimensional proposals for the coefficients, we follow the product-space strategy of \citet{carlin1995bayesian}, augmenting the coefficients with the inactive ones by setting
\begin{equation}
\label{Eq:AugmentedPosterior}
    \tilde\pi_n(J,\theta\mid D^{(n)})
    \propto
    e^{\ell_n(J,\theta_{1:J})}\,\pi(J)\varphi_{J_{\textnormal{max}}}(\theta),
    \qquad (J,\theta)\in\Jcal\times\R^{J_{\textnormal{max}}},
\end{equation}
where $\theta_{1:J}:=(\theta_1,\dots,\theta_J)$, $\ell_n$ is as in \eqref{Eq:SimLogLik},  and $\varphi_{J_{\textnormal{max}}}$ denotes the  probability density function of $N(0,\Lambda_{J_{\textnormal{max}}}^2)$. Since the likelihood depends only on the active coefficients $\theta_{1:J}$, the inactive ones $\theta_{J+1},\dots,\theta_{J_{\textnormal{max}}}$ are, conditionally on $J$, independent draws from the prior, and the marginal law of $(J,\theta_{1:J})$ under \eqref{Eq:AugmentedPosterior} is the hierarchical posterior arising from \eqref{Eq:HierPrior} and \eqref{Eq:FJ}.

We sample from \eqref{Eq:AugmentedPosterior} by a Metropolis-within-Gibbs algorithm, which, given the current state $(J,\theta)$, performs the following updates.
\begin{enumerate}
\item Active coefficients update: Propose $\theta'_{1:J}$ by applying the pCN proposal \eqref{Eq:pCNProposal} to $\theta_{1:J}$, with $\Lambda_J$ in place of $\Lambda_{\widehat J_n}$, set $\theta'_j:=\theta_j$ for $j=J+1,\dots,J_{\textnormal{max}}$, and accept $\theta'$ with probability $\min\{1,\exp(\ell_n(J,\theta'_{1:J})-\ell_n(J,\theta_{1:J}))\}$.
\item Truncation level update: propose $J'$ uniformly from the set of neighbours $\Ncal(J):=\{J-1,J+1\}\cap\Jcal$, leaving $\theta$ unchanged, and accept with probability
\begin{equation}
\label{Eq:HBJAcceptance}
    \min\left\{1,\exp\big(\ell_n(J',\theta_{1:J'})-\ell_n(J,\theta_{1:J})\big)\frac{\pi(J')\,|\Ncal(J)|}{\pi(J)\,|\Ncal(J')|}\right\}.
\end{equation}
\item Inactive coefficients update: draw $\theta_j\overset{\textnormal{ind}}{\sim}N(0,\lambda_j^{-\alpha})$, $j=J+1,\dots,J_{\textnormal{max}}$.
\end{enumerate}

	No ratio of Gaussian densities appears in the acceptance probability \eqref{Eq:HBJAcceptance}, since the Gaussian factor $\varphi_{J_{\textnormal{max}}}(\theta)$ in \eqref{Eq:AugmentedPosterior} does not depend on $J$. Note that, when $J'=J+1$, the newly activated coefficient $\theta_{J+1}$ is a fresh draw from its prior. The factors $|\Ncal(\cdot)|$ are the Metropolis--Hastings corrections at the endpoints of $\Jcal$. Each of the three updates leaves \eqref{Eq:AugmentedPosterior} invariant, the third one being an exact Gibbs step, and so does any composition of them. In particular, the truncation level need not be updated at every iteration. Since each proposed move of $J$ requires an additional forward solve for the computation of $\ell_n(J',\theta_{1:J'})$, and since the truncation level mixes considerably faster than the series coefficients (cf.~Appendix \ref{Subsec:SimDiagnostics}), in our implementation we propose a move of $J$ only every fifth iteration, while the other two updates are performed at every iteration. The procedure is summarised in Algorithm \ref{Alg:HB}.

\begin{algorithm}[ht]
\caption{Implementation of the hierarchical Bayes procedure}
\label{Alg:HB}
\KwInputs{Data $D^{(n)}$, truncation level range $\Jcal$, hyperprior $\pi$, initial state $(J^{(0)},\theta^{(0)})$, pCN step size $\delta$, number of iterations $T$.}
\For{$t=1,\dots,T$}{
    Update $\theta_{1:J^{(t-1)}}$ by a pCN step with acceptance probability $\min\{1,\exp(\ell_n(J^{(t-1)},\theta'_{1:J^{(t-1)}})-\ell_n(J^{(t-1)},\theta_{1:J^{(t-1)}}))\}$\;
    \If{$t$ is a multiple of $5$}{
        Draw $J'$ uniformly from $\Ncal(J^{(t-1)})$ and accept it with probability \eqref{Eq:HBJAcceptance}\;
    }
    Set $J^{(t)}$ to the current truncation level, and draw $\theta_j\overset{\textnormal{ind}}{\sim}N(0,\lambda_j^{-\alpha})$ for $j=J^{(t)}+1,\dots,J_{\textnormal{max}}$\;
    Set $\theta^{(t)}$ to the current coefficients\;
}
\end{algorithm}

%
%
%

\subsection{Initialisation, step size adaptation and convergence diagnostics}
\label{Subsec:SimDiagnostics}

%

\subsubsection{Initialisation and step size adaptation}

\begin{figure}[ht]
\centering
\begin{subfigure}[t]{0.48\textwidth}\centering
\includegraphics[width=\linewidth]{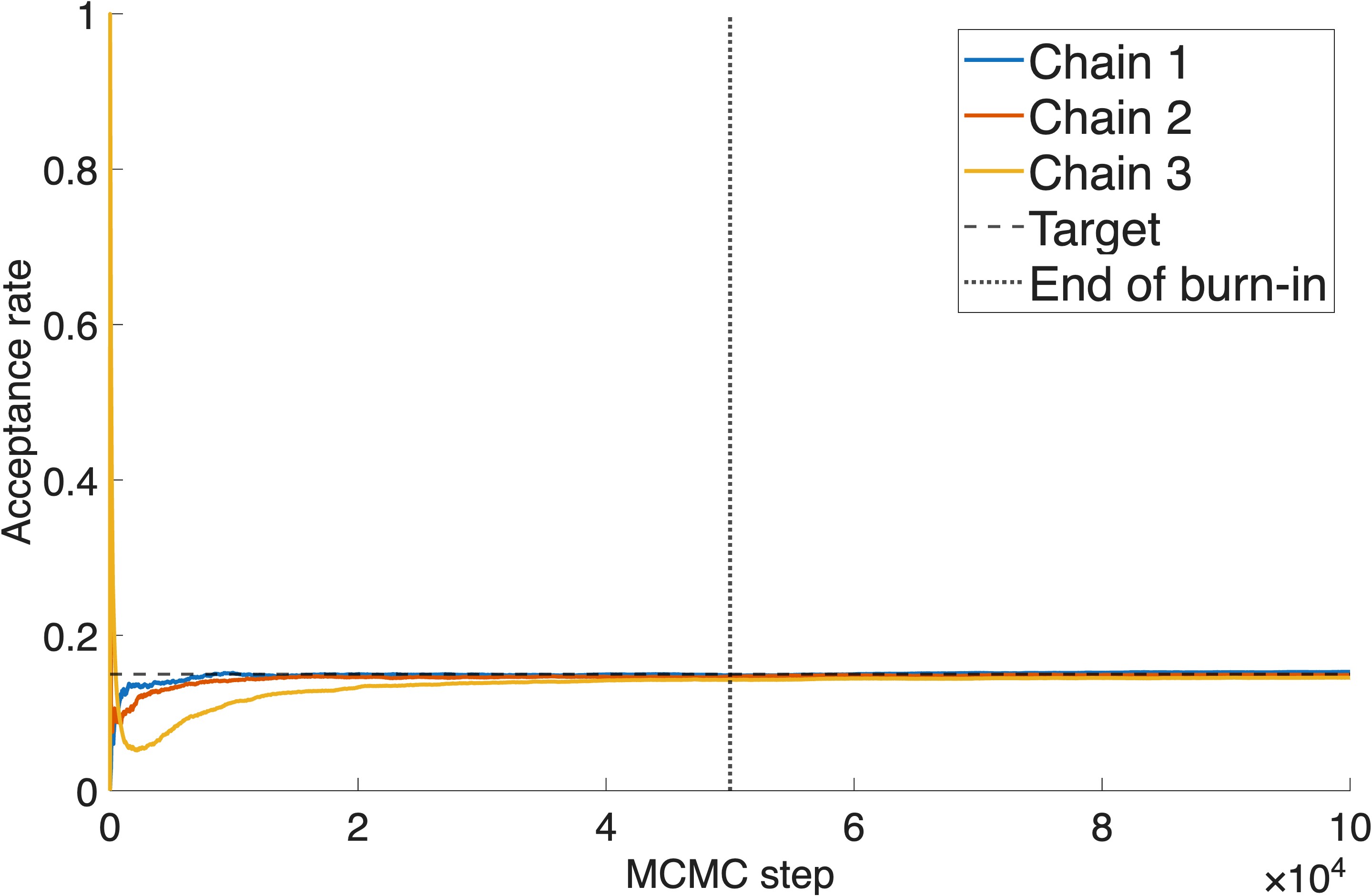}
\caption{EB}
\end{subfigure}\hfill
\begin{subfigure}[t]{0.48\textwidth}\centering
\includegraphics[width=\linewidth]{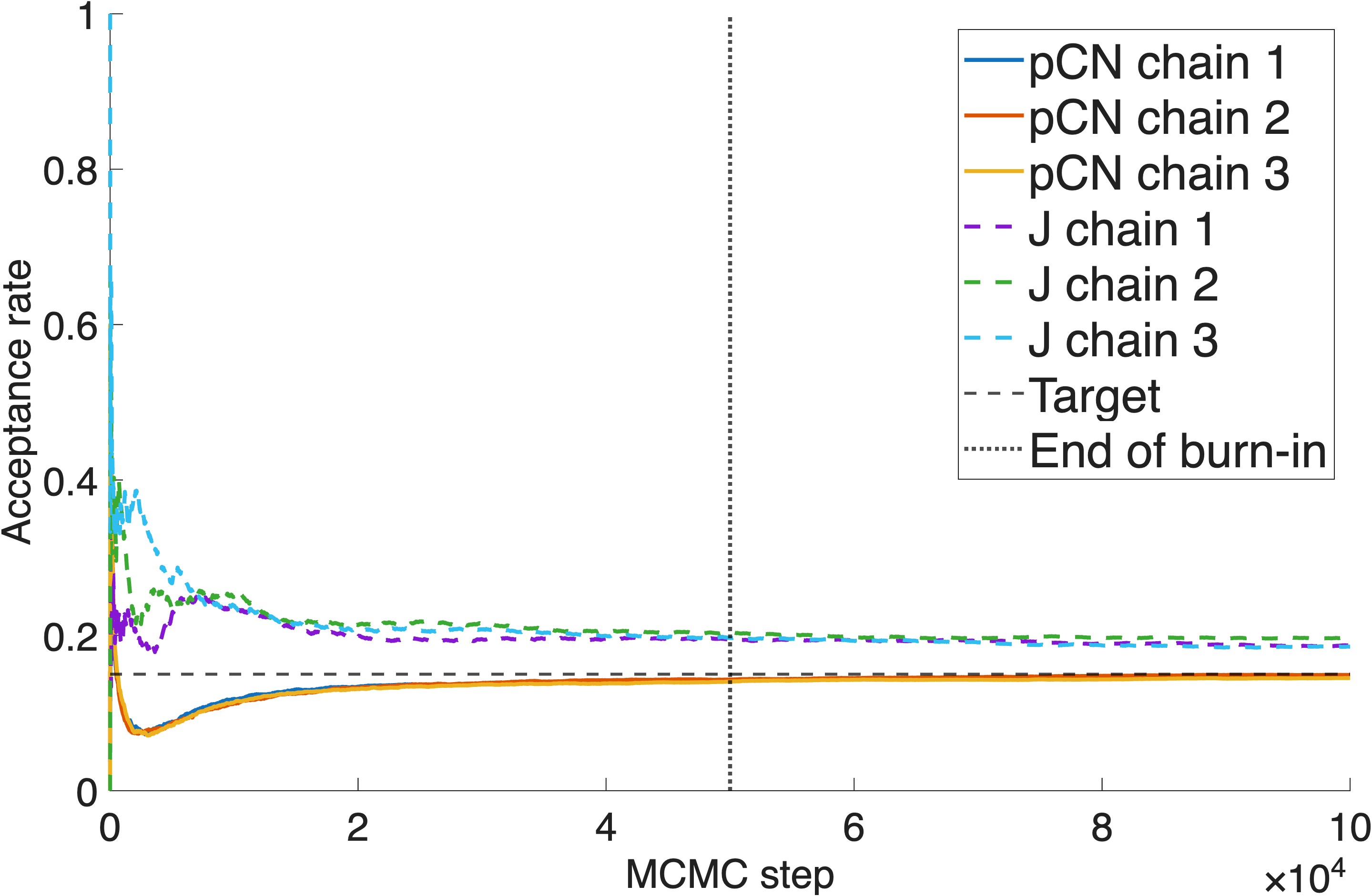}
\caption{HB}
\end{subfigure}
\caption{Left: running acceptance rates for the three pCN chains used in the implementation of the empirical Bayes procedure, for the ground truth $f_0^{(1)}$ with $n=5000$. Right: running acceptance rates for the three Metropolis-within-Gibbs chains used in the implementation of the hierarchical Bayes procedure, for the pCN updates of the active coefficients (solid lines) and for the moves of the truncation level (dashed lines). The horizontal dashed line marks the target acceptance rate $a^*=0.15$.}
\label{Fig:SimAcceptance}
\end{figure}

In all experiments, both the empirical and hierarchical Bayes procedures are run with three independent chains. For the former, the pCN chains are initialised at the computed posterior mode $\Lambda_{\widehat J_n}\hat\vartheta_{\widehat J_n}$, at the prior mean $\theta=0$, and at a draw from the prior, respectively. For the latter, the Metropolis-within-Gibbs chains are initialised at the truncation levels $J^{(0)}=30$, $60$ and $90$, respectively, with the active coefficients drawn from the prior. During the first half of each chain, namely the first $50{,}000$ iterations, which are discarded as burn-in, the pCN step size, initialised at $\delta_0=2.5\times10^{-4}$, is adapted by the Robbins--Monro-type recursion \citep[cf.][]{andrieu2008tutorial}
$$
    \log\delta_{t+1}=\log\delta_t+(t+10)^{-0.6}\big(a_t-a^*\big),
$$
where $a_t$ is the acceptance probability of the proposal at iteration $t$, and $a^*\in(0,1)$ is the target acceptance rate, set to $a^*=0.15$ for both procedures in our implementation. After the burn-in, the step size is kept fixed, so that the retained iterates are generated by a time-homogeneous Markov chain with the correct invariant distribution. Figure \ref{Fig:SimAcceptance} displays, for the ground truth $f_0^{(1)}$ and $n=5000$, the running acceptance rates of the coefficient updates, which approach the target value $a^*$, and, for the hierarchical procedure, of the proposed moves of the truncation level.

%

\subsubsection{Convergence diagnostics}

We consider several metrics to monitor the behaviour of the implemented samplers and the reliability of the obtained inferences. First, we assess the Monte Carlo accuracy of the posterior means of the conductivity by splitting the retained iterates of each run into $B=10$ consecutive blocks of $5000$ samples, computing the corresponding block means $\bar f_{n,b}$, $b=1,\dots,B$, pooled over the three chains, and estimating the Monte Carlo standard error of $\bar f_n$ by the method of batch means, in $L^2$-norm relative to $\|f_0\|_2$,
$$
    \textnormal{MCSE}(\bar f_n)
    :=\frac{1}{\|f_0\|_2}\Big(\frac{1}{B(B-1)}\sum_{b=1}^B\|\bar f_{n,b}-\bar f_n\|_2^2\Big)^{1/2}.
$$
We further record the `discrepancy' among the three chains, by computing the maximal relative $L^2$-distance $\max_{c\neq c'}\|\bar f_n^{(c)}-\bar f_n^{(c')}\|_2/\|f_0\|_2$ between the posterior means $\bar f_n^{(c)}$, $c=1,2,3$, each computed from all the retained iterates of the corresponding chain.

	Alongside the above metrics for the posterior means, we also assess the mixing of the samplers via the rank-normalised split-$\hat R$ statistics and the bulk effective sample sizes (ESS) \citep{vehtari2021rank} of the log-likelihood, of the first ten series coefficients and, for the hierarchical procedure, of the truncation level $J$, computed from the retained iterates. We report them for the ground truth $f_0^{(1)}$ and all considered sample sizes $n\in\{500,1000,5000\}$; those for the other ground truths are similar.

	Table \ref{Tab:SimStability} shows that, for both procedures and all sample sizes, the Monte Carlo standard errors of the posterior means are below $1\%$, about one order of magnitude smaller than the corresponding estimation errors in Table \ref{Tab:SimErrors}, and that the posterior means computed from the three chains separately agree to within about $1$--$4\%$. The largest discrepancy between chains, obtained for the empirical Bayes procedure with $n=1000$, indicates some residual slow variation of the chain-wise means over the retained iterations, which however remains small compared to the estimation error.

\begin{table}[ht]
\centering
\small
\begin{tabular}{l|cc|cc}
\hline
 & \multicolumn{2}{c|}{Empirical Bayes} & \multicolumn{2}{c}{Hierarchical Bayes}\\
\cline{2-5}
$n$ & MCSE & Chain discrepancy & MCSE & Chain discrepancy\\
\hline
500  & 0.66\% & 1.12\% & 0.84\% & 1.44\%\\
1000 & 0.82\% & 4.02\% & 0.87\% & 2.29\%\\
5000 & 0.39\% & 1.29\% & 0.33\% & 1.01\%\\
\hline
\end{tabular}
\caption{Relative Monte Carlo standard errors $\textnormal{MCSE}(\bar f_n)$ of the posterior means, computed by batch means over $10$ blocks of $5000$ retained iterates, and maximal relative $L^2$-distances between the posterior means computed from the three chains separately, for the ground truth $f_0^{(1)}$ for the sample sizes $n\in\{500,1000,5000\}$.}
\label{Tab:SimStability}
\end{table}

\begin{figure}[ht]
\centering
\begin{subfigure}[t]{0.48\textwidth}\centering
\includegraphics[width=\linewidth]{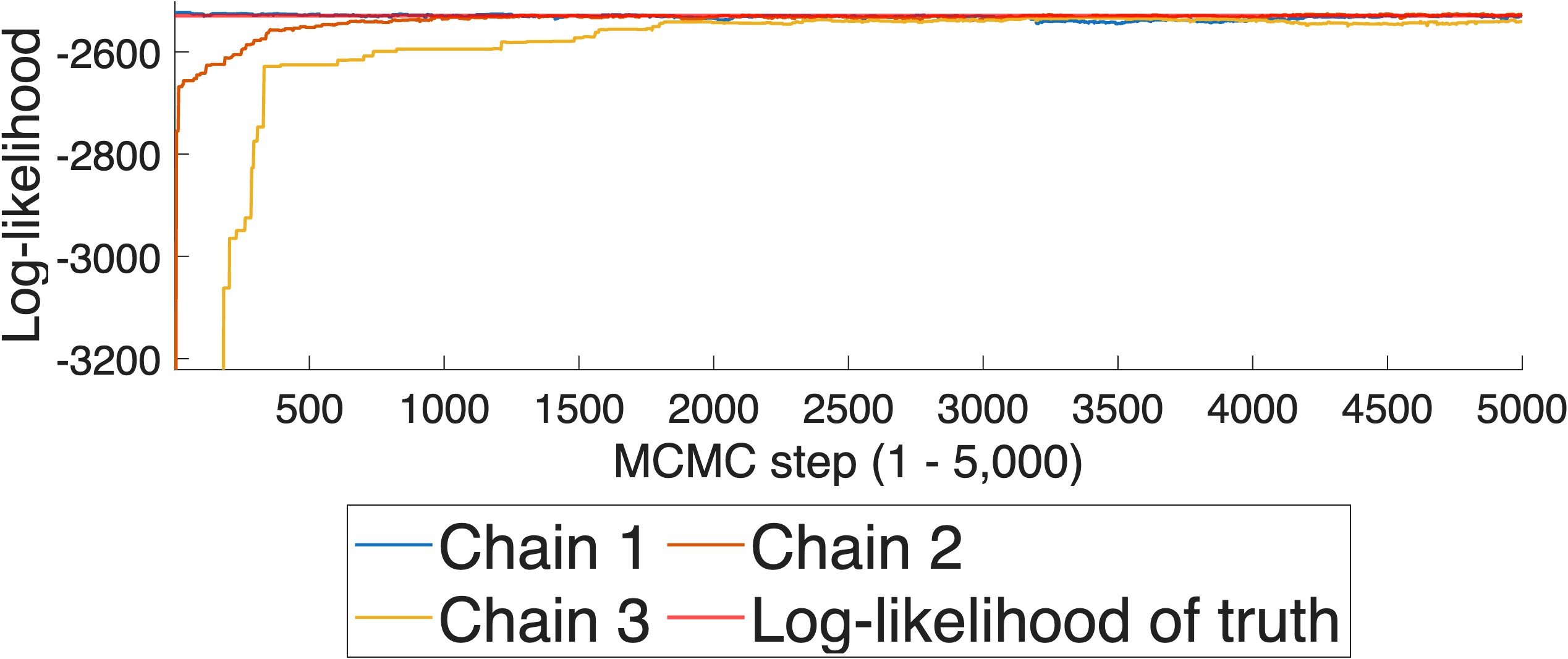}
\caption{EB, steps $1$--$5{,}000$}
\end{subfigure}\hfill
\begin{subfigure}[t]{0.48\textwidth}\centering
\includegraphics[width=\linewidth]{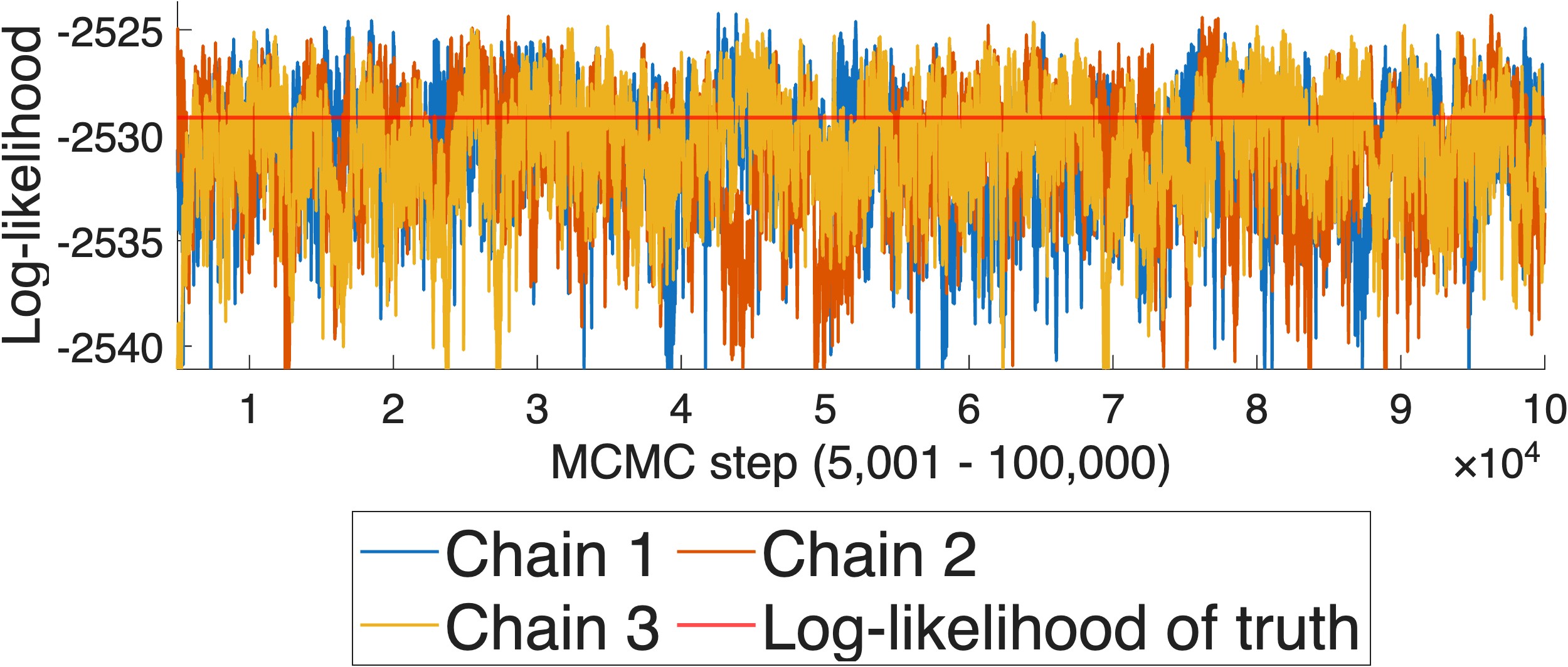}
\caption{EB, steps $5{,}001$--$100{,}000$}
\end{subfigure}

\medskip

\begin{subfigure}[t]{0.48\textwidth}\centering
\includegraphics[width=\linewidth]{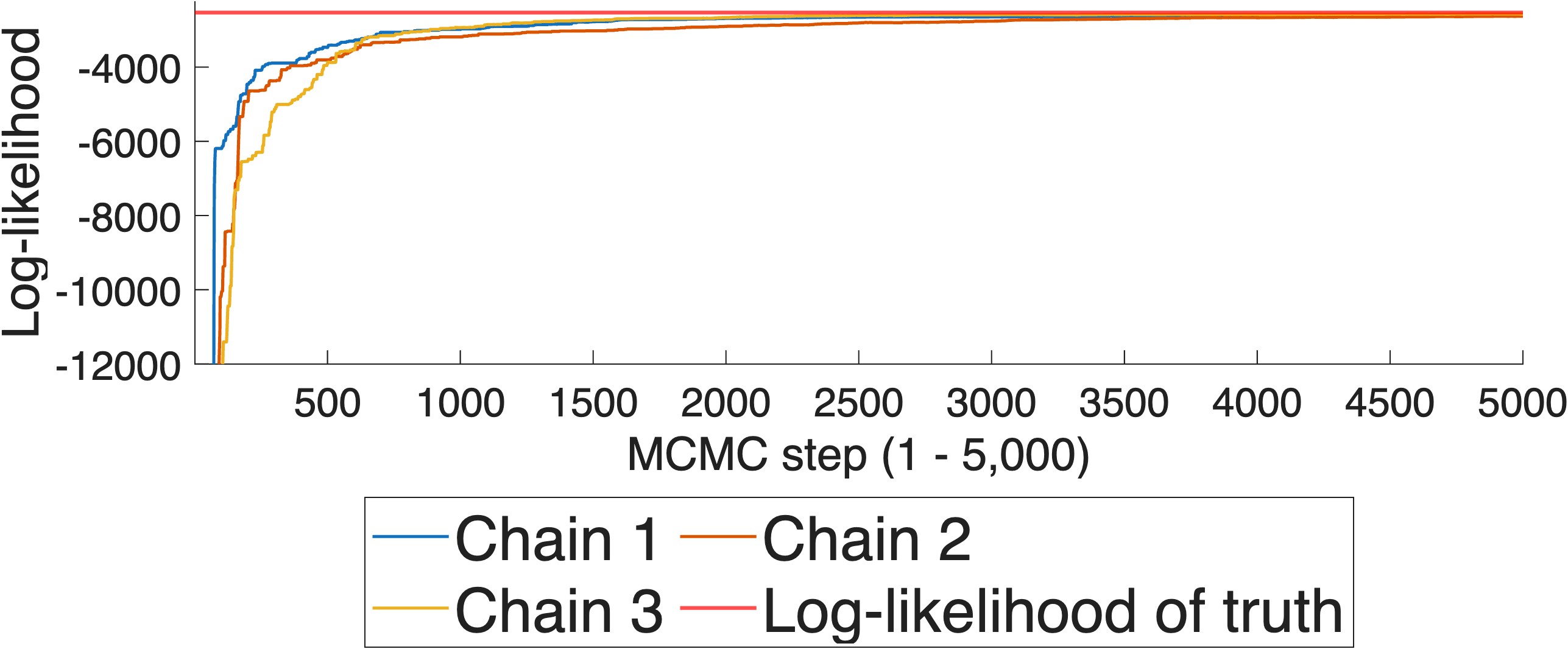}
\caption{HB, steps $1$--$5{,}000$}
\end{subfigure}\hfill
\begin{subfigure}[t]{0.48\textwidth}\centering
\includegraphics[width=\linewidth]{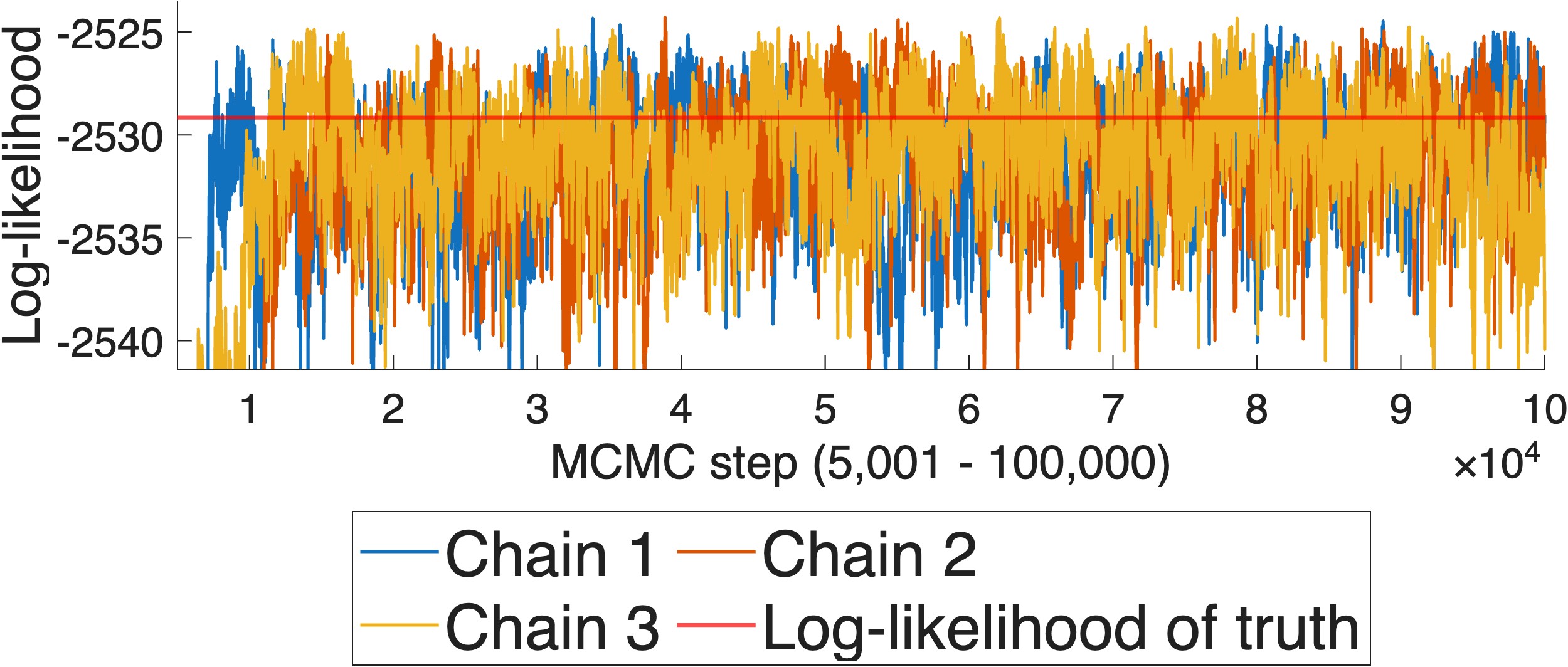}
\caption{HB, steps $5{,}001$--$100{,}000$}
\end{subfigure}
\caption{Trace plots of the log-likelihood for the three chains, for the ground truth $f_0^{(1)}$ with $n=5000$, over steps $1$--$5{,}000$ (left) and $5{,}001$--$100{,}000$ (right), for the empirical Bayes procedure (top row) and the hierarchical Bayes procedure (bottom row).}
\label{Fig:SimTraces}
\end{figure}

The split-$\hat R$ statistics of the log-likelihood shown in Table \ref{Tab:SimMixing} (first two blocks) provide evidence of satisfactory mixing, albeit with some remaining autocorrelation. The obtained values are close to the threshold $1.01$ recommended by \citet{vehtari2021rank}, exceeding it slightly for $n=5000$ and, for the hierarchical procedure, for $n=1000$, while the corresponding ESS decrease as $n$ increases. This is visually corroborated by the log-likelihood trace plots in Figure \ref{Fig:SimTraces}, which, for both procedures, move from the different starting points to the region of high posterior probability well within the burn-in, after which they overlap and fluctuate around the log-likelihood of the ground truth. The series coefficients instead mix more slowly, and comparably under both procedures, with maximal split-$\hat R$ of $1.061$ and minimum bulk ESS of $54$. This could be improved, for instance, by preconditioning the pCN proposals with the covariance matrix of the Laplace approximation from Appendix \ref{Subsec:LapApprox}, which however we did not deem necessary for the present illustration in view of the stability of the posterior means discussed above.

\begin{figure}[ht]
\centering
\begin{subfigure}[t]{0.32\textwidth}\centering
\includegraphics[width=\linewidth]{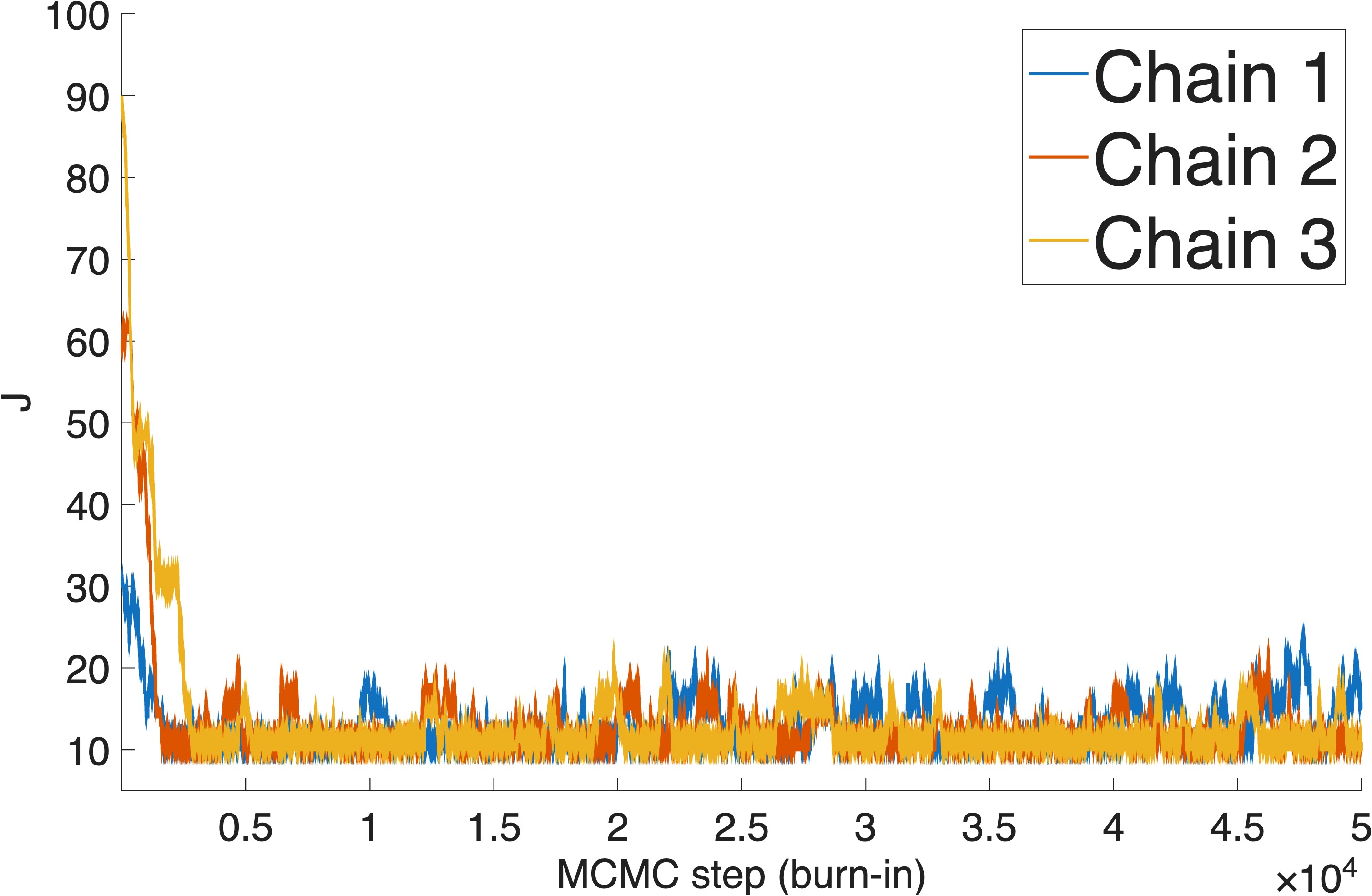}
\caption{$n=500$}
\end{subfigure}\hfill
\begin{subfigure}[t]{0.32\textwidth}\centering
\includegraphics[width=\linewidth]{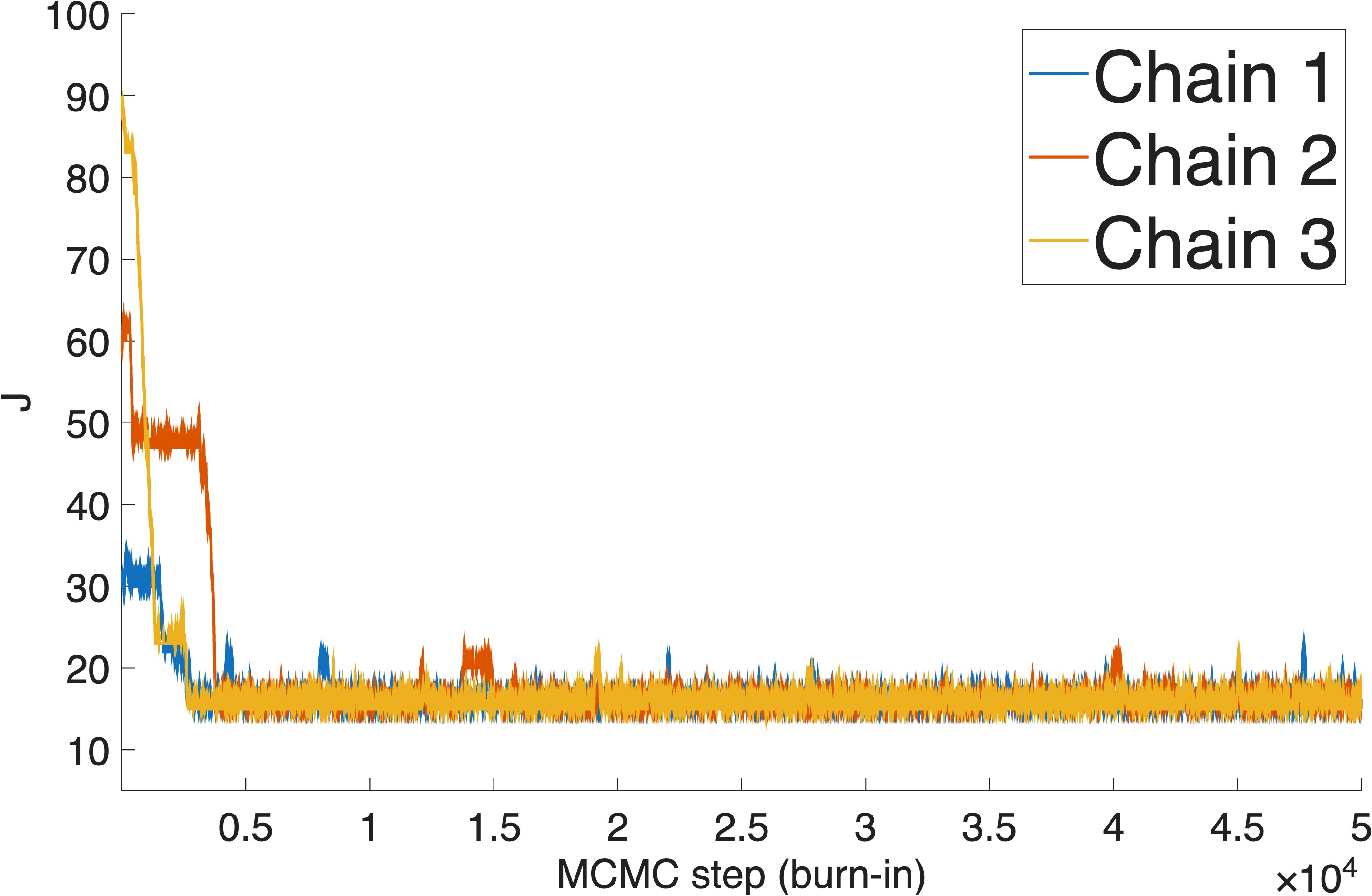}
\caption{$n=1000$}
\end{subfigure}\hfill
\begin{subfigure}[t]{0.32\textwidth}\centering
\includegraphics[width=\linewidth]{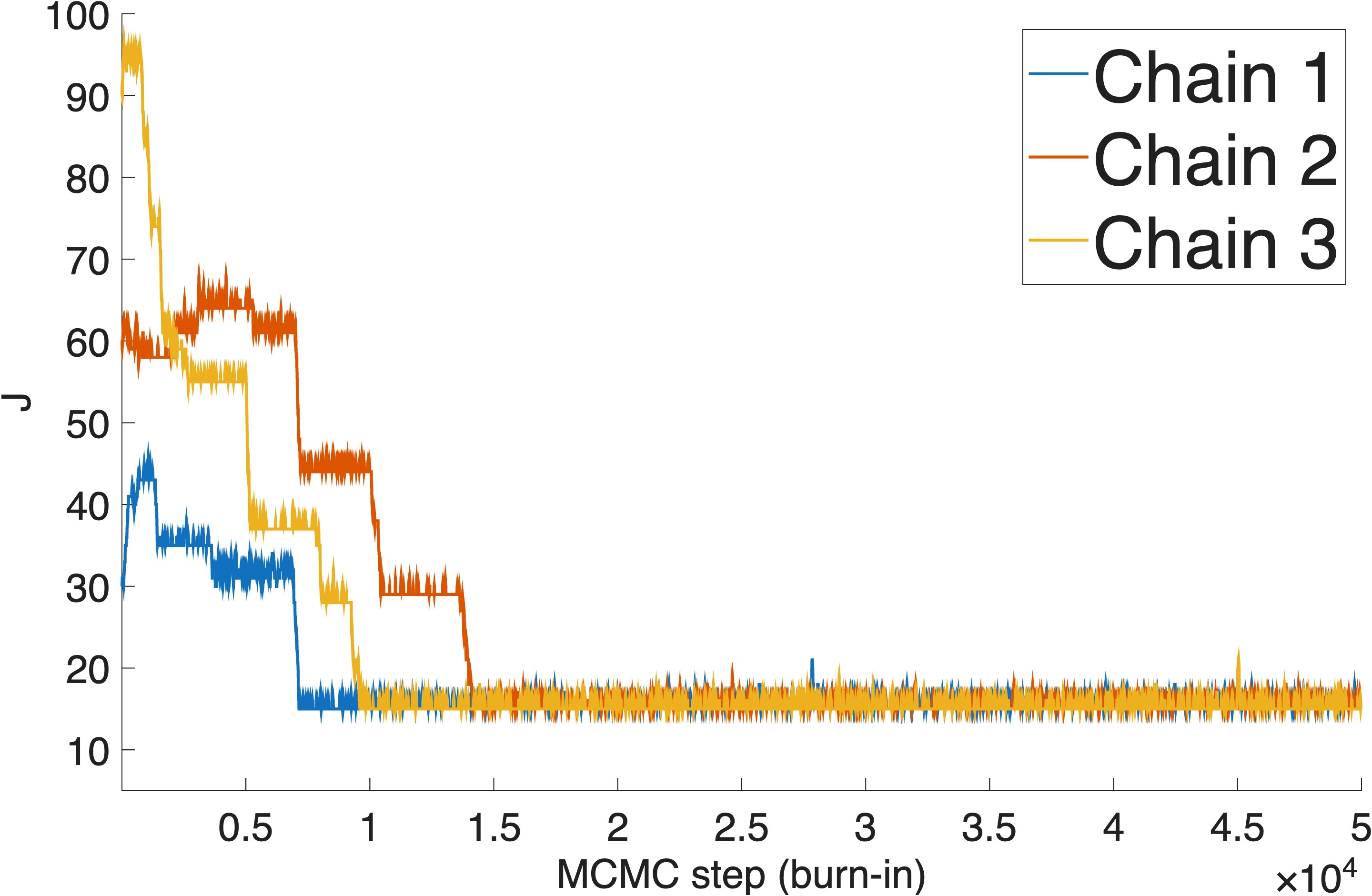}
\caption{$n=5000$}
\end{subfigure}
\caption{Trace plots of the truncation level $J$ during burn-in (steps $1$--$50{,}000$) for the three chains of the hierarchical Bayes procedure, initialised at $J^{(0)}=30$, $60$ and $90$, for the ground truth $f_0^{(1)}$ and sample sizes $n\in\{500,1000,5000\}$, to be compared with the corresponding posterior distributions of $J$ in Figure \ref{Fig:SimJ} (bottom row).}
\label{Fig:SimJTraces}
\end{figure}

On the other hand, the truncation level mixes well under the hierarchical procedure, with split-$\hat R$ values close to one at all sample sizes, and bulk ESS increasing with $n$, cf.~Table \ref{Tab:SimMixing} (last block). Figure \ref{Fig:SimJTraces} displays the trace plots of the truncation level over the burn-in period for all sample sizes, showing that the three chains, started at $J^{(0)}=30$, $60$ and $90$, reach the region of high posterior probability well within the burn-in.

\begin{table}[ht]
\centering
\small
\begin{tabular}{l|cc|cc|cc}
\hline
 & \multicolumn{2}{c|}{EB, log-likelihood} & \multicolumn{2}{c|}{HB, log-likelihood} & \multicolumn{2}{c}{HB, truncation level}\\
\cline{2-7}
$n$ & $\hat R$ & ESS & $\hat R$ & ESS & $\hat R$ & ESS\\
\hline
500  & 1.002 & 469 & 1.009 & 333 & 1.005 & 210\\
1000 & 1.008 & 284 & 1.011 & 288 & 1.003 & 993\\
5000 & 1.015 & 220 & 1.022 & 180 & 1.001 & 6268\\
\hline
\end{tabular}
\caption{Rank-normalised split-$\hat R$ statistics and bulk effective sample sizes (ESS) of the log-likelihood, for both procedures, and of the truncation level $J$, for the hierarchical procedure, for the ground truth $f_0^{(1)}$ and sample sizes $n\in\{500,1000,5000\}$. Both diagnostics are computed jointly from the retained iterates of the three chains.}\label{Tab:SimMixing}
\end{table}

%
%
%

\subsection{Additional results}
\label{Subsec:SimAdditional}

\begin{figure}[htbp]
\centering
\begin{subfigure}{0.32\textwidth}\centering
\includegraphics[width=\linewidth]{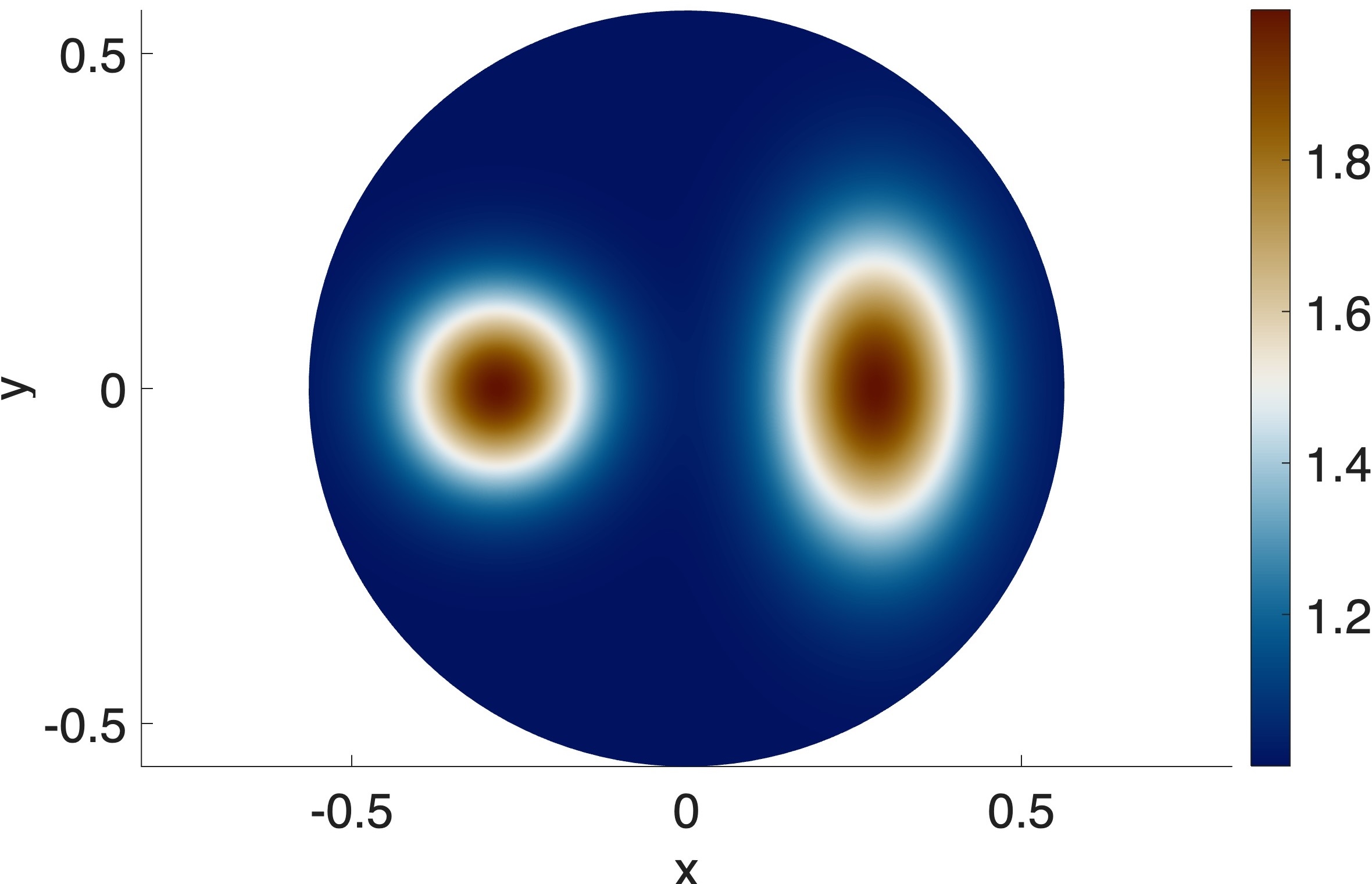}
\caption{$f_0^{(2)}$}
\end{subfigure}\hfill
\begin{subfigure}{0.32\textwidth}\centering
\includegraphics[width=\linewidth]{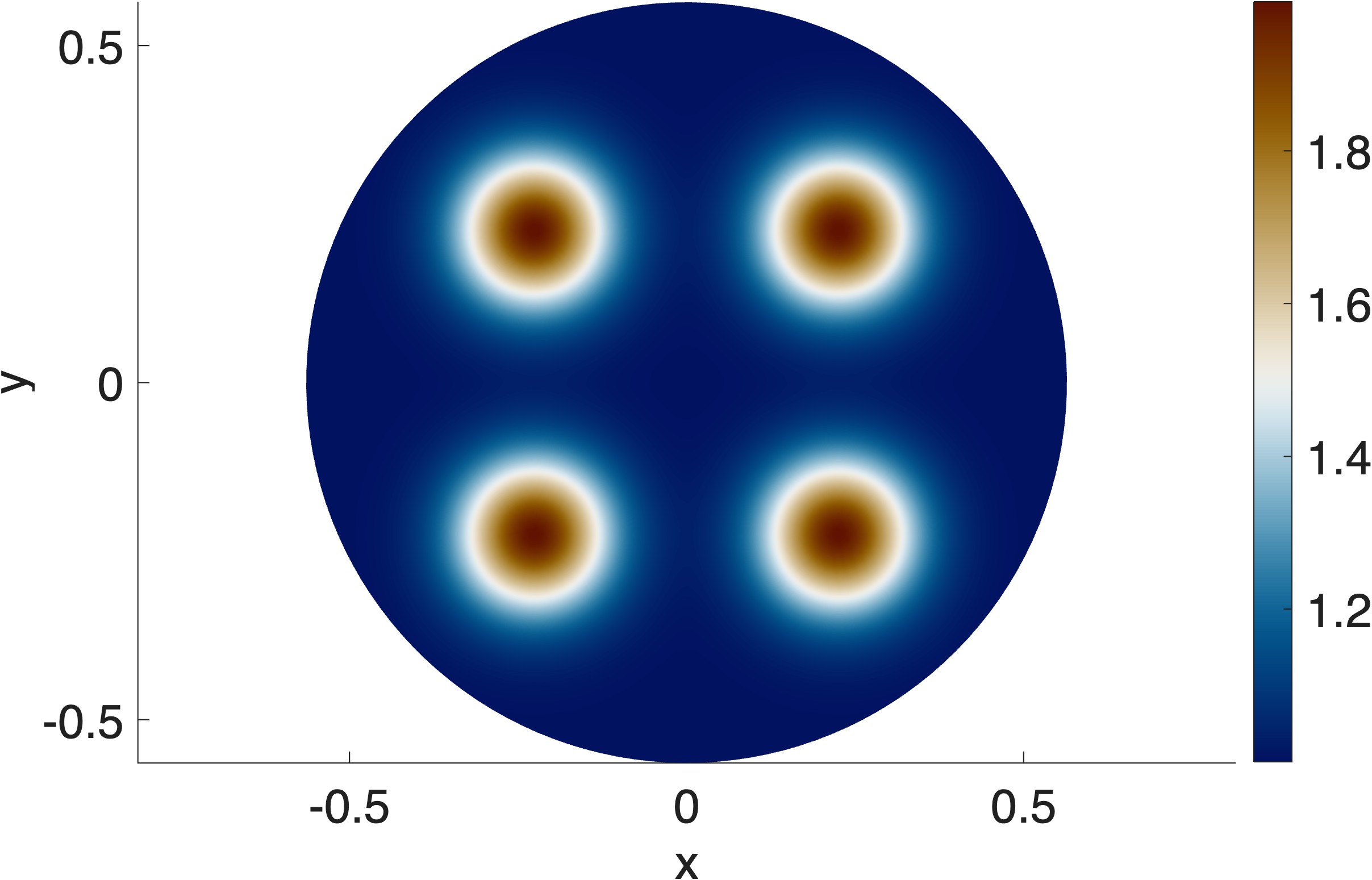}
\caption{$f_0^{(3)}$}
\end{subfigure}\hfill
\begin{subfigure}{0.32\textwidth}\centering
\includegraphics[width=\linewidth]{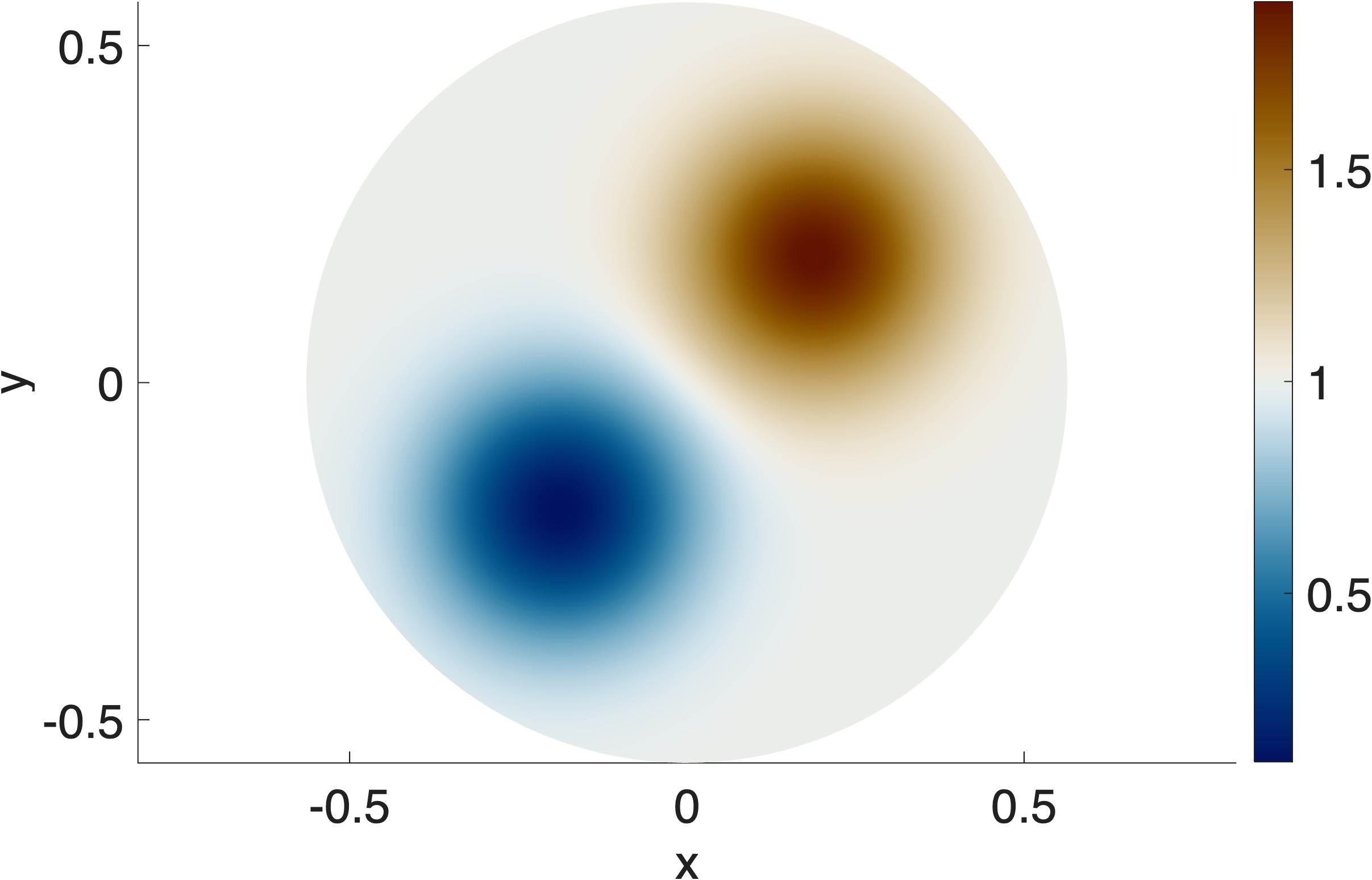}
\caption{$f_0^{(4)}$}
\end{subfigure}

\medskip

\begin{subfigure}{0.32\textwidth}\centering
\includegraphics[width=\linewidth]{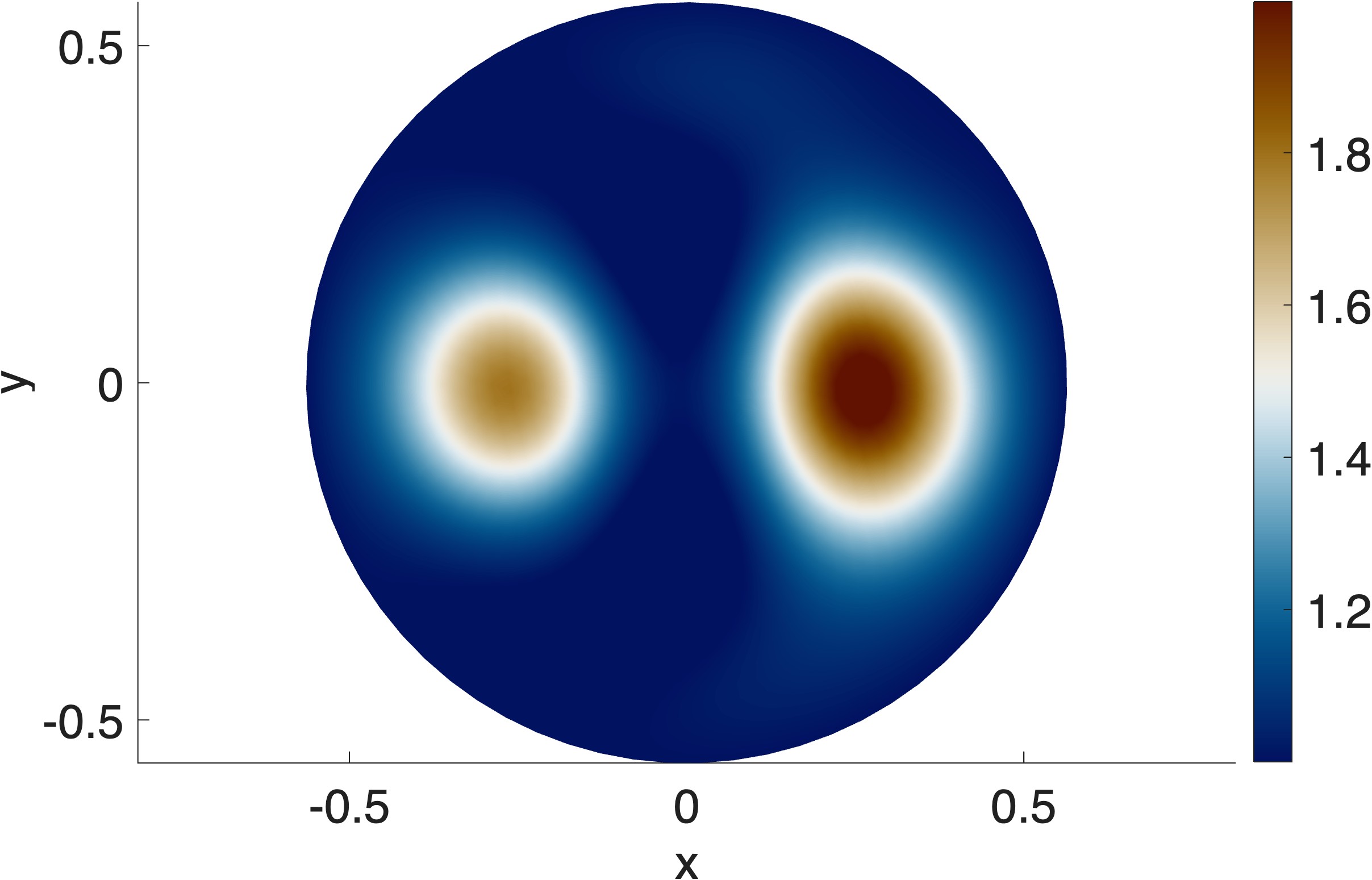}
\caption{EB, $f_0^{(2)}$}
\end{subfigure}\hfill
\begin{subfigure}{0.32\textwidth}\centering
\includegraphics[width=\linewidth]{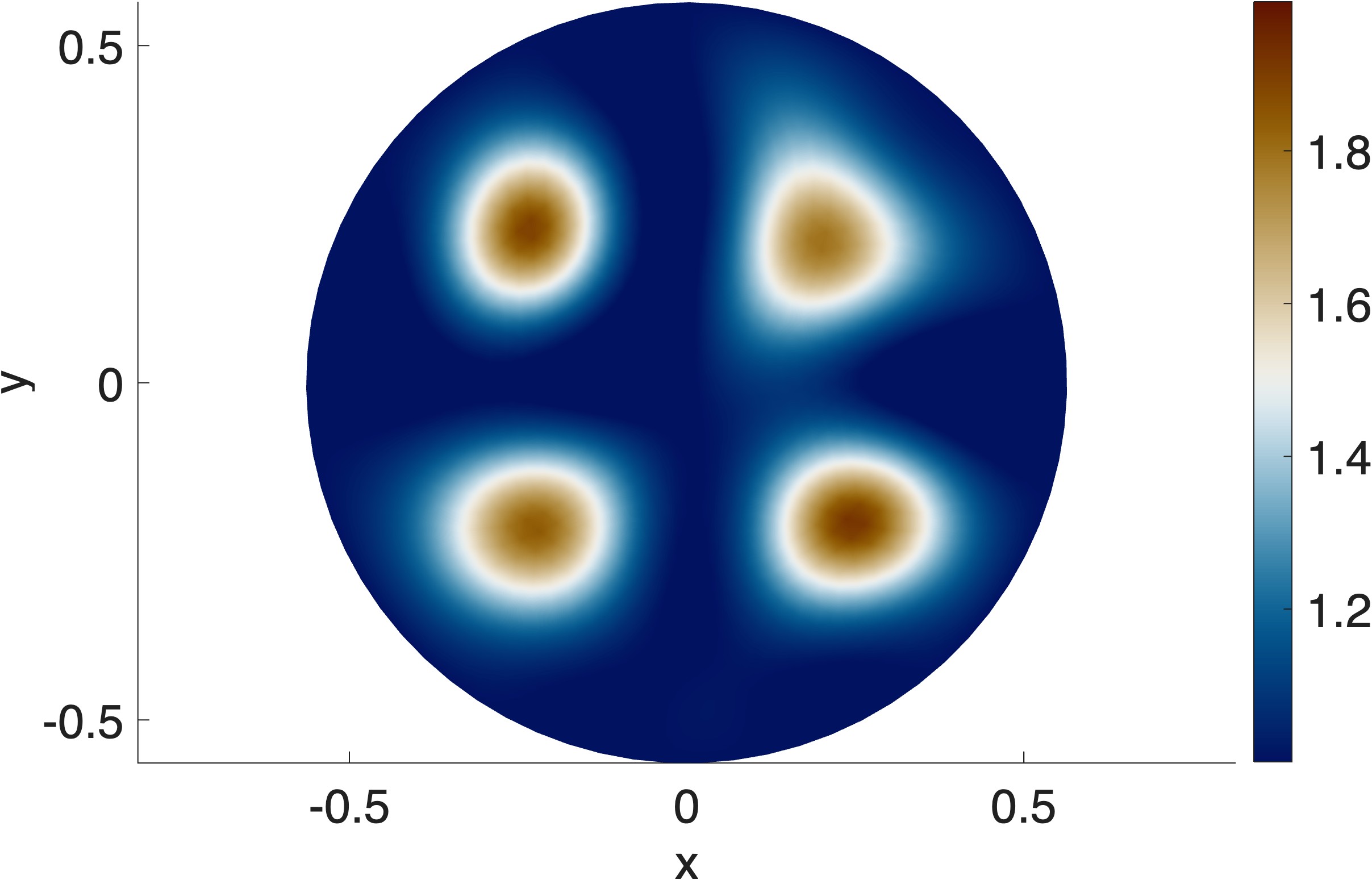}
\caption{EB, $f_0^{(3)}$}
\end{subfigure}\hfill
\begin{subfigure}{0.32\textwidth}\centering
\includegraphics[width=\linewidth]{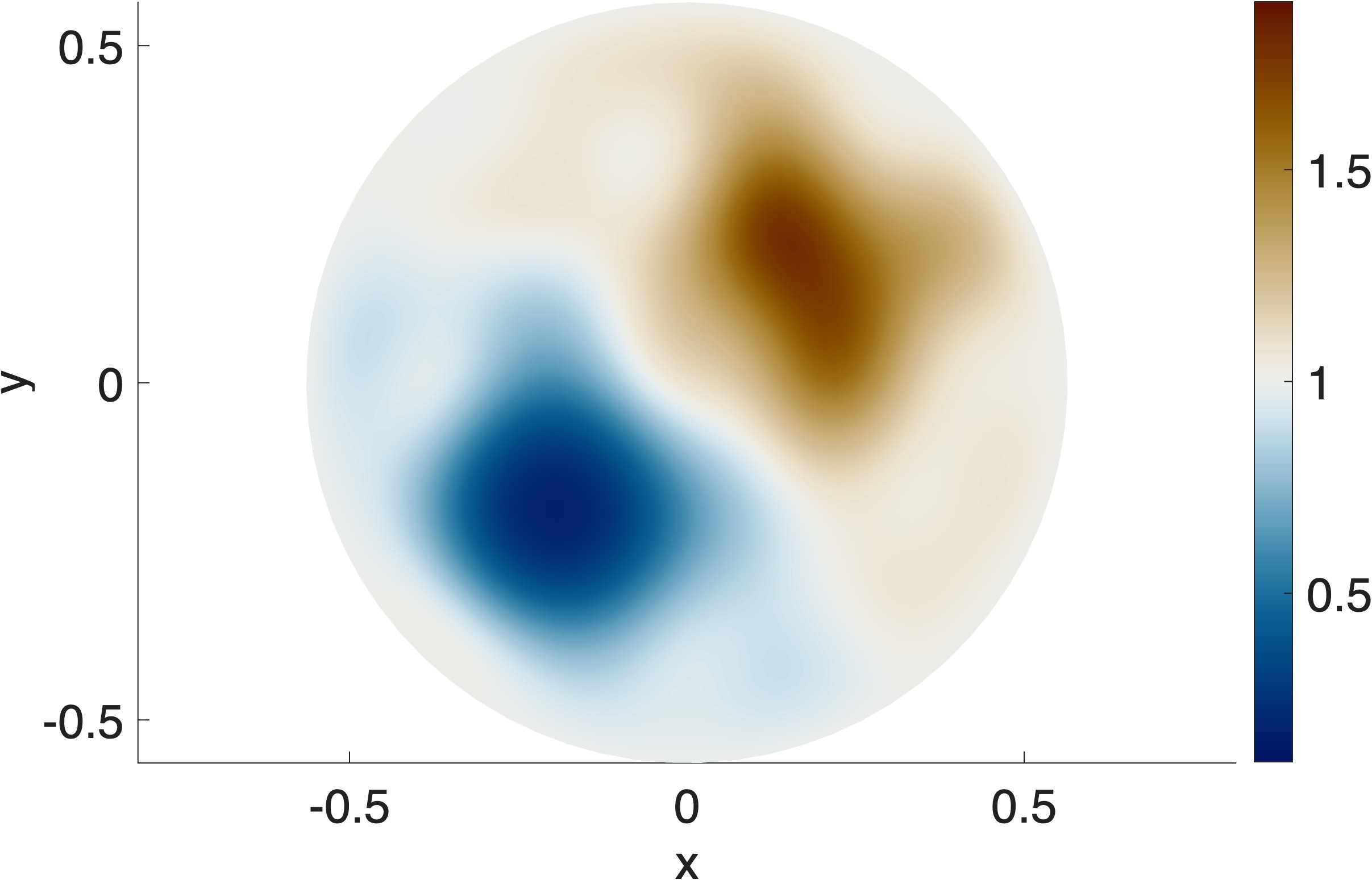}
\caption{EB, $f_0^{(4)}$}
\end{subfigure}

\medskip

\begin{subfigure}{0.32\textwidth}\centering
\includegraphics[width=\linewidth]{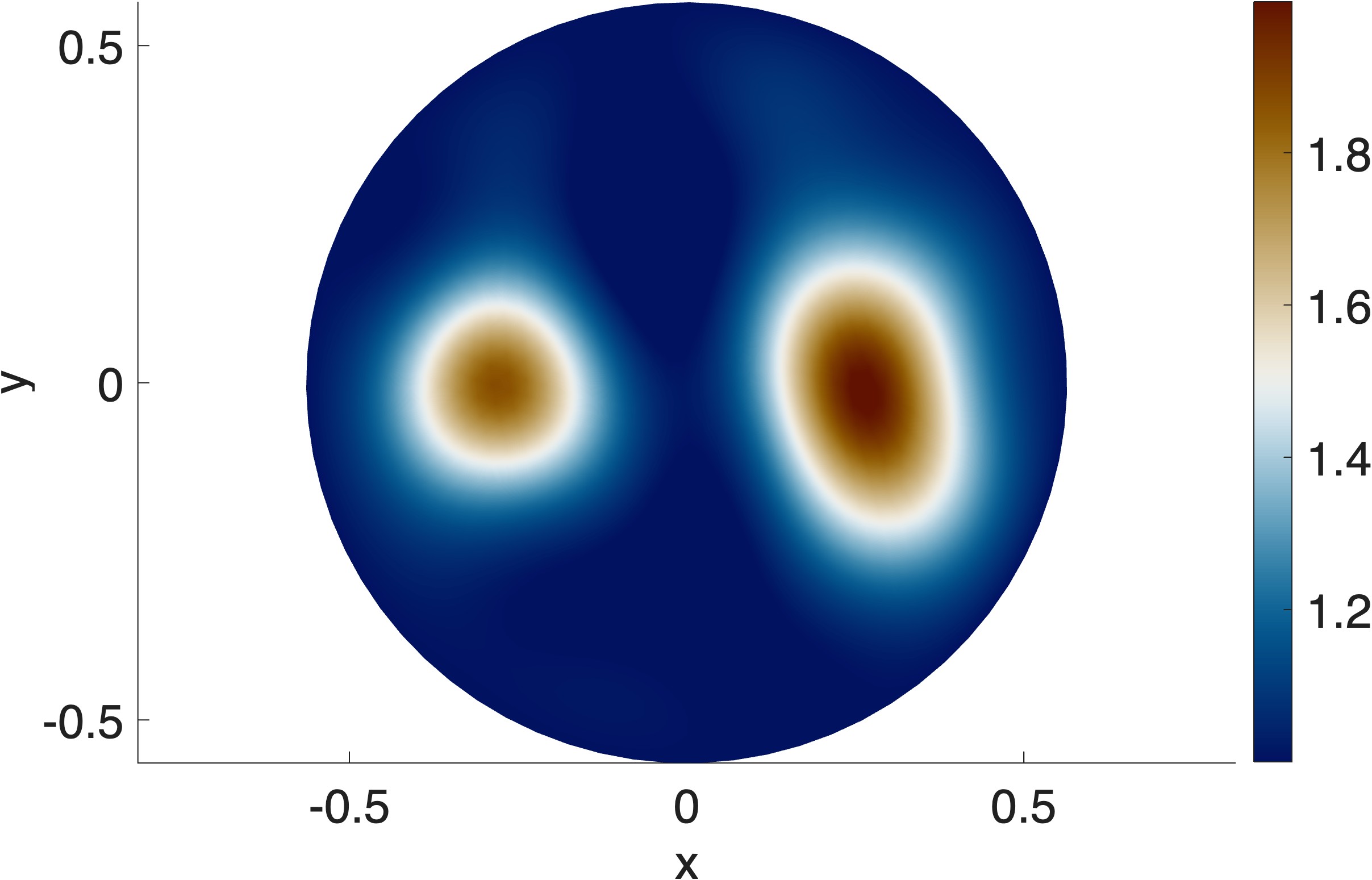}
\caption{HB, $f_0^{(2)}$}
\end{subfigure}\hfill
\begin{subfigure}{0.32\textwidth}\centering
\includegraphics[width=\linewidth]{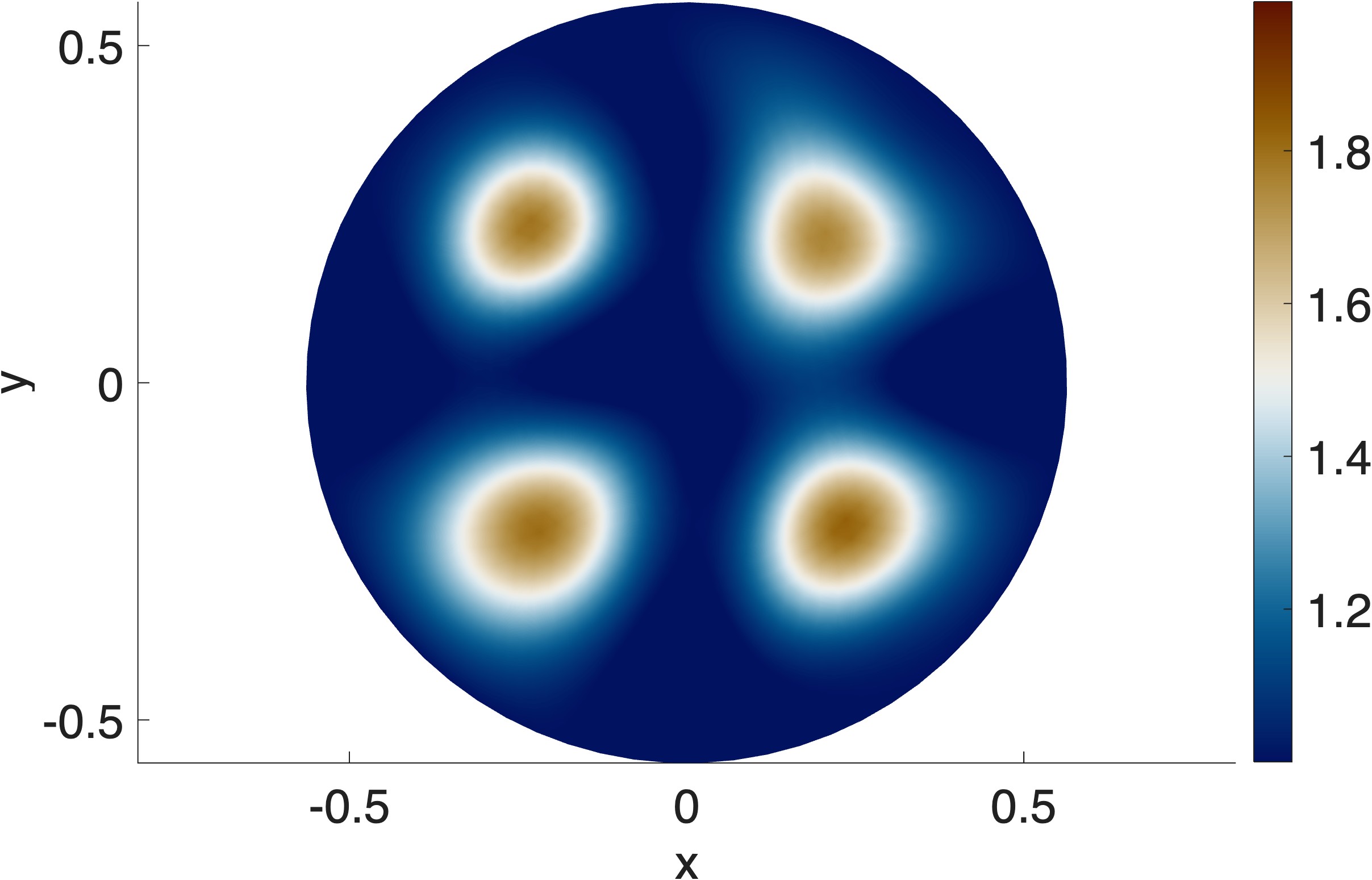}
\caption{HB, $f_0^{(3)}$}
\end{subfigure}\hfill
\begin{subfigure}{0.32\textwidth}\centering
\includegraphics[width=\linewidth]{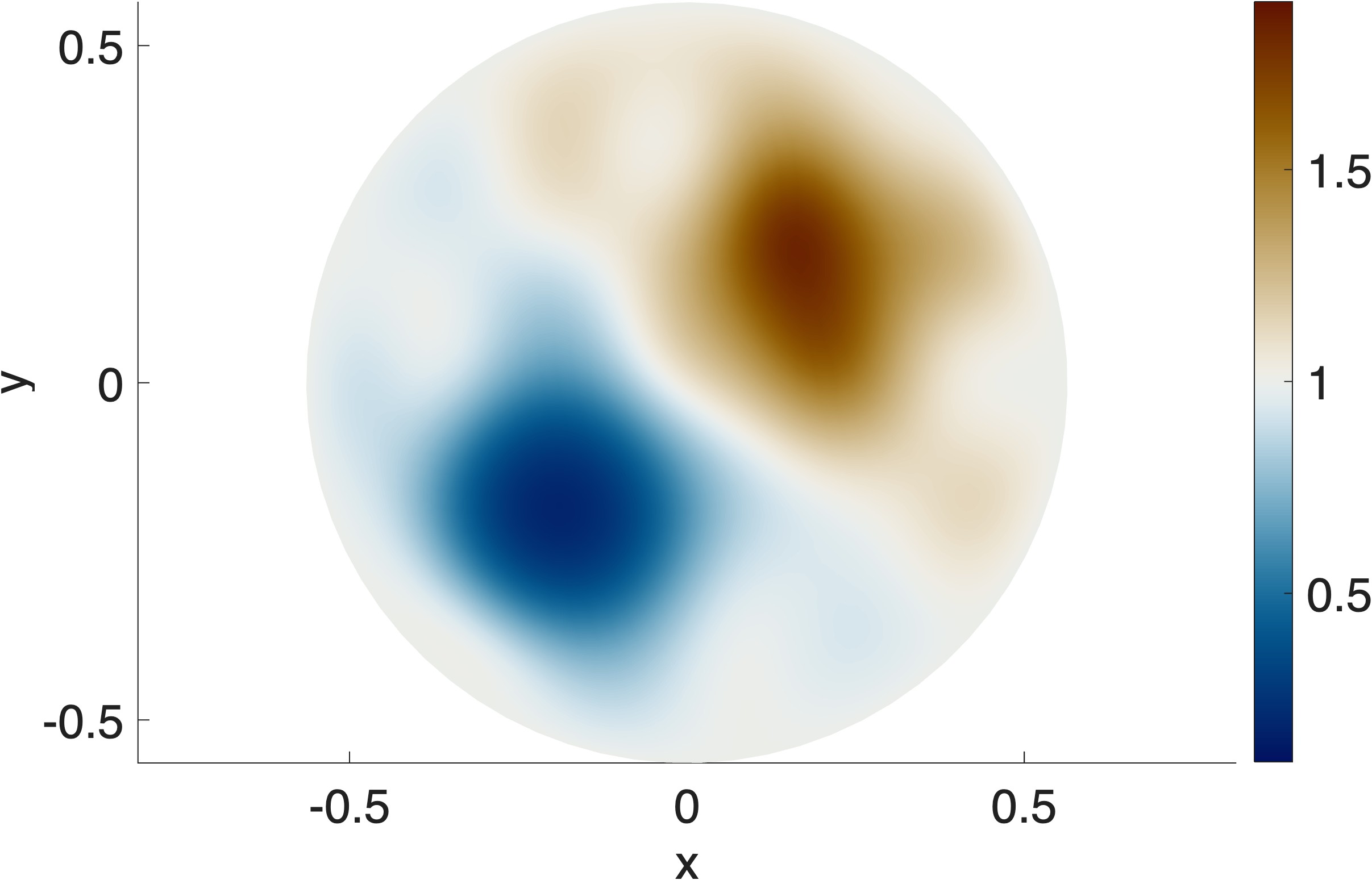}
\caption{HB, $f_0^{(4)}$}
\end{subfigure}
\caption{The ground truths $f_0^{(2)}$, $f_0^{(3)}$ and $f_0^{(4)}$ (top row), and the corresponding empirical Bayes (middle row) and hierarchical Bayes (bottom row) reconstructions, for $n=5000$.}
\label{Fig:SimOther}
\end{figure}

Figure \ref{Fig:SimOther} displays the ground truths $f_0^{(2)}$, $f_0^{(3)}$ and $f_0^{(4)}$ defined in Section \ref{Subsec:SimSetup} (top row), together with the corresponding posterior means obtained with the empirical Bayes procedure (middle row) and the hierarchical Bayes procedure (bottom row), for sample size $n=5000$. The associated relative $L^2$-estimation errors, including those of the MAP estimator, the approximate MMLEs $\widehat J_n$ and the posterior summaries of $J$ under the hierarchical Bayes procedure are reported in Table \ref{Tab:SimErrors} for all the considered sample sizes $n\in\{500,1000,5000\}$.

\clearpage 

\bibliography{References}

\end{document}